 \documentclass[a4paper, 11pt, reqno]{amsart} 
\usepackage{mathrsfs}
\usepackage[normalem]{ulem}
\usepackage{amsmath, amsthm, thmtools, amssymb, tikz, standalone} 
\usepackage{bbm}
\usepackage{bm}
\usepackage[utf8]{inputenc} 
\usepackage{graphicx} 
\usepackage[small]{caption}
\usetikzlibrary{arrows,calc,arrows.meta,decorations.pathreplacing,positioning}
\usepackage{stmaryrd}
\usepackage{mathtools}

\usepackage{lmodern} 
\usepackage[T1]{fontenc} 

\usepackage{enumitem} 
\usepackage{verbatim} 
\usepackage{color}
\usepackage{xcolor}
\usepackage{tabularx}
\usepackage{xspace}

\usepackage[colorlinks=true,linkcolor=blue!95!black, citecolor = green!55!black,bookmarksdepth=3]{hyperref}

\usepackage[letterpaper,nomarginpar]{geometry}

\usepackage[capitalise]{cleveref}
\numberwithin{equation}{section}

\newcommand{\R}{\mathbb{R}}
\newcommand{\E}{\mathbb{E}}

\newcommand{\N}{\mathbb{N}}
\newcommand{\Z}{\mathbb{Z}}
\newcommand{\C}{\mathbb{C}}

\newcommand{\fc}{\mathfrak{c}}

\newcommand{\cC}{\mathcal{C}}

\newcommand{\cI}{\mathcal{I}}
\newcommand{\cA}{\mathcal{A}}
\newcommand{\cB}{\mathcal B}
\newcommand{\cP}{\mathcal P}

\newcommand{\cE}{\mathcal{E}}
\newcommand{\cG}{\mathcal{G}}

\newcommand{\cL}{\mathcal L}

\newcommand{\cT}{\mathcal{T}}

\newcommand{\cW}{\mathcal{W}}
\newcommand{\cJ}{\mathcal{J}}
\newcommand{\cS}{\mathcal{S}}
\newcommand{\cY}{\mathcal{Y}}

\renewcommand{\P}{\mathbb{P}}

\newcommand{\ind}[1]{\mathbbm{1}_{\{ #1\}}}

\newcommand{\ep}{\varepsilon}

\renewcommand{\th}{\textsuperscript{th}\xspace}

\renewcommand{\flat}{\mathrm{flat}}

\newtheorem{maintheorem}{Theorem}
\newtheorem{maincoro}[maintheorem]{Corollary}

\newtheorem{theorem}{Theorem}[section]

\newtheorem*{theorem*}{Theorem}
\newtheorem{lemma}[theorem]{Lemma}

\newtheorem{proposition}[theorem]{Proposition}

\newtheorem{corollary}[theorem]{Corollary}

\newtheorem{convention}[theorem]{Convention}

\newtheorem*{questions*}{Questions}

\theoremstyle{definition}{

\newtheorem{definition}[theorem]{Definition}
\newtheorem*{definition*}{Definition}
\newtheorem*{example*}{Example}
\newtheorem*{examples*}{Examples}
\newtheorem{remark}[theorem]{Remark}
\newtheorem*{remark*}{Remark}

\newtheorem*{claim*}{Claim}
}

\newcommand{\norm}[1]{\left\Vert #1 \right\Vert}

\renewcommand{\bar}[1]{\overline{#1}}

\newcommand{\Var}{\operatorname{Var}}
\newcommand{\one}{\mathbbm{1}}
\newcommand{\given}{\;\big|\;}

\newcommand{\Cl}{\mathsf{Cl}}
\newcommand{\Ceil}{\mathsf{Ceil}}
\newcommand{\Cpts}{\mathsf{Cpts}}

\renewcommand{\H}{\mathbb{H}}

\newcommand{\sH}{\mathsf{H}}
\renewcommand{\u}{\mathsf{u}}
\renewcommand{\v}{\mathsf{v}}
\newcommand{\RW}{\mathsf{RW}}
\newcommand{\w}{\mathsf{w}}
\newcommand{\z}{\mathsf{z}}
\newcommand{\x}{\mathsf{x}}
\newcommand{\y}{\mathsf{y}}
\newcommand{\sX}{\mathsf{X}}

\newcommand{\sfL}{\mathsf{L}}
\newcommand{\sfR}{\mathsf{R}}
\newcommand{\sfA}{\mathsf{A}}
\newcommand{\sfS}{\mathsf{S}}
\newcommand{\btl}{\blacktriangleleft}
\newcommand{\btr}{\blacktriangleright}

\newcommand{\midd}{\ \Big|\ }
\newcommand{\diff}{\mathrm d}
\newcommand{\mrm}{\mathrm}
\newcommand{\msf}{\mathsf}
\newcommand{\bP}{\mathbf{P}}
\newcommand{\intint}[1]{\llbracket#1\rrbracket}

\makeatletter
\crefname{assumption}{Assumption}{Assumptions}
\makeatother

\newcommand{\fh}{\mathfrak{h}} 
\newcommand{\cR}{\mathcal{R}} 
\newcommand{\wR}{\widetilde{\mathcal{R}}} 
\newcommand{\fW}{\mathfrak{W}} 

\makeatletter
\renewcommand{\l@subsection}{\@tocline{2}{0pt}{2pc}{}{}}
\makeatother

\title[The 1:2:3 scaling relation for SOS level lines]{The 1:2:3 scaling relation for SOS level lines}
\author[J. Chen, M. Hegde, Y. H. Kim, and C. Serio]{Joseph Chen, Milind Hegde, Yujin H. Kim, and Christian Serio}
\allowdisplaybreaks
\begin{document}

\begin{abstract}
We study the $(2+1)\mathrm{D}$ Solid-on-Solid (SOS) model above a hard wall in a box of side length $L$ and zero boundary conditions.
This is a classical integer-valued random surface model for the formation of crystals. The macroscopic geometry of the surface is described by $\asymp \log L$-many nested level lines, whose joint scaling limit features four flat facets and non-Gaussian fluctuations from these flat facets.
We prove that the fluctuations of the level lines of the SOS model  from their flat facets satisfy a 1:2:3 scaling relation: they are typically of size $L^{1/3}$ and have correlation length $L^{2/3}$. This resolves a question from Caputo--Martinelli--Lubetzky--Sly--Toninelli (2012). We also establish Tracy--Widom-type upper-tail bounds for the one-point distribution of every level line. 

Towards these results, we develop a collection of estimates for Ising-type polymers and 2D random walks in a half-space holding uniformly over boundary conditions that can be superdiffusive. These extend results of many previous works on Ising-type polymers. We expect these estimates to find applications in several similar problems involving  1D interfaces in lattice models.
\end{abstract}

{\mbox{}
\maketitle
}
\vspace{-1cm}

\setcounter{tocdepth}{1}
\tableofcontents
\vspace{-1cm}

\section{Introduction}
A natural setting for the emergence of random surfaces in lattice statistical mechanics is \emph{phase coexistence}: 
the presence of two thermodynamically stable phases in direct contact, such as the presence of a liquid droplet or a solid crystal in a medium of a different phase. In this setting, the \emph{interface} separating the two phases forms a surface which can be modeled probabilistically.

\subsection{The SOS model} The focus of this paper is the $(2+1)$D Solid-on-Solid (SOS) model, a canonical interface model for phase coexistence in 3D space (so that interfaces are 2D surfaces) first introduced in the early 1950s by Burton--Cabrera--Frank  \cite{BCF51} and Temperley \cite{Temperley52} in the context of crystal formation. In particular, we consider the SOS model on the integer square $\Lambda_L := \llbracket -L, L\rrbracket \times \llbracket 0,2L \rrbracket$ at large inverse-temperature $\beta>0$, with zero boundary conditions, and a floor at height $0$: denoting by $\u \sim \v$ a pair of adjacent sites $\u,\v\in \Z^2$ and setting $\varphi_\u = 0$ for all $\u \not \in \Lambda_L$, the model assigns a height function $\varphi : \Lambda_L \to \Z_{\geq 0}$ the probability
\begin{equation}\label{eq:def-SOS}
    \pi_L^0(\varphi) \propto \exp \left( -\beta \sum_{\u \sim \v} |\varphi_\u -\varphi_\v| \right)\,.
\end{equation}
We now discuss the important roles played by dimension $(2+1)$, the low temperature, and the~floor.

Beyond its obvious relevance to 3D space, dimension $(2+1)$ is particularly interesting for the SOS model because it is the only dimension featuring the \emph{roughening}, or BKT, phase transition. In the $(2+1)$D SOS model \emph{with no floor} ($\varphi$ takes values in $\Z$ not just $\Z_{\geq 0}$), the following has been shown: (i) (\emph{Localization}) for large $\beta$, the surface is rigid at height $0$, in that, e.g., $|\varphi_\u|$ has exponential tails for $\u$ in the bulk \cite{BW82}; (ii) (\emph{Delocalization}) for small $\beta$, Fr\"ohlich--Spencer showed in a pioneering work that $\Var(\varphi_\u)\to\infty$, and in fact diverges like $\log L$. In a recent breakthrough, Lammers \cite{lammers22} showed that the phase transition is sharp and continuous. In $(1+1)$D, the interface is delocalized for all $\beta >0$ \cite{Temperley52}, and in $(d+1)$D for $d\geq 3$, the interface is always localized \cite{gopfert-mack,bricmont-fontaine-lebowitz}.

We consider the surface in the large $\beta$ regime (low temperature), with the restriction that the surface lies above a floor, also called a hard wall (the assumption $\varphi \geq 0$). 
In the context of phase coexistence, 
introducing a floor at height $0$ with zero boundary conditions models a crystal forming on a hard substrate (rather than ``floating'' in the middle of a bulk medium). While the surface in the no-floor setting lies essentially flat, the presence of a floor results in a fascinating geometry due to entropic repulsion: the surface no longer stays flat but is repelled to a diverging height in order to gain entropy.
A first observation was made by Bricmont, El-Mellouki, and Fr\"ohlich \cite{BEF86}, who showed $\pi_L^0(\varphi_\u) \asymp \frac{1}{\beta} \log 2L$, with implied constants independent of $\beta$. 
This was improved to $\pi_L^0(\varphi_\u) = \frac{1}{4\beta} \log 2L+O(1)$ by Caputo et\ al.\ \cite{CLMST14}, where it was also shown that $(1-\ep_\beta)(2L)^2$ sites lie at such a height with high probability. 

While the typical height of the surface is microscopic ($\asymp \log L$), striking macroscopic properties were uncovered in a sequel paper of Caputo et\ al.\ \cite{jems} through the surface's \emph{$h$-level lines}: the collection of loops formed by placing dual edges between each pair $\u\sim\v$ such that $\varphi_\u < h$ and $\varphi_\v \geq h$. To account for local thermal fluctuations, we (generously) call an $h$-level line \emph{macroscopic} if its length exceeds $\log L$. 
Observe that the zero boundary conditions induces a sequence of nested level lines: consider the connected component $\mathfrak{C}_h$ of sites of height $\leq h-1$ that includes the boundary sites. Its inner boundary is a $h$-level line, it is a loop, and for all $h\geq 1$ these level lines are nested. 
The  results of \cite{jems} state that these are the \emph{only} macroscopic level lines:

\begin{figure}
  \centering
  \raisebox{-0.5\height}{%
    \includegraphics[width=0.31\linewidth]{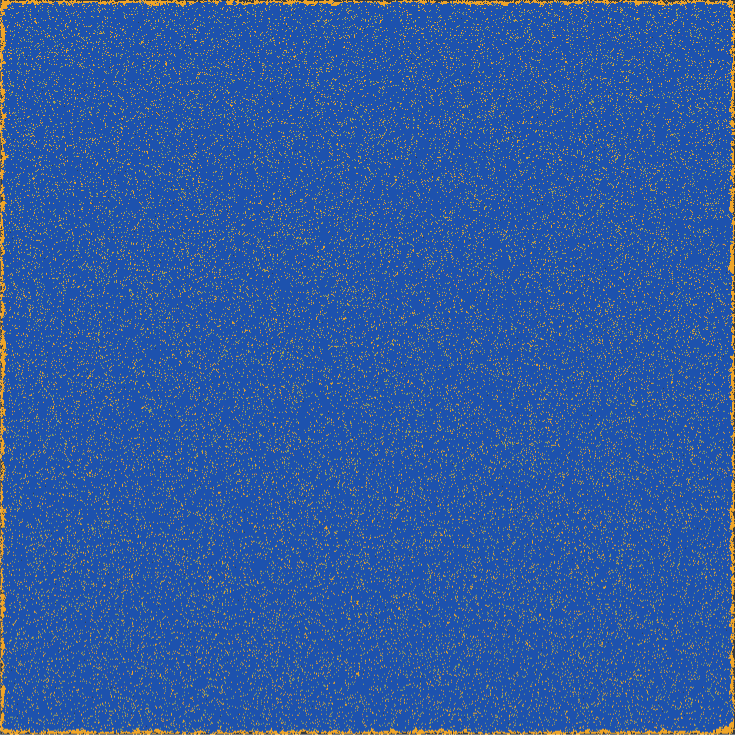}}%
    \hfill
  \raisebox{-0.5\height}{%
    \includegraphics[width=0.31\linewidth]{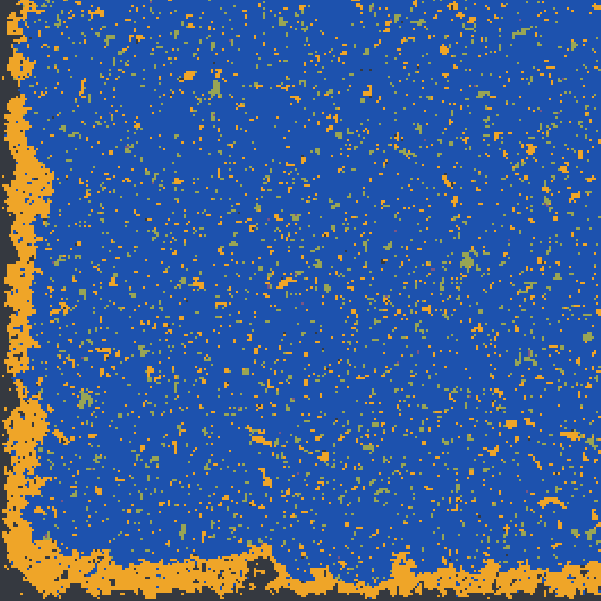}}%
  \hfill
 \raisebox{-0.5\height}{%
  \includegraphics[
    trim=5.8bp 5.8bp 5.8bp 5.8bp,
    clip,
    width=0.31\linewidth
    ]{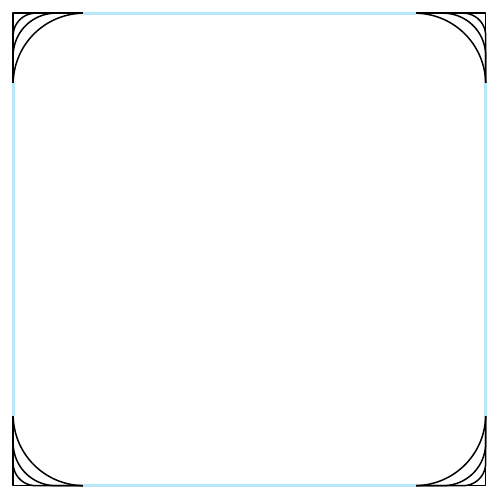}}
  \caption{(Left) Simulation of an SOS surface at $\beta=1$ in a square of side-length 3000. (Middle) The same simulation, zoomed in around the bottom-left corner. (Right) A sketch of the limit shape $\{\mathcal{W}_j\}_{j\in \N}$, flat facets colored in light blue.}
  \vspace{-0.5 em}
  \label{fig:limit-shape}
\end{figure}

\begin{theorem*}[{\cite{jems}, Theorems 1, 2, 3}]
For all $\beta$ sufficiently large, the following hold with $\pi_L^0$-probability tending to $1$ as $L\to\infty$:
\begin{enumerate}
    \item There exists a random $\fh \in \{\lfloor\frac{1}{4\beta} \log 2L\rfloor-1, \lfloor\frac{1}{4\beta} \log 2L\rfloor\}$ such that at least a $(1-\ep_\beta)$-fraction of sites $\u \in \Lambda_L$ have height $\varphi_\u = \fh$, where $\ep_\beta \to0$ as $\beta\to\infty$.

    \item (Wedding cake shape) There are no macroscopic $h$-level lines for $h >\fh$.  For each $j \in \{1, \dots, \fh\}$, define\footnote{
    By this indexing, $\cL_j$ is the ``$j$th level line from the top’’. We note  $\cL_j$ is also sometimes defined via a splitting rule, like as for Ising contours. Our proofs hold for either definition.} 
    $\cL_j$ to be the $(\fh-(j-1))$-level line forming the inner boundary of $\mathfrak{C}_{\fh-(j-1)}$. Then 
    $\cL_j$ is a macroscopic loop, and it is the \emph{unique} macroscopic $(\fh-(j-1))$-level line.

    \item (Scaling limit) For ``typical''\footnote{I.e., for any sequence $L$ such that the fractional part of $\frac{1}{4\beta}\log 2L$ converges to a limit different from an explicit constant $\lambda_c(\beta)$. \label{footnote:typical-sequences}} diverging sequences of $L$, 
    the collection of re-scaled macroscopic level lines $L^{-1}\cL_j$ converges to a deterministic collection of nested convex loops $\{\cW_1 \subset \cW_2 \subset \dots\}$. The limit shape $\{\cW_j\}_{j\in \N}$ possesses four flat facets: the limit shape coincides with the portion of the boundary of the square $[ -1, 1] \times [ 0,2]$ that lies at distance $ >\ep_\beta^*$ from the four corners of the square, where $\ep_\beta^* \searrow  0$ as $\beta \to\infty$.
\end{enumerate}
\end{theorem*}

See Figure~\ref{fig:limit-shape}. Each $\cW_j$ is formed by tiling the square with a dilation of a Wulff shape. The theorem was extended to all diverging sequences of $L$  (not just ``typical'' ones) in \cite[Theorem~1.4]{CL_DG_LL2}.

\subsubsection{The SOS level lines} In words, the above theorem states that the SOS surface resembles a wedding cake: a stack of $\fh$ shrinking layers of height $1$ sitting on the square ``plate'' $\Lambda_L$. The boundaries of these layers, viewed from above, are the  level lines $\cL_j$. At the $1/L$-resolution of the scaling limit, the level lines all merge with the boundary of the square, except at the corners, where they separate macroscopically. Due to this separation, the level lines do not interact and are therefore expected to have independent Gaussian fluctuations around their scaling limits at the corners (in particular, $\sqrt{L}$-sized fluctuations).

\begin{figure}
    \centering
    \raisebox{-0.5\height}{
    \includegraphics[width=0.55\linewidth]{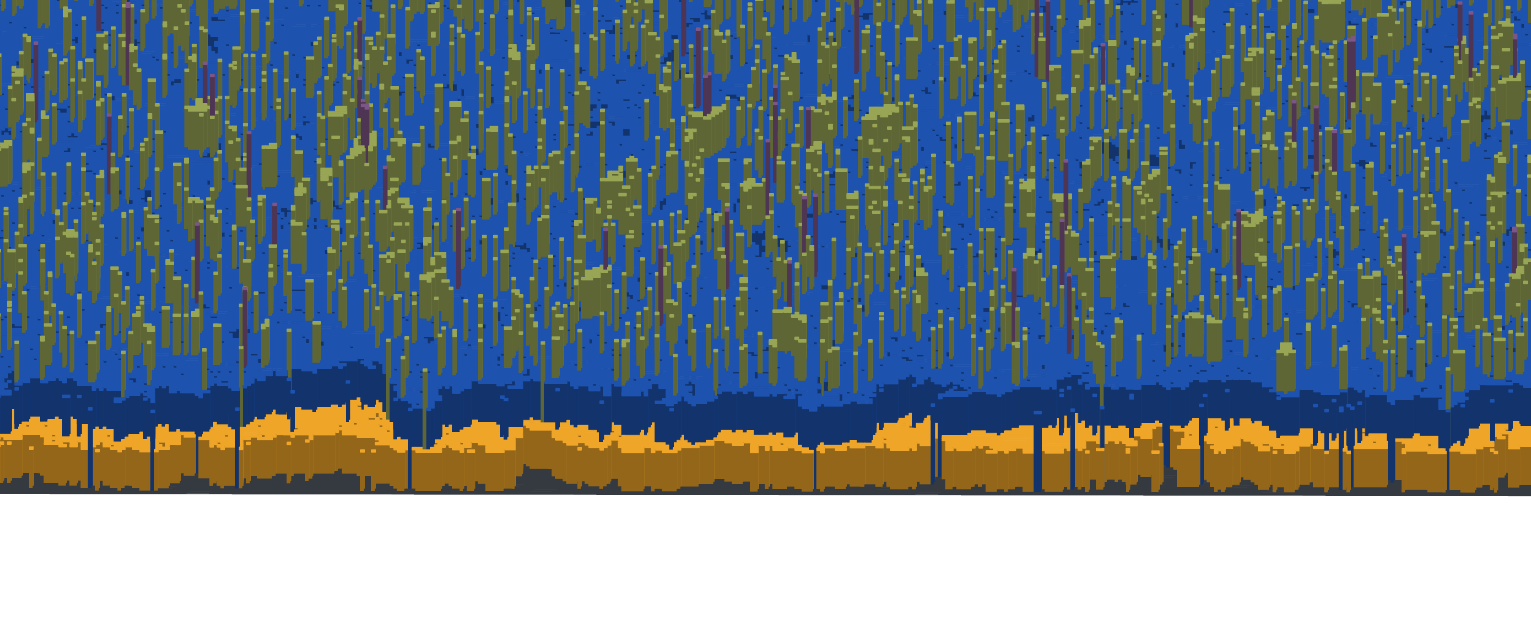}
    }
    \hfill 
    \raisebox{-0.4\height}{
    \includegraphics[width = 0.41 \linewidth]{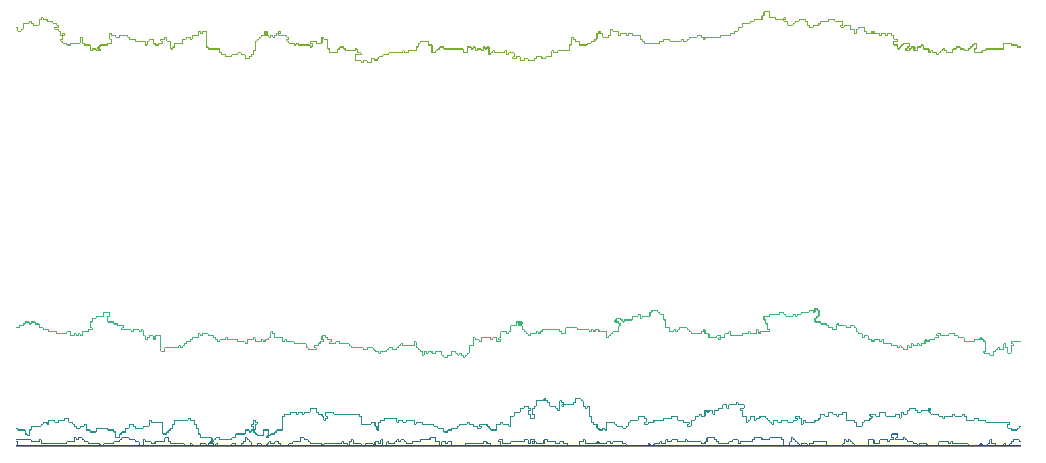}
    }
    \vspace{-1.75 em}
    \caption{(Left) SOS surface from Fig.\ \ref{fig:limit-shape}, viewed in 3D, zoomed in around $L \,\mathcal{I}_{\flat}$. \\ (Right) Simulation of an effective model of the level lines, given by the right-hand side of \eqref{eq:approximate-level-line-ensemble-law} without the $\Phi_\beta$ and $o(1)$ terms, above $L \, \mathcal{I}_\flat$ at $\beta=1$, $L= 6\times 10^6$.}
    \vspace{-0.5 em}
    \label{fig:level-lines}
\end{figure}

Much of the attention on the SOS model since \cite{jems} has been focused on understanding the fluctuations of the level lines along the flat facets, which are predicted to be non-Gaussian. There, the picture is much less clear since the level lines are trivialized at the resolution of the scaling limit. Without loss of generality, we investigate the fluctuations above the \textit{bottom} flat facet: let
\begin{align}\label{def:Iflat}
    \cI_\flat \times \{0\} \subset \partial Q
\end{align}
denote the bottom flat facet in the limit shape $\{\cW_j\}_{j\in \N}$, where $Q := [-1,1]\times[0,2]$. 
For each $j\in \{1,\dots,\fh\}$ and $x \in \Z$, define the \emph{fluctuation of $\cL_j$ above $x$} by
\begin{align}\label{def:Lj}
    \cL_j(x) := \begin{cases}
        \sup\{y \leq L : (x,y) \in \cL_j \} &\text{if } \cL_j \cap \{(x,y) : y \in \R\} \neq \emptyset \\
        -\infty &\text{otherwise.}
    \end{cases}
\end{align}
Note  for any $\ep \in (0,1)$, the collection of level lines $\{\cL_j(x): x\in (1-\ep) L \,\cI_\flat\}_{j=1}^{\fh} \subset \R^2$ forms a stack of non-intersecting open contours in the plane, such that $\cL_1$, the boundary of the highest layer of the surface, lies at the top of the stack, see Figure~\ref{fig:level-lines}.

The final theorem in \cite{jems} states that, with $\pi_L^0$-probability tending to $1$ as $L\to\infty$, 
\begin{align}\label{eq:jems-UB-informal}
    \max_{x \in (1-\ep)L\, \cI_\flat} \cL_1(x) \leq L^{\frac13+\eta}\,,
\end{align}
for any $\ep, \eta \in (0,1)$.
The presence of the $\eta$ in \eqref{eq:jems-UB-informal} is reflective of the maximum being taken over an interval which far exceeds the correlation length of $\cL_1$---the scale at which one observes typical fluctuations for the process---so that anomalous deviations occur.
Indeed, crucial to understanding the topmost level lines as stochastic processes is their \emph{scaling relation}, formulated as follows:
\begin{questions*}
Fix $\ep\in(0,1)$ and $j\in\N$. 
\begin{enumerate}
    \item (Typical fluctuations) For a fixed point $x_0 \in (1-\ep) L\, \cI_\flat$, what is the typical size of $\cL_j(x_0)$?

    \item (Correlation length) What is the largest length of an interval $\cJ \subset (1-\ep) L\, \cI_\flat$ such that $\max_{x \in \cJ} \cL_j(x) \asymp \cL_j(x_0)$?
\end{enumerate}
\end{questions*}

\subsection{Main results}\label{subsec:main-results}
Our main theorem resolves Questions 1 and 2 for every top level line.

\begin{maintheorem}\label{mainthm:scaling-relation}
For all $\beta>0$ sufficiently large and for any fixed $j\in \N$, the $j$th level line from the top $\cL_j$ exhibits a 1:2:3 scaling relation:  $\cL_j$ has typical fluctuations of size $L^{1/3}$ and correlation length of size $L^{2/3}$,
with $\pi_L^0$-probability tending to $1$ as $L\to\infty$. In particular, for any $n \in\N$ and $T>0$, the sequence of vectors (indexed by $L$)
\[
      \Big(\, L^{-1/3} \max_{x\in [-T,T]}\cL_j(x L^{2/3})\,,\, L^{-1/3} \min_{x\in [-T,T]} \cL_j(xL^{2/3}) \,\Big)_{j=1}^n\,, \qquad L \in \N
\]
is tight in $(0,\infty)^{2n}$.
\end{maintheorem}
The 1:2:3 scaling relation is shared by a host of fascinating models. Notably, it is the conjectured scaling relation of the Kardar--Parisi--Zhang (KPZ) universality class. As we explain in \cref{subsec:kpz}, the mechanism by which 1:2:3 scaling is expected to arise in the KPZ universality class is similar to that of the SOS level lines.
However, within the KPZ universality class, the 1:2:3 scaling relation has been shown almost exclusively for models which are \emph{exactly solvable} or possess a \emph{Gibbs property}; the only two exceptions of which we are aware are \cite{bks12, QS}. 
The SOS level lines lack both these properties, and, though they share the same scaling relation, are not expected to lie in the same universality class.

In lattice models of phase separation, an exact 1:2:3 scaling relation (with no logarithmic corrections)  has been shown for the interface in the low temperature 2D Ising model at critical prewetting \cite{GaGh21,ioffe2022critical}, where there is a single ``level line,'' and in the work of the first author and Lubetzky on the $|\nabla \varphi|^p$ model with $p>1$ \cite{CL_DG_LL}, where there are a diverging number of level lines as in the SOS model, but the level lines each live on different scales so that they do not interact. In \cite{ioffe2022critical}, a coupling is made between the Ising interface and an \emph{area-tilted random walk} via an Ornstein--Zernike coarse-graining theory. The 1:2:3 scaling relation has been shown in great generality for 1D area-tilted random walks and random walks/Brownian motion conditioned to avoid curved barriers \cite{FS05,HV-randomwalks,ISV14,ott-velenik-rw}. In \cref{subsec:phase-separation}, we review the literature around phase separation models and 1:2:3 scaling.

In work of the third author with Caddeo and Lubetzky \cite{CKL24}, 1:2:3 scaling was shown in the sense of a \emph{lower bound} for the top level line $\cL_1$: they proved $\min_{x\in \cJ} \cL_1(x) \gtrsim L^{1/3}$ on intervals $\cJ$ of length $O(L^{2/3})$ and dominates $L^{1/3}$ on larger intervals, with high probability. 
The first step of the proof is to employ monotonicity techniques to reduce to an SOS model with a \emph{single} level line. This level line experiences non-trivial interactions with the boundary of the domain, which were overcome via  developments of an Ornstein--Zernike theory and ``no-pinning'' results originating from \cite{IST}.

\vspace{.9 em}
Due to this reduction to a model with \emph{one} level line, it was left unaddressed how to analyze a \emph{diverging} number ($\fh \asymp \log L$)-many level lines which genuinely interact through  complex multi-body interactions (the results of \cite{IST} do not immediately extend to this situation), described below \eqref{eq:approximate-level-line-ensemble-law}, and in theory could push $\cL_1$ far above the $L^{1/3}$ scale. 
Indeed, in the
2018 survey of Ioffe--Velenik on low-temperature interfaces \cite{ioffe-velenik-survey}, the authors remark, ``it is not clear whether $L^{1/3}$ is the correct scaling of the paths \ldots in vertical direction, or whether additional, for instance logarithmic, corrections are needed. Furthermore, there are no clear conjectures about the existence and the structure of fluctuation scaling limits for the whole stack.''

In recent years a candidate scaling limit has been constructed, as a scaling limit of certain toy models for the SOS level lines. These toy models are \emph{line ensembles} of non-intersecting Brownian/random walk excursions with geometrically growing area tilts. For the SOS level lines, such area tilts are approximately induced by the floor constraint $\varphi \geq 0$, discussed around \eqref{eq:approximate-level-line-ensemble-law}.
A series of works on these Brownian/random walk models show the 1:2:3 scaling relation as well as a scaling limit for the topmost paths in the ensemble \cite{CIW19a,CIW19b,DLZ,ser1, caputo2025uniqueness, RWAT}. 
The same results can then be predicted to hold for the topmost SOS level lines. The Brownian/random walk models and the purported scaling limit are discussed in \cref{subsec:line-ensembles}. We note  these models benefit greatly from a Gibbsian resampling property and the absence of the aforementioned multi-body interactions.

Therefore, a central contribution of this article is to establish sharp \emph{upper bounds} on the fluctuations of a  given SOS level line, which requires a proof method that overcomes the interactions with all other level lines. In fact, we show more: we prove Tracy--Widom-type upper tails for all level lines. Before  stating this result, define
\begin{equation}\label{def:lambda-j}
        \lambda_j := a_{\beta,L} e^{4\beta(j-1)} = a'_{\beta,L} e^{4\beta j}
\end{equation}
where $a_{\beta,L}>0$ is an explicit constant\footnote{The exact definition is $a_{\beta, L} = c_\beta \exp(4\beta( \frac{1}{4\beta}\log 2L - \lfloor\frac{1}{4\beta}\log 2L\rfloor))$ when $\fh = \lfloor \frac{1}{4\beta}\log 2L\rfloor$. Here $c_\beta$ is a constant tending to 1 as $\beta \to \infty$. When $\fh = \lfloor \frac{1}{4\beta}\log 2L\rfloor-1$, $a_{\beta, L}$ has an additional factor of $\exp(4\beta)$.} that  is bounded in $L$ but tends to $\infty$ as $\beta\to\infty$. Define also the equilibrium scale of $\cL_j$ by 
\begin{equation}\label{def:Hj}
        H_j := \lambda_j^{-1/3} L^{1/3} = (a'_{\beta,L})^{-1/3} e^{-\frac{4\beta}{3}j} L^{1/3}\,.
\end{equation} 

\begin{maintheorem}\label{mainthm:jth-level-line}
Fix $\ep\in(0,1)$. There exist constants $c,C>0$ such that
for all $\beta >0$ sufficiently large, 
for any $j \in \{1,\dots, \mathfrak{h}\}$, 
for any $R \in [1, (\beta\log H_j^3)^{2/3}]$,
and for any interval $\cJ \subset (1-\ep )L\,\mathcal{I}_{flat}$ such that $|\cJ| \leq cR^{1/2} H_j^{2}$, 
\[
    \pi_L^0\Big(\, \sup_{x\in \cJ} \cL_j(x) > R H_j \, \Big) \leq  C e^{-cR^{3/2}} \,.
\]
\end{maintheorem}

A nice immediate consequence of \cref{mainthm:jth-level-line} is the exact scale of the maximum deviation of $\cL_1$ from its flat facets. This improves upon the bound  \eqref{eq:jems-UB-informal} from \cite[Theorem~3]{jems}.

\begin{maincoro}\label{cor:maxbound}
Fix $\ep\in(0,1)$.
For all $\beta>0$ sufficiently large,
the sequence
\[
L^{-1/3}(\log L)^{-2/3}\max_{x\in (1-\ep)L\,\mathcal{I}_{flat}} \cL_1(x)
\]
is tight in $(0,\infty)$.
\end{maincoro}
\cref{cor:maxbound} follows from \cref{mainthm:jth-level-line} applied in a union bound, along with the matching lower bound result \cite[Remark~1.6]{CKL24}.

\begin{remark}
For $j=1$, the $3/2$ exponent in \cref{mainthm:jth-level-line} is sharp: a matching lower bound was given in \cite[Remark~1.6]{CKL24}. We expect the $3/2$ exponent to be sharp for all $j$.
\end{remark}

\begin{remark}
We have made no attempt\footnote{For the curious reader, for $j=1$, it should be possible to improve the depth to $R =o(L^{2/9})$ without much complication. One just needs to improve the $\exp(-c\beta \log L)$ error term in \eqref{eq:coupling-level-line-ineq} to $\exp(-o(L^{1/3}))$, which is doable, as well as the various $\exp(-c(\log L)^2)$ terms that appear in \cite{jems}. The origin of these terms is the size of the ``wiggles'' (see \cref{subsec:proof-outline}), which are taken to be $\log L$. However, the wiggles could be up to size $o(L^{1/3})$ without changing the outcome of our proof method for $j\in\N$ fixed.}  
to optimize the depth of tail $R \leq (\beta \log H_j^3)^{2/3}$ for which \cref{mainthm:jth-level-line} holds. For $j=1$, taking $R = C(\log L)^{2/3}$ for $C$ large  is already enough for \cref{cor:maxbound}.
\end{remark}

We establish a matching lower bound for any level line $\cL_j$ of finite index $j$, stated below in \cref{mainthm:jth-level-line-LB}. 
Together, \cref{mainthm:jth-level-line} and \cref{mainthm:jth-level-line-LB} imply \cref{mainthm:scaling-relation}. 
\begin{maintheorem}\label{mainthm:jth-level-line-LB}
Fix $\ep, \ep'\in(0,1)$ and $j\in \N$.
For all $\beta >0$ sufficiently large 
 and for $\cJ \subset (1-\ep)L\,\mathcal{I}_{\mathrm{flat}}$
such that $|\cJ| \leq H_j^2$, 
there exists $\delta:= \delta_{\ep',j}\in (0,1)$  such that for all $L$ sufficiently large,
\[
\pi^0_L\Big(\, \min_{x\in \cJ} \cL_j(x) < \delta L^{1/3}\,\Big) \leq \ep'\,.
\]
\end{maintheorem}

In Section~\ref{subsec:related-work}, we discuss related work; in particular, we discuss the purported scaling limit of the top level lines. In \cref{subsec:proof-outline}, we describe the proofs of Theorems~\ref{mainthm:jth-level-line} and \ref{mainthm:jth-level-line-LB}. The proof requires the development of many new quantitative estimates for SOS level lines, so-called Ising polymers, and 2D (area-tilted) random walks, and we expect these along with our proof method to be applicable to other phase separation problems, such as those discussed in \cref{subsec:phase-separation}. Finally, in Section~\ref{subsec:notation}, we set  notation and conventions for  the remainder of the paper.

\subsection{Related work}\label{subsec:related-work}
\subsubsection{Phase separation models exhibiting 1:2:3 scaling}
\label{subsec:phase-separation}
Here we mention a few other lattice models of particular relevance which feature phase separation and 1:2:3 scaling. Consider the Ising model on an $L\times L$ box $\Lambda_L$ with $(-)$ boundary conditions and a magnetic field of strength $\lambda/L$, for  $\lambda$ greater than some $\lambda_c > 0$. For this model, \cite{schonmann1996constrained} showed that a macroscopic $(+)$ component forms without occupying the whole box, in fact with the same limit shape as the top SOS level line in \cite{jems}. The fluctuations of the boundary of this component were then studied in modified settings\footnote{The fluctuation results are still open in the original setting studied by Schonmann and Shlosman \cite{schonmann1996constrained} above.}: cube root fluctuations with logarithmic corrections were obtained in \cite{Velenik04}; the exact 1:2:3 scaling relation was obtained in \cite{GaGh21}; the full scaling limit to a Ferrari--Spohn diffusion was proved in \cite{ioffe2022critical}. 

In the subcritical random cluster or FK model on $\Z^2$ conditioned on the existence of a connected component of size $L^2$ enclosing the origin, one can study the fluctuations of this component from its convex hull. These fluctuations were bounded by $L^{1/3}(\log L)^{2/3}$ in an average sense in \cite{Alexander01}. Then, the series of works \cite{hammond1,hammond2,hammond3} showed that the maximum facet length of the convex hull is $O(L^{2/3}(\log L)^{1/3})$ and the maximum fluctuation of the component from the facets is $O(L^{1/3}(\log L)^{2/3})$. In the latter works, the log corrections are necessary since the maximum fluctuation is studied. Proving the typical fluctuations are $L^{1/3}$ is still open.

In the SOS model \eqref{eq:def-SOS} with boundary conditions $h$ on three sides of the square and $h-1$ on the fourth side, where $h= \lfloor \frac{1}{4\beta} \log 2L \rfloor -j$ for $j$ fixed, these Dobrushin boundary conditions induce a unique macroscopic $h$-level line that is an open contour. In \cite{CKL24}, the 1:2:3 scaling  relation and limit to a Ferrari--Spohn diffusion for this level line was shown en route to establishing a lower bound on the fluctuations of $\cL_1$, mentioned in \cref{subsec:main-results}.

The above works only feature a single curve, as opposed to a diverging number of level line curves addressed in this paper. Towards this, most relevant is the recent work on the class of $|\nabla\varphi|^p$ height functions which generalizes the SOS measure defined in \cref{eq:def-SOS} by taking the gradient to the power of $p$. The case of $p =1$ recovers the SOS model. Another special case is $p=2$, which is the Discrete Gaussian (integer-valued discrete GFF). For $1 < p < \infty$, \cite{CL_DG_LL} proved the 1:2:3 scaling relation, and in fact obtained that the scaling limit for the top finitely many level lines, each appropriately rescaled, is a collection of independent Ferrari--Spohns. In particular, a subtle effect of taking $p > 1$ is that the area tilt on the level lines increases much faster with each level, resulting in a separation of level lines where each lives on its own scale. This separating phenomenon does not occur in the SOS model, leading to a much different analysis---in fact, the conjectured scaling limit (see below) is expected to be completely different.

\subsubsection{The scaling limit and line ensemble models}\label{subsec:line-ensembles}
As mentioned earlier, the natural candidate for the limit of the edge of the ensemble of SOS level lines under  1:2:3 scaling is an  infinite-volume \emph{line ensemble} with geometrically growing area tilts, first constructed in \cite{CIW19a,CIW19b}. A line ensemble is  a collection of random curves in $\R$ whose mutual interaction is captured through an explicit Gibbs, or domain Markov, resampling property \cite{corwin2014brownian}. More precisely, a \emph{Gibbs property} specifies the conditional distribution of any $k$ consecutive curves on any interval $[a,b]$ given the data of the line ensemble outside those curves on $[a,b]$ in terms of only the boundary data (the values of the $k$ curves at $a,b$ and of the neighboring curves on $[a,b]$).

The ensemble from \cite{CIW19a,CIW19b} is stationary and has its resampling property given by independent Brownian excursions conditioned on avoiding each other and the other curves, reweighted by a geometrically growing area tilt. 
The law of the ensemble, which we call $\mu_{a,b}$, is parametrized by $a>0, b>1$ where, in the resampling, the $j$th curve from the top of the ensemble experiences area tilt $\exp(-a b^j \text{Area})$.
Note $\lambda_j$ in \eqref{def:lambda-j} is of the form $ab^j$.
The ensemble $\mu_{a,b}$ was shown to be the edge limit
 of $N$ non-intersecting Brownian excursions (on a domain growing with $N$) with geometrically growing area tilts with area tilt parameters $a,b$, as $N\to\infty$ \cite{CIW19a,CIW19b,DLZ, caputo2025uniqueness}. For area-tilted random walk models, the 1:2:3 scaling relation in addition to the $\mu_{a,b}$ scaling limit was shown \cite{ser1, RWAT} (in the Brownian models, the scaling relation does not appear due to diffusive scaling invariance). 

In \cite{caputo2025uniqueness}, $\mu_{a,b}$ is characterized uniquely among the class of line ensembles with infinitely-many non-negative curves in $\R$ and the above area-tilted Gibbs property satisfying two conditions: first, uniform tightness of the one-point distribution of the top curve, and second, the limit of the supremum of the $k$th curve over a unit interval is zero as $k\to\infty$. Using the results developed in this paper to establish the 1:2:3 scaling limit of the SOS level lines is the subject of ongoing work.
Theorem~\ref{mainthm:jth-level-line} proves that any subsequential limit  of $(L^{-1/3}\cL_j(xL^{2/3}))_{j=1}^\infty$ as a process in $x$ satisfies both these conditions. 
Thus, the scaling limit would follow from establishing path tightness and showing that all subsequential limits have the required Gibbs property. 

We conclude with two related results. In the case $b=1$, i.e., all  curves have a common area tilt, it was shown in \cite{dimitrov2025uniform} that the  model of non-intersecting Brownian excursions converges to the \emph{Airy line ensemble}, a canonical universal object in the \emph{Kardar--Parisi--Zhang  universality class}, see below.  In \cite{basu2025characterizing},  the characterization of $\mu_{a,b}$  is extended to a characterization of the class of extremal Gibbsian line ensembles (which need not be stationary) with geometrically growing area tilts, $b>1$.

\subsubsection{The KPZ universality class and 1:2:3 scaling} 
\label{subsec:kpz}
The 1:2:3 scaling relation we establish for the SOS level lines  is emblematic of the Kardar--Parisi--Zhang (KPZ) universality class. On a heuristic level, the mechanism behind this relation is fairly simple: it is a consequence of the competition between diffusive fluctuations and parabolic curvature. In the SOS model, we show diffusive behavior via the Ornstein--Zernike theory, while in the KPZ class, it is known only for exactly solvable models and is an open problem to establish in greater generality. In the KPZ class,  parabolic curvature is also known only for exactly solvable (or integrable) models, though the recent work \cite{openai}  claims strict convexity (rather than curvature, which is more akin to strong convexity) of the limit shape in  first passage percolation with exponential weights, which is a  non-integrable model believed to lie in the KPZ class; see also \cite{janjigian} for a development and generalization of that argument in the context of last passage percolation. 
In the SOS model, the curvature is not directly visible: it is essentially encoded by the area tilt on the level lines, which is induced by the floor $\varphi \geq 0$. Indeed, if one considers the putative scaling limit mentioned above, which is stationary, the area tilts can be transformed via Girsanov's theorem into shifts of the curves of the ensemble by parabolas with index-dependent coefficients, yielding curvature analogous to that seen in the continuum line ensembles arising in KPZ. 

Given curvature and diffusive behavior, the latter in the stronger form of a Gibbs property involving a tilted random walk or Brownian bridge, arguments have been developed in the continuum to establish 1:2:3 scaling as well as sharp upper tail bounds \cite{ganguly2022sharp}. These ideas were developed in the context of the continuum \emph{area-tilted} line ensembles in \cite{caputo2025uniqueness,basu2025characterizing}, and, on a high level, similar ideas were present in \cite{RWAT} as well as in the current work. However, we point out that establishing the scaling in the SOS model is very different on a technical level from the earlier works which were either in the continuum or worked with exact Gibbs properties.

\subsection{Proof overview}\label{subsec:proof-outline}
\cref{mainthm:scaling-relation} follows from  the upper bound in \cref{mainthm:jth-level-line}  and the lower bound in \cref{mainthm:jth-level-line-LB}.
We start with the proof of \cref{mainthm:jth-level-line}. A monotonicity trick from \cite{comptes} reduces the result to the $j=1$ case, see \cref{sec:last-proofs}. That is, it will suffice to prove the following.

\begin{maintheorem}\label{mainthm:tracy-widom-L1}
Fix $\ep\in(0,1)$. There exist constants $c,C>0$ such that
for all $\beta >0$ sufficiently large, 
for any $R \in [1, (\beta\log L)^{2/3}]$,
and for any interval $\cJ \subset (1-\ep)L\,\mathcal{I}_{flat}$ such that $|\cJ| \leq cR^{1/2} H_1^2$, 
\[
    \pi_L^0\Big(\,\sup_{x\in \cJ} \cL_1(x) > R H_1  \Big) \leq  C e^{-cR^{3/2}} \,.
\]
\end{maintheorem}

We now outline the main ideas in the proof of \cref{mainthm:tracy-widom-L1}.
Our proof is agnostic to where the interval $\cJ$ is centered, so for convenience, assume $\cJ$ is centered at $0$.

\subsubsection*{Level line interactions}
One of the central difficulties in obtaining  upper bounds on the fluctuations of a given level line $\cL_j$ is that one has to account for interactions with all other level lines, which in principle could push/pull $\cL_j$ upwards. Let us describe these interactions in  more detail.

We find it helpful to view the SOS model as a spin system in $\Lambda_L$, where each vertex is assigned a spin taking values in $\Z_{\geq 0}$. The existence of exactly $\fh$ macroscopic level lines can then be thought of as the SOS model exhibiting exactly $\fh$ low-temperature phases, with $\cL_j$ being the interface between the $(\fh-j)$-phase and the $(\fh-j+1)$-phase.  
Low-temperature interfaces in 2D lattice models typically fluctuate locally like random walks \cite{ioffe-velenik-survey}, and one way to see this rigorously is to use \emph{cluster expansion} to express the law of $\cL_j$ as a polymer. One cannot apply cluster expansion directly to our model  due to the hard-wall condition $\{\varphi_\u \geq 0 ~\forall \u\}$; however, it was observed in \cite{CLMST14,jems} that in small domains, such as those approximating the square $Q_L := \llbracket -L^{\frac23 +\nu}, L^{\frac23 +\nu} \rrbracket^2$ for $\nu>0$ sufficiently small, removing the hard-wall condition and then applying cluster expansion heuristically\footnote{See \cite[Section~1.3]{jems}, \cite[Section~4.1.3]{ioffe-velenik-survey}, \cite[Section~1.2]{CIW19a}, \cite[Section~1.1.3]{RWAT} for explanations of this heuristic.} 
leads to the following polymer-law approximation for the level lines:
\begin{align}\label{eq:approximate-level-line-ensemble-law}
    \pi_L^0\Big(\{\cL_j|_{Q_L}\}_{j=1}^\fh \Big) \propto \exp\Bigg(-\beta \sum_{j=1}^{\fh} |\cL_j|  - \sum_{j=1}^{\fh} \frac{\lambda_j}{L} \cA(\cL_j) + \Phi_\beta(\cL_1, \dots, \cL_\fh) +o(1)\Bigg)\,,
\end{align}
where  $\cL_j|_{Q_L}$ denotes the restriction of $\cL_j(x)$ to $x\in Q_L$, $\lambda_j$ is defined in \eqref{def:lambda-j}, $\cA(\cL_j)$ denotes the area underneath $\cL_j|_{Q_L}$, and $\Phi_\beta$ denotes a signed multi-body interaction term. Because $\Phi_\beta$ is signed, this interaction can cause both repulsion and attraction amongst level lines, with one another and with $\partial Q_L$. Due to the low temperature setting, one expects these interactions to be sub-leading. However, this matter is delicate: in \cite{IST},  it is shown that even in polymer models where $\Phi_\beta$ decays exponentially in the distance between adjacent $\cL_j$, the resulting interactions can still result in \emph{pinning}, the situation where a polymer sticks to another polymer or to $\partial Q_L$, if the exponential rate is low enough. This is not expected in the SOS model due to sufficiently rapid exponential decay in $\Phi_\beta$. In SOS models with a single level line, depinning from $\partial Q_L$ has been shown \cite{IST,CKL24}. However, we are not aware of rigorous results towards this in SOS models with more than one interacting level lines, and in any case \eqref{eq:approximate-level-line-ensemble-law} as stated is imprecise. See Fig.~\ref{fig:level-lines}, right, for a simulation of the polymer law on the right of \eqref{eq:approximate-level-line-ensemble-law}, modulo the $\Phi_\beta$ and $o(1)$ terms.

\subsubsection*{Reducing to a single level line}
To circumvent these complex interactions, we introduce a double induction scheme for bounding each level line $\cL_j$ such that, at every step, we use FKG (monotonicity) methods to stochastically dominate $\cL_j$ by the macroscopic level line in an SOS model with just \emph{one} macroscopic level line. We describe this scheme now. 

Ultimately, we prove a stronger result (\cref{mainthm:ceilings}) than \cref{mainthm:tracy-widom-L1}: fixing $R$ as in \cref{mainthm:tracy-widom-L1}, for each $j$ we show that  
$\cL_j(x)$ stays below the \emph{ceiling function} $\Cl_j(x;R)$  for all $x$ in an interval $\cI$ of length much larger than $L^{2/3}$, where we roughly have\footnote{$\Cl_j$ is defined in \eqref{def:ceiling}.}
\begin{align*}
    \Cl_j(x;R) \approx R H_j \Big(\log \tfrac{|x|}{R^{1/2} H_j^2} \Big)^{2/3}\,.
\end{align*}
The definition of $\Cl_j$ is motivated by the idea that, in light of \eqref{eq:approximate-level-line-ensemble-law},  $\cL_j$ resembles a 1D random walk excursion tilted by $\exp(-\frac{\lambda_j}{L} \mathcal{A}(\cL_j))$. Such random walks typically fluctuate on scale $H_j$, defined in \eqref{def:Hj}, on intervals of length $H_j^2$, with upper tail exponent $3/2$: hence the $\log$ and $2/3$ power. Note that $\Cl_j$ is monotonically increasing in $|x|$, symmetric in $x$, and lies at the target height $RH_j$ near $0$. 
We are also motivated by an earlier work of the last three authors \cite{RWAT}, where the analog of \cref{mainthm:ceilings} with a similar ceiling function was shown for  line ensembles of non-intersecting area-tilted random walk excursions; logarithmically growing bounds have also appeared in \cite{CIW19a,caputo2025uniqueness}.

\begin{figure}[htbp]
  \centering    \includegraphics[width=.95\linewidth]{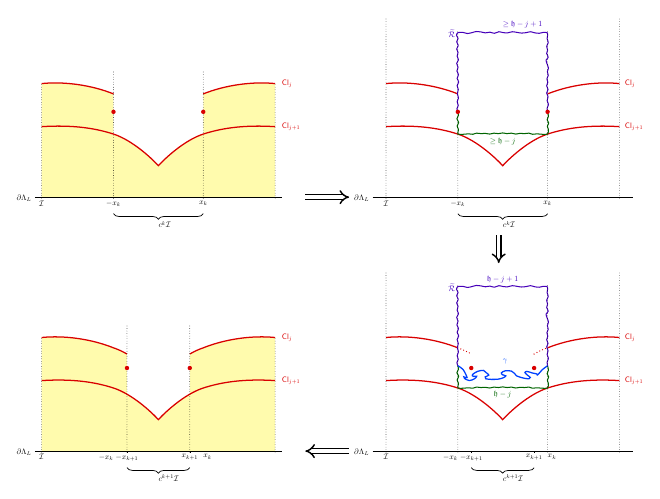}
    \vspace{-1 em}
  \caption{A depiction of the inner induction at step $k$. The inductive scheme shows $\cL_j$ drops as the floor $\Cl_{j+1}$ drops. \\
   \emph{(Top-left)} The outer and inner inductive hypotheses. In red, the ceiling functions $\Cl_{j+1}$ and part of $\Cl_{j}$, with additional low ``good points'' at $\pm x_k$. The shaded region indicates where we have proven the desired upper bound on $\cL_j, \cL_{j+1}$ up to Step $k$.\\
  \emph{(Top-right)} The wiggled rectangle $\widetilde{\mathcal{R}}$, which approximates the rectangle  $\mathcal{R}:=c^k \cI \times [\Cl_{j+1}(x_k), 2c^k |\cI|]$. The height  $2c^k |\cI|$ of the top of $\mathcal{R}$ is arbitrary: it just needs to be larger than the width of $\mathcal{R}$. Along $\partial\wR$, above the two ``good points'', we have $\varphi \geq \fh-j+1$, and below we have $\varphi \geq \fh-j$ (technically, these dots may not lie on $\partial \widetilde{\mathcal{R}}$, but this is a nonissue. See \cref{cor:wiggled-domain-jk} for rigorous statements). \\
  \emph{(Bottom right)} By lowering heights in the top-right figure, the domain $\widetilde{\mathcal{R}}$ features Dobrushin boundary conditions $\fh-j+1$ and $\fh-j$, which induce a \emph{unique} macroscopic $(\fh-j+1)$-level line $\gamma$ (blue). By monotonicity, $\gamma$ stochastically dominates $\cL_j|_{c^k \cI}$. We upper bound $\gamma$ on $[-x_k, -x_{k+1}]$ and $[x_{k+1}, x_k]$, and find new ``good points'' at $\pm x_{k+1}$.\\
  \emph{(Bottom left)} Finally, forget all information on $\gamma$ except for the next induction hypothesis.}
  \vspace{-1 em}
  \label{fig:outline-monotonicity}
\end{figure}

The \emph{outer} inductive hypothesis, indexed by $j$, is  
\[
    \big\{\forall x \in \cI \ : \ \cL_{j+1}(x) \leq \Cl_{j+1}(x;R)\,,\, \cL_j(x) \leq L^{\frac13+\eta} \big\}\,,
\]
for $\eta >0$ fixed. The inclusion of  the bound on $\cL_j$ is for free in light of \eqref{eq:jems-UB-informal} and leads to the base case for the \emph{inner} induction, described next.
The \emph{inner} inductive hypothesis, indexed by $k$, is
\[
    \big\{ \forall x \in \cI \setminus c^k \cI \ : \ \cL_j(x) \leq \Cl_j(x;R) \big\}
\]
for a constant $c \in (0,1)$, where $c^k \cI$ denotes the contraction of points in $\cI$ by $c^k$; that is, we assume $\cL_j$ is bounded by $\Cl_j$ outside an interval centered around $0$ that is shrinking-in-$k$. See Fig.~\ref{fig:outline-monotonicity}, top-left. (To be precise, we also assume in the \emph{inner} hypothesis that $\cL_j$ is a bit lower than $\Cl_j$ at the endpoints of $c^{k}\cI$; see the red dots in Fig.~\ref{fig:outline-monotonicity}, and below  Fig.~\ref{fig:good-point-outer} for the precise events.)
The \emph{inner} inductive step is  to bound the probability of
$\big\{ \exists x \in \cI \setminus c^{k+1}  \cI : \cL_j(x) > \Cl_j(x;R) \big\}$
conditional on these hypotheses. The double induction is set up and carried out in \cref{sec:double-induction}. 

We now describe the reduction to an SOS model with a single macroscopic level line, depicted in Fig.~\ref{fig:outline-monotonicity}. Initially, one might believe this inductive strategy is not well-suited for FKG arguments, since we are trying to bound the probability of a decreasing event conditional on two increasing events. However, 
observe that the sites above $\cL_j$ lie in the $(\fh-j+1)$-phase of the SOS surface, and so bounds on $\cL_j$ and $\cL_{j+1}$ identify the sites above these bounds as being ``mostly $\geq \fh-j+1$'' and ``mostly $\geq \fh-j$'', respectively.
In particular, we may find an approximately rectangular region above the interval $c^k\cI$ such that the bottom portion has boundary heights $\geq \fh -j$ while the top portion has boundary heights $\geq \fh -j + 1$. By domain Markov, we can forget the conditional events which are measurable with respect to heights outside of this ``wiggled'' rectangle. This moves us to an unconditioned SOS model, where we can lower the boundary conditions to be $=\fh-j$ and $=\fh-j+1$ using monotonicity of the height function. Such boundary conditions induce a unique macroscopic level line $\gamma$ which dominates $\cL_j$. The next aim is then to bound $\gamma$ on $\cI \setminus c^{k+1}\cI$.

We remark that the above procedure is analogous to the following procedure for a 1D random walk $S$, conditioned to stay above $\Cl_{j+1}$. Suppose we wish to bound $S|_{[-x_k, x_k]}$ conditioned on $\{\max(S(-x_k), S(x_k)) \leq \Cl_j(x_k)\}$. We can do this by (1) ``raising the floor'', i.e., replacing the conditioning $\{ S(x) \geq \Cl_{j+1}(x) : \forall x \in [-x_k, x_k]\}$ by $\{S(x) \geq \Cl_{j+1}(x_k) :\forall x\in [-x_k, x_k]\}$; (2) ``raising the boundary'', i.e., replacing the conditioning $\{\max(S(-x_k), S(x_k)) \leq \Cl_j(x_k)\}$ with $\{S(-x_k) = S(x_k) = \Cl_j(x_k)\}$; and (3) using the Gibbs property to resample $S|_{[-x_k,x_k]}$. In other words, assuming that $S$ satisfies the right monotonicity properties (which not all random walks do), $S|_{[-x_k, x_k]}$ is stochastically dominated by a random walk bridge from $(-x_k, \Cl_j(x_k))$ to $(x_k, \Cl_j(x_k))$ conditioned to stay above $\Cl_{j+1}(x_k)$. This random walk bridge is analogous to $\gamma$.

We emphasize: hidden in the double induction of this paper is a \emph{coupling and forgetting} scheme. The point is that once we couple $\cL_j$ to a random walk, we lose all monotonicity (as we have monotonicity properties only for the height function and not the associated random walk directly, unlike in the previous paragraph). Hence, in order to use monotonicity as we explore the walk, we need to keep resetting back to the SOS model. In other words, even in step $k=1$ of the induction, we \emph{already} couple $\cL_j$ to a random walk. We even prove detailed information on $\cL_j$ throughout the whole interval $c^k\cI$. Yet, we choose to forget everything we know about $\cL_j$ except for the $k+1$ inductive hypothesis, so that we can return to the SOS model and recover access to monotonicity. This monotonicity is crucial for several reasons as seen in the random walk proof outline, we will additionally use it to handle interactions with the boundary as discussed  below.

\subsubsection*{Coupling the single level line with an approximate area-tilted  random walk}
Recall $\gamma$ is the unique macroscopic level line in the SOS model depicted in Fig.~\ref{fig:outline-monotonicity}, bottom-right.
As was first observed in \cite{IST}, developed further in \cite{CKL24,CL_DG_LL}, an  \emph{Ornstein--Zernike} theory can be developed for $\gamma$: via the cluster expansion representation of $\gamma$, it can be shown
that $\gamma$ has many renewal points, called \emph{cone points}, such that the cluster expansion law of $\gamma$ factorizes in some sense over these cone points (see \eqref{eq:cone point-weight-factorization}). 
This leads to a coupling between $\gamma$  and a 2D random polymer called an \emph{area-tilted Ising polymer},
such that the process of the cone points of the Ising polymer follows an \emph{inhomogeneous} 2D random walk excursion $\sfS =(S_1, S_2)$, tilted by $\exp(-\frac{\lambda_j}{N} \mathsf{Area}(\sfS))$, for  $\lambda_j$ as in \eqref{def:lambda-j}. The increments of $\sfS$ are bounded and have positive $x$-coordinate, so that the walk is directed and resembles the graph of a 1D walk. The inhomogeneity comes from interactions with the $\partial \widetilde{\mathcal{R}}$, with interactions coming from the bottom ``side'' of $\partial\widetilde{\mathcal{R}}$ being particularly relevant. These interactions are of a different kind handled in \cite{IST, CKL24}, which only treat interactions with a flat boundary as opposed to a wiggled one, and this difference appears non-trivial to treat. 
To circumvent this, we use a ``soft floor'' idea of \cite{CL_DG_LL}: we condition on $\gamma$ staying, say, $L^{\ep}$ above the bottom boundary of $\partial\widetilde{\mathcal{R}}$. Such a conditioning only pushes $\gamma$ upwards by FKG, and the $L^\ep$ distance is already enough to render the interactions lower order, as the interactions decay exponentially with distance. This removes the aforementioned inhomogeneity. The price we pay, however, is that we condition on the soft floor event, which is not measurable with respect to the cone points--- it depends on the entire polymer staying above $L^\ep$, and thus we cannot directly reduce to a homogeneous area-tilted random walk. 

Despite this, the association is close enough that we are able to prove a host of estimates for the Ising polymer, and thus for single level line fluctuations, via establishing related estimates for 2D (area-tilted) random walks. We state the  reduction from level line estimates to Ising polymer estimates in a general form in \cref{prop:coupling-to-freepolymer}.

In particular, we prove a \emph{dropping lemma}: we leverage the area tilt to show that, with high probability, there exists a ``dropped'' point in $[-x_k, -c x_k]$ and a ``dropped'' point in $[c x_k, x_k]$, i.e., points  where $\gamma$ lies at height $\approx H_j + \Cl_{j+1}(x_k)$, even if the start and endpoints of $\gamma$ are far above this height (at the start of the induction, they are taken to be at height $L^{1/3+\eta}$, and then $H_j (\log L)^{2/3}$). The locations of these dropped points are random, which is unwieldy. We develop a one-point bound on the fluctuations of Ising polymers to show that, given the existence of these dropped points, one has $\gamma(\pm cx_k) \approx H_j + \Cl_{j+1}(x_k)$ as well, w.h.p. As a corollary of the one-point bound, we prove a bound on the \emph{maximum} fluctuation of Ising polymers over an interval; this is used to bound $\gamma(x)$ outside of $c^{k+1} \cI$. Iterating over $k$, the result is that $\cL_j$ roughly stays at height $H_j$ above $\Cl_{j+1}$, with Tracy--Widom-type fluctuations, descending as $|x|\to0$ like $\Cl_{j+1}$ does. Ultimately, this yields \cref{mainthm:ceilings}. A similar scheme was used in \cite{RWAT} in the simpler context of area-tilted random walk ensembles.

\subsubsection*{Ballot theorem for 2D random walk}
An important technical input for controlling the partition function and the one-point upper tail of an Ising polymer is a ballot theorem for the 2D random walk associated with the cone points, i.e., bounds on the probability that the polymer remains in the upper half plane given its two endpoint heights. 

Ballot theorems are well-known for one-dimensional random walks when the endpoints are at a diffusive height (with respect to the length of the interval), but here we require them for two-dimensional random walks and at larger heights (due to the weaker a priori control we have on the level line heights). In \cite{RWAT} a ballot theorem was proven for one-dimensional random walks with large endpoint heights under a certain stochastic monotonicity condition, but no such monotonicity property is expected to hold for the 2D random walks we are dealing with.

Here we develop new ballot theorems for general 2D random walks on $\Z^2$ with a positive mean in the first coordinate and finite exponential moments, and for endpoints as high as linear in the interval length (Theorems~\ref{t.ballot theorem for true 2D random walk} and \ref{t.ballot theorem with fixed number of steps}). We do this using a few ingredients. On a conceptual level, the main idea is that the ballot theorem probability is governed by comparing the random walk bridge with endpoints $\u$ and $\v$ over an interval of length $n$ to a random walk with drift $(\v-\u)/n$ and analysing that walk on the critical scale where the contributions from the drift and the diffusive fluctuations match; if the random walk remains positive till that scale, the probability of remaining positive for the rest of the interval is of constant order. Such an idea was also used in \cite{RWAT}. Here, the difficulty is the 2D nature of the random walk and the lack of stochastic monotonicity, which was a crucial tool in the arguments of \cite{RWAT}. On a technical level, we make up for these by making use of exponential tilts, uniform local limit theorem estimates, and careful comparisons to 1D  walks.

\subsubsection*{Matching lower bounds.}
Finally, the lower bound result \cref{mainthm:jth-level-line-LB}, proved in \cref{sec:last-proofs}, is obtained by iterating the proof of \cite[Theorem~1.1]{CKL24}, which gives the $j=1$ case. The iteration is as follows: conditional on $\cL_{j-1} \geq \delta L^{1/3}$, we can bound $\cL_j$ from below by the (unique) level line $\gamma$ in a wiggled box containing $[-10H_j^2, 10H_j^2] \times [0,\delta L^{1/3}]$ with boundary conditions $\fh -j$ on the bottom side and $\fh + 1 - j$ everywhere else. We can then couple $\gamma$ with a random walk excursion with area-tilt, conditioned to stay below height $\delta L^{1/3}$. The area tilt parameter is $O(1/L)$, so the total tilt is a constant order effect, whence the equilbrium scale is $O(L^{1/3})$ in an interval of length $O(H_j^2) = O(L^{2/3})$. Thus we can always find a $\delta'$ sufficiently small compared to $\delta$, such that the probability of $\gamma$  dipping back down to below $\delta' L^{1/3}$ in the bulk of the walk is small compared to the probability of the conditioned event that $\gamma$ stays below height $\delta L^{1/3}$.

\subsection{Outline of the paper} The remainder of the paper is organized as follows. The double induction scheme is carried out in \cref{sec:double-induction}, leading to the proofs of Theorems~\ref{mainthm:tracy-widom-L1} and \ref{mainthm:ceilings} given the induction inputs. In \cref{sec:SOS-to-polymers}, we carry out the above monotonicity argument to reduce the induction inputs to bounds in an SOS model with a single macroscopic level line $\gamma$ (\cref{cor:wiggled-domain-jk}); we then define Ising polymers, state a general result that deduces ceilings on $\gamma$ given ceilings on Ising polymers (\cref{prop:coupling-to-freepolymer}), and then prove the induction inputs given certain ceilings on Ising polymers. In \cref{sec:polymer-ceilings}, we state the Gibbs property and one-point/maximum fluctuation bounds for Ising polymers and then use these to prove the needed ceilings on Ising polymers. In \cref{sec:proof-single-curve,s.ballot theorem}, we prove the remaining Ising polymer inputs, establishing a ballot theorem for 2D random walks along the way (\cref{t.ballot theorem for true 2D random walk}). In \cref{sec:prove-level-line-polymer-coupling}, we prove \cref{prop:coupling-to-freepolymer} via cluster expansion and Ornstein--Zernike theory. Finally, in \cref{sec:last-proofs}, we prove Theorems~\ref{mainthm:jth-level-line} and~\ref{mainthm:jth-level-line-LB}.

\subsection{Notation and conventions} \label{subsec:notation}
Throughout, we fix $\beta>\beta_0$ for some large universal constant $\beta_0>0$. We let $c$ and $C$ denote positive universal constants independent of $\beta$ that may vary from line to line, with $c$ chosen sufficiently close to $0$ and $C$ chosen sufficiently large. We use Bachmann--Landau big-O and little-o notation, where implied constants do not depend on $\beta$ and hold for all $L\geq 1$.  In some places, real-valued quantities $r$ appear when an integer rounding $\lfloor r\rfloor$ or $\lceil r \rceil$ should  appear instead: we simply write $r$ when this is clear. 

For sites in $\Z^2$, we use the notation $\mathsf{u} = (u_1, u_2)$. That is, when a sans-serif $\mathsf{u}$ appears, always assume $u_1$ and $u_2$ refer to the coordinates of $\mathsf{u}$. $\H$ refers to the upper half plane $\{\z \in \R^2: \z_2 \geq 0\}$.

\textbf{Henceforth, $\fh$ will be treated as deterministic, fixed either at} $\lfloor\frac{1}{4\beta} \log 2L \rfloor$ or $\lfloor\frac{1}{4\beta} \log 2L \rfloor-1$; its exact value never comes up. Our work below shows that, when necessary, $\fh$ can be identified with high probability; see the discussion above \cref{cor:wiggled-domain-jk}.

For any simply connected $D \subset \Z^2$ and $\xi: \Z^2 \to \Z$, we let $\pi_D^\xi$ denote the SOS model in $D$ with boundary conditions $\xi$. With respect to any underlying SOS measure $\pi_D^\xi$, we always define $\cL_j(x)$ via \eqref{def:Lj}, where $\cL_j$ appearing on the right-hand side of \eqref{def:Lj} is still defined as the inner boundary of the connected component $\mathfrak{C}_{\fh-j}$ of sites of height $\leq \fh-j-1$ containing the boundary sites.

We  also set two parameters, $\fW = \log L$ indicating the threshold for unfavorable contours and the size of the \emph{wiggles} mentioned in \cref{subsec:proof-outline}, and $\Upsilon = L^{10\eta+1/50}$ bounding the  increments of the random walks to which we couple, where $\eta$ is fixed in \eqref{def:eta}. For clarity, we leave certain estimates in terms of $\fW$ and $\Upsilon$ when relevant.

\subsection*{Acknowledgments}
JC was supported by the Fondation Sciences Math\'ematiques de Paris (FSMP). MH was supported by the NTU Support Grant for Research Award Number \#025661-0000. 
YHK was supported by an NSF Postdoctoral Fellowship (DMS-2502920). Significant progress towards this work was made while JC was a visitor at the California Institute of Technology, supported by NSF grant DMS-1928930, and while YHK was a visitor at the Forschungsinstitut
für Mathematik (FIM) at ETH Zürich and at Sorbonne Universit\'e; we thank these institutions for their  hospitality.  CS was supported by an NSF Postdoctoral Fellowship (DMS-2602524) and a fellowship from the Northern California Chapter of the ARCS Foundation. 

\subsection*{Disclosure of AI Usage}
Usage of AI for this project was limited to the purposes of generating figures, locating a few references in the literature (\cite{bks12}, \cite{ioffe2014}), and proofreading a draft.

\section{Proof of \cref{mainthm:tracy-widom-L1} via double induction analysis}
\label{sec:double-induction}

In this section, we set up a double induction scheme that will lead to the proof of \cref{mainthm:tracy-widom-L1}. This scheme was outlined in detail in \cref{subsec:proof-outline}.
Briefly, we remark that the first, or \emph{outer}, level of the double induction  inducts on the index of the level line: given a \emph{ceiling function} $\Cl_{j+1}$ such that $\cL_{j+1}(x) \leq \Cl_{j+1}(x)$ for all $x$ in some interval $\cI_{j+1}$, we construct a function $\Cl_j$ such that $\cL_j(x) \leq \Cl_j(x)$ for all $x$ in a slightly smaller interval $\cI_j \subset \cI_{j+1}$. The  $\Cl_j$ are defined in \eqref{def:ceiling}. The second, or \emph{inner}, level of the double induction is to show that, if one assumes $\cL_j(x) \leq \Cl_j(x)$ for a portion of $\cI_j$, then $\cL_j$ can be shown to stay below $\Cl_j$ on a larger portion of $\cI_j$, and this can be iterated until all of $\cI_j$ is covered. 
Throughout the remainder of the paper, we arbitrarily fix\footnote{The choice of $\eta$ just needs to be sufficiently small to ensure that we can couple $\cL_j$ to an area-tilted polymer, this comes into effect in \cref{prop:CE} where it is clear that $\eta < 1/120$ suffices.} 
\begin{align}\label{def:eta}
    \eta \in (0,1/120)\,.
\end{align}

\subsection{A priori upper bounds}
An upper bound on the maximum fluctuation of each of the topmost level lines was established in \cite{jems,comptes}\footnote{While Corollary~4 of \cite{comptes} does not give a decay rate of the complement probability to $0$, the quantitative statement below is clear from the proof. Also, we mean ``typical $L$'' in the sense of Footnote~\ref{footnote:typical-sequences}.} for typical $L$, and extended to all $L$ in \cite[Thm.~6.3]{CL_DG_LL2}. 
\begin{proposition}[\cite{jems,comptes,CL_DG_LL2}]\label{thm:jems-UB}
Fix $\ep\in(0,1)$. Recall $\cI_{flat}$ from \eqref{def:Iflat}, recall we fixed $\eta\in(0,1/120)$ arbitrarily in \eqref{def:eta}. There exists $c>0$ such that for all $L\geq 1$,
\begin{align}
    \pi_{L}^0\bigg(\, \max_{x \in (1-\ep)L\,\cI_{flat}} \mathcal{L}_{1}(x) \leq L^{\frac13+\eta}  \, \bigg) \geq 1 - e^{-c(\log L)^2}\,.
\end{align}
Further, for any $b \in (0,1)$,
\begin{align}\label{eq:jems-corollary1.4}
    \pi_{L}^0 \bigg(\, \max_{x \in (1-\ep)L\,\cI_{flat}} \mathcal{L}_{b\mathfrak{h}}(x) \leq L^{\frac{1}{3}- \frac{b}{6}} \, \bigg) \geq 1- e^{-c(\log L)^2}\,.
\end{align}
\end{proposition}
The bounds are not sharp: they will be an input for the base case of both levels of the induction.
The outer induction will start with the base case $j=\frac{1}{100}\fh$.\footnote{Similarly to the choice of $\eta$, the choice  $1/100$  ensures we have our polymer coupling via \cref{prop:CE}.} A ceiling on $\cL_{\frac{1}{100}\fh}$ is provided by \eqref{eq:jems-corollary1.4}, which says that, with high probability, the maximum deviation of $\cL_{\frac{1}{100}\fh}$ is bounded by 
\begin{equation} \label{def:o_L}
 \mathfrak{s}_L := L^{\frac13 - \frac{1}{600}} =o(L^{1/3}) \,.
\end{equation}
Note shifts of size $\mathfrak{s}_L$ play no role towards validating \cref{mainthm:tracy-widom-L1}, which only concerns fluctuations of size $L^{1/3}$. 
It will be convenient to shift the domain $\Lambda_L$ downwards by $\mathfrak{s}_L$ to avoid carrying an additive $\mathfrak{s}_L$ in all of our ceiling functions in \eqref{def:ceiling} ahead. Thus, we adopt Convention~\ref{convention:shift} for the remainder of the paper.

\begin{convention}\label{convention:shift} 
Recall  $\mathfrak{s}_L$ from \eqref{def:o_L}.
We redefine the measure $\pi_L^0$ in \eqref{eq:def-SOS} to be the SOS model in the redefined box 
\[
    \Lambda_L := \llbracket -L, L \rrbracket \times \llbracket-\mathfrak{s}_L, 2L- \mathfrak{s}_L \rrbracket\,.
\]
Equivalently, we work with $\varphi(\cdot + (0, \mathfrak{s}_L))$, and $\cL_j(x)$ becomes $\cL_j(x) - \mathfrak{s}_L$.
\end{convention}
Under Convention~\ref{convention:shift}, \cref{thm:jems-UB} becomes the following after the shift.
\begin{proposition}\label{prop:jems-UB-shifted}
Assume Convention~\ref{convention:shift}.
Fix $\ep\in(0,1)$. Recall $\cI_{flat}$ from \eqref{def:Iflat}, and recall we fixed $\eta \in (0,1/120)$ arbitrarily.
There exists $c>0$ such that for all $L\geq 1$,
\begin{align}\label{eq:jems-maxbd-shifted}
    \pi_{L}^0\bigg( \max_{x \in (1-\ep)L\,\cI_{flat}} \mathcal{L}_{1}(x) \leq L^{\frac13+\eta}  \bigg) \geq 1 - e^{-c(\log L)^2}
\end{align}
Moreover,
\begin{align}\label{eq:jems-corollary1.4-shifted}
    \pi_{L}^0 \bigg( \max_{x \in (1-\ep)L\,\cI_{flat}} \mathcal{L}_{\frac{1}{100}\fh}(x) \leq 0 \bigg) \geq 1- e^{-c(\log L)^2}\,.
\end{align}
\end{proposition}

\subsection{The ceiling functions}
For $j \in [1, \frac{1}{100}\fh]$, we now introduce the ceiling functions $\Cl_j$ and the nested intervals $\cI_j$ mentioned at the start of this section. 
We start with the intervals $\cI_j$. 
For the remainder of the paper, fix
\begin{align}\label{def:fc}
    \fc \in (0,1/8]
\end{align}
arbitrarily.
Define
\begin{equation}\label{eq:Ij-definition}
\begin{aligned}
    \cI_{\frac{1}{100}\fh} &:= \llbracket -L^{\frac23+ 6\eta} , L^{\frac23+6\eta} \rrbracket\,,  \\
    \cI_{j} &:= (1-2\fc) \cI_{j+1} \quad \quad \qquad \qquad \text{for $j \in \llbracket 1, \tfrac{1}{100}\mathfrak{h}-1\rrbracket$}\,. 
\end{aligned}
\end{equation}
Recalling $\fh \approx (1/4\beta)\log 2L$, we choose $\beta>0$  large so that 
$
    (1-2\fc)^{\fh/100} > L^{-\eta}
$
for all $L\geq 1$.
In particular, for any $j \in [ 1, \frac{1}{100}\fh]$, 
\begin{align}\label{eq:I1-is-bigenough}
    \cI_j \supset \cI_1 \supset \llbracket -L^{\frac23+5\eta}, L^{\frac23+5\eta} \rrbracket \,.
\end{align}

We now define our ceiling functions.
 Let $\mathcal{T}>0$ denote a large universal constant.\footnote{The constant $\cT$ just needs to be sufficiently large such that various estimates in \cref{sec:polymer-ceilings} hold.}
 Then, for every $R\geq 1$, we define $\Cl_j(\cdot;R): \R \to [0,\infty)$ by
\begin{align}\label{def:ceiling}
    \Cl_j(x;R) := 
    \begin{cases}
        R j\, H_j \left( \log 2 \mathcal{T}\right)^{2/3}  &|x| \leq 2\mathcal{T} (Rj)^{1/2}H_j^2\\
        Rj\, H_j\,\Big(\log \tfrac{|x|}{(R j)^{1/2}H_j^2} \Big)^{2/3} &x\in \mathcal{I}_j \,,\, |x|>2\mathcal{T}(Rj)^{1/2}H_j^2  \\
        L^{1/3+\eta}  &x \not \in \cI_j\,.
    \end{cases}
\end{align}
Observe that $\Cl_j$ is symmetric, monotonically increasing in $|x|$, continuous on $\cI_j$ for $R\leq L^{4\eta}$, and constant around $0$ and on $\cI_j^c$.
These facts will be used repeatedly.

\cref{mainthm:tracy-widom-L1} asks for the probability that $\cL_1$ exceeds $RH_1$ on an interval of size $R^{1/2}H_1^2$. Note that $\Cl_1(x;R)$ is defined so that on an interval of length $R^{1/2}H_1^2$  around $0$, it lies constant around height $RH_1$ (the extraneous $j$ prefactors for $j>1$ are  present to make estimates summable in $j$). Thus, \cref{mainthm:ceilings}, stated next, shows more than \cref{mainthm:tracy-widom-L1}.

\begin{theorem}\label{mainthm:ceilings}
There exist  $c, C>0$ such that for all $L, R \geq 1$ and for all $j \in \{1,\dots, \frac{1}{100}\fh\}$,
\[
    \pi_L^0\big(\forall x\in\cI_j  \ : \ \cL_j(x) \leq \Cl_j(x;R) \big) \geq 1- C\exp\big(-cj^{3/2}R^{3/2}\big)-Ce^{-c \beta \log L} \,.
\]
\end{theorem}
\cref{mainthm:tracy-widom-L1} is an immediate consequence of the $j=1$ case of \cref{mainthm:ceilings}. 

\begin{proof}[Proof of \cref{mainthm:tracy-widom-L1}]
Assume $\cJ$ in the hypothesis of \cref{mainthm:tracy-widom-L1} is centered at $0$ (if not, redefining $\cI_j$ and $\Cl_j$ to be symmetric about the center of $\cJ$ does not change \cref{mainthm:ceilings}). 
Observe  $\Cl_1(x;R) = O(R H_1)$ for  $|x| = O(R^{1/2}H_1^2)$. The result then follows from the  $j=1$, $R \leq (\beta \log L)^{2/3}$ case of \cref{mainthm:ceilings}, where, due to the range of $R$, the  $C\exp(-c\beta \log L)$ term can be absorbed.
\end{proof}

We now describe the double induction scheme which yields the proof of  \cref{mainthm:ceilings}.

\subsection{Outer induction: constructing a ceiling on $\cL_j$ given a ceiling on the $\cL_{j+1}$}
Define 
\begin{equation}\label{def:ceilj}
\mathsf{Ceil}_{j}(R)  := \left\{\forall x \in \cI_j, \cL_j(x) \leq \mathsf{Cl}_j(x; R)\right\} \cap \{\sup_{x \in \cI_{\frac{1}{100}\fh}} \cL_{1}(x) \leq L^{1/3 + \eta}\}.
\end{equation}
The base case for the \emph{outer} induction, $j = \frac{1}{100}\fh$, is established below.

\begin{lemma}[Base case for outer induction]\label{lem:base-j}
There exists $c>0$ such that for all $L, R \geq 1$,
    \[
    \pi^0_L\Big(\mathsf{Ceil}_{\frac{1}{100}\fh}(R) \Big) \geq  1- e^{-c(\log L)^2}\,.
    \]
\end{lemma}
\begin{proof}
    Since $\Cl_j(x;R)\geq 0$ for all $x$, this follows immediately from \cref{prop:jems-UB-shifted}. 
\end{proof}

Most of the work in this paper will be towards establishing the following. 
\begin{proposition}[Induction step for $j$]
\label{prop:induction-j}
There exist $c,C>0$ such that for all $L,R \geq1$ and for all $j\in [1, \frac{1}{100}\fh-1]$,
\[
    \pi_L^0\Big( \mathsf{Ceil}_{j}(R) \given \mathsf{Ceil}_{j+1}(R)  \Big) \geq 1 - C\exp\Big(-cj^{3/2}R^{3/2}\Big) - Ce^{-c \beta \log L}\,.
\]
\end{proposition}

With \cref{lem:base-j} and \cref{prop:induction-j}, we can prove \cref{mainthm:ceilings}.

\begin{proof}[Proof of \cref{mainthm:ceilings}]
The case $j=\frac{1}{100}\fh$ is exactly \cref{lem:base-j}.
For $j \in \{1,\dots,\frac{1}{100}\fh-1\}$, we use the simple inequality $\P(A) \geq \P(A\given B)\P(B)$ to write 
\begin{align*}
    \pi_L^0\Big(\mathsf{Ceil}_j(R) \Big) &\geq \pi_L^0\Big(\mathsf{Ceil}_{\frac{1}{100}\fh}(R)\Big) \,  \prod_{m=j}^{\frac{1}{100}\fh-1}\pi_L^0\Big(\mathsf{Ceil}_m(R)  \given \mathsf{Ceil}_{m+1}(R) \Big) \,.
\end{align*}
Using \cref{lem:base-j} and \cref{prop:induction-j}, we find
\begin{align*}
    \pi_L^0\Big(\mathsf{Ceil}_j(R) \Big)
    &\geq \Big( 1- e^{-c(\log L)^2}\Big) \, \prod_{m=j}^{\frac{1}{100}\fh-1}\Big(1 - Ce^{-cm^{3/2}R^{3/2}} -Ce^{-c \beta \log L}\Big) \\
    &\geq 1- C \sum_{m=j}^{\frac{1}{100}\fh-1}e^{-cm^{3/2}R^{3/2} } -C\fh e^{-c \beta \log L} \,.
\end{align*}
Since the summation is bounded by $C\exp(-c j^{3/2}R^{3/2})$ and $\fh = O(\log L)$, the result follows.
\end{proof}

It remains to prove \cref{prop:induction-j}, which will follow from another inductive scheme.

\subsection{Inner induction: proof of \cref{prop:induction-j}} \label{subsec:inner-induction}
In what follows, we fix $j \in [1,\frac{1}{100}\fh-1]$. 
It is useful to record that for any such $j$, for $\beta >0$ sufficiently large, and for all $L$ sufficiently large,
\begin{align}\label{eq:Hj-uniform-bounds}
    L^{\frac{1}3 - \frac{1}{200}}\leq H_j \leq L^{\frac13}\,.
\end{align}

For $k\geq 0$, we define:
\begin{equation}\label{def:I(k)-x_k}
\begin{aligned}
    I(0) := \cI_{j+1} &:= [-x_0, x_0]\\ 
    x_{k+1} &:= x_k - \fc |I(k)| \,, \qquad k \geq 0\\
    I(k) &:= [-x_{k}, x_{k}]\,, \qquad k\in [0,\bar{k}]\,,
\end{aligned}
\end{equation}
where $\bar{k}$ is defined as the first index for which $x_k$ lies inside the flat portion of $\Cl_j$ around $0$:
\begin{align} \label{def:kbar}
    \bar{k} := \min\big\{\, k\in \N :  x(k) \leq 2 \mathcal{T} (Rj)^{1/2}H_j^2 \,\big\}\,.
\end{align}
Lastly, we define 
\begin{align}\label{def:I(bark+1)}
    I(\bar{k}+1) := \emptyset\,.
\end{align}
It will be useful to observe  $\cI_j = I(1)$,  $\bar{k} \leq C \log L$,
and, for all $k \in [0,\bar{k}]$, 
\begin{equation}\label{eq:xk-Ik-prelim}
x_k = \frac12|I(k)| \qquad x_k = (1-2\fc)x_{k-1} = (1-2\fc)^k x_0 \qquad |I(k)| = (1-2\fc)^k |I(0)| \,.
\end{equation}

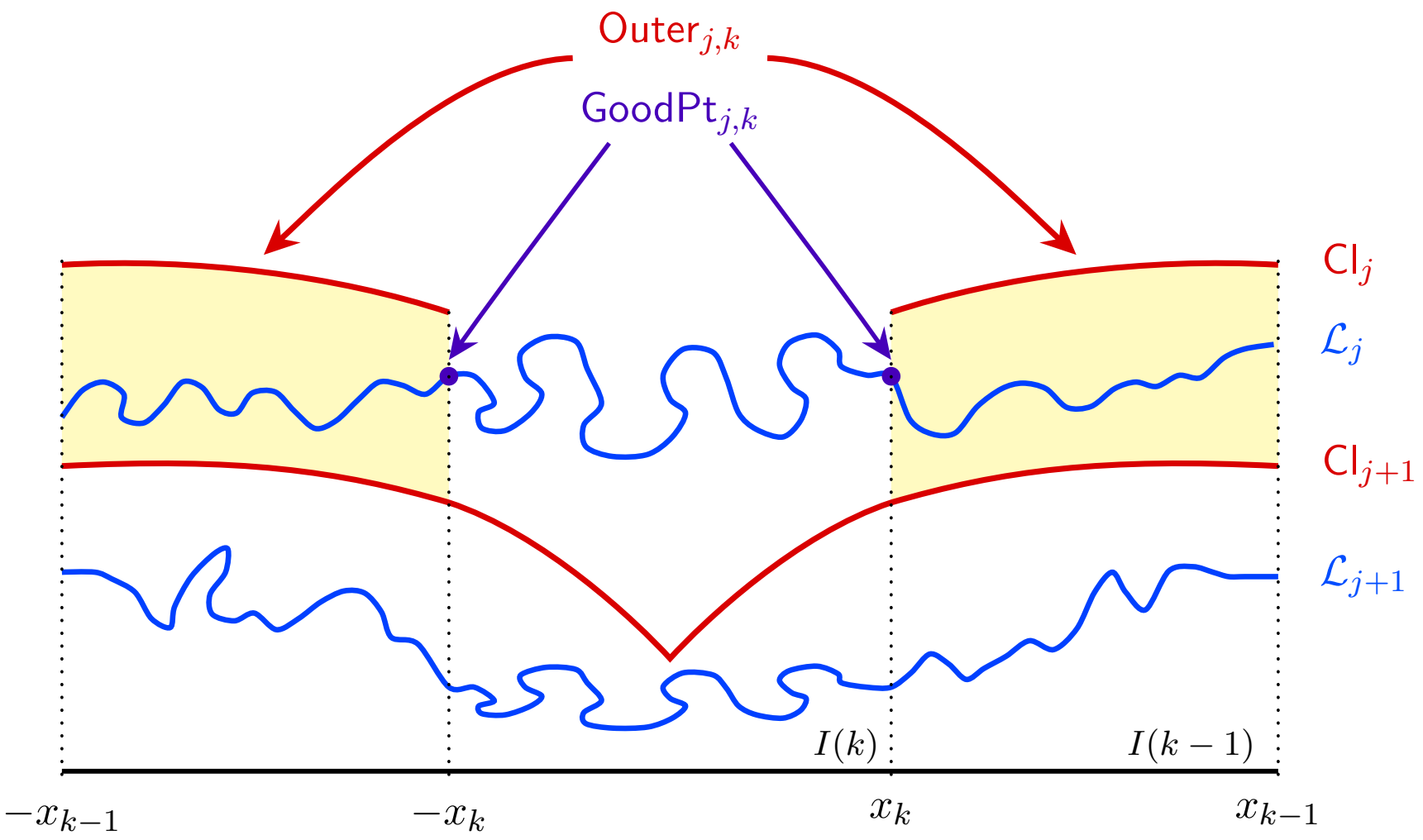
\begin{figure}[t]
  \centering
\begin{tikzpicture}[
  x=1cm,y=1cm,
  level/.style={red!85!black,line width=1.5pt},
  contour/.style={blue!75!cyan,line width=1.4pt},
  purple/.style={violet!55!blue},
  guide/.style={black,line width=0.8pt,
                dash pattern=on 0pt off 3.2pt,line cap=round}
]

\draw[black,line width=1.25pt] (-5.5,0) -- (5.5,0);

\fill[yellow!30]
  (-5.5,2.76) -- (-5.5,4.58)
  .. controls (-4.3,4.65) and (-3.0,4.48) .. (-2,4.15)
  -- (-2,2.43)
  .. controls (-3.0,2.72) and (-3.9,2.84) .. (-5.5,2.76) -- cycle;
\fill[yellow!30]
  (2,2.43) -- (2,4.15)
  .. controls (3.0,4.48) and (4.3,4.65) .. (5.5,4.58)
  -- (5.5,2.76)
  .. controls (3.9,2.84) and (3.0,2.72) .. (2,2.43) -- cycle;

\draw[level,yshift=-1.50cm]
  (-5.5,6.08) .. controls (-4.3,6.15) and (-3.0,5.98) .. (-2,5.65);
\draw[level,yshift=-1.50cm]
  (2,5.65) .. controls (3.0,5.98) and (4.3,6.15) .. (5.5,6.08);
\draw[level,yshift=-0.40cm]
  (-5.5,3.16)
  .. controls (-3.9,3.24) and (-3.0,3.12) .. (-2,2.83)
  .. controls (-1.15,2.55) and (-0.30,1.75) .. (0,1.42)
  .. controls (0.30,1.75) and (1.15,2.55) .. (2,2.83)
  .. controls (3.0,3.12) and (3.9,3.24) .. (5.5,3.16);

\draw[contour,yshift=-1.50cm] plot[smooth,tension=0.55] coordinates {
  (-5.50,4.70) (-5.32,4.94) (-5.12,5.02) (-4.94,4.91)
  (-4.96,4.70) (-4.76,4.65) (-4.58,4.81) (-4.41,5.02)
  (-4.23,4.97) (-4.08,4.77) (-3.92,4.74) (-3.78,4.92)
  (-3.57,4.93) (-3.40,4.76) (-3.21,4.60) (-3.02,4.67)
  (-2.82,4.86) (-2.63,5.02) (-2.42,4.99) (-2.21,4.91)
  (-2.00,5.072) (-1.77,5.072) (-1.59,4.837) (-1.73,4.749)
  (-1.70,4.602) (-1.49,4.582) (-1.26,4.739) (-1.16,4.915)
  (-1.31,5.062) (-1.35,5.278) (-1.12,5.425) (-0.85,5.386)
  (-0.75,5.141) (-0.62,4.827) (-0.78,4.631) (-0.76,4.435)
  (-0.52,4.347) (-0.20,4.366) (0.02,4.523) (0.14,4.739)
  (0.00,4.866) (-0.06,5.092) (0.12,5.317) (0.39,5.288)
  (0.51,5.052) (0.62,4.739) (0.78,4.592) (1.02,4.523)
  (1.18,4.670) (1.23,4.866) (1.10,4.974) (0.99,5.180)
  (1.08,5.376) (1.33,5.444) (1.52,5.307) (1.55,5.160)
  (1.78,5.082) (2.00,5.072) (2.17,4.68) (2.37,4.55)
  (2.58,4.56) (2.78,4.80) (3.00,4.96) (3.19,5.01)
  (3.40,4.96) (3.59,4.79) (3.81,4.80) (4.02,4.96)
  (4.21,5.02) (4.40,4.98) (4.60,5.08) (4.80,5.06)
  (5.01,5.24) (5.20,5.32) (5.46,5.36)
};

\draw[contour,yshift=-0.40cm] plot[smooth,tension=0.55] coordinates {
  (-5.50,2.20) (-5.20,2.20) (-5.05,2.14) (-4.84,2.02)
  (-4.69,1.78) (-4.52,1.70) (-4.48,1.89) (-4.33,2.16)
  (-4.12,2.37) (-4.00,2.41) (-4.02,2.20) (-4.16,2.00)
  (-4.14,1.82) (-3.94,1.76) (-3.76,1.83) (-3.56,1.68)
  (-3.36,1.78) (-3.16,1.93) (-2.95,2.03) (-2.76,2.01)
  (-2.61,1.84) (-2.52,1.61) (-2.28,1.55) (-2.00,1.16)
  (-1.77,1.16) (-1.59,1.04) (-1.73,0.99) (-1.70,0.92)
  (-1.49,0.91) (-1.26,0.99) (-1.16,1.08) (-1.31,1.16)
  (-1.35,1.27) (-1.12,1.34) (-0.85,1.32) (-0.75,1.20)
  (-0.62,1.04) (-0.78,0.93) (-0.76,0.83) (-0.52,0.79)
  (-0.20,0.80) (0.02,0.88) (0.14,0.99) (0.00,1.06)
  (-0.06,1.17) (0.12,1.29) (0.39,1.27) (0.51,1.15)
  (0.62,0.99) (0.78,0.91) (1.02,0.88) (1.18,0.95)
  (1.23,1.06) (1.10,1.11) (0.99,1.22) (1.08,1.31)
  (1.33,1.35) (1.52,1.28) (1.55,1.20) (1.78,1.16)
  (2.00,1.16) (2.18,1.29) (2.35,1.46) (2.52,1.37)
  (2.68,1.23) (2.84,1.33) (3.04,1.44) (3.25,1.58)
  (3.47,1.50) (3.68,1.69) (3.84,2.02) (4.00,2.20)
  (4.12,2.02) (4.30,1.86) (4.51,2.21) (4.73,2.25)
  (4.91,2.20) (5.05,2.16) (5.20,2.16) (5.50,2.16)
};

\fill[purple,yshift=-1.50cm] (-2,5.072) circle (2.4pt);
\fill[purple,yshift=-1.50cm] ( 2,5.072) circle (2.4pt);

\node[level,anchor=west,yshift=-1.50cm] at (5.74,6.08) {$\mathsf{Cl}_{j}$};
\node[level,anchor=west,yshift=-0.40cm] at (5.74,3.16) {$\mathsf{Cl}_{j+1}$};
\node[blue!70!cyan,anchor=west,yshift=-1.50cm] at (5.74,5.36) {$\mathcal{L}_{j}$};
\node[blue!70!cyan,anchor=west,yshift=-0.40cm] at (5.74,2.16) {$\mathcal{L}_{j+1}$};

\node[purple,yshift=-1.50cm] at (0,7.45) {$\mathsf{GoodPt}_{j,k}$};
\draw[purple,yshift=-1.50cm,line width=1.15pt,-{Stealth[length=8pt,width=7pt]}]
  (-0.55,7.18) .. controls (-0.95,6.65) and (-1.48,5.95) ..
  (-2,5.22);
\draw[purple,yshift=-1.50cm,line width=1.15pt,-{Stealth[length=8pt,width=7pt]}]
  (0.55,7.18) .. controls (0.95,6.65) and (1.48,5.95) ..
  (2,5.22);

\node[level] at (0,6.67) {$\mathsf{Outer}_{j,k}$};
\draw[level,-{Stealth[length=9pt,width=8pt]}]
  (-0.88,6.45) .. controls (-1.95,6.41) and (-3.10,5.20) ..
  (-3.675,4.67);
\draw[level,-{Stealth[length=9pt,width=8pt]}]
  (0.88,6.45) .. controls (1.95,6.41) and (3.10,5.20) ..
  (3.675,4.67);

\draw[guide] (-5.5,-0.03) -- (-5.5,4.67);
\draw[guide] (-2.0,-0.03) -- (-2.0,4.23);
\draw[guide] ( 2.0,-0.03) -- ( 2.0,4.23);
\draw[guide] ( 5.5,-0.03) -- ( 5.5,4.67);

\node[anchor=north] at (-5.5,-0.12) {$-x_{k-1}$};
\node[anchor=north] at (-2.0,-0.12) {$-x_k$};
\node[anchor=north] at ( 2.0,-0.12) {$x_k$};
\node[anchor=north] at ( 5.5,-0.12) {$x_{k-1}$};

\node[anchor=south east,inner sep=0pt,font=\footnotesize] at (5.3,0.06) {$I(k-1)$};
\node[anchor=south east,inner sep=0pt,font=\footnotesize] at (1.9,0.06) {$I(k)$};

\end{tikzpicture}
  \caption{The event $\mathsf{Ceil}_{j,k}(R)$, for $k \in [1,\bar{k}]$, with the bound on $\cL_1$ from  $\mathsf{Ceil}_j(R)$ \eqref{def:ceilj} not depicted.  Note $\mathsf{GoodPt}_{j,k}$ asks $\cL_j$ to be lower than $\Cl_j$ at $\pm x_k$. The events $\mathsf{GoodPt}_{j,k}$ and $\mathsf{Outer}_{j,k}$ only concern $\cL_j$ in the yellow region, in particular, on $I(k-1) \setminus I(k)$.} 
  \vspace{-.5 em}
  \label{fig:good-point-outer}
\end{figure}
Define the function 
\begin{align}\label{def:f(k)}
    f(k) := (\bar{k}+2-k)^{1/10}\,.
\end{align}
The function $f(k)$ is an arbitrarily chosen super-logarithmic function that makes the below estimates summable in $k$. 
Letting $\Omega$ denote the full probability space, define the following events, depicted in Figure~\ref{fig:good-point-outer}:
\begin{align*}
\mathsf{GoodPt}_{j,k} &:= \begin{cases}
    \big\{\max\left(\mathcal{L}_j(-x_0), \cL_j(x_0)\right) \leq  L^{1/3+\eta} \big\} &\text{ for $k=0$} \\
     \big\{\max\left(\mathcal{L}_j(-x_{k}), \cL_j(x_{k})\right) \leq  f(k)Rj H_j + \Cl_{j+1}(x_{k-1};R) \big\} &\text{ for $k \in [1,\bar{k}]$} \\
     \Omega &\text{ for $k =\bar{k}+1$}
\end{cases} \\
 \mathsf{Outer}_{j,k} &:= \{\forall x \in I(k-1)\setminus I(k) \ : \ \cL_j(x) \leq \mathsf{Cl}_j(x; R)\} \  \text{for $k\geq 1$}\\
\mathsf{Ceil}_{j, k}(R) &:= \begin{cases}
    \mathsf{Ceil}_{j,k-1}(R) \cap \mathsf{Outer}_{j,k} \cap \mathsf{GoodPt}_{j,k}   &\text{for $k\geq 1$} \\
    \mathsf{Ceil}_{j+1}(R) &\text{for $k=0$}\,.
    \end{cases} 
\end{align*}

The event $\mathsf{Ceil}_{j, k}(R)$ represents the portion of the upper bound (or, \textit{ceiling}) proved on  $\cL_j$ by step $k$ of the \emph{inner induction}, described by the following propositions (see also Fig.~\ref{fig:outline-monotonicity}).
Recall $\Ceil_{j,0}(R) = \Ceil_{j+1}(R)$, and a bound on the probability of $\Ceil_{j+1}(R)$ was provided by the previous step of the outer induction: \cref{mainthm:ceilings} for $j+1$.

\begin{proposition}[Base case for inner induction]\label{prop:base-k}
There exist $c,C>0$ such that for all $L,R\geq 1$ and for all $1 \leq j \leq \frac{1}{100}\fh-1$, 
    \[
    \pi^0_L(\mathsf{Ceil}_{j, 1}(R) \given \mathsf{Ceil}_{j,0}(R)) \geq 1 - C\exp\left(-cf(1)^{3/2} j^{3/2} R^{3/2}\right)- Ce^{-c\beta \log L} \,.
    \]
\end{proposition}

\begin{proposition}[Induction step for inner induction]\label{prop:induction-k}
There exist $c,C>0$ such that for all $L,R\geq 1$, for all $1 \leq j \leq \frac{1}{100}\fh-1$, and for all $k \in [2, \bar{k}]$,
    \[\pi^0_L\Big( \mathsf{Ceil}_{j,k}(R) \given \mathsf{Ceil}_{j,k-1}(R)\Big) \geq 1 - C \exp\left(-cf(k)^{3/2}j^{3/2}R^{3/2} \right) - Ce^{-c\beta \log L}\,.\]
\end{proposition}

The two propositions above construct the ceiling on $\cL_j$ over $I(\bar{k})^c$. 
It remains to construct the ceiling on $I(\bar{k})$.
In the estimate below, note $f(\bar{k}+1) =1$, but we have left it for consistency with the previous two propositions. 
\begin{proposition}[Final step for inner induction]
\label{prop:induction-k-finalpiece}
There exist $c,C>0$ such that for all $L,R\geq 1$ and for all $1 \leq j \leq \frac{1}{100}\fh-1$,
\[
    \pi_L^0\Big( \mathsf{Ceil}_{j,\bar{k}+1}(R) \given \Ceil_{j,\bar{k}}(R) \Big) \geq 1- C \exp\left( -c f(\bar{k}+1)j^{3/2} R^{3/2} \right) - Ce^{-c\beta \log L}\,.
\]
\end{proposition}
Note that, on the event $\Ceil_{j,\bar{k}}(R)$,  $\mathsf{Ceil}_{j,\bar{k}+1}(R) = \mathsf{Outer}_{j,\bar{k}+1}$. Also, since $I(\bar{k}+1):= \emptyset$, the event $\mathsf{Outer}_{j,\bar{k}+1}$ is the event that $\cL_j(x) \leq \Cl_j(x;R)$ for all $x \in  I(\bar{k})$. Note further $\Cl_j(x;R)$ is constant for all such $x$, see the definitions of  $\Cl_j$ and $\bar{k}$ in \eqref{def:ceiling} and \eqref{def:kbar}.

Assuming~Propositions~\ref{prop:base-k}---\ref{prop:induction-k-finalpiece}, we can prove \cref{prop:induction-j}.
\begin{proof}[Proof of \cref{prop:induction-j}]
Observe  
\[
     \mathsf{Ceil}_j(R)  \cap \mathsf{Ceil}_{j+1}(R)  \supset   \bigcap_{k=1}^{\bar{k}+1} \mathsf{Ceil}_{j,k}(R) \,.
\]
Using the simple inequality $\P(A) \geq \P(A | B) \P(B)$, $\mathsf{Ceil}_{j+1}(R) = \mathsf{Ceil}_{j,0}(R)$,  $\Ceil_{j,k}(R) \subset \Ceil_{j,k-1}(R)$, and Propositions~\ref{prop:base-k}---\ref{prop:induction-k-finalpiece}, we obtain
\begin{align*}
    \pi_L^0&\Big( \mathsf{Ceil}_j(R)  \given \mathsf{Ceil}_{j+1}(R)  \Big) 
    \geq \pi^0_L\Bigg(\ \bigcap_{k=1}^{\bar{k}+1}\mathsf{Ceil}_{j, k}(R)  \;\Big|\; \mathsf{Ceil}_{j,0}(R) \,\Bigg)\\
    &\geq \pi^0_L\Big(\mathsf{Ceil}_{j, 1}(R)  \given \mathsf{Ceil}_{j,0}(R)\Big) \ \prod_{k=2}^{\bar{k}+1} \pi_L^0\Big(\mathsf{Ceil}_{j,k}(R)  \given \mathsf{Ceil}_{j,k-1}(R)  \Big) \\
    &\geq \Big(1- Ce^{-cf(1)^{3/2}j^{3/2} R^{3/2}} - C e^{-c\beta \log L}\Big)
    \prod_{k=2}^{\bar{k}+1} \Big(1-Ce^{-cf(k)^{3/2}j^{3/2}R^{3/2}} - Ce^{-c\beta\log L}\Big)
\end{align*}
Write $e^{-cf(k)^{3/2}j^{3/2}R^{3/2}} \leq s(k) e^{-cj^{3/2}R^{3/2}}$, where $\sum_{k=1}^{\bar{k}+1}s(k)$ is bounded by a constant. Then the right-hand side in the last display is bounded from below by 
\[
    1 - C \sum_{k=1}^{\bar{k}+1}s(k) e^{-cj^{3/2}R^{3/2}} - C(\bar{k}+1)e^{-c\beta \log L}\,,
\]
concluding the proof as $s(k)$ is summable and $\bar{k} = O(\log L)$, see \eqref{def:kbar}.
\end{proof}
In the next section, Propositions~\ref{prop:base-k}---\ref{prop:induction-k-finalpiece} are reduced to statements about \emph{Ising polymers}.

\section{From SOS level lines to polymers}\label{sec:SOS-to-polymers}
To prove the inner induction results, we follow the heuristic that the SOS level lines behave like 2D directed area-tilted random walks, even in certain conditional spaces. The goal of this section is to make such a reduction rigorous: we show that to prove \cref{prop:base-k,prop:induction-k,prop:induction-k-finalpiece}, it suffices to prove corresponding ceiling estimates for a polymer model which is very close to such a 2D random walk, \cref{prop:ising-polymer-ceiling-basecase,prop:ising-polymer-ceiling,prop:ising-polymer-ceiling-final}.

In \cref{sec:wiggled-domains}, we show that with high probability under $\pi^0_L( \cdot \given \mathsf{Ceil}_{j,k-1}(R))$, we can find a \emph{wiggled} rectangle with boundary conditions   $\geq \fh-j+1$ and $\geq \fh - j$ enclosing the relevant part of $\cL_j$. Since we seek to establish an upper bound on $\cL_j$, by monotonicity we can lower the boundary to obtain Dobrushin boundary conditions $\fh-j+1$ and $\fh-j$. In this domain, we  use cluster expansion  to express the law of $\cL_j$ as a polymer, and then Ornstein--Zernike theory to reduce to a nicer model introduced in \cref{sec:def-polymer-model} and defined in  \cref{def:key-measure}. The reduction is completed in \cref{sec:OZ-coupling-prop}. Proofs of cluster expansion and Ornstein--Zernike results are deferred to \cref{sec:prove-level-line-polymer-coupling}.

\subsection{Moving to a model with one level line}\label{sec:wiggled-domains}
The following lemma says that if we look at a rectangle $\cR$ in the interior of $\cL_{j+1}$ that is also partially inside $\cL_j$, we can with high probability find a \emph{wiggled} circuit approximating $\cR$ with $\geq \fh-j+1$ and $\geq \fh-j$ boundary conditions. Similar lemmas have appeared in prior works; here we will need a statement which holds in a more complicated than usual conditional space. Recall that we set the parameter $\fW = \log L$ throughout.
\begin{lemma}[Wiggled domains]
\label{lem:wiggled-domains}
    Fix an interval $\mathcal{I} \subset [-L, L]$. Let $\cE_{\mathsf{assump}}$ be an event of the form $\{\forall 1 \leq i \leq \mathfrak{h},\,\forall x \in \mathcal{I},\, \cL_i(x) \leq A_i(x)\}$ for some functions $A_i: \cI \to \R\cup\{\infty\}$. Fix an index $j$. Fix any  rectangle $\cR$ and two boundary points $\w, \z \in \partial\cR$ such that the following hold: $\cR$ is contained in the subset of the strip $\cI \times [0,L)$ lying above the graph of $A_{j+1}$; and the upper arc of $\partial \cR$ between the points $\w$ and $\z$, denoted $\partial^{\mathsf{up}}_{\w,\z} \cR$, lies above the graph of $A_j$.
    
    Let $\cE_\mathsf{bdry}$ be the event that there exists a circuit of sites $\cC \subset \cR$ with marked points $\tilde{\w}, \tilde{\z}$ such that 
    \begin{itemize}
        \item $\cC$ differs from $\partial\cR$  via excursions of length at most $\fW$ (i.e., $\cC\Delta \partial\cR$ consists of connected components of length at most $\fW$), and $d(\w, \tilde{\w}) \vee d(\z, \tilde{\z}) \leq \fW$, 

        \item all sites on $\cC$ have height $\geq\fh-j$, and

        \item there exists a chain of sites $\cC^{\mathsf{up}} \subset \cC$ connecting $\tilde{\w}$ and $\tilde{\z}$ approximating $\partial_{\w,\z}^{\mathsf{up}} \cR$ with height $\geq \fh +1 - j$ (i.e., $d(\cC^{\mathsf{up}},\partial^{\mathsf{up}}_{\w,\z} \cR) \leq \fW$).
    \end{itemize}
    Then, there exists $c > 0$ such that
    \[\pi^0_L(\neg\cE_{\mathsf{bdry}} \given \cE_{\mathsf{assump}}) \leq e^{-c\beta \log L}.\]
\end{lemma}
\begin{proof}
    First, reveal all heights outside of $\cR$. (By \cite[Thm. 1.4]{CL_DG_LL2}, with probability $e^{-c\beta\log L}$, the value of $\fh$ can be determined from these revealed heights. Hence, $\fh$ may be considered a deterministic value of either $\lfloor\frac1{4\beta}\log 2L\rfloor - 1$ or $\lfloor\frac1{4\beta}\log 2L\rfloor$, justifying the bold comment in \cref{subsec:notation}.)
    
    Along $\partial^{\mathsf{up}}_{\w,\z} \cR$, reveal connected components of sites with height $<\fh+1-j$, which in particular reveals external boundaries at height $\geq \fh+1-j$. Then along the remainder of $\partial \cR$, reveal connected components of sites with height $<\fh-j$, revealing external boundaries at height $\geq \fh-j$. If all components revealed have boundary length $\leq \fW$, then the circuit $\cC$ is produced by piecing together these external boundaries. It remains to upper bound the probability that such a revealed component can have boundary length $> \fW$. Note that this is a decreasing event, while $\cE_{\mathsf{assump}}$ is increasing. Hence, starting with the components revealed along $\partial^{\mathsf{up}}_{\w,\z} \cR$ first, on $\pi^0_L(\cdot \given \cE_{\mathsf{assump}})$ we may reveal $\cL_j$ and the sites adjacent to it. This reveals a boundary condition $\xi$ on the interior of $\mathsf{Int}(\cL_j)$ with $\xi \geq \fh+1-j$. By domain Markov we can forget the information revealed outside of $\mathsf{Int}(\cL_j)$ so we are left with $\pi^{\xi}_{\mathsf{Int}(\cL_j)}(\cdot \given \cE_{\mathsf{assump}})$. Then by FKG we may forget the rest of the conditioning on $\cE_{\mathsf{assump}}$, and by monotonicity we may lower $\xi$ to be $=\fh+1-j$. In any subset of $\Lambda_L$ with $\fh+1-j$ boundary conditions, a component of sites with height $<\fh+1-j$ has boundary length smaller than $\leq \fW$ except with probability $e^{-c\beta \fW}$ by a Peierls argument. The same proof applies for components revealed along the remainder of $\partial \cR$, only revealing $\cL_{j+1}$ instead of $\cL_j$.
\end{proof}

The following construction is depicted in Fig.~\ref{fig:outline-monotonicity}, top-left and top-right. 
Our goal is to prove Propositions~\ref{prop:base-k}---\ref{prop:induction-k-finalpiece}. Each proposition aims to bound the probability of $\pi_L^0(E \given \mathsf{Ceil}_{j,k-1}(R))$ for an increasing event $E$. In light of this, \cref{lem:wiggled-domains} will be applied with $\cE_{\mathsf{assump}} := \mathsf{Ceil}_{j,k-1}(R)$ as follows. Note that on the event $\mathsf{Ceil}_{j,k-1}(R)$, we have:
\begin{enumerate}
    \item $\sup_{x\in I(k-1)} \cL_{j+1}(x) \leq \Cl_{j+1}(x_{k-1})$ for all $k\in[1,\bar{k}+1]$, from the first event in the  definition of $\mathsf{Ceil}_{j+1}(R)$, the definition $I(k-1) := [-x_{k-1},x_{k-1}]$,  and that $\Cl_{j+1}$ is increasing in $|x|$.

    \item $\max(\cL_j(-x_{k-1}), \cL_j(x_{k-1})) \leq \Cl_{j+1}(x_{k-2};R)+f(k-1)RjH_j$ for $k\in [2, \bar{k}+1]$, from the event $\mathsf{GoodPt}_{j,k-1}$. 
    
    \item $\max(\cL_j(-x_0), \cL_j(x_0)) \leq L^{1/3+\eta}$ for the case $k = 1$, from the event  $\mathsf{GoodPt}_{j, 0}$.

    \item $\sup_{x\in I(k-1)} \cL_j(x) \leq L^{1/3+\eta}$ for all $k\in[1,\bar{k}+1]$, from the second event in $\mathsf{Ceil}_{j+1}(R)$.
\end{enumerate}
In the notation of \cref{lem:wiggled-domains} with $\cI := I(k-1)$, items (1)---(4) give the upper bounds $A_j$ and $A_{j+1}$ on $\cL_j$ and $\cL_{j+1}$ respectively, for all $k\in [1, \bar{k}+1]$. Next, define the rectangle
\begin{equation}\label{eq:rectangle-jk}
    \cR_{j,k} := I(k-1) \times [\Cl_{j+1}(x_{k-1}), 2|I(k-1)|]\,,
\end{equation}
for all $k \in [1,\bar{k}+1]$. Define also the two boundary points (motivated by $\mathsf{GoodPt}_{j,k-1}$): when $k = 1$, 
\begin{align}\label{eq:wiggleddomain-boundaryconditions-k=1}
    \w_{j,1} := \big(-x_{0},\, L^{1/3+\eta}\big) \qquad \mbox{and} \qquad
    \z_{j,1} := \big(x_{0},\, L^{1/3+\eta}\big)\,,
\end{align}
and when $k \geq 2$,
\begin{align}\label{eq:wiggleddomain-boundaryconditions}
\begin{split}
    \w_{j,k} &:= \big(-x_{k-1},\, \Cl_{j+1}(x_{k-2};R) + f(k-1) Rj H_j\big) \\
    \z_{j,k} &:= \big(x_{k-1},\, \Cl_{j+1}(x_{k-2};R) + f(k-1) Rj H_j\big)\,.
\end{split}
\end{align}
We then have that the hypotheses of \cref{lem:wiggled-domains} are satisfied by $\cI := I(k-1)$, $\cE_{\mathsf{assump}} := \mathsf{Ceil}_{j,k-1}$, $\cR := \cR_{j, k}$, $\w:= \w_{j,k}$, $\z := \z_{j,k}$. (Recall from the bold comment in \cref{subsec:notation} that we treat $\fh$ as deterministic, justified by the start of the proof of \cref{lem:wiggled-domains}.)
By the proof, we may find a circuit of sites approximating $\cR_{j, k}$, with heights $\geq \fh-j$ and $\geq \fh+1-j$ determined by marked points $\tilde{\w}_{j,k}$, $\tilde{\z}_{j,k}$ on the circuit (Fig.~\ref{fig:outline-monotonicity}, top right, marked points as red dots). Let $\mathsf{Circuits}(\cR_{j, k}, \w_{j,k}, \z_{j,k})$ 
denote the set of such circuits, each labeled with the marked points $\tilde{\w}_{j,k}$ and $\tilde{\z}_{j,k}$. For every such circuit $\cC$, consider the domain $\wR$ which is the interior of $\cC$, and the boundary condition $\mathsf{Dob}$ taking values $\fh+1-j$ on $\cC^{\mathsf{up}}$ and $\fh-j$ on the arc $ \cC\setminus \cC^{\mathsf{up}}$, where $\cC^{\mathsf{up}}$ is as in \cref{lem:wiggled-domains} (Fig.~\ref{fig:outline-monotonicity}, bottom right). Let $\mathsf{Wiggle}(\cR_{j, k}, \w_{j,k}, \z_{j,k})$ denote the set of pairs $(\wR, \mathsf{Dob})$ which may arise from circuits in $\mathsf{Circuits}(\cR_{j, k}, \w_{j,k}, \z_{j,k})$. \cref{lem:wiggled-domains} and monotonicity then imply the following. 

\begin{corollary}\label{cor:wiggled-domain-jk}
For all $R\geq 1$, $L$ sufficiently large, $j \in [1, \frac{1}{100} \fh-1]$, $k\in [1, \bar{k}+1]$, and $\cR_{j,k}, \w_{j,k}$, and $\z_{j,k}$ as in \eqref{eq:rectangle-jk}---\eqref{eq:wiggleddomain-boundaryconditions}, we have
\[
    \pi_L^0\left(\neg \mathsf{Ceil}_{j,k}(R) \given \mathsf{Ceil}_{j,k-1}(R)\right) \leq \sup_{(\wR, \mathsf{Dob}) \in \mathsf{Wiggle}(\cR_{j,k}, \w_{j,k}, \z_{j,k})}\!\!\pi_{\wR}^{\mathsf{Dob}}\left(\neg \big\{\mathsf{Outer}_{j,k} \cap \mathsf{GoodPt}_{j,k}\big\} \right) + e^{-c\beta \log L}
\]
where we recall $\cL_j(x)$ appearing in the events on the right-hand side is defined as in \cref{subsec:notation}.
Recall also that $\cL_j(x) = -\infty$  for all $x$ such that $\wR \cap \{(u_1,u_2) \in\Z^2 : u_1 = x\} =\emptyset$.
\begin{proof}
By definition, $\pi_L^0\left(\neg \mathsf{Ceil}_{j,k}(R) \given \mathsf{Ceil}_{j,k-1}(R)\right) = \pi_L^0\left(\neg \big\{\mathsf{Outer}_{j,k} \cap \mathsf{GoodPt}_{j,k}\big\} \given \mathsf{Ceil}_{j,k-1}(R)\right)$. As per the discussion above, we have by \cref{lem:wiggled-domains} that this is bounded above by 
\[
    \pi_L^0\left(\neg \big\{\mathsf{Outer}_{j,k} \cap \mathsf{GoodPt}_{j,k}\big\} \given \cE_\mathsf{bdry}, \mathsf{Ceil}_{j,k-1}(R)\right) + e^{-c\beta \log L}\,.
\]
To bound the $\pi_L^0$--probability above, we first reveal the outermost circuit $\cC$ satisfying the event $\cE_\mathsf{bdry}$, as well as the height of all sites on and outside of $\cC$. We claim it is impossible for $\cL_j$ to climb so fast as to violate $\mathsf{Outer}_{j,k}$ in this revealed region. Indeed, for $k = 1$, we have $\mathsf{Outer}_{j, 1} = \Omega$ so there is nothing to prove. For $k \geq 2$, note that the constraint that $\cC \Delta \partial \cR_{j, k}$ consists of components of size at most $\fW$ from \cref{lem:wiggled-domains} implies that we only need to consider $\cL_j$ violating $\mathsf{Outer}_{j, k}$ in the intervals $[-x_{k-1}, -x_{k-1}+\fW]\cup [x_{k-1}-\fW, x_{k-1}]$. The same constraint implies that, on these intervals, $\cL_j$ can only climb distance at most $\fW$ above the starting boundary points $\w_{j, k}, \z_{j, k}$. Hence, the claim follows from the inequality:
\begin{align}\label{eq:corollary-wiggled-domain-suffice}
    \Cl_{j+1}(x_{k-2};R)+f(k-1) Rj H_j+ \fW  \leq \min_{x \in [-x_{k-1}, -x_{k-1}+\fW]\cup [x_{k-1}-\fW, x_{k-1}]} \Cl_j(x;R)\,,
\end{align}
From the proof of \eqref{eq:Cl-j+1-k-1<=Cl-j-k}, taking $k := k-1$ there, it is easy to see
\[
    \Cl_{j+1}(x_{k-2};R)+f(k-1) Rj H_j+ \fW  \leq \Cl_j(x_{k-1};R) - \fW\,.
\]
On the other hand, since $|x_{k-1}-\fW| = (1+o(1))x_{k-1}$ and $\Cl_j$ grows logarithmically, see \eqref{def:ceiling}, the right-hand side of the above display is smaller than the right-hand side of \eqref{eq:corollary-wiggled-domain-suffice}, This proves \eqref{eq:corollary-wiggled-domain-suffice}.

Letting $\wR$ be the interior of $\cC$, the revealed sites give a boundary condition $\xi$ for the measure on $\wR$. It remains to bound $\pi_{\wR}^\xi\left(\neg \big\{\mathsf{Outer}_{j,k} \cap \mathsf{GoodPt}_{j,k}\big\} \given \mathsf{Ceil}_{j,k-1}(R)\right)$. By FKG, we can forget the conditioning on $\mathsf{Ceil}_{j,k-1}$. Then by monotonicity we can lower the heights of $\xi$ to obtain a boundary condition $\mathsf{Dob}$ such that $(\wR, \mathsf{Dob}) \in \mathsf{Wiggle}(\wR_{j, k}, \w_{j, k}, \z_{j, k})$.
\end{proof}
\end{corollary}

\subsection{Defining the polymer model}\label{sec:def-polymer-model}
We will now take a pause to define a polymer model. Let $\H$ denote the upper half plane of $\Z^2$. The goal of this subsection is to define the measure
\begin{equation}\label{eq:key-measure}
    \P^{\lambda;\u, \v}(\cdot \given \gamma \subset \H)\,,
\end{equation}
ultimately defined in \cref{def:key-measure}. This measure will come from cluster expansion and Ornstein--Zernike theory, which couples the law of a level line $\cL$ with a polymer model $\gamma$ and then identifies renewal points called \textit{cone points} such that the law of these cone points is a 2D random walk bridge between the first and last cone points. Note however that the conditional event in \eqref{eq:key-measure} concerns the whole polymer, not just its cone points, hence we will not have a true random walk.

\begin{definition}[Admissible polymers between $\x$ and $\y$]\label{def:admissible-polymers}
For $\x, \y \in \Z^2$ and a domain $V$ in $\Z^2$, define the set of \emph{polymers} $\cP_V(\x, \y)$ as the set of paths of $\Z^2$-edges from $\x$ to $\y$ contained in $V$, such that upon applying a northeast splitting rule whenever the path revisits a vertex, the path becomes a simple path (i.e., no self intersections). Equivalently, if $e_i, e_{i+1}, e_j, e_{j+1}$ are four edges in the path which meet at a single vertex, then $e_i, e_{i+1}$ must lie on the same side of the southwest-to-northeast diagonal, and otherwise the path visits each vertex at most once. (See Fig.~\ref{fig:animal-cone points} for an illustration.)
\end{definition}
To define the polymer weights, we first define a class of decoration functions. For a polymer $\gamma$, let $\Delta_\gamma$ denote the set of sites immediately adjacent to $\gamma$.
\begin{definition}\label{def:decoration-function}
    A function $\Phi$ on connected subsets  $\cC\subset\Z^2$ and polymers $\gamma$ is a \emph{decoration function} if \begin{enumerate}
            \item\label{it:phi(W)-locality}
            $\Phi(\cC, \gamma)$ only depends on $\gamma$ through the set $\cC \cap \Delta_\gamma$
			\item \label{it:phi(W)-symmetric}
			    $\Phi$ is invariant under translations in the sense that $\Phi(\cC,\gamma) = \Phi(\cC + \v, \gamma+\v)$ for all $\v \in \Z^2$
			
			\item There exists a constant $C > 0$ such that for every connected set $\cC$, we have 
			$
			|\Phi(\cC,\gamma)| \leq \exp(-(\beta - C)\mathbf{d}(\cC))
			$, 
			where $\mathbf{d}(\cC)$ is the size of the smallest connected set of bonds in $(\Z^2)^*$ containing all the boundary bonds of $\cC$.\label{it:phi(W)-decay-bound}
		\end{enumerate}
\end{definition}
A particular decoration function $\Phi$ arises from the SOS model via a cluster expansion calculation, which is the content of \cref{prop:CE}. For a polymer $\gamma \in \cP_V(\x, \y)$ where $\x,\y \in \partial V$, let $\cA_F(\gamma)$ be defined as the area underneath $\gamma$ intersected with $F$. For $\lambda \geq 0$, define
\begin{align}\label{eq:def-q}
q^{\lambda}_{U;F}(\gamma) := \exp(-\beta|\gamma| + \sum_{\cC \cap \Delta_\gamma \neq \emptyset}\Phi(\cC,\gamma)\one_{\cC \subset U})e^{-\lambda \cA_F(\gamma)/L}\,, \qquad q_U(\gamma) := q^0_{U;F}(\gamma)\,.
\end{align}

\begin{definition}\label{def:polymer-partition-function}
    Define the partition function $Z^\lambda_{V, U; F}(\x,\y) := \sum_{\gamma \in \cP_V(\x,\y)} q^\lambda_{U;F}(\gamma)$, writing $Z_{V, U}$  when $\lambda = 0$. This defines a probability measure on polymers $\gamma \in \cP_V(\x, \y)$, which we denote $\bP_{V, U; F}^{\lambda; \x, \y}$, or $\bP_{V, U}^{\x, \y}$ when $\lambda = 0$. 
\end{definition}
\subsubsection{Animals and cone point decompositions}\label{subsec:animals}
\begin{figure}
    \centering
    \resizebox{0.8\linewidth}{!}{%
    \begin{tikzpicture}[
  x=2.2mm, y=2.2mm,
  walk/.style={draw=blue,line width=1.65pt,
               line cap=round,line join=round},
  guide/.style={draw=gray,line width=.55pt,
                dash pattern=on 1.4pt off 1.4pt},
  vertex/.style={fill=gray!65,draw=black!65,line width=.13pt},
  highlight/.style={fill=green,draw=black!75,line width=.35pt}
]

  \fill[gray!10] (-2,0) rectangle (68,25);

  \def\Diamonds{
    -1/8/3/9, 3/9/14/12, 14/12/37/13, 37/13/38/13,
    38/13/43/14, 43/14/44/14, 44/14/50/14, 50/14/67/14
  }
  \def\DiamondPath#1#2#3#4{
    (#1,#2)
    -- ({(#1+#3+#4-#2)/2},{(#3-#1+#2+#4)/2})
    -- (#3,#4)
    -- ({(#1+#3+#2-#4)/2},{(#1-#3+#2+#4)/2}) -- cycle
  }

  \begin{scope}
  \clip \foreach \ax/\ay/\bx/\by in \Diamonds {
    \DiamondPath{\ax}{\ay}{\bx}{\by}
  };

  \foreach \x/\y in {
    1/9,5/9,5/10,6/10,6/11,7/11,
    10/11,11/11,10/14,15/12,
    17/11,17/12,18/11,18/12,19/11,20/14,
    21/7,24/10,25/10,26/10,26/11,27/10,27/11,27/12,28/10,
    30/15,39/12,40/12,47/12,47/13,48/13,
    56/17,56/18,57/17,57/18,61/16,61/17,62/16,62/17
  }{
    \fill[pink] (\x,\y) rectangle ++(1,1);
  }

  \draw[walk]
    (-1,8) -- (1,8) -- (1,9) -- (4,9) -- (4,8)
    -- (8,8) -- (8,12) -- (9,12) -- (9,13) -- (9.66,13.00) -- (10.00,13.34)
    -- (10,14) -- (11,14) -- (11,13) -- (10.34,13.00) -- (10.00,12.66) -- (10,11)
    -- (12,11) -- (12,12) -- (18,12) -- (18,13) -- (19,13)
    -- (19,14) -- (19.66,14.00) -- (20.00,14.34) -- (20,15) -- (21,15) -- (21,16)
    -- (22,16) -- (22,14) -- (20.34,14.00) -- (20.00,13.66) -- (20,12) -- (21,12)
    -- (21,10) -- (22,10) -- (22,12) -- (23,12) -- (23,8)
    -- (22,8) -- (22,5) -- (23,5) -- (23,6) -- (24,6)
    -- (24,5) -- (25,5) -- (25,8) -- (27,8) -- (27,10)
    -- (26,10) -- (26,11) -- (25.34,11.00) -- (25.00,10.66) -- (25,9) -- (24,9)
    -- (24,11) -- (24.66,11.00) -- (25.00,11.34) -- (25,16) -- (29,16) -- (29,15)
    -- (30,15) -- (30,14) -- (32,14) -- (32,13) -- (33,13)
    -- (33,10) -- (34,10) -- (34,13) -- (42,13) -- (42,14)
    -- (45,14) -- (45,15) -- (46,15) -- (46,16) -- (48,16)
    -- (48,14) -- (51,14) -- (51,13) -- (52,13) -- (52,14)
    -- (53,14) -- (53,13) -- (55,13) -- (55,15) -- (55.66,15.00) -- (56.00,15.34)
    -- (56,16) -- (57,16) -- (57,15) -- (56.34,15.00) -- (56.00,14.66) -- (56,14)
    -- (59,14) -- (59,17) -- (62,17) -- (62,15) -- (63,15)
    -- (63,14) -- (67,14);

  \foreach \x/\y in {
    -1/8, 0/8, 1/8, 1/9, 2/9, 3/9, 4/9, 4/8, 5/8, 6/8, 7/8, 8/8, 8/9, 8/10,
    8/11, 8/12, 9/12, 9/13, 10/14, 11/14, 11/13, 10/12, 10/11, 11/11, 12/11, 12/12, 13/12, 14/12,
    15/12, 16/12, 17/12, 18/12, 18/13, 19/13, 19/14, 20/15, 21/15, 21/16, 22/16, 22/15, 22/14, 21/14,
    20/13, 20/12, 21/12, 21/11, 21/10, 22/10, 22/11, 22/12, 23/12, 23/11, 23/10, 23/9, 23/8, 22/8,
    22/7, 22/6, 22/5, 23/5, 23/6, 24/6, 24/5, 25/5, 25/6, 25/7, 25/8, 26/8, 27/8, 27/9,
    27/10, 26/10, 26/11, 25/10, 25/9, 24/9, 24/10, 24/11, 25/12, 25/13, 25/14, 25/15, 25/16, 26/16,
    27/16, 28/16, 29/16, 29/15, 30/15, 30/14, 31/14, 32/14, 32/13, 33/13, 33/12, 33/11, 33/10, 34/10,
    34/11, 34/12, 34/13, 35/13, 36/13, 37/13, 38/13, 39/13, 40/13, 41/13, 42/13, 42/14, 43/14, 44/14,
    45/14, 45/15, 46/15, 46/16, 47/16, 48/16, 48/15, 48/14, 49/14, 50/14, 51/14, 51/13, 52/13, 52/14,
    53/14, 53/13, 54/13, 55/13, 55/14, 55/15, 56/16, 57/16, 57/15, 56/14, 57/14, 58/14, 59/14, 59/15,
    59/16, 59/17, 60/17, 61/17, 62/17, 62/16, 62/15, 63/15, 63/14, 64/14, 65/14, 66/14, 67/14
  }{
    \filldraw[vertex] (\x,\y) circle[radius=.33pt];
  }
  \end{scope}

  \draw[guide] \foreach \ax/\ay/\bx/\by in \Diamonds {
    \DiamondPath{\ax}{\ay}{\bx}{\by}
  };

  \filldraw[highlight] (-1,8) circle[radius=1.65pt];
  \foreach \ax/\ay/\bx/\by in \Diamonds {
    \filldraw[highlight] (\bx,\by) circle[radius=1.65pt];
  }

\end{tikzpicture}%
}
    \caption{A polymer $\gamma$ in blue, with a collection $\overline\cC$ of connected components, in pink. Observe the northeast splitting rule. Together, they form an animal $\Gamma = [\gamma, \overline\cC]$. Cone points are colored green. The entire animal, including the pink components, are contained inside the diamonds formed by the forward and backward cones emanating from the cone points.}
    \label{fig:animal-cone points}
\end{figure}
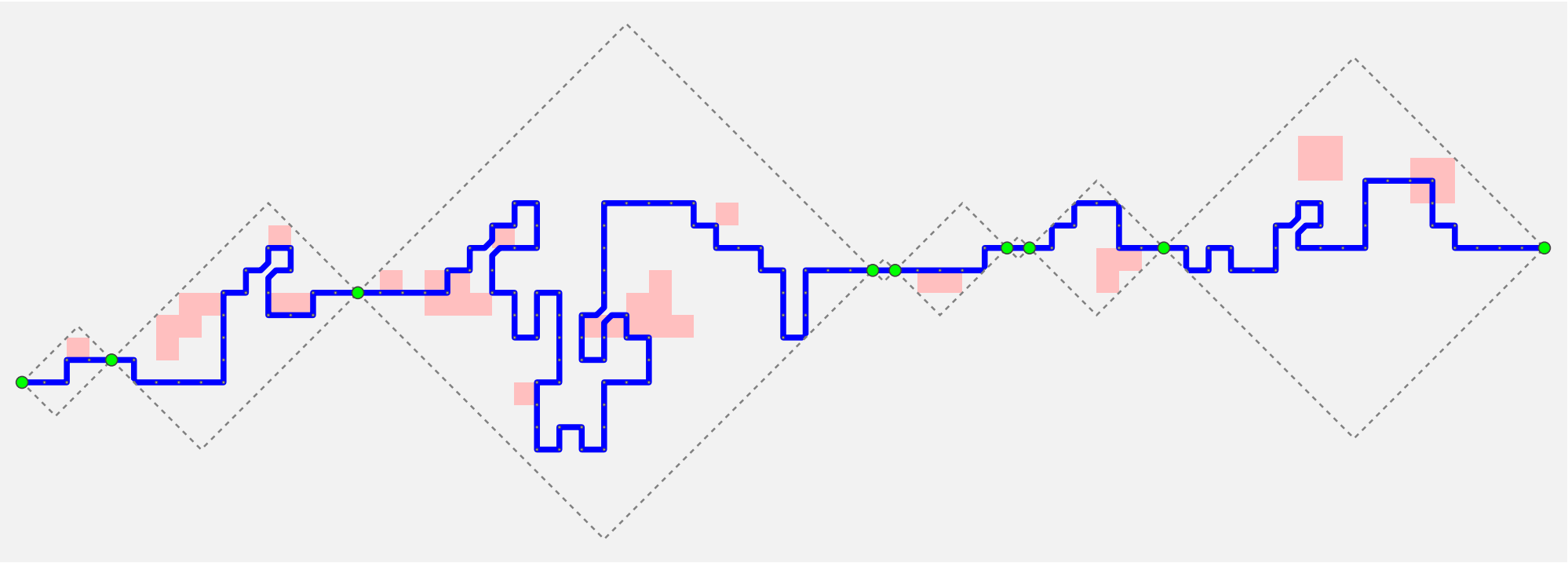
The following animal and cone point decompositions originate from \cite{IST} and can be applied to any $q^\lambda_{U;F}$. For brevity we only write them for~$q_U$.

By a construction dating back to \cite{DS99} (see \cite[Sec.~3.1]{IST}, \cite[Sec.~2.4]{CKL24}, \cite[Sec.~3.1]{CL_DG_LL} for applications like this one),  we replace the $\Phi(\cC, \gamma)\one_{\cC \subset U}$ with non-negative functions $\Phi'_U(\cC, \gamma)$ in the definition of $q_U(\gamma)$ by moving a factor of $\varepsilon_\beta|\gamma|$ from the primary energy term $\beta|\gamma|$ to the interaction term $\sum_{\cC \cap \Delta_\gamma \neq \emptyset}\Phi(\cC,\gamma)\one_{\cC \subset U}$.
The function $\Phi'_U$ still satisfies the exponential decay bound and translational invariance as in \cref{def:decoration-function}. 
We may then make the following expansion, exchanging product and sum:
\[
    \exp\Big(\ \sum_{\cC \cap \Delta_\gamma \neq \emptyset} \Phi'_U(\cC, \gamma)\ \Big) = \prod_{\cC \cap \Delta_\gamma \neq \emptyset}\Big((e^{\Phi'_U(\cC,\gamma)} - 1)+1\Big) = \sum_{\overline{\cC}} \prod_i \Psi_U(\cC_i;\gamma)\,,
\]
where the latter sum is over collections of finite connected components $\overline{\cC}$, and $\Psi_U(\cC, \gamma)=(e^{\Phi'_U((\cC,\gamma)}-1)\one_{\{\cC \cap \Delta_\gamma \neq \emptyset\}}$. We may thus reinterpret the weight $q_U(\gamma)$ as a sum over weights of \emph{animals} $\Gamma = [\gamma, \overline{\cC}]$, that is, a pair of a polymer $\gamma$ and a collection $\overline{\cC}$ of finite connected components:
\[
    q_U(\gamma) = \sum_{\Gamma = [\gamma, \overline{\cC}]}q_U(\Gamma)\,, \qquad q_U(\Gamma) := \exp(-(\beta+\varepsilon_\beta)|\gamma|)\prod_{\cC \in \overline{\cC}} \Psi_U(\cC,\gamma)\,.
\]
(We ignore the extra factor of $\epsilon_\beta$ when defining our polymer weights as it simply amounts to changing $\beta$ everywhere.) Thus, $\bP_{V,U}^{\x,\y}$ and $\bP_{V, U; F}^{\lambda; \x, \y}$ extend to  probability measures on animals $\Gamma = [\gamma, \overline{\cC}]$ such that $\gamma \in \cP_V(\x,\y)$. For brevity, we  simply write $\Gamma \in \cP_V(\x,\y)$.

\begin{definition}[Cone points]
		Define the \emph{forward} and \emph{backward cones} from a point $\u$ to be the sets $\cY^\btl(\u) := \u + \{(x, y) \in \Z^2: |y| \leq x\}$ and  $\cY^\btr(\u) = \u - \{(x, y) \in \Z^2: |y| \leq x\}$. When $\u$ is omitted, we assume $\u = (0, 0)$. We say $\u \in \gamma$ is a \emph{cone point} of an animal $\Gamma = [\gamma, \overline{\cC}]$ if $\gamma$ and each $\cC_i$ are contained in $\cY^\btr(\u) \cup \cY^\btl(\u)$. The set of cone points of $\Gamma$ is denoted $\mathsf{Cpts}(\Gamma)$, see \cref{fig:animal-cone points}.
	\end{definition}
	
	\begin{definition}[Irreducible components]\label{def:irreducible-comp}
		An animal $\Gamma \in \cP_V(\u, \v)$ is a \emph{left-irreducible component} if $\mathsf{Cpts}(\Gamma\setminus\v) = \emptyset$ and $\Gamma \subset \cY^\btr(\v)$. Similarly, $\Gamma$ is \emph{right-irreducible component} if $\mathsf{Cpts}(\Gamma\setminus\u) = \emptyset$ and $\Gamma \subset \cY^\btl(\u)$. We say $\Gamma$ is \emph{irreducible} if it is both right and left irreducible. Denote by $\sfA_\sfL$ the set of all left-irreducible components, i.e., all left-irreducible $\Gamma \in \cP_{\Z^2}(\u, (0, 0))$ for some vertex $\u$. Analogously, define $\sfA_\sfR$ and $\sfA$ as the set of right-irreducible and irreducible components, respectively.
	\end{definition}

The first key property is the following cone point decomposition. Suppose $\u \in \mathsf{Cpts}(\Gamma)$, and $\Gamma_1 = \Gamma \cap \cY^\btr(\u)$ and $\Gamma_2 = \Gamma \cap \cY^\btl(\u)$. Then, by definition we have $q_U(\Gamma) = q_U(\Gamma_1)q_U(\Gamma_2)$. In particular, whenever $\Gamma$ has at least two cone points, we can split it up into a left-irreducible component, followed by $k \geq 1$ irreducible components, followed by a right-irreducible component: $\Gamma = \Gamma^{(\sfL)} \circ \Gamma^{(1)} \circ \ldots \circ \Gamma^{(k)} \circ \Gamma^{(\sfR)}$, and we have 
\begin{align}\label{eq:cone point-weight-factorization}q_U(\Gamma) = q_U(\Gamma^{(\sfL)})q_U(\Gamma^{(1)}) \ldots q_U(\Gamma^{(k)})q_U(\Gamma^{(\sfR)})\,.\end{align}

The second key property, this time holding only for $q_U$ (i.e., when $\lambda = 0$) is  exponential decay in the size of $\Gamma$ after an appropriate tilt. 
The formulation we use is from \cite{CKL24}, but the result essentially appeared in earlier results of \cite{IV08}, \cite{IST} in slightly different settings.
Let $X(\Gamma)$ be the difference vector between the start and end of $\Gamma$ (i.e., for $\Gamma \in \cP_V(\u,\v)$, $X(\Gamma) := \v-\u$). 

\begin{proposition}[{\cite[Prop. 2.14]{CKL24}}]\label{prop:OZ-normalization}
    Let\footnote{One could choose other unit vectors besides $(1, 0)$, see \cite{CKL24}.} $\mathsf{h}:= \nabla\tau_\beta((1, 0))$ be the gradient of the surface tension at $(1, 0)$ for the polymer model given by $q_U$. There exists a $\beta$ independent constant $c > 0$ such that
    \[\sum_{\Gamma \in \sfA_\sfL \cup \sfA_\sfR}e^{\mathsf{h} \cdot X(\Gamma)}q_{U}(\Gamma)\one_{\{|\Gamma| \geq k\}} \leq e^{-c\beta k}\,.\]
    In the special case $U = \Z^2$, the tilted weight defines a probability measure on irreducible components:
    \[\sum_{\Gamma \in \sfA} \bP(\Gamma) := \sum_{\Gamma \in \sfA}e^{\mathsf{h} \cdot X(\Gamma)}q_{\Z^2}(\Gamma) = 1\,.\]
\end{proposition}

\begin{definition}\label{def:key-measure}We can now formally define the measure $\P^{\lambda;\u,\v}$. Such a measure is over animals $\Gamma$ in $\Z^2$ from $\u$ to $\v$ such that $\u$ and $\v$ are cone points. More precisely, $\P^{\lambda;\u,\v}$ samples $\Gamma$ by sampling i.i.d.\  irreducible components $\Gamma^{(i)} \sim \bP(\Gamma^{(i)} \given |X(\Gamma^{(i)})| \leq \Upsilon)$ (with $\bP$ from \cref{prop:OZ-normalization} and $\Upsilon := L^{10\eta+1/50}$) that concatenate to form an animal from $\u$ to $\v$, and then tilting the law by an area tilt of $e^{-\lambda\cA(\sfS)/L}$, where $\cA(\sfS)$ is the area under the linear interpolation $\sfS$ of the cone points of $\Gamma$ and above the half plane $\H$. When $\lambda = 0$, we will omit the superscript. When we do not condition on an ending cone point $\v$, we write $\P^{\lambda; \u}$.
\end{definition}

An important observation is that the marginal of $\P^{\lambda;\u, \v}(\cdot)$ on the cone points of $\Gamma$ gives the law of an area-tilted random walk $\sfS$ in $\Z^2$ from $\u$ to $\v$. In particular, in $\P^{\lambda;\u, \v}(\cdot \given \gamma \subset \H)$, the only dependency on the rest of the animal is through the conditioning on $\{\gamma \subset \H\}$.

\subsection{Reductions of \cref{prop:base-k,prop:induction-k,prop:induction-k-finalpiece} to polymer ceilings}\label{sec:OZ-coupling-prop}
We now state \cref{prop:coupling-to-freepolymer}, which allows us to transition from proving ceilings on the $j$th level line $\cL_j$ to proving ceilings on the polymer $\gamma$ under the measure $\P^{\lambda;\u,\v}(\cdot \mid \gamma \subset\H)$, defined above in \cref{def:key-measure}. 
Note that the law $\P^{\lambda;\u,\v}(\cdot | \gamma \subset \H)$ is much nicer than the law one obtains for $\cL_j$  via cluster expansion in the right-hand side of \cref{cor:wiggled-domain-jk}; the latter law\footnote{See \cref{prop:CE}.} involves weights of the form $\widetilde{q}_U(\Gamma)$ defined above, which experiences interactions with $\partial U$, may not have cone points, or may have a non-irreducible first and last component. The gap between cluster expansion and \cref{prop:coupling-to-freepolymer} is supplied by the soft floor idea and Ornstein--Zernike theory. Such ideas have appeared in a few variations across different works; we defer these ideas and the full proof to \cref{sec:prove-level-line-polymer-coupling}. 

Recall $\cR_{j, k}$ from \eqref{eq:rectangle-jk} and  $\w_{j,k}, \z_{j,k} \in \partial \cR_{j,k}$ from \eqref{eq:wiggleddomain-boundaryconditions-k=1} and \eqref{eq:wiggleddomain-boundaryconditions}. Recall also the set of domain and boundary condition pairs $(\wR, \mathsf{Dob}) \in \mathsf{Wiggle}(\cR_{j, k}, \w_{j,k}, \z_{j,k})$ introduced above \cref{cor:wiggled-domain-jk}. Recall from \cref{subsec:notation} that we set the parameters $\fW = \log L$ and $\Upsilon = L^{10\eta+1/50}$.

\begin{proposition}[From level line to polymer]\label{prop:coupling-to-freepolymer}
Consider $j \in [1, \frac{1}{100}\fh -1]$ and $k\in [1,\bar{k}+1]$. 
    Suppose there exists a  function $\mathsf{Cl}: \R \to [0,\infty]$ and $p \in [0, 1]$ such that uniformly over $(\wR,\mathsf{Dob})\in \mathsf{Wiggle}(\cR_{j, k}, \w_{j,k}, \z_{j,k})$ and uniformly over $\bar\u, \bar\v \in \wR$  such that $\bar \u$ and $\bar\v$ are at distance at most $5\fW + \Upsilon$ from $\w_{j,k}$ and $\z_{j,k}$ respectively, we have 
    \begin{align}\label{eq:coupling-polymer-ineq}
        \P^{\lambda_j; \u, \v}(\exists x \in [u_1,v_1]:\, \gamma(x) > \Cl(x) \given \gamma \subset \H) <  p
    \end{align}
    where 
    \begin{align}\label{def:uv-from-uvbar}
    \u := \bar\u - (\Cl_{j+1}(x_{k-1};R) +\fW + \Upsilon)\mathsf{e}_2\qquad \text{and} \qquad \v:= \bar\v - (\Cl_{j+1}(x_{k-1};R) +\fW + \Upsilon)\mathsf{e}_2\,.
    \end{align}
    Define $\widetilde{I}_{j,k} := [-x_{k-1} + 5\fW +\Upsilon, x_{k-1} - 5\fW -\Upsilon]$. Then, for all $\wR,\mathsf{Dob}\in \mathsf{Wiggle}(\cR_{j, k}, \w_{j,k}, \z_{j,k})$, we have 
\begin{multline}\label{eq:coupling-level-line-ineq}
     \pi^\mathsf{Dob}_{\wR}\Big( \big\{\exists x \in \widetilde{I}_{j,k} :  \cL_j(x) > \Cl(x) + \Cl_{j+1}(x_{k-1};R) +2\fW+\Upsilon \big\} \\
      \cup \big\{\exists x \not \in \widetilde{I}_{j,k} : \cL_j(x) > \max((w_{j,k})_2, (z_{j,k})_2) +6\fW+\Upsilon \big\} \Big) < p(1 + L^{-1/6}) + e^{-c\beta\log L}\,.
\end{multline}
\end{proposition}
The connection between \eqref{eq:coupling-polymer-ineq} and \eqref{eq:coupling-level-line-ineq} can be understood as follows. Beginning from $\pi^\mathsf{Dob}_{\wR}$, we first switch from $\cL_j$ to a polymer model $\gamma$ which may differ from $\cL_j$ at microscopic components due to the splitting rule convention in \cref{def:admissible-polymers}. Except with probability $e^{-c\beta\log L}$, this contributes a discrepancy of at most $\fW$. We identify the first and last cone points of $\gamma$; these are represented by $\overline{\u}, \overline{\v}$ respectively and will be found outside of $\widetilde{I}_{j,k}$. Then as a technical step, we also condition that $\gamma$ stays in the half plane $\{(z_1, z_2) : z_2 \geq \mathsf{Cl}_{j+1}(x_{k-1}) + \fW + \Upsilon\}$. For simplicity, within the proof of \cref{prop:coupling-to-freepolymer}, we will recenter the coordinates by a downward shift of $\mathsf{Cl}_{j+1}(x_{k-1}) + \fW + \Upsilon$ so that this half plane becomes $\H$, hence we see the conditioning $\gamma \subset \H$ and the shifted boundary conditions $\u, \v$ in \eqref{eq:coupling-polymer-ineq}. In total, this accounts for the factor of $\mathsf{Cl}_{j+1}(x_{k-1}) + 2\fW + \Upsilon$ present in \eqref{eq:coupling-level-line-ineq} but not in \eqref{eq:coupling-polymer-ineq}. Finally, the bulk of the proof is to show that the law of $\gamma$ in between the first and last cone points can be coupled with $\P^{\lambda_j;\u,\v}(\cdot \given \gamma \subset \H)$. Hence, the bound in \eqref{eq:coupling-polymer-ineq} leads to the first event in \eqref{eq:coupling-level-line-ineq}.
The second event in \eqref{eq:coupling-level-line-ineq} concerns the behavior of $\cL_j$ before the first cone point and after the last cone point, which we also show has a maximum fluctuation of $\Upsilon$ except for a sufficiently small error probability. Hence, the proof of \cref{prop:coupling-to-freepolymer} requires
\begin{enumerate}
    \item Relating the law of $\cL_j$ to the polymer model introduced in \cref{sec:def-polymer-model},\label{it:cL_j-to-gamma}

    \item Showing that cone points exist and are common, so we can find first and last points $\u, \v$,

    \item Bounding the fluctuations in between cone points by $\Upsilon$.
\end{enumerate}

By combining \cref{prop:coupling-to-freepolymer} and \cref{cor:wiggled-domain-jk}, we can reduce Propositions~\ref{prop:base-k}---\ref{prop:induction-k-finalpiece} to bounding the probability of ceiling events for our Ising polymer, which is nearly a 2D area-tilted random walk excursion. This statement is made precise in the following propositions. First, we reduce the base case \cref{prop:base-k}, which deals with anomalously high boundary conditions at $L^{1/3+\eta}$.
Below, for $a,b,c\in\R$,  we write $a \in b \pm c$ to denote the statement $a\in [b-c, b+c]$. 

\begin{proposition}\label{prop:ising-polymer-ceiling-basecase}
For all $L, R \geq 1$, for all $j \in [1, \frac{1}{100} \fh-1]$, and for all $\u,\v \in \Z^2$ satisfying
\begin{gather}
    u_1 \in -x_0 \pm (5\fW + \Upsilon) \qquad v_1 \in x_0 \pm (5\fW + \Upsilon) \label{eq:isingceiling-condition-u-v-basecase} \\
    u_2,v_2  \in L^{\frac13+\eta} -\Cl_{j+1}(x_0;R)  \pm (6\fW + 2\Upsilon)\,, \label{eq:isingceiling-condition-u-v-basecase-2}
\end{gather}
there exist constants $c,C>0$ such that 
\begin{multline}\label{eq:ising-polymer-ceiling-basecase}
    \P^{\lambda_j; \u, \v}\Bigl( 
        \max\big(\gamma(-x_1), \gamma(x_1)\big) > f(1)RjH_j -2\fW-\Upsilon \given \gamma \subset \H
    \Bigr) \\
    \leq C\exp\Big(-cf(1)^{3/2}j^{3/2}R^{3/2}\Big) +Ce^{-cL^{5\eta}}\,.
\end{multline}
\end{proposition}
Next, we reduce the inductive step \cref{prop:induction-k}, which bounds the level line outside of $I(\bar{k})$, as well as at $\partial I(\bar{k})$.
\begin{proposition}\label{prop:ising-polymer-ceiling}
Recall $\bar{k}$ from \eqref{def:kbar} and fix $k \in [2, \bar{k}]$. 
There exist constants $C,c >0$ such that 
for all $L$ and $R$ sufficiently large, for all $j\in [1, \frac{1}{100}\fh-1]$,  and for all $\u,\v \in \Z^2$ satisfying
\begin{gather}
    u_1 \in -x_{k-1} \pm (5\fW + \Upsilon) \qquad v_1 \in x_{k-1} \pm (5\fW + \Upsilon) \label{eq:isingceiling-condition-u-v}\\
    u_2,v_2  \in \Cl_{j+1}(x_{k-2};R) +f(k-1)Rj H_j  - \Cl_{j+1}(x_{k-1};R)\pm (6\fW + 2\Upsilon)\,, \label{eq:u2-v2-condition}
\end{gather}
there exists a function $\Cl: \R \to [0,\infty]$ such that, 
$\Cl|_{(-x_k,x_k)} = \infty$ and 
\begin{align}\label{eq:ising-polymer-ceiling}
    \P^{\lambda_j; \u, \v}\left(\exists x\in [u_1,v_1] : 
        \gamma(x) > \Cl(x) \given \gamma \subset \H
    \right) \leq C\exp\Big(-cf(k)^{3/2}j^{3/2}R^{3/2} \Big)\,,
\end{align}
and
\begin{align}\label{eq:ceiling-condition-shifts}
    \Cl(x) + \Cl_{j+1}(x_{k-1};R) + 2\fW + \Upsilon \leq 
    \begin{cases}
        \Cl_j(x;R) &\text{for all } x\not\in I(k) \\
        f(k)Rj H_j+\Cl_{j+1}(x_{k-1};R) &\text{for } x \in \{-x_k, x_k\}\,.
    \end{cases}
\end{align}
\end{proposition}

The relation between \cref{prop:ising-polymer-ceiling} and \cref{prop:induction-k} as follows. The level line in \cref{prop:ising-polymer-ceiling} is conditioned on $\Ceil_{j+1}(R) \supset\Ceil_{j,k-1}(R)$, which in particular implies the level line stays below $\Cl_{j+1}(x;R)$  for all $x \in I(k-1)$. The Ising polymer $\gamma \sim \P^{\lambda_j;\u,\v}(\cdot \given \gamma \subset \H)$ in \cref{prop:ising-polymer-ceiling} should be thought of as the level line shifted downwards by $\Cl_{j+1}(x_{k-1};R)  = \max_{x \in I(k-1)} \Cl_{j+1}(x;R)$ and possibly perturbed by factors of $\fW$ and $\Upsilon$. The boundary conditions \eqref{eq:isingceiling-condition-u-v} and \eqref{eq:u2-v2-condition} come from the bound on the level line at $\pm x_{k-1}$ in the conditioned-on event $\mathsf{GoodPt}_{j,k-1} \supset \Ceil_{j,k-1}(R)$. Thus, the bound in \eqref{eq:ceiling-condition-shifts} over $x \in [u_1,v_1] \setminus I(k)$ leads to $\mathsf{Outer}_{j,k} \supset \Ceil_{j,k}(R)$, and the bound at $x \in \{-x_k, x_k\}$ leads to $\mathsf{GoodPt}_{j,k} \supset \Ceil_{j,k}(R)$.

Finally, the next proposition leads to \cref{prop:induction-k-finalpiece}, i.e., the bound on the level line over $I(\bar{k})$. 

\begin{proposition} \label{prop:ising-polymer-ceiling-final}
Recall $\bar{k}$ from \eqref{def:kbar}. 
There exist constants $C,c>0$ such that for all $L$ and $R$ sufficiently large, for all $j\in [1, \frac{1}{100}\fh-1]$, for all $\u,\v \in \Z^2$ satisfying
\begin{gather}
    u_1 \in -x_{\bar{k}} \pm (5\fW + \Upsilon) \qquad v_1 \in x_{\bar{k}} \pm (5\fW + \Upsilon) \label{eq:isingceiling-condition-u-v-final}\\
    u_2,v_2  \in \Cl_{j+1}(x_{\bar{k}-1};R) +f(\bar{k})Rj H_j  - \Cl_{j+1}(x_{\bar{k}};R)\pm (6\fW + 2\Upsilon)\,, \label{eq:u2-v2-condition-final}
\end{gather}
there exist constants $C,c>0$ such that 
\begin{align}\label{eq:isingceiling-final}
    \P^{\lambda_j;\u,\v}\left( \exists x \in [u_1, v_1] : \gamma(x) > R j H_j( \log 2\cT  )^{2/3} - 2\fW -\Upsilon \given \gamma \subset \H\right) \leq C \exp\Big( -c j^{3/2} R^{3/2} \Big)
\end{align}
\end{proposition}

We now prove Propositions~\ref{prop:base-k}---\ref{prop:induction-k-finalpiece} assuming Propositions~\ref{prop:ising-polymer-ceiling-basecase}---\ref{prop:ising-polymer-ceiling-final}, completing the reduction.

\begin{proof}[Proof of \cref{prop:base-k}]
Fix $j\in [1, \frac{1}{100}\fh-1]$.
Our goal is to prove an upper bound on
\[
    \pi_L^0\left( \neg \mathsf{Outer}_{j,1} \cup \neg \mathsf{GoodPt}_{j,1} \given \mathsf{Ceil}_{j,0}(R) \right) \,.
\]
Observe that $\mathsf{Outer}_{j,1}$ is trivial on $\mathsf{Ceil}_{j,0}(R)$; indeed, the latter event is contained in the event $\cL_j(x) \leq L^{1/3+\eta}$ for all $x \in I(0)$, and recall from \eqref{def:ceiling} that $\Cl_j(x;R) = L^{1/3+\eta}$ for all $x \not \in \cI_j$ (recall also $I(1) = \cI_j$). Thus, it suffices to bound $\pi_L^0(\neg\mathsf{GoodPt}_{j,1}\given \mathsf{Ceil}_{j,0}(R))$.
By \cref{cor:wiggled-domain-jk} (and its proof), it suffices to bound from above 
\[
    \sup_{(\wR, \mathsf{Dob}) \in \mathsf{Wiggle}(\cR_{j,1}, \w_{j,1}, z_{j,1})} \pi_{\wR}^{\mathsf{Dob}}\big( \neg \mathsf{GoodPt}_{j,1}\big) + e^{-c\beta \log L}\,.
\]
For this, we apply \cref{prop:coupling-to-freepolymer}, with \cref{prop:ising-polymer-ceiling-basecase} supplying the function $\Cl$, defined by
\begin{align*}
    \Cl(x) := \begin{cases}
        f(1) R jH_j - 2\fW - \Upsilon &\text{for $x \in \{-x_1, x_1\}$} \\
        \infty &\text{otherwise}
    \end{cases}
\end{align*}
and $p$ given by the right-hand side of \eqref{eq:ising-polymer-ceiling-basecase}. Equation~\eqref{eq:ising-polymer-ceiling-basecase} implies \eqref{eq:coupling-polymer-ineq} holds for any $\u$ and $\v$ satisfying \eqref{eq:isingceiling-condition-u-v-basecase}--\eqref{eq:isingceiling-condition-u-v-basecase-2}. From the definition of $\w_{j,1}, \z_{j,1}$ in 
\eqref{eq:wiggleddomain-boundaryconditions-k=1} and the definition of $\bar\u, \bar\v$ in \eqref{def:uv-from-uvbar}, it is clear that we can find $\u, \v$ satisfying \eqref{eq:isingceiling-condition-u-v-basecase}--\eqref{eq:isingceiling-condition-u-v-basecase-2} such that $\bar\u, \bar\v$ lie within distance $5\fW+\Upsilon$ from $\w_{j,1}$ and $\z_{j,1}$, respectively. Thus, the hypotheses of \cref{prop:coupling-to-freepolymer} are satisfied and \eqref{eq:coupling-level-line-ineq} holds, so that forgetting the second event in the union in \eqref{eq:coupling-level-line-ineq} yields
\begin{align*}
     \pi_{\wR}^{\mathsf{Dob}}\Big( \max\big(\cL_j(-x_k) , \cL_j(x_k)\big) > f(1) R jH_j + \Cl_{j+1}(x_{k-1}) \Big) 
    \leq Ce^{-cf(1)^{3/2} j^{3/2} R^{3/2}} +Ce^{-c\beta \log L}
\end{align*}
uniformly over $(\wR, \mathsf{Dob}) \in \mathsf{Wiggle}(\cR_{j,1}, \w_{j,1}, z_{j,1})$. The left-hand side above is exactly $\neg \mathsf{GoodPt}_{j,1}$. Since $\exp(-c\beta \fW) = \exp(-c\beta \log L)$, we are done.
\end{proof}

Before proving Propositions~\ref{prop:induction-k}---\ref{prop:induction-k-finalpiece}, we record the following lemma, which bounds some of the quantities appearing in Propositions~\ref{prop:ising-polymer-ceiling}---\ref{prop:ising-polymer-ceiling-final}.
\begin{lemma}
For all $j \in [1, \frac{1}{100} \fh-1]$,  for all $k \in [2, \bar{k}]$, for all $R \geq 1$ and for all $L$ large, we have 
\begin{align} 
    \Cl_{j+1}(x_{k-1};R) &\leq e^{-\beta}\Cl_j(x_k;R)  \label{eq:Cl-j+1-k-1<=Cl-j-k}
\end{align}
and
\begin{align}  \label{eq:Cl-j+1-k-2}
    \Cl_{j+1}(x_{k-2};R) - \Cl_{j+1}(x_{k-1};R)&\leq e^{-\beta} R j H_{j}\,.
\end{align}
\begin{proof}
We first show \eqref{eq:Cl-j+1-k-1<=Cl-j-k}.
Recalling $\fc \in (0,1/8]$, $x_k = (1-2\fc) x_{k-1}$, $H_{j+1}/H_j = e^{-4\beta/3}$, and $\sup_j (j+1)/j \leq 2$, we have 
\begin{multline*}
    \Cl_{j+1}(x_{k-1};R) 
    = R j H_j \cdot \bigg(\frac{j+1}{j} \cdot \frac{H_{j+1}}{H_j} \bigg) \cdot \bigg( \log \frac{x_k}{(Rj)^{1/2}H_j^2} + \log \frac{e^{8\beta/3} \, j^{1/2}}{(1-2\fc)(j+1)^{1/2}} \bigg)^{2/3} \\
    \leq R j H_j \cdot 2e^{-4\beta/3} \cdot \bigg( \log \frac{x_k}{(Rj)^{1/2}H_j^2} + \log \frac{e^{8\beta/3} \, j^{1/2}}{(1-2\fc)(j+1)^{1/2}} \bigg)^{2/3}
    \leq e^{-1.1\beta} \Big( \Cl_j(x_k;R) +R jH_j\Big)\,,
\end{multline*}
where in the final inequality we used $(a+b)^p \leq a^p +b^p$ for $p\in(0,1)$ and $a,b>0$. Equation~\eqref{eq:Cl-j+1-k-1<=Cl-j-k} follows by absorbing $R jH_j$ into $\Cl_j(x_k)$ at the cost of increasing the $-1.1\beta$ exponent to $-\beta$.

Equation \eqref{eq:Cl-j+1-k-2} follows similarly. Again using $(a+b)^p\leq a^p+b^p$ and the above relations, we find
\begin{align*}
    \Cl_{j+1}(x_{k-2};R) &= R (j+1)H_{j+1} \bigg(\log \frac{x_{k-1}}{(R(j+1))^{1/2} H_{j+1}^2} +\log \frac{1}{1-2\fc} \bigg)^{2/3} \\
    &\leq \Cl_{j+1}(x_{k-1};R)+ CR(j+1)H_{j+1}\,.
\end{align*} 
The inequality $C (j+1) H_{j+1}  \leq C e^{-4\beta/3} jH_j \leq e^{-\beta} jH_j$ finishes the proof of \eqref{eq:Cl-j+1-k-2}. 
\end{proof}
\end{lemma}

We now give the proofs of \cref{prop:base-k,prop:induction-k,prop:induction-k-finalpiece} assuming \cref{prop:ising-polymer-ceiling-basecase,prop:ising-polymer-ceiling,prop:ising-polymer-ceiling-final}.

\begin{proof}[Proof of \cref{prop:induction-k}]
Fix $j\in [1, \frac{1}{100}\fh-1]$ and $k\in [2, \bar{k}]$. 
Our goal is to bound
\begin{align*}
    \pi_L^0\left( \neg \mathsf{Outer}_{j,k} \cup \neg \mathsf{GoodPt}_{j,k} \given \mathsf{Ceil}_{j,k-1}(R) \right) \,.
\end{align*}
By \cref{cor:wiggled-domain-jk}, it suffices to bound
\begin{align}\label{eq:induction-k-1}
    \sup_{(\wR, \mathsf{Dob}) \in \mathsf{Wiggle}(\cR_{j,k}, \w_{j,k}, \z_{j,k})} \pi_{\widetilde{R}}^{\mathsf{Dob}}(\neg \{\mathsf{Outer}_{j,k} \cap \mathsf{GoodPt}_{j,k}\}) + e^{-c\beta \log L}\,.
\end{align}
(Recall also the convention used in \cref{cor:wiggled-domain-jk} that, under $\pi_{\wR}^{\mathsf{Dob}}$, we have $\cL_j(x) = -\infty$  for all $x$ such that $\wR \cap \{(x,u_2) \in\Z^2 \} =\emptyset$.)
We again apply \cref{prop:coupling-to-freepolymer}, this time with $\Cl$ given by \cref{prop:ising-polymer-ceiling} and $p$ given by the right-hand side of \eqref{eq:ising-polymer-ceiling}.
From the definition of $\w_{j,k}$, $\z_{j,k}$  in \eqref{eq:wiggleddomain-boundaryconditions} and the definition of $\bar{\u}, \bar{\v}$ in \eqref{def:uv-from-uvbar}, it is clear we can find $\u, \v$ satisfying \eqref{eq:isingceiling-condition-u-v} and \eqref{eq:u2-v2-condition} such that $\bar{\u}, \bar{\v}$ lie within distance $5\fW+\Upsilon$ from $\w_{j,k}$, $\z_{j,k}$, respectively.
Thus, the hypotheses of \cref{prop:coupling-to-freepolymer} are satisfied and \eqref{eq:coupling-level-line-ineq} holds.
We now prove that, for $k\geq 2$ and for all $L$ large,
\begin{align}\label{eq:wjk2-bound}
    \max((w_{j,k})_2, (z_{j,k})_2) + 6 \fW + \Upsilon \leq \min_{x \not \in \widetilde{I}_{j,k}} \Cl_j(x;R)\,.
\end{align}
Given this, note \eqref{eq:wjk2-bound} and \eqref{eq:ceiling-condition-shifts} substituted into \eqref{eq:coupling-level-line-ineq} yield
\begin{align}\label{eq:induction-k-2}
    \pi_{\widetilde{R}}^{\mathsf{Dob}}\big(\neg \big\{\mathsf{Outer}_{j,k} \cap \mathsf{GoodPt}_{j,k} \big\} \big) \leq p(1+ L^{-1/6}) + e^{-c\beta \log L}\,,
\end{align}
uniformly over $(\widetilde{R},\mathsf{Dob})$, and where, as stated above, $p$ is supplied by the right-hand side of \eqref{eq:ising-polymer-ceiling}. As we explain in the last sentence of the proof, simplifying the right-hand side finishes the proof.

To see \eqref{eq:wjk2-bound}, we use \eqref{eq:Cl-j+1-k-1<=Cl-j-k} to obtain
\[
    \Cl_{j+1}(x_{k-2};R) + f(k-1) RjH_j + 6 \fW + \Upsilon \leq e^{-\beta} \Cl_j(x_{k-1};R) + f(k-1) RjH_j + 6 \fW +\Upsilon \,.
\]
Note from \eqref{eq:thequantity-lb}, the definition of $\Cl_j$ from \eqref{def:ceiling}, and the definition of $f(k)$ from \eqref{def:f(k)} that the bound 
$f(k-1) RjH_j+ 6\fW+\Upsilon\leq 0.1 \Cl_j(x_{k-1};R)$ holds for all $L$ large enough.
Finally, since $\fW$ and $\Upsilon$ are negligible compared with $R^{1/2}H_j^2$, we see from \eqref{def:ceiling} that 
\[
    (e^{-\beta} +0.1) \Cl_j(x_{k-1};R) \leq \Cl_j(x_{k-1}-5\fW-\Upsilon;R)\,.
\]
The right-hand side equals the right-hand side of \eqref{eq:wjk2-bound} since  $\Cl_j$ is increasing in $|x|$, proving \eqref{eq:wjk2-bound}.

As said earlier, this implies \eqref{eq:induction-k-2}. Applying \eqref{eq:induction-k-2}
to \eqref{eq:induction-k-1} yields  an upper bound of 
\[
    C \exp\left(-cf(k)^{3/2}j^{3/2}R^{3/2} \right) +Ce^{-c\beta \log L}\,,
\]
where we have absorbed the $(1+L^{-1/6})$ prefactor into the first constant $C$ and we have absorbed
$\exp(-c\beta\fW)$ into the second constant $C$.
\end{proof}

\begin{proof}[Proof of \cref{prop:induction-k-finalpiece}]
The proof is nearly identical to the previous two proofs: by \cref{cor:wiggled-domain-jk}, it suffices to bound
\begin{align}\label{eq:ising-final-1}
    \sup_{(\wR, \mathsf{Dob}) \in \mathsf{Wiggle}(\cR_{j,\bar{k}+1}, \w_{j,\bar{k}+1}, \z_{j,\bar{k}+1})} \pi_{\widetilde{R}}^{\mathsf{Dob}}\left(\exists x \in I(\bar{k}) : \cL_j(x) > \Cl_j(x;R)\right) + e^{-c\beta \log L}\,.
\end{align}
where we have used the fact that the event 
$\neg \{\mathsf{Outer}_{j,\bar{k}+1} \cap \mathsf{GoodPt}_{j,\bar{k}+1}\}$ is equal to the event in the  above probability, as explained in the text below \cref{prop:induction-k-finalpiece}. By definition of $\bar{k}$ and $I(\bar{k})$ (see \eqref{def:kbar}) and definition of $\Cl_j$ (see \eqref{def:ceiling}), we have that for all $x \in I(\bar{k})$, 
\[
    \Cl_j(x;R) = RjH_j \left( \log2\mathcal{T}\right)^{2/3}\,.
\]
Thus, the desired bound on \eqref{eq:ising-final-1} follows from Propositions~\ref{prop:coupling-to-freepolymer} and~\ref{prop:ising-polymer-ceiling-final} as before.
\end{proof}

\section{Polymer ceilings given single curve estimates}\label{sec:polymer-ceilings}
In this section, we prove the remaining polymer ceiling bounds (\cref{prop:ising-polymer-ceiling-basecase,prop:ising-polymer-ceiling,prop:ising-polymer-ceiling-final}), given key single curve results stated in \cref{subsec:single-curve-estimates}. These results are: a Gibbs property, a partition function lower bound, a ballot theorem, a one point bound, and a maximum bound. We prove the Gibbs property here, but delay the proofs of the remaining statements to \cref{sec:proof-single-curve,s.ballot theorem} due to their length and technicality. In \cref{subsec:proof-of-polymer-ceiling}, we  prove the polymer ceilings. Recall Definition \ref{def:key-measure} (the polymer random walk measure) and the notation set forth there.

\subsection{Single curve estimates}
\label{subsec:single-curve-estimates}

We begin by developing a resampling property for Ising polymers on possibly random domains. This will be a natural analogue of the ``strong Gibbs property'' for area-tilted random walks, see for instance \cite[Definition 2.10]{RWAT}. Although Ising polymers do not possess a general domain Markov property, their irreducible pieces do. In other words, we can establish a Gibbs property on domains delineated by (possibly random) cone points.

\begin{proposition}[Gibbs property]\label{prop:gibbs}
    Fix $\u,\v$ with $u_1 < v_1$ and $u_2,v_2\ge 0$ and $\lambda\ge 0$, and let $\Gamma = [\gamma,\overline{C}]$ have law $\P^{\lambda;\u,\v}(\cdot \mid \gamma \subset\mathbb{H})$. Fix two rectangles of the form $\mathfrak{R}_{\mathsf{left}} = [a,b]\times[c,d]$ and $\mathfrak{R}_{\mathsf{right}} = [a',b']\times[c',d']$, where $u_1 \le a < b \le a' < b' \le v_1$, and $c,c'\ge 0$. Also assume $\min(b-a, b'-a', d-c, d'-c')\ge \Upsilon$, so that $\gamma$ has cone points in both rectangles. Let $\u^*$ denote the leftmost cone point of $\Gamma$ in $\mathfrak{R}_{\mathsf{left}}$ and $\v^*$ the rightmost cone point in $\mathfrak{R}_{\mathsf{right}}$. Then conditional on the random variables $\u^*,\v^*$, the law of $\Gamma \cap ([u_1^*,v_1^*]\times[0,\infty))$ is $\P^{\lambda;\u^*,\v^*}(\cdot\mid\gamma\subset\H)$.
\end{proposition}

\begin{proof}
    Let $\mathsf{A}$ denote any event depending only on $\Gamma\cap([u_1^*,v_1^*]\times[0,\infty))$. For any $\w\in\mathfrak{R}_{\mathsf{left}}\cap\Z^2$, $\z\in\mathfrak{R}_{\mathsf{right}}\cap\Z^2$, we have
    \begin{multline*}
        \P^{\lambda;\u,\v}(\mathsf{A} \cap \{\u^* = \w\} \cap \{\v^* = \z\} \mid \gamma\subset\H) \\
        = \P^{\lambda;\u,\v}(\mathsf{A}\cap\mathsf{NoCpt}[a,w_1) \cap \mathsf{NoCpt}(z_1,b] \mid \mathsf{Cpt}(\w,\z)\cap \{\gamma\subset\H\})
        \quad \cdot \P^{\lambda;\u,\v}(\mathsf{Cpt}(\w,\z) \mid \gamma\subset\H),
    \end{multline*}
    where $\mathsf{NoCpt}[a,w_1)$ and $\mathsf{NoCpt}(z_1,b]$ are the events that $\Gamma$ has no cone points in the rectangles $[a,w_1)\times[0,\infty)$ and $(z_1,b]\times[0,\infty)$, and $\mathsf{Cpt}(\w,\z)$ is the event that $\w$ and $\z$ are cone points.
    
    Now we observe that conditional on $\mathsf{Cpt}(\w,\z)$, the law of $\Gamma$ splits into three independent pieces, namely $\P^{\lambda;\u,\w}\otimes\P^{\lambda;\w,\z}\otimes\P^{\lambda;\z,\v}$. Indeed, on the event $\mathsf{Cpt}(\w,\z)$, any animal $\Gamma$ has a unique decomposition $\Gamma = \Gamma^{(\mathsf{L})} \circ \Gamma^{(\mathsf{M})} \circ \Gamma^{(\mathsf{R})}$ into (not necessarily irreducible) pieces, where $\Gamma^{(\mathsf{L})} \in \mathcal{P}_{\Z^2}(\u,\w)$, $\Gamma^{(\mathsf{M})} \in \mathcal{P}_{\Z^2}(\w,\z)$, and $\Gamma^{(\mathsf{R})} \in \mathcal{P}_{\Z^2}(\z,\v)$. Recall Definition \ref{def:key-measure} of the measures. The weight $\mathbf{P}(\Gamma) $ of the animal $\Gamma$ factorizes into $\mathbf{P}(\Gamma^{(\mathsf{L})}) \mathbf{P}(\Gamma^{(\mathsf{M})}) \mathbf{P}(\Gamma^{(\mathsf{R})})$, and the area $\mathcal{A}(\mathsf{S}_\Gamma)$ under the linear interpolation $\mathsf{S}_\Gamma$ of the cone points of $\Gamma$ splits into $\mathcal{A}(\mathsf{S}_{\Gamma^{(\mathsf{L})}}) + \mathcal{A}(\mathsf{S}_{\Gamma^{(\mathsf{M})}}) + \mathcal{A}(\mathsf{S}_{\Gamma^{(\mathsf{R})}})$. Lastly, the constraint $\gamma\subset\H$ clearly splits into $\{\gamma^{(\mathsf{L})} \subset \H\} \cap \{\gamma^{(\mathsf{M})}\subset\H\} \cap \{\gamma^{(\mathsf{R})}\subset\H\}$. Then the claimed factorization of the law of $\Gamma$ follows immediately from the definition. 
    
    Since $\mathsf{A}$ depends only on the irreducible pieces of $\gamma$ in $[w_1,z_1]\times[0,\infty)$, the above factorizes into
    \begin{align*}
        \P^{\lambda;\u,\v}(\mathsf{A} \cap \{\u^* = \w\} \cap \{\v^* = \z\} \mid \gamma\subset\H) &= \P^{\lambda;\w,\z}(\mathsf{A} \mid \gamma\subset\H) \cdot \P^{\lambda;\u,\w}(\mathsf{NoCpts}[a,w_1) \mid \gamma\subset\H)\\
        &\quad \cdot \P^{\lambda;\z,\v}( \mathsf{NoCpts}(z_1,b] \mid \gamma\subset\H) \cdot \P^{\lambda;\u,\v}(\mathsf{Cpts}(\w,\z) \mid \gamma\subset\H)\,.
    \end{align*}
    Taking $\mathsf{A}$ to be the whole probability space $\Omega$, we get
    \begin{multline*}
        \P^{\lambda;\u,\v}(\u^* = \w, \v^* = \z \mid \gamma\subset\H) \\
        = \P^{\lambda;\u,\w}(\mathsf{NoCpts}[a,w_1) \mid \gamma\subset\H)
         \cdot \P^{\lambda;\z,\v}( \mathsf{NoCpts}(z_1,b] \mid \gamma\subset\H) \cdot \P^{\lambda;\u,\v}(\mathsf{Cpts}(\w,\z) \mid \gamma\subset\H)\,.
    \end{multline*}
    Dividing the last two displays yields
    \begin{align*}
        \P^{\lambda;\u,\v}(\mathsf{A}\mid \u^* = \w, \v^* = \z, \gamma\subset\H\}) &= \P^{\lambda;\w,\z}(\mathsf{A}\mid \gamma\subset\H),
    \end{align*}
    which proves the claimed conditional law.
\end{proof}

Next, we will state a key estimate on the area tilt experienced by the walk, which allow us to prove in \cref{cor:init-drop} that $\gamma$ must drop to low heights within certain intervals. Define $H_\lambda:= \lambda^{-1/3} L^{1/3}$ for $\lambda > 0$. (One should keep in mind the application $\lambda = \lambda_j$,  whence $H_\lambda = H_j$; see \eqref{def:lambda-j}, \eqref{def:Hj}.) Recall that $\mathsf{S}$ is the linear interpolation of the cone points.
\begin{proposition}\label{prop:partition-function-estimate}  
There exists $L_0, c_* > 0$ such that for all $L \geq L_0$ and $\lambda\Upsilon^3 = o(L)$, the following holds. Fix points $\u, \v$. Define $A, B$ by $u_2 = AH_\lambda$, $v_2 = BH_\lambda$, and let $I = [u_1, v_1]$. Suppose $|I| \geq 2\max(\sqrt{A}, \sqrt{B})H_\lambda^2$, $A/2 \leq B \leq 2A$, $\max(A, B) = o(\sqrt{H_\lambda})$, and $A, B \geq 1$. Then, 
\begin{equation*}
\E^{\u,\v}[e^{-\tfrac{\lambda}{L}\cA(\sfS)}\given \gamma \subset \H] \geq \exp(-c_*(A^{3/2} + B^{3/2} + \tfrac{|I|}{H_\lambda^2}))\,.
\end{equation*}
The above holds also conditioning on $\sfS \subset \H$ instead of $\gamma \subset \H$.
\end{proposition}

\begin{corollary}[Dropping lemma]\label{cor:init-drop}
    Let $\u, \v$ be as in \cref{prop:ising-polymer-ceiling-basecase} or \cref{prop:ising-polymer-ceiling}. Fix any $K>0$ and $\delta \in (0,1)$. Let $I_\delta \subset [u_1, v_1]$ be such that $|I_\delta| \geq \delta(v_1 - u_1)$. Then, for $c_*$ as in \cref{prop:partition-function-estimate}, we have
    \begin{align*}\P^{\lambda_j;\u,\v}(\exists x \in I_\delta: \gamma(x) \leq KH_j + \Upsilon, &(x, \gamma(x)) \in \mathsf{Cpts}(\Gamma) \given \gamma \subset \H) \\
    &\geq 1 - \exp\Big(-(K\delta - c_*)\tfrac{|v_1 - u_1|}{H_j^2} + c_*\tfrac{u_2^{3/2} + v_2^{3/2}}{H_j^{3/2}}\Big)\,.
    \end{align*}
\end{corollary}
\begin{proof}[Proof of \cref{cor:init-drop}]
    Denote the complement of the above event by $\cE$. That is, $\cE$ is the event that on the entire interval $I_\delta$, all the cone points of $\gamma$ stay above height $KH_j + \Upsilon$, which in particular implies that $\gamma$ stays above height $KH_j$. Hence, on $\cE$, we have that $\frac{\lambda_j}{L}\cA(\sfS) \geq \lambda_jKH_j\delta(v_1-u_1)/L = K\delta(v_1-u_1)/H_j^2$. We can thus write
    \[\P^{\lambda_j;\u,\v}(\cE \given \gamma \subset\H) = \frac{\E^{\u,\v}[e^{-\tfrac{\lambda_j}{L}\cA(\sfS)}\one_{\cE}\given \gamma \subset\H]}{\E^{\u,\v}[e^{-\tfrac{\lambda_j}{L}\cA(\sfS)}\given \gamma \subset\H]} \leq \exp\Big(c_*(\tfrac{u_2^{3/2} + v_2^{3/2}}{H_j^{3/2}} + \tfrac{v_1 - u_1}{H_j^2})-K\delta\tfrac{v_1-u_1}{H_j^2}\Big)\,.\qedhere\] 
\end{proof}

Next we state a ballot theorem for the polymer model. It is important that this statement allows for boundary conditions which are higher than diffusive heights.

\begin{proposition}[Ballot theorem]\label{prop:ballot-theorem-polymer}
There exist constants $\varepsilon,c>0$ such that, if $\u,\v\in \mathbb H$ are such that $|v_2-u_2|\leq \varepsilon |v_1-u_1|$, then
\begin{align*}
c\cdot \frac{u_2v_2}{v_1-u_1} \leq \P^{\u,\v}\bigg(\min_{i \in (0,\msf H_{\v})} S_2(i) > 0\bigg) \leq C\cdot \frac{u_2v_2}{v_1-u_1}.
\end{align*}
Also, there exist $C,c>0$ such that, if $u_2, v_2 < 0$, then
\begin{align*}
\P^{\u,\v}\bigg(\min_{i \in(0,\msf H_{\v})} S_2(i) > 0\bigg) \leq \frac{C}{v_1-u_1}e^{-c(|u_2|+|v_2|)}\,.
\end{align*}
\end{proposition}
Finally we conclude by stating a one point and maximum bound.
\begin{proposition}[One-point bound]\label{prop:polymer_onept}
    Let $\Gamma = [\gamma,\underline{\mathcal{C}}]$ have law $\P^{\lambda;\u,\v}$, where $\u = (0,u_2)$, $\v=(v_1,v_2)$ are cone points with $v_1 \ge H_\lambda^2$, $u_2,v_2 \le AH_\lambda$ for some $A>0$, and $\lambda\Upsilon^3 = o(L)$. Then for all $x\in (0,v_1)$ and $1\le R = o(\sqrt{H}_\lambda)$, we have 
    \begin{equation}\label{eq:onept}
        \P^{\lambda;\u,\v}\left( \gamma(x) \ge (R+A)H_\lambda \given \gamma \subset \H \right) \le Ce^{-cR^{3/2}}.
    \end{equation}
\end{proposition}

\begin{corollary}[Maximum bound]\label{cor:polymer_max}
    Assume the same conditions as in Proposition \ref{prop:polymer_onept}, and for $R>0$ write $\widetilde{R} = R(\log\frac{v_1}{R^{1/2}H_\lambda^2})^{2/3}$. Also assume that $v_1 \ge R^{1/2}H_\lambda^2$. Then there is a constant $R_0>0$ so that for $R_0 \le R = o(\sqrt{H_\lambda})$,
    \begin{equation}
        \P^{\lambda;\u,\v}\bigg( \max_{x\in[0,v_1]} \gamma(x) \ge (\widetilde{R}+A)H_\lambda \given \gamma \subset \H\bigg) \le Ce^{-c\widetilde{R}^{3/2}}.
    \end{equation}
\end{corollary}

\subsection{Proofs of \cref{prop:ising-polymer-ceiling-basecase,prop:ising-polymer-ceiling,prop:ising-polymer-ceiling-final}}
\label{subsec:proof-of-polymer-ceiling}
We are now ready to prove Propositions~\ref{prop:ising-polymer-ceiling-basecase}---\ref{prop:ising-polymer-ceiling-final}. Recall the definitions of $\fc$, $x_k$, $I(k) = [-x_k, x_k]$,  $\bar{k}$, and $f(k)$ set forth at the start of \cref{subsec:inner-induction} through equation \eqref{def:f(k)}. These quantities  depend on $\fc$, which can be fixed arbitrarily within $(0,1/8]$ (the exact choice does not matter at all).
Below, all terms involving $\fW$ and $\Upsilon$ will be negligible compared to the main terms, and so they can safely be ignored on a first reading.

\begin{proof}[Proof of \cref{prop:ising-polymer-ceiling-basecase}]
Let $x_{0,1}$ denote the midpoint of $x_0$ and $x_1$; that is, $x_{0,1} = (x_0+x_1)/2$.
Our strategy will be to use the dropping lemma (\cref{cor:init-drop}) to establish the existence of a ``dropped point'' in each of $[x_{0,1}, v_1]$ and $[u_1, -x_{0,1}]$, i.e., points at which $\gamma$ stays below $O(R jH_j)$ with high probability. The locations of these dropped points are random; however, we show using the one-point bound (\cref{prop:polymer_onept})  that for any Ising polymer whose start and endpoint are given by dropped points in these intervals, the Ising polymer at $\pm x_1$ cannot exceed a large multiple of $RjH_j$, with high probability.

We begin by producing the two dropped points, starting with a dropped point in $[x_{0,1},v_1]$. Note the length of this interval satisfies
\[
    v_1 - x_{0,1} \geq x_0 - x_{0,1} - (5\fW+\Upsilon)  = \frac{\fc}{2} |I(0)| - (5\fW+\Upsilon) \geq \frac{\fc}{3}|v_1- u_1|\,.
\]
for all $L\geq 1$, where in the first   and last inequalities, we used \eqref{eq:isingceiling-condition-u-v-basecase} to go between $v_1$ and $x_0$ (respectively $u_1$ and $-x_0$); and in the last inequality, we used that the length of $I(0) := \cI_{j+1}$ dominates $5\fW+\Upsilon$, see \eqref{eq:I1-is-bigenough}. For any $K>0$, the dropping lemma (\cref{cor:init-drop}) applied with $K:= Kj$,  $\delta := \fc/3$ and $I_\delta := [x_{0,1} , v_1]$ yields the following for any $K>0$:
\begin{align*}
    \P^{\lambda_j;\u,\v}\left(\exists x \in [x_{0,1} ,v_1] : \gamma(x) \le K jH_j +\Upsilon  \,,\, (x,\gamma(x)) \in \Cpts(\Gamma) \given \gamma \subset \H \right) \\
    \geq 1- C \exp\Bigg( - (K j \tfrac{\fc}{3} - c_*) \frac{|v_1-u_1|}{H_j^2} + C\frac{L^{\frac12+\frac{3\eta}{2}}}{H_j^{3/2}} \ \Bigg)\,,
\end{align*}
where we have used $\max(u_2,v_2) \leq 2L^{1/3+\eta}$ from \eqref{eq:isingceiling-condition-u-v-basecase-2}. Since $j \geq 1$, we have 
\[
    K j \tfrac{\fc}{3}-c^* > C_0
\]
for any $C_0 >0$ and for all $K$ large determined by $C_0$ and $\fc$ only. Further,  from \eqref{eq:isingceiling-condition-u-v-basecase} and \eqref{eq:I1-is-bigenough},
\[
    |v_1- u_1| \geq \frac12 |I(0)| = \frac12 |\cI_{j+1}| \geq L^{\frac23 +5\eta}\,.
\]
Defining $H_j^* := L^{-1/3} H_j$, which is a quantity bounded above by $1$ (see \eqref{def:Hj}), we have 
\[
    ( K j \tfrac{\fc}{3} - c_*)\frac{|v_1-u_1|}{H_j^2} \ \geq \ c \frac{L^{5\eta}}{(H_j^*)^2} \quad\qquad \text{and} \quad\qquad \frac{L^{\frac12+\frac{3\eta}{2}}}{H_j^{3/2}} \ \leq \ C  \frac{L^{3\eta/2}}{(H_j^*)^{3/2}}\,.
\]
It follows that the first quantity above dominates the second quantity, and thus 
\begin{align}\label{eq:isingpolymer-base-drop1}
    \P^{\lambda_j;\u,\v}\left(\exists x \in [x_{0,1} ,v_1] : \gamma(x) \le K jH_j +\Upsilon  \,,\, (x,\gamma(x)) \in \Cpts(\Gamma) \given \gamma \subset \H \right)
    \geq 1- Ce^{-cL^{5\eta}} .
\end{align}
By a symmetric argument, we can also find a dropped point in $[u_1, -x_{0,1}]$ with high probability:
\begin{align}\label{eq:isingpolymer-base-drop2}
    \P^{\lambda_j;\u,\v}\left(\exists x \in [u_1, -x_{0,1}] : \gamma(x) \le K jH_j +\Upsilon  \,,\, (x,\gamma(x)) \in \Cpts(\Gamma) \given \gamma \subset \H \right)
    \geq 1- Ce^{-cL^{5\eta}} .
\end{align}

Now, let $\u^*$ and $\v^*$ be the left-most and right-most cone points of $\gamma$ in the rectangles
\[
    \mathfrak{R}_{\mathsf{left}} := [u_1, -x_{0,1}] \times [0, KjH_j+\Upsilon] \qquad \text{and} \qquad \mathfrak{R}_{\mathsf{right}} := [x_{0,1}, v_1] \times [0, KjH_j+\Upsilon]\,,
\]
respectively. 
Conditioning on $\u^*$ and $\v^*$, and then applying the {Gibbs property} (Proposition~\ref{prop:gibbs}) as well as \eqref{eq:isingpolymer-base-drop1} and \eqref{eq:isingpolymer-base-drop2}, we find
\begin{multline*}
    \P^{\lambda_j;\u,\v}\left( \max(\gamma(-x_1), \gamma(x_1)) > f(1)R jH_j - 2\fW - \Upsilon \given \gamma \subset \H \right)   
    \ \leq \ Ce^{-cL^{5\eta}} \\
     + \E^{\lambda_j;\u,\v}\left[ \P^{\lambda_j;\u^*, \v^*}\left( \max(\gamma(-x_1), \gamma(x_1)) > f(1)R jH_j - 2\fW - \Upsilon \given \gamma \subset \H\right) \ind{\max(u_2^*, v_2^*) \leq K jH_j+\Upsilon}\right]\,.
\end{multline*}
Recall $f(1)\geq 1$, so that  $f(1)R jH_j - 2\fW - \Upsilon \geq 0.9 f(1) RjH_j$ for all $L$ large. Choose $K = 0.01R$ so that $KjH_j+\Upsilon \leq 0.1 f(1) RjH_j$ for all $L$ large enough. The one-point bound (\cref{prop:polymer_onept}) with $A:= 0.8f(1)R j$ then bounds the right-hand side above as
\[
    Ce^{-cL^{5\eta}} + e^{-cf(1)^{3/2}j^{3/2}R^{3/2}}\,.\qedhere
\]
\end{proof}

\begin{proof}[Proof of \cref{prop:ising-polymer-ceiling}]
Our task is to bound the fluctuations of $\gamma$ on $[u_1, -x_k] \cup [x_k, v_1]$, for all $k \in [2,\bar{k}]$. The proof begins similarly to the proof of \cref{prop:ising-polymer-ceiling-basecase} (we recommend the reader read that proof as a warm-up to this one): we apply the dropping lemma twice, followed by the one-point bound, to bound $\gamma(-x_k)$ and $\gamma(x_k)$. We will then use the max bound (\cref{cor:polymer_max}) to bound the maximum fluctuation of $\gamma$ on $[u_1, -x_k]$ and $[x_k, v_1]$.

We begin with some preliminary estimates relating to $|I(k)|$ and $x(k)$ holding uniformly in $k\in [2, \bar{k}]$. 
Recall $x(\bar{k}-1) \geq 2 \cT (Rj)^{1/2}H_j^2$ by definition, see \eqref{def:kbar}.
From \eqref{eq:xk-Ik-prelim}, we have 
$x_{\bar k} = (1-2\fc)x(\bar{k}-1)$. Since $\fc \in (0,1/8]$, we have
\begin{align}\label{eq:x-bark-estimate}
    x_{\bar k} \in [ \tfrac32 \cT (Rj)^{1/2}H_j^2, 2 \cT (Rj)^{1/2}H_j^2] \,.
\end{align}
Using $|I(k)| = (1-2\fc)^{-(\bar{k}-k)}|I(\bar{k})|$ and $|I(\bar{k})| = 2x(\bar{k})$  for all $k\in [1,\bar{k}]$, we find
\begin{align}\label{eq:Ik-length-lowerbound}
    |I(k)|  \geq 3\cT (1-2\fc)^{-(\bar{k}-k)} (Rj)^{1/2}H_j^2 \,.
\end{align}
Lastly, we note
\begin{align*}
    \bigg( \log \frac{|x_k|}{(Rj)^{1/2}H_j^2} \bigg)^{2/3} = \bigg( \log \frac{|I(k)|}{2(Rj)^{1/2}H_j^2} \bigg)^{2/3} \geq \left( \log \tfrac{3\mathcal{T}}{2}+ (\bar{k}-k) \log \tfrac{1}{1-2\fc} \right)^{2/3}
\end{align*}
so that letting $\mathcal{C}(\mathcal{T})$ denote a quantity tending to $\infty$ as $\mathcal{T}\to\infty$, we have 
\begin{align}\label{eq:thequantity-lb} 
    \bigg( \log \frac{|x_k|}{(Rj)^{1/2}H_j^2} \bigg)^{2/3} \geq \cC(\cT) (\bar{k}-k+1)^{2/3}\,.
\end{align}

Next, we give some estimates on the boundary conditions uniform over \eqref{eq:isingceiling-condition-u-v}, \eqref{eq:u2-v2-condition}.
From \eqref{eq:isingceiling-condition-u-v}, $I(k-1) := [-x_{k-1},x_{k-1}]$, and \eqref{eq:Ik-length-lowerbound}, we have $|v_1 - u_1| = (1+o(1)) |I(k-1)|$, and thus 
\begin{align}\label{eq:length-v1-u1-lowerbound}
    |v_1-u_1| \geq 2 \cT (1-2\fc)^{-(\bar{k}+1-k)} (Rj)^{1/2} H_j^2
\end{align}
for $L$ large, using \eqref{eq:Ik-length-lowerbound} again.
From \eqref{eq:isingceiling-condition-u-v}, \eqref{eq:Cl-j+1-k-2}, and $f(n) \geq 1$ for all $n\in [0, \bar{k}]$,
\begin{align}\label{eq:boundary-condition-UB}
    \max(u_2,v_2) \leq e^{-\beta} RjH_j + f(k-1)RjH_j + 6\fW+2\Upsilon \leq 2f(k-1)RjH_j\,.
\end{align}

We shall prove the proposition with 
\begin{align*}
    \Cl(x) := \begin{cases}
        0.1 f(k) RjH_j &\text{for } x\in \{-x_k,x_k\} \\
        0.9 \Cl_j(x_k; R) &\text{for } x\not \in I(k)\,.
    \end{cases}
\end{align*}
Since $0.1 f(k) RjH_j + 2\fW+\Upsilon \leq f(k) R jH_j$ for $L$ large enough, we see \eqref{eq:ceiling-condition-shifts} is satisfied for $x \in \{-x_k, x_k\}$.
For all $x \not\in I(k)$ and $L$ large, we have  from \eqref{eq:Cl-j+1-k-1<=Cl-j-k} that
\[
    \Cl(x) + \Cl_{j+1}(x_{k-1};R) + 2\fW +\Upsilon \leq (0.9+e^{-\beta}) \Cl_j(x_k;R) + 2\fW + \Upsilon \leq \Cl_j(x_k;R)\,.
\]
Since the minimum of $\Cl_j(x;R)$ over $x \not \in I(k)$ is attained at $x_k$, the above shows
 \eqref{eq:ceiling-condition-shifts} for all $x$.

It remains to prove \eqref{eq:ising-polymer-ceiling}.
We begin by producing the aforementioned dropped points. Let $x_{k-1,k}$ be the midpoint of $x_{k-1}$ and $x_k$; that is, $x_{k-1,k} := (x_{k-1}+x_k)/2$. 
We now produce a dropped point in  $I_{k-1,k} := [x_{k-1,k}, v_1]$.
Recall from \eqref{eq:xk-Ik-prelim} that 
$|x_{k-1} - x_k| = \fc |I(k-1)|$.
Thus, for all $k \in [2,\bar{k}]$, $R\geq 1$, and $L$ large,
\begin{align}\label{eq:length-droppinginterval}
    |v_1 - x_{k-1,k}| \geq x_{k-1} -x_{k-1,k} - (5\fW+\Upsilon) = \frac{\fc}{2}|I(k-1)| - (5\fW+\Upsilon) \geq \frac{\fc}{3}|v_1- u_1|\,,
\end{align}
where we have used \eqref{eq:isingceiling-condition-u-v} to go between $(u_1, v_1)$ and $(-x_{k-1}$, $x_{k-1})$, and \eqref{eq:Ik-length-lowerbound} to absorb the $\fW$ and $\Upsilon$ terms. 
Taking $\delta = \fc/3$ and $I_{\delta} = [x_{k-1,k}, v_1]$ in \cref{cor:init-drop}, we find that for any $K>2c^*/\delta$, 
\begin{multline}\label{eq:stepk-dropping}
    \P^{\lambda_j;\u,\v}\Big(\exists x \in [x_{k-1,k},v_1] : \gamma(x) \leq KjH_j+\Upsilon, (x,\gamma(x)) \in \Cpts(\Gamma) \given \gamma \subset \H\Big) \\
    > 1- C\exp\Bigg(- cK j \frac{|v_1- u_1|}{H_j^2} + c_* \frac{u_2^{3/2} + v_2^{3/2}}{H_j^{3/2}} \ \Bigg) 
\end{multline}
Substituting \eqref{eq:length-v1-u1-lowerbound}---\eqref{eq:boundary-condition-UB}  into the right-hand side of \eqref{eq:stepk-dropping} bounds that quantity from below by
\[
    1- C\exp\Big(- c\mathcal{T} (1-2\fc)^{-(\bar{k}+1-k)}  R^{1/2} Kj^{3/2}  + C f(k-1)^{3/2}(Rj)^{3/2} \Big) \,.
\]
Taking $K= 0.001R$ and $\mathcal{T}$ sufficiently large with respect to $C$ and $c$ in the above, recalling $f(k)$ from \eqref{def:f(k)}, we see the first term in the exponential above dominates the second. Bounding $KjH_j +\Upsilon \leq 0.01 RjH_j$, we find
\begin{multline} \label{eq:T-used-2}
    \P^{\lambda_j;\u,\v}\Big(\exists x \in [x_{k-1,k},v_1] : \gamma(x) \leq 0.01RjH_j \,,\, (x,\gamma(x)) \in \Cpts(\Gamma) \given \gamma \subset \H\Big)\\
    > 1- C\exp\Big(-c (1-2\fc)^{-(\bar{k}+1-k)}(Rj)^{3/2} \Big)\,.
\end{multline}
By a symmetric argument, the above bound also holds with the interval $[x_{k-1,k},v_1]$ replaced by $[u_1, -x_{k-1,k}]$.
Thus, with probability bounded below by the right-hand side above, there exist cone points of $\gamma$ in $\mathfrak{R}_{\mathrm{right}} := [x_{k-1,k}, v_1] \times [0,0.01R jH_j]$ and $\mathfrak{R}_{\mathrm{left}} :=  [u_1,-x_{k-1,k}] \times [0,0.01R jH_j]$.
Let $\u^*$ denote the left-most cone point of $\gamma$ in $\mathfrak{R}_{\mathrm{left}}$, and let $\v^*$ denote the right-most cone point of $\gamma$ in $\mathfrak{R}_{\mathrm{right}}$. Conditioning on $\u^*$ and $\v^*$, then applying the Gibbs property (Proposition \ref{prop:gibbs}) between $\u^*$ and $\v^*$, we find
\begin{align*}
    &\P^{\lambda_j;\u,\v}\Big( \max\big( \gamma(-x_k), \gamma(x_k)\big) > \min\big(\Cl(-x_k), \Cl(x_k)\big) \given \gamma \subset \H\Big)  \\
    &\leq C\exp\Big(-c (1-2\fc)^{-(\bar{k}-k)} (Rj)^{-3/2} \Big) \\
    &+ \E^{\lambda_j;\u,\v}\left[\P^{\lambda_j;\u^*, v^*}\Big( \max\big(\gamma(-x_k), \gamma(x_k)\big)> 0.1f(k)RjH_j \Big) 
    \ind{\max(u_2^*, v_2^*) \leq 0.01RjH_j} \given \gamma \subset \H\right]\,.
\end{align*}
Applying \cref{prop:polymer_onept} with $R := (0.1f(k)-0.01)Rj$ and $A := 0.01Rj$ to the $\P^{\lambda_j; \u^*,\v^*}$--probability, and recalling from \eqref{def:f(k)} that $f(k) \geq 1$ for all $k \leq \bar{k}$, we find
\begin{align}\label{eq:gamma-xk-bound}
    \P^{\lambda_j;\u,\v}\Big( \max( \gamma(-x_k), \gamma(x_k)) > \min(\Cl(-x_k), \Cl(x_k))   \given \gamma \subset \H\Big) 
    \leq 
    C\exp\Big(-cf(k)^{3/2}R^{3/2} j^{3/2}\Big)\,.
\end{align}      

We now bound the probability of $\gamma$ exceeding $\Cl$ on  $[u_1,-x_k) \cup (x_k,v_1]$ by bounding the maximum fluctuation of $\gamma$ on the full interval $[u_1,v_1]$.  
The tool for this is the max bound (\cref{cor:polymer_max}): using \eqref{eq:boundary-condition-UB}, we may take $A$ and $R$ in \cref{cor:polymer_max} to be $2f(k-1) R j$ and $c_0Rj$ respectively, so that for any $c_0 \in (0,1)$ and $R$ sufficiently large with respect to $c_0$, we have
\begin{align} \label{eq:polymerceiling-maxbound-1}
    \P^{\lambda_j;\u,\v}\Bigg(\max_{x \in [u_1, v_1]}  \gamma(x) \geq 2f(k-1) RjH_j  
    &+  c_0RjH_j \bigg(\log \frac{|v_1-u_1|}{(c_0Rj)^{1/2}H_j^2} \bigg)^{2/3} \given \gamma \subset \H\Bigg) \nonumber \\
    &\leq C \exp\left( -cc_0^{3/2}R^{3/2}j^{3/2} \log \frac{|v_1-u_1|}{(c_0Rj)^{1/2}H_j^2} \right)\nonumber\\
    &\leq C\exp\left(-c c_0^{3/2} R^{3/2}  j^{3/2} (\bar{k}+1-k) \right)\,,
\end{align}
where in the last line we used \eqref{eq:length-v1-u1-lowerbound}.
We now show the left-hand side above is bounded below by the probability of exceeding $0.9 \Cl_j(x_k;R)$.
First, 
we have
\begin{align}  
\label{eq:Cl-lowerbound}
    0.9 \Cl_j(x_k;R)  \geq  c R jH_j\bigg( \log \frac{x_k}{(Rj)^{1/2}H_j^2} \bigg)^{2/3}\,,
\end{align}
where the $0.9$ prefactor turned into $c$  due to the $k =\bar{k}$ case, wherein $x_{\bar{k}} \leq 2 \mathcal{T} (Rj)^{1/2} H_j^2$, so referring to \eqref{def:ceiling} we see $\Cl_j(x_{\bar{k}};R)$ does not equal $R jH_j( \log \frac{x_{\bar{k}}}{(Rj)^{1/2}H_j^2})^{2/3}$; nevertheless, the inequality still holds for $\mathcal{T}$ sufficiently large. This and \eqref{eq:thequantity-lb} imply that for $\mathcal{T}$ sufficiently large, 
\begin{align}\label{eq:Cl(v_1)-lb-1}
    0.9 \Cl_j(x_k;R) \geq  3f(k-1) R jH_j \,.
\end{align}
Next, since $x_k = (1-2\fc)|I(k-1)|/2 \geq c |v_1-u_1|$, we have 
\[
    0.9 \Cl_j(x_k;R) \geq  c R jH_j\bigg( \log \frac{|v_1-u_1|}{(Rj)^{1/2}H_j^2} \bigg)^{2/3}\,.
\]
Thus, taking $c_0$ sufficiently small and $\mathcal{T}$ sufficiently large, the above two displays yield 
\begin{align}\label{eq:T-used-3} 
    0.9 \Cl_j(x_k;R) \geq 2f(k-1) RjH_j +  c_0RjH_j \bigg(\log \frac{|v_1-u_1|}{(c_0Rj)^{1/2}H_j^2} \bigg)^{2/3}\,.
\end{align}
Altogether, we've found
\begin{align}\label{eq:isingceiling-maxbound2}
    \P^{\lambda_j;\u,\v}\Big( \max_{x \in [u_1, v_1]}  \gamma(x) \geq 0.9 \Cl_j(x_k;R) \given \gamma \subset \H\Big) \leq C\exp\left(-c R^{3/2}  j^{3/2} (\bar{k}+1-k) \right)\,.
\end{align}
Since $\Cl(x) = 0.9 \Cl_j(x_k;R)$ for all $x \in [u_1,v_1]\setminus I(k)$, this  with \eqref{eq:gamma-xk-bound} proves \eqref{eq:ising-polymer-ceiling}.
\end{proof}

\begin{proof}[Proof of \cref{prop:ising-polymer-ceiling-final}]
Observe that  the boundary conditions, given in \eqref{eq:isingceiling-condition-u-v-final} and \eqref{eq:u2-v2-condition-final}, are of the same form as the boundary conditions in \cref{prop:ising-polymer-ceiling}, given in \eqref{eq:isingceiling-condition-u-v} and \eqref{eq:u2-v2-condition}. We therefore use the maximum bound (\cref{cor:polymer_max}) exactly as in \eqref{eq:polymerceiling-maxbound-1}--\eqref{eq:isingceiling-maxbound2} to find (recall $\Cl(v_1)$ in those equations is equal to $0.9 \Cl_j(x_k;R)$)
\begin{align*}
    \P^{\lambda_j;\u,\v}\Big( \max_{x \in [u_1, v_1]} \gamma(x) > 0.9 \Cl_j(x_{\bar{k}};R)\given \gamma \subset \H \Big) \leq  C \exp\left( -c R^{3/2} j^{3/2} \right)\,.
\end{align*}
To obtain \eqref{eq:isingceiling-final}, we replace $\Cl_j(x_{\bar{k}};R)$ with its definition in \eqref{def:ceiling}, recalling $x_{\bar{k}} \leq 2\cT (Rj)^{1/2}H_j^2$ by definition. Noting $f(\bar{k}+1) = 1$ finishes the proof of \eqref{eq:isingceiling-final}.
\end{proof}

\section{Proofs of single curve estimates: partition function, one point, and max bounds}
\label{sec:proof-single-curve}
In this section as well as \cref{s.ballot theorem}, we fill in the missing proofs of the single curve estimates. Here, we prove the lower bound on the partition function (\cref{prop:partition-function-estimate}), a one-point bound (\cref{prop:polymer_onept}), and a maximum bound (\cref{cor:polymer_max}). Along the way we will need a ballot theorem for our polymer model (\cref{prop:ballot-theorem-polymer}) which can handle high boundary conditions, as well as negative boundary conditions. We prove this as an isolated result in a more general 2D random walk setting in \cref{s.ballot theorem}, as it may be of independent interest.

Recall the notation set forth in \cref{def:key-measure}. Let $\sH_\v$ denote the hitting time of $\v\in\Z^2$ by $\sfS$.

\subsection{Proof of partition function lower bound}
Here we prove \cref{prop:partition-function-estimate}. The idea of the proof is to show that the polymer model without an area tilt can be forced along a prespecified path with a probability which is not too low. An analog of this proof for 1D walks satisfying a strong stochastic monotonicity assumption appears in \cite[Prop.~4.1]{RWAT}, though adjustments are needed here due to the lack of monotonicity in the 2D setting.

\begin{proof}[Proof of \cref{prop:partition-function-estimate}]
    Denote the first coordinate of the mean of the cone point increment under $\P$ from \cref{prop:OZ-normalization} by $\mu$. Let $J_A := \sqrt{A}H_\lambda^2$, $J_B:= \sqrt{B}H_\lambda^2$. Let $I_{\mathsf{Mid}} := [u_1 + J_A, v_1 - J_B]$, and let $I_{\mathsf{Left}}, I_{\mathsf{Right}}$ be the parts of $I$ to the left and right of $I_{\mathsf{Mid}}$. Define the events
    \begin{align*}
        &\cE_{\mathsf{Left}} := \max_{x \in I_{\mathsf{Left}}}\sfS(x) \leq 2AH_\lambda, \qquad \cE_{\mathsf{Mid}} := \max_{x \in I_{\mathsf{Mid}}}\sfS(x) \leq H_\lambda, \qquad \cE_{\mathsf{Right}} := \max_{x \in I_{\mathsf{Right}}}\sfS(x) \leq 2BH_\lambda\,.
    \end{align*}
    Let $\cE := \cE_{\mathsf{Left}} \cap \cE_{\mathsf{Mid}} \cap \cE_{\mathsf{Right}}$. Observe that on $\cE$, we have
    \begin{align*}
        \cA(\sfS) \leq (AJ_A+BJ_B)2H_\lambda + H_\lambda|I_{\mathsf{Mid}}| = (A^{3/2}+B^{3/2})2H_\lambda^3 + H_\lambda(|I| - (\sqrt{A} + \sqrt{B})H_\lambda^2)\,.
    \end{align*}
    Since $H_\lambda^3 = L/\lambda$ by definition, we have 
    \begin{align*}
    \E^{\u,\v}[e^{-\tfrac{\lambda}{L}\cA(\sfS)}\mid \gamma \subset \H] &\geq \exp\big(-(A^{3/2}+B^{3/2})2 - |I|H_\lambda^{-2} + (\sqrt{A} + \sqrt{B})\big)\P^{\u,\v}(\cE \mid \gamma \subset \H)\\
    &\geq \exp\big(-(A^{3/2}+B^{3/2})2 - |I|H_\lambda^{-2}\big)\P^{\u,\v}(\cE \mid \gamma \subset \H)\,.
    \end{align*}
    
    It suffices to lower bound $\P^{\u,\v}(\cE \mid \gamma \subset \H) \geq \exp(-c(A^{3/2} + B^{3/2} + \tfrac{|I|}{H_\lambda^2}))$ for some $c > 0$. As a first step, we can write
    \[\P^{\u,\v}(\cE \mid \gamma \subset \H) \geq \P^{\u,\v}(\cE, \gamma \subset \H) \geq \P^{\u,\v}(\cE, \mathsf{S} \subset \H + \Upsilon)\]
    where $\H + \Upsilon$ denotes the half plane shifted up by $\Upsilon$. In the above, we choose to pay the cost
    of the event $\gamma \subset \H$ in order to change the floor event from $\gamma$ to $\mathsf{S}$. This is convenient, as now the events are measurable with respect to the cone points, and the law of the cone points under $\P^{\u,\v}$ is a 2D random walk bridge with bounded increments. (If we started by conditioning on $\sfS \subset \H$ instead $\gamma \subset \H$, we just skip this step and the rest of the proof proceeds the same way.)
    
    Next, let $\sH_\v$ denote the hitting time of $\v$. For shorthand, we write $S_2([i_1, i_2]) \in [a, b]$ to mean that $\forall i_1 \leq i \leq i_2$, we have $S_2(i) \in [a, b]$. We also denote the ball of radius $r$ centered at $\x$ by $\cB(\x, r)$. Define the balls \begin{align*}
        \cB^\sfL = \cB((u_1 + J_A, \tfrac{H_\lambda}{2}), \tfrac{H_\lambda}{10\sqrt{A}}), \qquad \cB^\sfR = \cB((v_1 - J_B, \tfrac{H_\lambda}{2}),  \tfrac{H_\lambda}{10\sqrt{B}})\,.
    \end{align*} 
    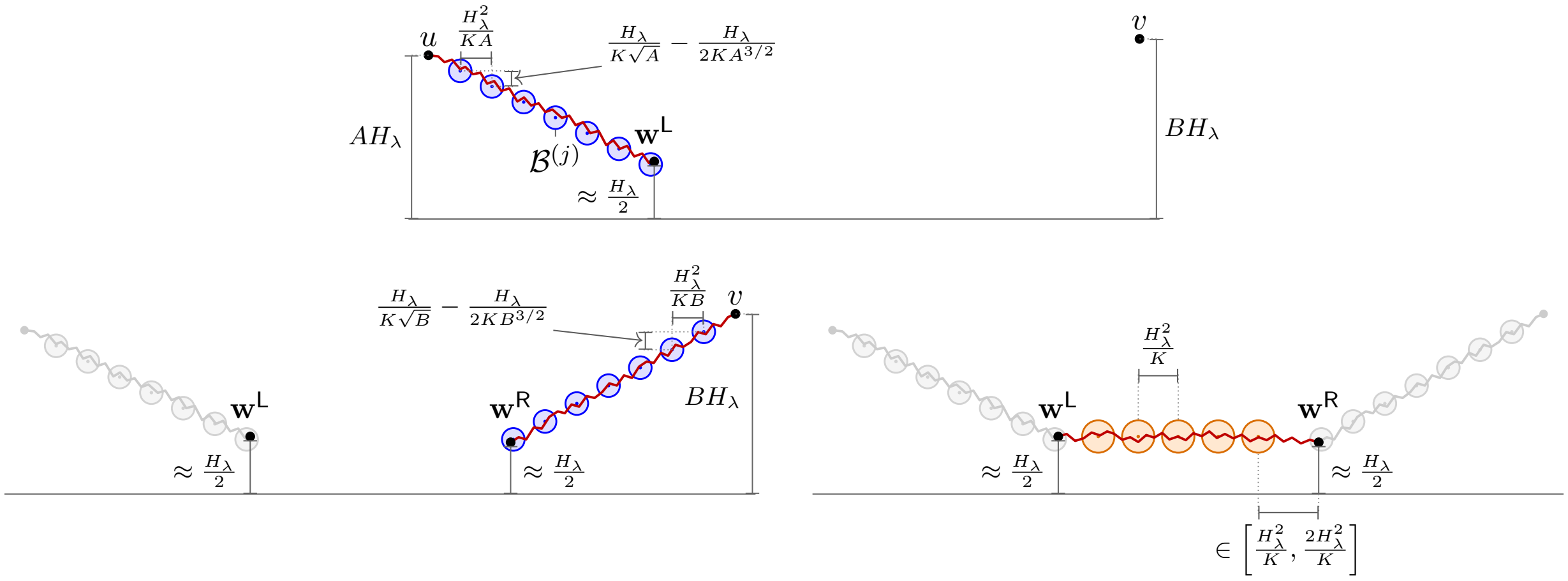
\begin{figure}
        \centering
        \resizebox{0.98\linewidth}{!}{%
\begin{tikzpicture}[
  x=1cm,y=1cm,
  every node/.style={font=\normalsize,inner sep=2pt},
  panel/.style={x=.55cm,y=.45cm},
  sample/.style={line width=.85pt,line cap=round,line join=round},
  projection/.style={draw=gray,densely dotted,line width=.4pt},
  dimension/.style={draw=black!65,line width=.45pt,|-|},
  height/.style={draw=black!60,line width=.45pt,|-|},
  measure label/.style={font=\footnotesize,fill=white,inner sep=1pt},
  floor/.style={draw=black!60,line width=.45pt},
  point/.style={fill=black,draw=black,line width=.2pt}
]
  \def\LeftCenters{.714286/4.071429,1.428571/3.642857,2.142857/3.214286,2.857143/2.785714,3.571429/2.357143,4.285714/1.928571,5/1.5}
  \def\RightCenters{15.285714/4.457143,14.571429/3.964286,13.857143/3.471429,13.142857/2.978571,12.428571/2.485714,11.714286/1.992857,11/1.5}
  \def\LeftPath{
    (0,4.5) -- (.22,4.47) -- (.36,4.31) -- (.53,4.38)
    -- (.71,4.12) -- (.83,4.18) -- (1,3.98)
    -- (1.17,4.02) -- (1.32,3.72) -- (1.48,3.79)
    -- (1.64,3.52) -- (1.82,3.59) -- (2,3.23)
    -- (2.15,3.34) -- (2.31,3.12) -- (2.48,3.18)
    -- (2.63,2.94) -- (2.79,3.01) -- (3,2.78)
    -- (3.17,2.84) -- (3.31,2.58) -- (3.48,2.66)
    -- (3.64,2.36) -- (3.83,2.42) -- (4,2.03)
    -- (4.16,2.16) -- (4.31,1.93) -- (4.47,2.01)
    -- (4.63,1.72) -- (4.81,1.80) -- (4.96,1.54)
    -- (5.08,1.58)
  }
  
  \def\RightPath{
    (10.94,1.42) -- (11.12,1.56) -- (11.29,1.50)
    -- (11.46,1.83) -- (11.64,1.80) -- (11.81,2.12)
    -- (12,2.27) -- (12.16,2.22) -- (12.31,2.46)
    -- (12.48,2.40) -- (12.65,2.69) -- (12.83,2.64)
    -- (13,2.80) -- (13.16,3.04) -- (13.33,2.98)
    -- (13.49,3.26) -- (13.67,3.19) -- (13.83,3.50)
    -- (14,3.64) -- (14.16,3.60) -- (14.32,3.88)
    -- (14.48,3.80) -- (14.65,4.10) -- (14.82,4.04)
    -- (15,4.18) -- (15.16,4.45) -- (15.33,4.39)
    -- (15.50,4.67) -- (15.67,4.61) -- (15.83,4.86)
    -- (16,4.95)
  }
  
  \def\DrawLeft#1#2#3#4{
    \foreach \x/\y in \LeftCenters {
      \filldraw[draw=#1,fill=#2,line width=.65pt]
        (\x,\y) circle[radius=#4];
      \fill[#1] (\x,\y) circle[radius=.6pt];
    }
    \draw[sample,draw=#3] \LeftPath;
    \fill[#3] (0,4.5) circle[radius=1.5pt];
  }
  \def\DrawRight#1#2#3#4{
    \foreach \x/\y in \RightCenters {
      \filldraw[draw=#1,fill=#2,line width=.65pt]
        (\x,\y) circle[radius=#4];
      \fill[#1] (\x,\y) circle[radius=.6pt];
    }
    \draw[sample,draw=#3] \RightPath;
    \fill[#3] (16,4.95) circle[radius=1.5pt];
  }
  \def\Floor{\draw[floor] (-.45,0) -- (16.45,0);}
  \def\LeftEndpoint{
    \filldraw[point] (5.08,1.58) circle[radius=1.6pt];
    \node at (5.08,2.45) {$\mathbf{w}^{\mathsf L}$};
    \draw[height] (5.08,0) -- (5.08,1.48);
    \node[measure label,anchor=east] at (4.88,.63)
      {$\approx\frac{H_\lambda}{2}$};
  }
  \def\RightEndpoint{
    \filldraw[point] (10.94,1.42) circle[radius=1.6pt];
    \node at (10.94,2.45) {$\mathbf{w}^{\mathsf R}$};
    \draw[height] (10.94,0) -- (10.94,1.32);
    \node[measure label,anchor=west] at (11.14,.63)
      {$\approx\frac{H_\lambda}{2}$};
  }

  \begin{scope}[shift={(5.7,5)},panel]
    \Floor
    \DrawLeft{blue}{blue!12}{red!75!black}{.14cm}
    \filldraw[point] (0,4.5) circle[radius=1.6pt];
    \filldraw[point] (16,4.95) circle[radius=1.6pt];
    \node[above] at (0,4.59) {$u$};
    \node[above] at (16,5.04) {$v$};

    \draw[height] (-.38,0) -- (-.38,4.5);
    \draw[projection] (-.38,4.5) -- (0,4.5);
    \node[measure label,anchor=east] at (-.48,2.25) {$AH_\lambda$};
    \draw[height] (16.38,0) -- (16.38,4.95);
    \draw[projection] (16,4.95) -- (16.38,4.95);
    \node[measure label,anchor=west] at (16.48,2.475) {$BH_\lambda$};
    \LeftEndpoint

    \draw[projection] (.714286,4.071429) -- (.714286,4.46);
    \draw[projection] (1.428571,3.642857) -- (1.428571,4.46);
    \draw[dimension] (.714286,4.42) -- (1.428571,4.42)
      node[midway,above=3pt,measure label] {$\frac{H_\lambda^2}{KA}$};
    \draw[projection] (.714286,4.071429) -- (1.908571,4.071429);
    \draw[projection] (1.428571,3.642857) -- (1.908571,3.642857);
    \draw[dimension] (1.868571,3.642857) -- (1.868571,4.071429);
    \node[measure label,anchor=west] (dropA) at (3.9,4.8)
      {$\frac{H_\lambda}{K\sqrt A}-\frac{H_\lambda}{2KA^{3/2}}$};
    \draw[->,draw=black!65,line width=.45pt,shorten >=1pt]
      (dropA.south west) -- (1.868571,3.857143);

    \draw[black!65,line width=.4pt] (2.857143,2.455714) -- (2.857143,2.265714);
    \node[anchor=north] at (2.857143,2.245714) {$\mathcal B^{(j)}$};
  \end{scope}

  \begin{scope}[shift={(.7,1.6)},panel]
    \Floor
    \DrawLeft{gray!35}{gray!8}{gray!40}{.14cm}
    \DrawRight{blue}{blue!12}{red!75!black}{.14cm}
    \filldraw[point] (16,4.95) circle[radius=1.6pt];
    \node[above] at (16,5.04) {$v$};
    \LeftEndpoint
    \RightEndpoint
    \draw[height] (16.38,0) -- (16.38,4.95);
    \draw[projection] (16,4.95) -- (16.38,4.95);
    \node[measure label,anchor=east] at (16.20,2.65) {$BH_\lambda$};

    \draw[projection] (14.571429,3.964286) -- (14.571429,4.88);
    \draw[projection] (15.285714,4.457143) -- (15.285714,4.88);
    \draw[dimension] (14.571429,4.84) -- (15.285714,4.84)
      node[midway,above=3pt,measure label] {$\frac{H_\lambda^2}{KB}$};
    \draw[projection] (13.931429,3.964286) -- (14.571429,3.964286);
    \draw[projection] (13.931429,4.457143) -- (15.285714,4.457143);
    \draw[dimension] (13.971429,3.964286) -- (13.971429,4.457143);
    \node[measure label,anchor=east] (dropB) at (11.9,5.1)
      {$\frac{H_\lambda}{K\sqrt B}-\frac{H_\lambda}{2KB^{3/2}}$};
    \draw[->,draw=black!65,line width=.45pt,shorten >=1pt]
      (dropB.south east) -- (13.971429,4.210714);
  \end{scope}

  \begin{scope}[shift={(10.7,1.6)},panel]
    \Floor
    \DrawLeft{gray!35}{gray!8}{gray!40}{.14cm}
    \DrawRight{gray!35}{gray!8}{gray!40}{.14cm}
    \foreach \x in {5.98,6.88,7.78,8.68,9.58} {
      \filldraw[draw=orange!85!black,fill=orange!18,line width=.65pt]
        (\x,1.58) circle[radius=.20cm];
      \fill[orange!85!black] (\x,1.58) circle[radius=.6pt];
    }
    \draw[sample,red!75!black]
      (5.08,1.58) -- (5.27,1.65) -- (5.46,1.46)
      -- (5.65,1.53) -- (5.83,1.69) -- (6.02,1.61)
      -- (6.18,1.72) -- (6.33,1.66) -- (6.52,1.49)
      -- (6.70,1.56) -- (6.88,1.43) -- (7.06,1.62)
      -- (7.24,1.55) -- (7.42,1.68) -- (7.58,1.50)
      -- (7.77,1.58) -- (7.95,1.48) -- (8.12,1.67)
      -- (8.31,1.59) -- (8.48,1.72) -- (8.65,1.54)
      -- (8.83,1.65) -- (9.02,1.53) -- (9.21,1.63)
      -- (9.40,1.45) -- (9.59,1.56) -- (9.77,1.48)
      -- (9.96,1.62) -- (10.15,1.44) -- (10.34,1.55)
      -- (10.54,1.39) -- (10.74,1.49) -- (10.94,1.42);
    \LeftEndpoint
    \RightEndpoint

    \draw[projection] (6.88,2.05) -- (6.88,3.29);
    \draw[projection] (7.78,2.05) -- (7.78,3.29);
    \draw[dimension] (6.88,3.25) -- (7.78,3.25)
      node[midway,above=3pt,measure label] {$\frac{H_\lambda^2}{K}$};

    \draw[projection] (9.58,1.10) -- (9.58,-.55);
    \draw[projection] (10.94,0) -- (10.94,-.55);
    \draw[dimension] (9.58,-.51) -- (10.94,-.51)
      node[midway,below=3pt,measure label]
        {$\in\left[\frac{H_\lambda^2}{K},\frac{2H_\lambda^2}{K}\right]$};
  \end{scope}
\end{tikzpicture}%
}
        \caption{Proof of \cref{prop:partition-function-estimate}: (\emph{Top}) We start by lower bounding the probability that the walk from $\u$ to $\v$ passes through balls $\cB^{(j)}$ and reaches $\w^\sfL$. (\emph{Bottom left}) Then we repeat for the time-reversed walk from $\v$ to $\w^\sfL$, exploring until we reach $\w^\sfR$. (\emph{Bottom right}) Finally we lower bound the probability that the walk from $\w^\sfL$ to $\w^\sfR$ passes through the orange balls. The spacing between the balls here is notably different than during dropping.}
        \label{fig:dropping-lemma}
        \vspace{-1 em}
    \end{figure}
    Then we have
    \begin{align*}
        \P^{\u,\v}(\cE, \mathsf{S} \subset \H + \Upsilon) \geq \P^{\u,\v}(&S_2([0, J_A/\mu]) \in [\Upsilon, 2AH_\lambda], S_2([J_A/\mu, \sH_\v - J_B/\mu]) \in [\Upsilon, H_\lambda],\\
        &S_2([\sH_\v-J_B/\mu,\sH_\v]) \in [\Upsilon, 2BH_\lambda], \sfS(J_A/\mu) \in \cB^\sfL, \sfS(\sH_\v - J_B/\mu)\in \cB^\sfR)
        \,.
    \end{align*}
    By the standard Gibbs property for random walks, we can lower bound the above by the following (note that $\sH_v$ also changes as the measure changes, so for instance below we write $\sfS([J_A/\mu, \sH_\v - J_B/\mu])$ under $\P^{\u,\v}$ becomes $\sfS([0, \sH_\v - J_B/\mu])$ under $\P^{\w^\sfL,\v}$, as opposed to $\sfS([0, \sH_\v - J_B/\mu-J_A/\mu])$):
    \begin{align*}&\P^{\u,\v}(S_2([0, J_A/\mu]) \in [\Upsilon, 2AH_\lambda], \sfS(J_A/\mu) \in \cB^\sfL)\,\\&\cdot\inf_{\w^\sfL \in \cB^\sfL}\P^{\w^\sfL,\v}(S_2([0, \sH_\v-J_B/\mu]) \in [\Upsilon, H_\lambda], S_2([\sH_\v-J_B/\mu,\sH_\v]) \in [\Upsilon, 2BH_\lambda], \sfS(\sH_\v - J_B/\mu) \in \cB^\sfR)\,.
    \end{align*}

    Similarly, we can lower bound the second term above by considering the time reversed random walk from $\v$ to $\w^\sfL$, applying the Gibbs property, and then reversing time again:
    \[\inf_{\w^\sfL \in \cB^\sfL}\inf_{\w^\sfR \in \cB^\sfR}\P^{\w^\sfL,\w^\sfR}(S_2([0,\sH_{\w^\sfR}])\in [\Upsilon, H_\lambda])\P^{\w^\sfL,\v}(S_2([\sH_\v-J_B/\mu,\sH_\v]) \in [\Upsilon, 2BH_\lambda], \sfS(\sH_\v - J_B/\mu) \in \cB^\sfR)\,.\]
    
    To summarize, we wish to lower bound the three terms for some $c > 0$:
    \begin{align}
        &\P^{\u,\v}(S_2([0, J_A/\mu]) \in [\Upsilon, 2AH_\lambda], \sfS(J_A/\mu) \in \cB^\sfL)\geq e^{-cA^{3/2}} &\mbox{(left)}\,,\label{eq:droplem-left}\\
        &\inf_{\w^\sfL \in \cB^\sfL}\P^{\w^\sfL,\v}(S_2([\sH_\v-J_B/\mu,\sH_\v]) \in [\Upsilon, 2BH_\lambda], \sfS(\sH_\v - J_B/\mu) \in \cB^\sfR)\geq e^{-cB^{3/2}} &\mbox{(right)}\,,\label{eq:droplem-right}\\
        &\inf_{\w^\sfL \in \cB^\sfL}\inf_{\w^\sfR \in \cB^\sfR}\P^{\w^\sfL,\w^\sfR}(S_2([0,\sH_{\w^\sfR}])\in [\Upsilon, H_\lambda])\geq e^{-c|I|/H_\lambda^2} &\mbox{(middle)}\,.\label{eq:droplem-mid}
    \end{align}
    The proof of all three bounds above is to guide $\sfS$ along a path of balls, spaced so the ceiling/floor event is satisfied in between the balls at a constant cost, and so the probability of landing in the next ball is also a constant, see Fig.~\ref{fig:dropping-lemma}. This obtains a lower bound of $e^{-c(\text{\# of balls in the path})}$.

    \textbf{Proof of \cref{eq:droplem-left} (left part):}
    Let $K > 0$ be a constant to be chosen sufficiently large later (think of $K = 100$, for instance). For $j = 1, \ldots, KA^{3/2}$, let $\cB^{(j)}$ be the ball centered at $(u_1 + j\tfrac{H_\lambda^2}{KA}, u_2 - j(\tfrac{H_\lambda}{K\sqrt{A}}-\tfrac{H_\lambda}{2KA^{3/2}})$ with radius $\tfrac{H_\lambda}{10\sqrt{A}}$. Observe that by definition, the event $\sfS(jH_\lambda^2/(\mu KA)) \in \cB^{(j)}$ at $j = KA^{3/2}$ is equal to $\sfS(J_A/\mu) \in \cB^\sfL$. Then, we can lower bound using the Gibbs property for the second inequality that
    \begin{align*}\P^{\u,\v}(&S_2([0, J_A/\mu]) \in [\Upsilon, 2AH_\lambda], \sfS(J_A/\mu) \in \cB^\sfL)\\ &\geq \P^{\u,\v}(S_2([0, J_A/\mu]) \in [\Upsilon, 2AH_\lambda], \{\forall j \in [1, KA^{3/2}]:\, \sfS(jH_\lambda^2/(\mu KA)) \in \cB^{(j)}\})\\
    &\geq \prod_{j = 1}^{KA^{3/2}}\inf_{\z^{(j-1)} \in \cB^{(j-1)}}\P^{\z^{(j-1)}, \v}(S_2([0, H_\lambda^2/(\mu KA)]) \in [\Upsilon, 2AH_\lambda], \sfS(H_\lambda^2/(\mu KA)) \in \cB^{(j)})\,.
    \end{align*}
    The goal is now to show that $\P^{\z^{(j-1)}, \v}(S_2([0, H_\lambda^2/(\mu KA)]) \in [\Upsilon, 2AH_\lambda], \sfS(H_\lambda^2/(\mu KA)) \in \cB^{(j)}) \geq c$, uniformly over $j,\z^{(j)}$ in the range above. Rewriting in terms of the open-ended walk $\P^{ \z^{(j-1)}}$, we get
\begin{align}\label{eq:droplem-open-ended}
    &\frac{\P^{ \z^{(j-1)}}(\sH_\v < \infty \mid S_2([0, H_\lambda^2/(\mu KA)]) \in [\Upsilon, 2AH_\lambda], \sfS(H_\lambda^2/(\mu KA)) \in \cB^{(j)})}{\P^{ \z^{(j-1)}}(\sH_\v < \infty)}\\
    &\hspace{2cm}\cdot\P^{ \z^{(j-1)}}(S_2([0, H_\lambda^2/(\mu KA)]) \in [\Upsilon, 2AH_\lambda], \sfS(H_\lambda^2/(\mu KA)) \in \cB^{(j)})\,.\nonumber\end{align}
    The second term above is easily bounded below by standard 1D and 2D random walk estimates. Indeed, we can split it up into the two bounds \begin{align}&\P^{ \z^{(j-1)}}(S_2([0, H_\lambda^2/(\mu KA)]) \in [\Upsilon, 2AH_\lambda]) \geq 99/100\label{eq:droplem-floor}\\
    &\P^{ \z^{(j-1)}}(\sfS(H_\lambda^2/(\mu KA)) \in \cB^{(j)}) \geq 1/3\,,\label{eq:droplem-ball}
    \end{align}
    and then use a union bound on the complement of the events. For \eqref{eq:droplem-floor}, the number of steps we care about is deterministic, so we only need to look at the second coordinate which has the law of a 1D random walk. The bound then follows by classical estimates for maxima of i.i.d.\ sums for sufficiently large $K$, where the constant 99/100 can be taken arbitrarily close to 1 as we take $K$ large. For \eqref{eq:droplem-ball}, the measure is now a 2D random walk with no floor, so the bound follows by the classical CLT for 2D random walks. More precisely, $\sfS(H_\lambda^2/(\mu KA))$ has a constant probability of landing in a ball $\cB$ of size $\sqrt{H_\lambda^2/(\mu KA)}$ around $\E^{\z^{(j-1)}}[\sfS(H_\lambda^2/(\mu KA))]$. By construction, this ball has a positive fraction which intersects with $\cB^{(j)}$, even as $K \to \infty$ (1/3 is a conservative estimate for the fraction, anything $< 1/2$ works, as the worst case picture for large $K$ tends towards a small ball centered at an even smaller distance outside of $\partial \cB^{(j)}$).

    We now turn to the ratio in \eqref{eq:droplem-open-ended}. By the Gibbs property, we can lower bound the numerator by $\inf_{\z^{(j)} \in \cB^{(j)}}\P^{\z^{(j)}}(\sH_\v < \infty)$. Since the expected value of an increment under this walk is $(\mu, 0)$, we can restrict the hitting time $\sH_\v$ to a square root window around its mean. That is, by a generic bound on hitting times for random walks (\cref{lem:hitting-time-est}), there exists a constant $K'> 0$ such that
    \begin{equation}\label{eq:estimate-hitting-time}\inf_j\inf_{z^{(j)} \in \cB^{(j)}}\P^{\z^{(j)}}(\sH_\v \in \tfrac{v_1 - z^{(j)}_1}{\mu} \pm K'\max(\sqrt{v_1 - z^{(j)}_1}, v_2 - z^{(j)}_2)\mid \sH_\v < \infty) \geq 1/2\,.
    \end{equation}
    Hence, we can rewrite the ratio as
    \[\frac{\P^{\z^{(j)}}(\sH_\v < \infty)}{\P^{\z^{(j-1)}}(\sH_\v < \infty)} \geq \frac12\frac{\P^{\z^{(j)}}(\sH_\v \in \tfrac{v_1 - z^{(j)}_1}{\mu} \pm K'\max(\sqrt{v_1 - z^{(j-1)}_1}, v_2 - z^{(j-1)}_2))}{\P^{\z^{(j-1)}}(\sH_\v \in \tfrac{v_1 - z^{(j-1)}_1}{\mu} \pm K'\max(\sqrt{v_1 - z^{(j-1)}_1}, v_2 - z^{(j-1)}_2))}\,.\]
    Note that we only need to use \eqref{eq:estimate-hitting-time} for the denominator above, while the numerator on the right side just has a smaller event. In particular, we are allowed to take the same interval width in the numerator as in the denominator. It then suffices to lower bound by a constant
    \begin{equation}\label{eq:droplem-key-eq}\frac{\P^{\z^{(j)}}(\sH_\v = \tfrac{v_1 - z^{(j)}_1}{\mu} + k)}{\P^{\z^{(j-1)}}(\sH_\v = \tfrac{v_1 - z^{(j-1)}_1}{\mu} + k )} = \frac{\P^{\mathsf{0}}(\sfS((v_1 - z^{(j)}_1)/\mu + k) = \v-\z^{(j)})}{\P^{\mathsf{0}}(\sfS((v_1 - z^{(j-1)}_1)/\mu + k) = \v-\z^{(j-1)})} \geq c
    \end{equation}
    uniformly for all $k \in \pm K'\max(\sqrt{v_1 - z^{(j-1)}_1}, v_2 - z^{(j-1)}_2)$ (and over all $\z^{(j-1)} \in \cB^{(j-1)}, \z^{(j)} \in \cB^{(j)}$). 

    We prove \eqref{eq:droplem-key-eq} using the local limit theorem stated in \cref{lem:2D-local-lim-theorem-Ric}. In our application in the numerator, we have $n_j = (v_1 - z^{(j)}_1)/\mu + k$ and $\w_j = (-\mu k, v_2 - z^{(j)}_2)$. In the denominator, we have $n_{j-1} = (v_1 - z^{(j-1)}_1)/\mu+k$ and $\w_{j-1} = (-\mu k, v_2 - z^{(j-1)}_2)$. We obtain that the above ratio is equal to
    \begin{align*}
        \frac{n_{j-1}}{n_j}\frac{\exp\Big(-\frac{\w_{j}^t\Sigma^{-1}\w_{j}}{2n_j}\Big)}{\exp\Big(-\frac{\w_{j-1}^t\Sigma^{-1}\w_{j-1}}{2n_{j-1}}\Big)}\frac{\exp(n_j\Psi(\tfrac{\w_{j}}{n_j}))}{\exp(n_{j-1}\Psi(\tfrac{\w_{j-1}}{n_{j-1}}))}\frac{1+\frac{\norm{\w_{j}}}{n_j}}{1+\frac{\norm{\w_{j-1}}}{n_{j-1}}}\,,
    \end{align*}
    where $\Sigma$ is the covariance matrix for the random walk increment under $\P$. The first of the four ratios is always bounded below by 1 by definition.

    For the second ratio (the Gaussian term), let $\Sigma^{-1}$ have entries $a_\beta, b_\beta, c_\beta$. In the exponent, we~get
    \begin{equation}\label{eq:dropping-gaussian-term}
    \begin{aligned}
        \frac{\mu\w_{j-1}^t\Sigma^{-1}\w_{j-1}}{v_1 +k\mu - z^{(j-1)}_1}&-\frac{\mu\w_{j}^t\Sigma^{-1}\w_{j}}{v_1 +k\mu- z^{(j)}_1} = \frac{\mu\w_{j-1}^t\Sigma^{-1}\w_{j-1}}{v_1+k\mu - z^{(j)}_1}(1+O\Big(\frac{z^{(j)}_1 - z^{(j-1)}_1}{v_1+k\mu-z^{(j)}_1}\Big))-\frac{\mu\w_{j}^t\Sigma^{-1}\w_{j}}{v_1 +k\mu- z^{(j)}_1}\\
        &= \mu\frac{2b_\beta k(z^{(j)}_2 - z^{(j-1)}_2)+2c_\beta v_2(z^{(j)}_2 - z^{(j-1)}_2)-c_\beta((z^{(j)}_2)^2 - (z^{(j-1)}_2)^2)}{v_1+k\mu-z^{(j)}_1} \\
        &+ O\Big((a_\beta k^2 + 2b_\beta k(v_2 - z^{(j-1)}_2) + c_\beta(v_2 - z_2^{(j-1)})^2)\tfrac{z^{(j)}_1 - z^{(j-1)}_1}{(v_1+k\mu-z^{(j)}_1)^2}\Big)\,.
    \end{aligned}
    \end{equation}
    For our desired lower bound, we need to show that this is at least a (possibly negative) constant. It is easy to verify this is true given the following bounds we have on the parameters:
    \begin{alignat*}{2}
    &v_1 - z^{(j)}_1 \geq \sqrt{B}H_\lambda^2\,,
    &\qquad\qquad &\max\{z_2^{(j)}, z_2^{(j-1)}, v_2\}
        \leq BH_\lambda\,,\\
    &|k| \leq K'\max(\sqrt{v_1 - z^{(j-1)}_1}, BH_\lambda)\,,
    &\qquad\qquad &|z^{(j)}_2 - z^{(j-1)}_2|
        \leq \tfrac{H_\lambda}{K\sqrt{A}}
        + 2\tfrac{H_\lambda}{10\sqrt{A}}\,,
\end{alignat*}
    with the dominant terms being the second line of \eqref{eq:dropping-gaussian-term} which are $O(1)$ (uniformly in $j$). Here we use the fact that $A/2 \leq B \leq 2A$. (Note that without utilizing any cancellation, we would have the term $c_\beta(v_2 - z^{(j)})_2^2/(v_1 +k\mu-z^{(j)}_1)$, giving a term of size $O(B^{3/2})$ which is not good enough since we allow $B \gg 1$.)

    For the third ratio (the $\Psi$ terms), the exponent is
    \begin{align*}
        ((v_1 - z^{(j)}_1)/\mu + k)\Psi(\tfrac{\w_{j}}{(v_1 - z^{(j)}_1)/\mu + k}) - ((v_1 - z^{(j-1)}_1)/\mu + k)\Psi(\tfrac{\w_{j-1}}{(v_1 - z^{(j-1)}_1)/\mu + k})\,.
    \end{align*}
    Here we use the fact that the multivariate series expansion of $\Psi$ begins at degree three. Hence, using the parameter bounds listed above, the largest terms are of order $\smash{O(\frac{(BH_\lambda)^3}{BH_\lambda^4}) = O(\frac{B^2}{H_\lambda})}$. This is $o(1)$ since we assume that $B = o(\sqrt{H_\lambda})$.\footnote{As done for the Gaussian term, we could also utilize a cancellation between the two terms, and this would allow us to extend the range of $A, B$ for this lemma all the way up to $O(H_\lambda^2)$. This is done in the 1D setting in \cite[Lemma 4.3]{RWAT}.}

    Finally, the last ratio is equal to $1+o(1)$ by the parameter bounds listed above.
    
    \textbf{Proof of \cref{eq:droplem-right} (right part):}
    Consider the time reversed random walk from $\v$ to $\w^\sfL$. The law of the increments in the time reversed random walk is simply the law of the increments in the forward walk composed with a reflection, since the set of irreducible components and their weights feature this symmetry. Hence, this follows nearly exactly as in the proof of \eqref{eq:droplem-left}, with the same parameter bounds holding after swapping the roles of $A$ and $B$ and replacing $\v$ with $\w^\sfL$. (The setting is not exactly symmetric since now the endpoint $\w^{\sfL}$ is low. However, \cref{lem:hitting-time-est,lem:2D-local-lim-theorem-Ric} still apply, and the listed parameter bounds above still hold, so the proof remains the same.) 
        
    \textbf{Proof of \cref{eq:droplem-mid} (middle part):} Again, let $K > 0$ be a constant to be chosen sufficiently large later. Fix $\w^\sfL \in \cB^\sfL, \w^\sfR \in \cB^\sfR$. By construction, $|w^\sfL_2 - w^\sfR_2| \leq \tfrac{H_\lambda}{10\sqrt{A}} + \tfrac{H_\lambda}{10\sqrt{B}}$. Recall also that $w^\sfL_2 \in \frac{H_\lambda}{2} \pm \frac{H_\lambda}{10\sqrt{A}}$. Let $\cB_\mathsf{Mid}^{(j)}$ denote the ball of radius $\frac{H_\lambda}{10}$ centered at $(w^\sfL_1 + j\frac{H_\lambda^2}{K}, w^\sfL_2)$. Let $\bar j$ be the largest index $j$ such that $w_1^\sfL + j\frac{H_\lambda^2}{K} \leq w^\sfR_1 - \frac{H_\lambda^2}{K}$. In particular, the first coordinate of the center of the last ball will be at $w^\sfL_1 + \bar j \frac{H_\lambda^2}{K} \in [w^\sfR_1 - 2\frac{H_\lambda^2}{K}, w^\sfR_1 - \frac{H_\lambda^2}{K}]$. 
    Then, using the Gibbs property for the second inequality, we have

    \begin{align*}\P^{\w^\sfL, \w^\sfR}(S_2([0,\sH_{\w^\sfR}])&\in [\Upsilon, H_\lambda]) \geq \P^{\w^\sfL, \w^\sfR}(S_2([0,\sH_{\w^\sfR}])\in [\Upsilon, H_\lambda], \{\forall j \in [1, \bar j]:\, \sfS(jH_\lambda^2/(\mu K)) \in \cB_{\mathsf{Mid}}^{(j)}\})\\
    &\geq \prod_{j = 1}^{\bar j} \inf_{\z^{(j-1)} \in \cB_{\mathsf{Mid}}^{(j-1)}}\P^{\z^{(j-1)}, \w^\sfR}(S_2([0,H_\lambda^2/(\mu K)]) \in [\Upsilon, H_\lambda], \sfS(H_\lambda^2/(\mu K)) \in \cB_{\mathsf{Mid}}^{(j)})\,.
    \end{align*}
    It suffices to lower bound $\P^{\z^{(j-1)}, \w^\sfR}(S_2([0,H_\lambda^2/(\mu K)]) \in [\Upsilon, H_\lambda], \sfS(jH_\lambda^2/(\mu K)) \in \cB_{\mathsf{Mid}}^{(j)})$ by a constant uniformly over all $j$ and all $\z^{(j)}$ in the range above. Analogous to \eqref{eq:droplem-open-ended}, we can rewrite this in terms of an open ended random walk:
    \begin{align}\label{eq:droplem-mid-open-ended}
        &\frac{\P^{\z^{(j-1)}}(\sH_{\w^\sfR} < \infty \mid S_2([0,H_\lambda^2/(\mu K)]) \in [\Upsilon, H_\lambda], \sfS(H_\lambda^2/(\mu K)) \in \cB_{\mathsf{Mid}}^{(j)})}{\P^{\z^{(j-1)}}(\sH_{\w^\sfR} < \infty)}\\
        &\hspace{2cm}\cdot\P^{\z^{(j-1)}}(S_2([0,H_\lambda^2/(\mu K)]) \in [\Upsilon, H_\lambda], \sfS(H_\lambda^2/(\mu K)) \in \cB_{\mathsf{Mid}}^{(j)})\nonumber\,.
    \end{align}
    Note that $z^{(j-1)}_2 \in w^{\sfL}_2 \pm \frac{H_\lambda}{10} \subset \frac{H_\lambda}{2} \pm (\frac{H_\lambda}{10\sqrt{A}} + \frac{H_\lambda}{10})$, and recall we assume $A \geq 1$. Hence $z^{(j-1)}_2$ is sufficiently far from $\Upsilon$ and $H_\lambda$, and as in \eqref{eq:droplem-open-ended}, the second term is lower bounded by a constant by separately bounding $\P^{\z^{(j-1)}}(S_2([0,H_\lambda^2/(\mu K)]) \in [\Upsilon, H_\lambda])$ and $\P^{\z^{(j-1)}}(\sfS(H_\lambda^2/(\mu K)) \in \cB_{\mathsf{Mid}}^{(j)})$ via classical 1D and 2D random walk estimates, increasing $K$ if necessary,  then using a union bound.

    The ratio is also treated as in \eqref{eq:droplem-open-ended}. By the Gibbs property, the numerator in the ratio of \eqref{eq:droplem-mid-open-ended} can be lower bounded by $\inf_{\z^{(j)} \in \cB_{\mathsf{Mid}}^{(j)}} \P^{\z^{(j)}}(\sH_{\w^\sfR} < \infty)$. By \cref{lem:hitting-time-est}, we can restrict the hitting time $\sH_{\w^\sfR}$ to a square root window. Then we can use the local limit theorem stated in \cref{lem:2D-local-lim-theorem-Ric} to lower bound the ratio by a constant, by repeating the calculations following \eqref{eq:droplem-key-eq}. Here, $\v$ is replaced with $\w^\sfR$, and the parameters now have the following bounds (the constants are not important, all that matters is the order with respect to $H_\lambda$):
    \begin{alignat*}{2}
&w^{\mathsf{R}}_1 - z^{(j)}_1 \geq \tfrac{H_\lambda^2}{K},
&\qquad\qquad &\max\{z_2^{(j)}, z_2^{(j-1)}, w^{\mathsf{R}}_2\}
\leq \tfrac{7}{10}H_\lambda,\\
&k \leq \sqrt{w^{\mathsf{R}}_1 - z^{(j-1)}_1},
&\qquad\qquad &|z^{(j)}_2 - z^{(j-1)}_2|
\leq \tfrac{H_\lambda}{5}.
\end{alignat*}
    Plugging these bounds into the analog of \eqref{eq:dropping-gaussian-term}, it is clear that the Gaussian term in the local limit ratio is bounded below by a constant. The $n\Psi(\w/n)$ terms here become $O(H_\lambda^{-1}) = o(1)$, and are negligible.
\end{proof}

\subsection{Proofs of one-point and max bounds} In this subsection we give the proofs of the one-point and max bounds on a single area-tilted Ising polymer above a flat floor, Proposition \ref{prop:polymer_onept} and Corollary \ref{cor:polymer_max}. The proofs of these results largely follow the analogous statements for area-tilted random walks in \cite{RWAT}, with the necessary adjustments to the Ising polymer setting.

The first input we need is a tail bound on the maximum of the polymer with no area tilt or upper half-plane constraint. Recall from Definition \ref{def:key-measure} that we denote this law by $\P^{\u,\v}$ and the trajectory of the cone points by $\mathsf{S} = (S_1,S_2)$, which is a directed 2D random walk bridge. 

\begin{lemma}\label{lem.2DRWtail}
    For all $\u = (0,u_2), \v = (v_1,v_2)$ with $v_1 \ge C$ and $M \in [0, v_1]$, we have
    \begin{equation}\label{eq.2DRWmax}
        \P^{\u,\v}\left(\max_k S_2(k) \ge M + (u_2\vee v_2)\right) \le C\exp\left(-c\left(\frac{M^2}{v_1} \wedge M\right)\right).
    \end{equation}
\end{lemma}

We give the proof of this lemma in Appendix \ref{s.RWGreen}.
We  now  prove the one point bound.
\begin{proof}[Proof of Proposition \ref{prop:polymer_onept}]
    Let $E_{x,R}$ denote the event in question.
    In the following, for points $\mathsf{w}_1,\dots,\mathsf{w}_k$, we let $\mathsf{Cpt}(\mathsf{w}_1,\dots,\mathsf{w}_k)$ denote the event that $\mathsf{H}_{\mathsf{w}_i} < \mathsf{H}_{\mathsf{v}}$  and $\mathsf{w}_i$ is a cone point for $1\le i\le k$. We split the proof into several steps.\\

    \noindent\textbf{Step 1.} We first observe that we can reduce to the case $A=0$, as follows If $A < 1$, then $A$ can of course be absorbed into $R$, so assume $A \ge 1$. On $E_{x,R}$, there must exist a \emph{rightmost} cone point $\u'$ with $u_1'\le x$ and $u_2'\le AH_\lambda$, and a \emph{leftmost} cone point $\v'$ with $v_1'\ge x$ and $v_2'\le AH_\lambda$. The boundedness of irreducible pieces further implies that $u_2'\wedge v_2' \ge AH_\lambda - \Upsilon$. Indeed, $\u'$ and $\v'$ cannot lie in the same irreducible piece, as this would imply $\gamma(x)\le AH_\lambda + \Upsilon < (\rho R+A)H_\lambda$, contradicting $E_{x,R}$ as long as $R\ge 1$ and $L$ is large enough. Therefore there must exist a cone point $\x$ between $\u'$ and $\v'$ with $x_2 > AH_\lambda$. Letting $\x_\mathrm{L}$ be the leftmost such cone point and $\x_\mathrm{R}$ the rightmost, we have $u_1'\ge x_\mathrm{L} - \Upsilon \ge AH_\lambda - \Upsilon$ and $v_1'\ge x_\mathrm{R} - \Upsilon \ge AH_\lambda - \Upsilon$.

    Now observe that given $\u',\v'$ the law of the trajectory $\mathsf{S}$ of cone points of $\gamma$ in the rectangle $[u_1',v_1']\times[0,\infty)$ is that of an area-tilted 2D random walk conditioned to have $S_2 \ge AH_\lambda$ everywhere. In particular we use here that $A\ge 1$ and $S_2 \ge AH_\lambda$ with $\lambda = o(L)$ implies that $\gamma\subset\H$ for large enough $L$. (The conditional law then follows from an argument similar to that used to prove the strong Gibbs property, Proposition \ref{prop:gibbs}.) 
    
    Under this measure, $\mathsf{S}(\cdot) - (0,AH_\lambda)$ has the law of an area-tilted 2D random walk bridge $\mathsf{S}'$ from $\u'' = \u' - (0,AH_\lambda)$ to $\v'' = \v' - (0,AH_\lambda)$, so that in particular $u_2'',v_2''\in[-\Upsilon,0]$, with floor at 0. Again using boundedness of increments, the event $E_{x,R}$ for $\gamma$ implies the event $E'_{x,R}$ that $\mathsf{S}'$ hits some point in $[x-\Upsilon,x+\Upsilon]\times[RH_\lambda-\Upsilon,\infty)$. Our argument in the following two steps will imply $\P^{\lambda;\u'',\v''}(E'_{x,R}) \le Ce^{-cR^{3/2}}$ under these conditions.\\

    \noindent\textbf{Step 2.} In view of Step 1, we assume $A=0$ from now on. Fix $\rho\in(0,1/2)$. On the event $E_{x,R}$, there must exist a \emph{rightmost} cone point $\w$ in the rectangle $[0,x-1]\times[0,\rho RH_\lambda)$ and a \emph{leftmost} cone point $\z \in [x+1,v_1]\times[0,\rho RH_\lambda)$. In particular, this implies the event $\mathcal{E}_{\mathsf{w},\mathsf{z}}'$ that all cone points $\mathsf{x} \in (w_1,z_1)\times[0,\infty)$ have $x_2 \ge \rho RH_\lambda$. Moreover, by boundedness of increments we know that $w_2,z_2 \ge \rho RH_\lambda - \Upsilon \ge (\frac12\rho R+A)H_\lambda$. 
    
    Define $\Delta = K\sqrt{R}\cdot H_\lambda^2$, where $K$ is a large fixed constant. We bound
    \begin{equation}\label{eq:onept_ubd}
        \P^{\lambda;\u,\v}\left(E_{x,R} \given \gamma \subset \H\right) \le \P^{\lambda;\u,\v}(z_1-w_1>\Delta) + \P^{\lambda;\u,\v}(z_1-w_1\le\Delta),
    \end{equation}
    and we will show in the following two steps that both of these terms are bounded by $e^{-cR^{3/2}}$, proving the proposition. \\

    We first prove the large $z_1-w_1$ bound in \eqref{eq:onept_ubd}. The basic idea is, for each possible value of $w_1,z_1$ with $z_1-w_1>\Delta$, to use the dropping lemma to argue that the event $\mathcal{E}'_{\w,\z}$ is unlikely. However, simply summing over all possible values of $w_1,z_1$ would cause too much loss, so we instead perform the following decomposition into blocks with size of order $\Delta$. 
    
    Partition the interval $[u_1,v_1]$ into consecutive blocks $B_1,\dots,B_k$, with $B_1,\dots,B_{k-1}$ having length $d = \lfloor \Delta/8\rfloor$, and $|B_k| = v_1-u_1 - (k-1)d \le d$. Let $B_\ell$ be the block containing $x$. Then if $w_1\in B_i$ and $z_1\in B_j$, we have $i\le\ell\le j$ and $j-i\ge 8$. Thus we have a union bound
    \begin{equation}\label{eq:e'_ubd}
        \{z_1-w_1 > \Delta\} \subseteq \bigcup_{\substack{1\le i\le \ell\le j\le k,\\ j-i \ge 8}} \mathcal{E}_{ij} \cap \mathcal{E}'_{ij},
    \end{equation}
    where $\mathcal{E}_{ij}$ is the event that $B_i \times [\frac12\rho RH_\lambda,\rho RH_\lambda)$ and $B_j\times[\frac12\rho RH_\lambda,\rho RH_\lambda)$ both contain cone points, and $\mathcal{E}'_{ij}$ is the event that all cone points $\x$ with $x_1 \in B_{i+1}\cup\cdots \cup B_{j-1}$ have $x_2 \ge \rho RH_\lambda$.

    Now on $\mathcal{E}_{ij}$, let $\w'$ be the leftmost cone point in $B_i\times[\frac12\rho RH_\lambda,\rho RH_\lambda)$ and $\z'$ the rightmost cone point in $B_j\times[\frac12\rho RH_\lambda,\rho RH_\lambda)$. By a union bound in \eqref{eq:e'_ubd} and the strong Gibbs property Proposition \ref{prop:gibbs}, 
    \begin{equation}\label{eq:E'wz_ubd}
        \begin{split}
        \P^{\lambda;\u,\v}(z_1-w_1 \ge \Delta \given \gamma\subset\H) &\le \sum_{\substack{1\le i\le\ell\le j\le k,\\ j-i\ge 8}} \P^{\lambda;\w',\z'}(\mathcal{E}_{ij} \cap \mathcal{E}'_{ij}\given \gamma\subset\H)\\
        &\le \sum_{\substack{1\le i\le\ell\le j\le k,\\ j-i\ge 8}} \E^{\lambda;\w',\z'}\left[ \mathbf{1}_{\mathcal{E}_{ij}} \P^{\lambda;\w',\z'}(\mathcal{E}'_{ij}\given \gamma\subset\H)\right],
    \end{split}
    \end{equation}
    To bound the probability inside the expectation in the last line, note that $B_{i+1}\cup\cdots\cup B_{j-1}$ has length at least $\frac{1}{2}(z_1-w_1) \ge \frac12(z_1'-w_1')$, and $\mathcal{E}'_{ij}$ implies there is no cone point in $B_{i+1}\cup\cdots\cup B_{j-1} \times [0,\frac12\rho RH_\lambda + \Upsilon]$. It follows from the  dropping lemma, Corollary \ref{cor:init-drop}, (using $R,A = o(\sqrt{H_\lambda})$ and $\lambda = o(L)$) that
    \begin{equation*}
        \P^{\lambda;\w',\z'}(\mathcal{E}'_{ij} \given \gamma\subset\H) \le \exp\left(-\left(\frac{\rho R}{4}-c_*\right)\frac{z_1-w_1}{H_\lambda^2} + c_*\frac{w_2^{3/2}+z_2^{3/2}}{H_\lambda^{3/2}} \right)
    \end{equation*}
    We have $z_1-w_1 \ge (j-i-1)d \ge \frac12(j-i-1)K\sqrt{R}\,H_\lambda^2$, and $w_2,z_2\le \rho RH_\lambda$, so for $R$ large enough depending on $c_*,\rho,A$, it follows that
    \begin{equation}\label{eq:E'ij}
        \P^{\lambda;\w',\z'}(\mathcal{E}'_{ij} \given \gamma\subset\H) \le \exp\left(-cK(j-i-1)R^{3/2}\right).
    \end{equation}
    
    Now returning to \eqref{eq:E'wz_ubd}, the number of terms in the sum with $i\le \ell \le j$ for a given value of $j-i = m$ is at most $m+1$. Using \eqref{eq:E'ij}, this gives the desired upper bound of
    \begin{equation}
        \P^{\lambda;\u,\v}\left(z_1-w_1>\Delta\right) \le \sum_{m\ge 8} (m+1)\exp\left(-cK(m-1)R^{3/2}\right) \le Ce^{-cR^{3/2}}\,.
    \end{equation}

    \noindent\textbf{Step 3.} Now we handle the small $z_1-w_1$ case. We bound
    \begin{equation}
        \P^{\lambda;\u,\v}(z_1-w_1\le\Delta) \le \sum_{\substack{w_1 < x < z_2,\\ z_1-w_1\le\Delta}} \sum_{w_2,z_2=\frac12\rho RH_\lambda}^{\rho RH_\lambda + 1} \P^{\lambda;\u,\v}\left(E_{x,R}, \mathsf{Cpt}(\mathsf{w},\mathsf{z}),\mathcal{E}_{\mathsf{w},\mathsf{z}}'\given \gamma \subset \H\right)\,.
    \end{equation}
    Note that the events $\mathsf{Cpt}(\w,\z)\cap\mathcal{E}'_{\w,\z}$ are disjoint across different values of $\w,\z$, so by Bayes' rule it suffices to bound the probability of $E_{x,R}$ conditional on these events. 
    
    Since $\mathcal{E}'_{\w,\z}$ only depends on the polymer between $\w$ and $\z$, the Gibbs property Proposition \ref{prop:gibbs} implies
    \begin{align*}
        \P^{\lambda;\u,\v} (E_{x,R} \mid \mathsf{Cpt}(\mathsf{w},\mathsf{z}), \mathcal{E}'_{\mathsf{w},\mathsf{z}}, \gamma\subset\H) &= \P^{\lambda;\w,\z}(E_{x,R} \mid \mathcal{E}'_{\w,\z}, \gamma\subset\H) = \P^{\lambda;\w,\z}(E_{x,R} \mid \mathcal{E}'_{\w,\z}).
    \end{align*}
    In the last equality, we used the fact that $\mathcal{E}'_{\w,\z}$ and the boundedness of irreducible pieces of $\gamma$ together imply $\gamma\subset\H$, since $\rho RH_\lambda \ge \Upsilon$. Now if $\mathsf{w}$ and $\mathsf{z}$ were to both lie within one irreducible component of the polymer, then $\gamma(x)$ would be deterministically bounded above by $\rho RH_\lambda + \Upsilon$, contradicting $E_{x,R}$. So on $E_{x,R}$ there must exist at least one cone point $\mathsf{x}\in(w_1,z_1)\times[0,\infty)$. The event $E_{x,R}$ along with boundedness of irreducible pieces of $\gamma$ then implies that there is a (possibly different) cone point $\mathsf{y}$ with $w_1 < y_1 < z_1$ and $y_2 \ge RH_\lambda - \Upsilon$. Note that the law of the linear interpolation $\sfS$ between cone points of $\gamma$, conditional on $\mathcal{E}'_{\w,\z}$, is that of an area-tilted 2D random walk conditioned to have $S_2 \ge \rho RH_\lambda$. Shifting down by this height to set the floor to zero, and changing the boundary conditions to $\mathsf{w}' = (w_1, w_2 - \rho RH_\lambda)$, $\mathsf{z}' = (z_1,z_2-\rho RH_\lambda)$, we get
    \[
    \P^{\lambda;\w,\z} (E_{x,R} \mid \mathcal{E}'_{\mathsf{w},\mathsf{z}}) \le \P^{\lambda;\mathsf{w}',\mathsf{z}'}\Bigg( \bigcup_{T \ge (1-\rho)RH_\lambda - \Upsilon} \{\mathsf{H}_{(x,T)}<\infty\}  \mid \sfS\subset\H \Bigg)\,,
    \]
    where $\sfS \subset \H$ above is interpreted to mean all cone points between $\w'$ and $\z'$ lie in $\H$. Note that $w_2',z_2' \le 0$, so we will resample at points where the walk rises above the floor at zero. The event on the right-hand side implies the existence of a leftmost cone point $\mathsf{w}''$ and a rightmost cone point $\mathsf{z}''$ between $\w$ and $\z$ with $w_2'',z_2'' \ge \rho RH_\lambda$.

 \    Since increments are by definition bounded by $\Upsilon$, we must have $w_2'',z_2'' \le \frac32 \rho RH_\lambda$. By the strong Gibbs property,
    \begin{align*}
        &\P^{\lambda;\mathsf{w}',\mathsf{z}'}\Bigg(\bigcup_{T\ge(1-\rho)RH_\lambda-\Upsilon} \{\mathsf{H}_{(x,T)}<\infty\} \mid \sfS\subset\H\Bigg)\\
        &\qquad \le \E^{\lambda;\w',\z'}\Bigg[ \P^{\lambda;\w'',\z''}\Bigg(\bigcup_{T\ge (1-\rho)RH_\lambda-\Upsilon} \{\mathsf{H}_{(x,T)}<\infty\} \mid \sfS\subset\H\Bigg) \mathbf{1}_{w_2'',z_2''\in [\rho RH_\lambda,\frac32\rho RH_\lambda]} \Bigg].
    \end{align*}
    The probability inside the expectation is bounded above by
    \[
    \P^{\lambda;\mathsf{w}'',\mathsf{z}''}\Bigg(\bigcup_{T\ge(1-\rho)RH_\lambda-\Upsilon} \{\mathsf{H}_{(j,T)}<\infty\} \mid \sfS\subset\H\Bigg)  \le \frac{\P^{\mathsf{w}'',\mathsf{z}''}(\max S_2 \ge (1-\rho)RH_\lambda-\Upsilon)}{\E^{\mathsf{w}'',\mathsf{z}''}[e^{-\frac{\lambda}{L}\mathcal{A}(\mathsf{S})} \mathbf{1}_{\sfS\subset\H}]}.
    \]
    By Lemma \ref{lem.2DRWtail}, the numerator is bounded above by $\exp(-c(1-3\rho)^2R^2H_\lambda^2/\Delta) \le \exp(-c(1-3\rho)^2R^{3/2}/K)$. The denominator is bounded below by $\exp(-c'\frac{\lambda}{L}\Delta(\frac32\rho RH_\lambda+\sqrt{\Delta}))\cdot (\frac{(\rho RH_\lambda)^2}{\Delta} \wedge 1) \ge C(\frac{\rho^2 R^{3/2}}{K}\wedge 1)\exp(-c'\cdot\frac32\rho R\cdot K\sqrt{R}) \ge \exp(-c'\rho KR^{3/2})$. This lower bound follows for instance from the invariance principle for random walk excursion, diffusive scaling of Brownian excursion, and the ballot theorem.
    
    Altogether, taking $\rho$ small enough so that $(1-3\rho)^2/\rho \ge 2cK^2/c'$ (this is possible because $K$ was chosen independent of $\rho$ in the last step), the above probability is bounded by $\exp(-c''R^{3/2})$ as desired. The remaining sum in the previous line is over disjoint events and is thus bounded by 1, so we are done.
\end{proof}

\begin{proof}[Proof of Corollary \ref{cor:polymer_max}]
 The proof proceeds by applying the one-point bound at a mesh of suitably spaced points along with a simple maximum estimate between mesh points and a union bound.

    For $0\le i\le M:= \lfloor \frac{v_1}{ R^{1/2}H_\lambda^2}\rfloor$, let $x_i = \lfloor i \cdot  R^{1/2}H_\lambda^2\rfloor $, and $x_{M+1}:= v_1$. By a union bound, for any $\rho\in(0,1)$ we have
    \begin{equation}\label{eq:max_union}
    \begin{split}
        &\P^{\lambda;\u,\v}\left( \max_{x\in[0,v_1]} \gamma(x) \ge (\widetilde{R}+A)H_\lambda \mid \gamma\subset\H\right)
        \le \sum_{i=1}^M \P^{\lambda;\u,\v}(\gamma(x_i) \ge (\rho\widetilde R+A)H_\lambda \mid \gamma\subset\H)\\ 
        &\qquad + \sum_{i=0}^M \P^{\lambda;\u,\v}\left(\max_{x\in[x_i,x_{i+1}]} \gamma(x_i) \ge (\widetilde{R}+A)H_\lambda, \, \gamma(x_i)\vee\overline\gamma(x_{i+1}) < (\rho\widetilde R+A)H_\lambda \mid \gamma\subset\H\right)
    \end{split}
    \end{equation}
    The first sum is bounded above by $Me^{-c\rho^{3/2}\widetilde R^{3/2}}$ by Proposition \ref{prop:polymer_onept}.

    For the second sum, let us isolate the $i$th term. By the boundedness of increments, there must exist a leftmost cone point $\u^i$ and a rightmost cone point $\v^i$ such that $|u^i_1-x_i| \vee |v^i_1-x_i| \le \Upsilon$. It then follows from the bound on $\gamma(x_i)\vee\gamma(x_{i+1})$ that $\gamma(u^i_1)\vee\gamma(v^i_1) \le (\rho\widetilde{R}+A)H_\lambda + \Upsilon $. Let $W = \{(\u^i,\v^i) : |u^i_1-x_i|\vee|v^i_1-x_i| \le \Upsilon, \, u^i_2\vee v_i^2 \le (\rho\widetilde{R}+A)H_\lambda + \Upsilon\}$. By the strong Gibbs property Proposition \ref{prop:gibbs}, the $i$th term in the sum in the last display line is bounded above by
    \begin{align*}
        \E^{\lambda;\u,\v} \left[ \P^{\lambda;\u^i,\v^i}\left(\max_{x\in[u^i_1,v^i_1]} \gamma(x) \ge (\widetilde R+A)H_\lambda \mid \gamma\subset\H\right) \cdot \mathbf{1}_{(\u^i,\v^i)\in W}\right]
    \end{align*}

    As in Step 3 of the proof of Proposition \ref{prop:polymer_onept}, we can find two new cone points $\mathsf{w}^i,\mathsf{z}^i$ with $u^i_1 < w^i_1 < z^i_1 < v^i_1$ such that $w^i_2 \wedge z^i_2 \ge (2\rho\widetilde R+A)H_\lambda$ but for all cone points $\y$ with $y_1 \notin [w^i_1,z^i_1]$ we have $y_2 < (2\rho\widetilde R+A)H_\lambda$. The boundedness of irreducible pieces of $\gamma$ further implies that $w^i_2 \vee z^i_2 \le (3\rho\widetilde{R}+A)H_\lambda$. Then by the strong Gibbs property, it suffices to bound
    \begin{equation}\label{eq:max_mesh}
    \begin{split}
        &\P^{\lambda;\mathsf{w}^i,\mathsf{z}^i} \left( \max_{x\in[w^i_1,z^i_1]} \gamma(x) \ge (\widetilde R+A)H_\lambda \mid \gamma\subset\H\right) \le \frac{\E^{\mathsf{w}^i,\mathsf{z}^i}\left[e^{-\frac{\lambda}{L}\mathcal{A}(\mathsf{S})} \mathbf{1}_{\max S_2 \ge (\widetilde{R}+A)H_\lambda} \mid \gamma\subset\H\right]}{\E^{\mathsf{w}^i,\mathsf{z}^i}[e^{-\frac{\lambda}{L}\mathcal{A}(\mathsf{S})} \mid \gamma\subset\H]}\\
        &\qquad\qquad\qquad\qquad\qquad \le \frac{\E^{\mathsf{w}^i,\mathsf{z}^i}\left[\exp\left(-\frac{\lambda}{L}\mathcal{A}(\mathsf{S})\right) \mathbf{1}_{\max S_2 \ge (\widetilde{R}+A)H_\lambda} \right]}{\P^{\w^i,\z^i}(\sfS\subset\H+\Upsilon) \cdot \E^{\mathsf{w}^i,\mathsf{z}^i}[e^{-\frac{\lambda}{L}\mathcal{A}(\mathsf{S})} \mid \gamma\subset\H]},
    \end{split}
    \end{equation}
    uniformly over $w^i_2,z^i_2 \in [(2\rho\widetilde R+A)H_\lambda, (3\rho\widetilde R+A)H_\lambda]$. Here $\sfS = (S_1,S_2)$ is the cone point trajectory of $\gamma$, and we used the boundedness of irreducible pieces to deduce that $\sfS\subset\H+\Upsilon$ implies $\gamma\subset\H$.

    Now let $\mathsf{S}' = \mathsf{S} - (0,AH_\lambda)$. Then $\mathcal{A}(\mathsf{S}) = \mathcal{A}(\mathsf{S}') - (z_1^i-w_1^i)AH_\lambda$, so we can replace $\mathcal{A}(\mathsf{S})$ in the last line of \eqref{eq:max_mesh} by $\mathcal{A}(\mathsf{S'})$, as the constant factor cancels from numerator and denominator. In the numerator, we can bound $\mathcal{A}(\mathsf{S}') \ge (z_1^i-w_1^i)\min S_2'$. By Cauchy--Schwarz,
    \begin{align*}
        \E^{\mathsf{w}^i,\mathsf{z}^i}\left[\exp\left(-\frac{\lambda}{L}\mathcal{A}(\mathsf{S}')\right) \mathbf{1}_{\max S_2 \ge (\widetilde{R}+A)H_\lambda} \right] &\le \left(\E^{\w^i,\z^i}\left[\exp\left(-2H_\lambda^{-3}(z_1^i-w_1^i)\min S_2'\right)\right] \right)^{1/2}\\
        &\qquad\qquad \cdot \left(\P^{\w^i,\z^i}\left(\max S_2 \ge(\widetilde{R}+A)H_\lambda\right)\right)^{1/2}
    \end{align*}
    By Lemma \ref{lem.2DRWtail} and reflection, we have a sub-Gaussian upper tail bound on $-\min S_2'$ with variance $z_1^i-w_1^i$. By a standard Gaussian Laplace transform computation, this implies
    \begin{align*}
        \E^{\w^i,\z^i}\left[\exp\left(-2H_\lambda^{-3}(z_1^i-w_1^i)\min S_2'\right)\right] &\le \exp\left(CH_\lambda^{-6}(z_1^i-w_1^i)^2\cdot(z_1^i-w_1^i)\right) = \exp\left(C\frac{(z_1^i-w_1^i)^3}{H_\lambda^6}\right).
    \end{align*}
    Using Lemma \ref{lem.2DRWtail} again for the probability in the second to last display, we get
    \begin{equation}\label{eq:numerator3rho}
    \begin{split}
        \E^{\mathsf{w}^i,\mathsf{z}^i}\left[\exp\left(-\frac{\lambda}{L}\mathcal{A}(\mathsf{S}')\right) \mathbf{1}_{\max S_2 \ge (\widetilde{R}+A)H_\lambda} \right] &\le \exp\left(C\frac{(z_1^i-w_1^i)^3}{H_\lambda^6} - c\frac{\widetilde{R}^2H_\lambda^2}{z_1^i-w_1^i}\right)\\
        &\le \exp\left(C R^{3/2} - c(1-3\rho)\widetilde{R}^2/R^{1/2}\right),
    \end{split}
    \end{equation}
    where we used $z_1^i-w_1^i \le R^{1/2}H_\lambda^2$ in the last line. Since $R = o(\widetilde{R})$ as $L\to\infty$, the last expression is bounded above by $\exp(-c(1-3\rho)\widetilde{R}^{3/2})$.
    
    Returning to \eqref{eq:max_mesh}, we now lower bound the denominator, recalling that we replaced $\mathcal{A}(\mathsf{S})$ with $\mathcal{A}(\mathsf{S}')$. By the ballot theorem (shifting down by $\Upsilon$), the first factor is at least $c\rho^2(\widetilde{R}+A)^2/R^{1/2} \ge c\rho^2\widetilde{R}^{3/2}$. For the second factor, we require $\mathsf{S}'$ to remain within the tube $[w_1^i,z_1^i] \times [\rho \widetilde{R}H_\lambda,4\rho\widetilde{R}H_\lambda]$. This event has probability at least $1/2$ for large $L$ by Lemma \ref{lem.2DRWtail}, and on this event the area tilt is at least $\exp(-H_\lambda^{-3}4\rho\widetilde{R}H_\lambda\cdot R^{1/2}H_\lambda^2) \ge \exp(-4\rho\widetilde{R}^{3/2})$.

    Combining with \eqref{eq:numerator3rho}, we finally obtain
    \begin{align*}
        \P^{\lambda;\mathsf{w}^i,\mathsf{z}^i} \left( \max_{x\in[w^i_1,z^i_1]} \gamma(x) \ge (\widetilde R+A)H_\lambda \mid \gamma\subset\H\right) &\le \exp\left(-c(1-3\rho)\widetilde{R}^{3/2}+CR^{3/2}+4\rho\widetilde{R}^{3/2}\right).
    \end{align*}
    Taking $\rho$ small enough depending on $c$, this gives a bound of $\exp(-c\widetilde{R}^{3/2})$. Returning to \eqref{eq:max_union}, the factor of $M$ from the sums can be absorbed into the exponent by decreasing $c$. This completes the proof.
\end{proof}

\section{Ballot theorems for 2D random walk}\label{s.ballot theorem}
In this section we state and prove the ballot theorem of \cref{prop:ballot-theorem-polymer} in the more general setting of 2-dimensional random walks under an exponential moment condition for the increments. One aspect of interest is that we allow boundary conditions as high as linear in the horizontal dimension. This is much higher than the diffusive heights from earlier ballot theorems (e.g., \cite{addario2008ballot,denisov2015random}), which worked with general random walks but with only a finite number of moments. Allowing these high boundary conditions is necessary for our application in the proof of \cref{prop:polymer_onept}.

In the following, $\mathsf S$ is a general discrete random walk taking values in $\Z^2$ and indexed by $k\in\N\cup\{0\}$. We assume that the increments of $\mathsf S$ have a finite exponential moment and non-degenerate covariance matrix. To emphasize that in this section the random walk is a general random walk and not necessarily the one associated to the cone point process, we denote the probability measure by $\P_{\RW}$ throughout, where under $\P_{\RW}^\u$ and $\P_{\RW}^{\u, \v}$, $\sfS$ is a random walk started from $\u$ and a random walk bridge between $\u$ and $\v$, respectively, i.e.,
\begin{align*}
 \P_{\RW}^{\u, \v}(\cdot) = \P_{\RW}^{\u}\left(\,\cdot\mid \msf H_\v < \infty\right).
 \end{align*}

\begin{theorem}\label{t.ballot theorem for true 2D random walk}
There exist constants $\varepsilon,c>0$ such that, if $\u,\v\in \mathbb H$ are such that $|v_2-u_2|\leq \varepsilon |v_1-u_1|$, then
\begin{align*}
c\cdot \left(\frac{u_2v_2}{v_1-u_1} \wedge 1\right) \leq \P^{\u,\v}_{\RW}\left(\min_{(0,\msf H_{\v})} S_2 > 0\right) \leq C\cdot \frac{u_2v_2}{v_1-u_1}.
\end{align*}
Also, there exist $C,c>0$ such that, if $u_2, v_2 < 0$, then
\begin{align*}
\P^{\u,\v}_{\RW}\left(\min_{(0,\msf H_{\v})} S_2 > 0\right) \leq \frac{C}{v_1-u_1}\exp(-c(|u_2|+|v_2|)).
\end{align*}
\end{theorem}

To prove Theorem~\ref{t.ballot theorem for true 2D random walk}, we first reduce to the case of a 2D random walk with a fixed number of steps. Let
\begin{align*}
\tau_0 := \min\left\{k\geq 1: S_2(k) \leq 0\right\}.
\end{align*}
Next let $\P^{\u,\v}_{\RW, n}$ be such that under it, $\sfS$ is a random walk started at $u$ and conditioned on $\msf H_\v = n$. Also let $\bm \mu$ be the mean of the increment of $\sfS$.

\begin{theorem}\label{t.ballot theorem with fixed number of steps}
There exist constants $\varepsilon,c>0$ such that, if $\u,\v\in \mathbb H$ are such that $\|\frac{\v-\u}{n}-\bm\mu\| \leq \varepsilon$, then
\begin{align*}
c\cdot \left(\frac{u_2v_2}{n}\wedge 1\right) \leq \P^{\u,\v}_{\RW, n}\left(\tau_0 > n\right) \leq C\cdot \frac{u_2v_2}{n}.
\end{align*}
Also, there exist $C,c>0$ such that, if $u_2, v_2 < 0$, then
\begin{align*}
\P^{\u,\v}_{\RW}\left(\min_{(0,\msf H_{\v})} S_2 > 0\right) \leq \frac{C}{n}\exp(-c(|u_2|+|v_2|)).
\end{align*}

\end{theorem}

\subsection{Reduction to fixed number of steps}

To move from Theorem~\ref{t.ballot theorem with fixed number of steps} to Theorem~\ref{t.ballot theorem for true 2D random walk} we make use of the following simple lemma. Here and below, $\mathbb H_- := \Z^2\setminus \mathbb H = \{\z\in\Z: z_2<0\}$.

\begin{lemma}\label{l.reduce to fixed number of steps}
Let $M = (v_1-u_1)/\mu$. There exists $c$ such that for all $\rho\in(0,1)$, there exists $\varepsilon>0$ such that for all $|v_2-u_2| \leq \varepsilon(v_1-u_1)$,
\begin{align*}
\tfrac{1}{2}\min_{n\in [(1-\rho)M , (1+\rho)M]} \P^{\u,\v}_{\RW, n}(\tau_0 > n)
&\leq \P^{\u,\v}_{\RW}(\msf H_{\v} < \msf H_{\mathbb H_-})
\leq \max_{n\in [(1-\rho)M , (1+\rho)M]} \P^{\u,\v}_{\RW, n}(\tau_0 > n) + e^{-c\rho^2|v_1-u_1|}.
\end{align*}
\end{lemma}

\begin{proof}[Proof of Theorem~\ref{t.ballot theorem for true 2D random walk}]
This is an immediate consequence of Theorem~\ref{t.ballot theorem with fixed number of steps} and Lemma~\ref{l.reduce to fixed number of steps}.
\end{proof}

To prove Lemma~\ref{l.reduce to fixed number of steps}, we need the following hitting time estimate. Its proof is a fairly straightforward argument given a sharp local limit estimate from \cite{richter58} and we give it in Appendix~\ref{app.miscellaneous}.

\begin{lemma}[Hitting time estimate]\label{lem:hitting-time-est}
    There exist constants $C, K_0, c, \varepsilon > 0$ such that for any $\v \in \Z^2$ such that $v_2 \leq \varepsilon v_1$ and $\P^{\mathsf{0}}(\sH_\v < \infty) > 0$, the following holds for $K>K_0$. If $0 < v_2 \leq \sqrt{v_1}$,
    \[\P^{\mathsf{0}}_{\RW}\left(\sH_\v \not\in [\tfrac{v_1}{\mu} - K\sqrt{v_1}, \tfrac{v_1}{\mu} + K\sqrt{v_1}] \given \sH_\v < \infty\right) \leq C\exp\left(-c\min(K^2, v_1)\right)\,\]
    and if $v_2 \geq \sqrt{v_1}$,
    \begin{align*}
    \P^{\mathsf{0}}_{\RW}\left(\sH_\v \not\in [\tfrac{v_1}{\mu} - Kv_2, \tfrac{v_1}{\mu} + Kv_2] \given \sH_\v < \infty\right) \leq C\exp\left(-c\min\left(K^2\frac{v_2^2}{v_1}, v_1\right)\right)\,.
    \end{align*}
\end{lemma}

\begin{proof}[Proof of Lemma~\ref{l.reduce to fixed number of steps}]
We observe that
\begin{align}
\P^{\u, \v}_{\RW}\left(\min_{(0,\msf H_{\v})} S_2 > 0\right) 
&= \sum_n \frac{\P^{\u}_{\RW}(\min_{(0,\msf H_{\v})} S_2 > 0, \msf H_{\v} = n)}{\P^{\u}_{\RW}(\msf H_{\v} < \infty)}\nonumber\\
&= \sum_n \P^{\u, \v}_{\RW, n}(\tau_0 > n)\cdot \frac{\P^{\u}_{\RW}(\msf H_{\v} = n)}{\P^{\u}_{\RW}(\msf H_{\v} < \infty)}\nonumber\\
&= \sum_n \P^{\u, \v}_{\RW, n}(\tau_0 > n)\cdot \P^{\u}_{\RW}(\msf H_{\v} = n \mid \msf H_{\v} < \infty). \label{e.reduction to fixed steps}
\end{align}

We start with the upper bound of the lemma.  For $\rho > 0$, we break up the sum in \eqref{e.reduction to fixed steps} into three subsums: $n < (1-\rho)\frac{v_1-u_1}{\mu_1}$, $n \in [(1-\rho)\frac{v_1-u_1}{\mu_1}, (1+\rho)\frac{v_1-u_1}{\mu_1}]$, and $n> (1+\rho)\frac{v_1-u_1}{\mu_1}$. The second subsum is trivially upper bounded by
\begin{align*}
\max_{n\in [(1-\rho)\frac{v_1-u_1}{\mu_1}, (1+\rho)\frac{v_1-u_1}{\mu_1}]} \P^{\u,\v}_{\RW, n}(\tau_0 > n),
\end{align*}
while the first and third subsums are upper bounded by
\begin{align*}
\P^{\u}_{\RW}\left(\msf H_{\v} < (1-\rho)\tfrac{v_1-u_1}{\mu_1} \mid \msf H_{\v} < \infty\right) \quad\text{ and }\quad \P^{\u}_{\RW}\left(\msf H_{\v} > (1+\rho)\tfrac{v_1-u_1}{\mu_1} \mid \msf H_{\v} < \infty\right),
\end{align*}
respectively. By Lemma~\ref{lem:hitting-time-est}, these are both bounded by
\begin{align*}
\exp\left(-c\rho^2(v_1-u_1)\right).
\end{align*}

Next we turn to the lower bound claimed in the lemma. Using \eqref{e.reduction to fixed steps}, we write
\begin{align*}
\P^{\u, \v}_{\RW}(\msf H_{\v} < \msf H_{\mathbb H_-}) 
&\geq \sum_{n\in[(1-\rho)\frac{v_1-u_1}{\mu_1}, (1+\rho)\frac{v_1-u_1}{\mu_1}]} \P^{\u, \v}_{\RW, n}(\tau_0 > n)\cdot \P^{\u}_{\RW}(\msf H_{\v} = n \mid \msf H_{\v} < \infty)\\
&\geq \min_{n\in[(1-\rho)\frac{v_1-u_1}{\mu_1}, (1+\rho)\frac{v_1-u_1}{\mu_1}]} \P^{\u, \v}_{\RW, n}(\tau_0 > n)\\
&\qquad\times \P^{\u}_{\RW}(\msf H_{\v} \in [(1-\rho)\tfrac{v_1-u_1}{\mu_1}, (1+\rho)\tfrac{v_1-u_1}{\mu_1}] \mid \msf H_{\v} < \infty).
\end{align*}
The probability in the final line is lower bounded by $1-\exp(-c\rho^2(v_1-u_1))$ by Lemma~\ref{lem:hitting-time-est}. This is lower bounded by $\frac{1}{2}$, which completes the proof.
\end{proof}

In the remainder of this section, we focus on the case of a fixed number of steps, i.e., Theorem~\ref{t.ballot theorem with fixed number of steps}. We first address the case  $\u, \v \in \mathbb H$, and turn to the case that both lie below the $x$-axis in Section~\ref{s.ballot with negative endpoints}.

\subsection{Preliminary tools}
We start by collecting some tools and estimates that will be used a number of times in the main arguments. As most of the proofs are standard, we will defer them to Appendix~\ref{app.miscellaneous}.

\subsubsection{Tools for 2D random walks}
Let $\tilde \P^{\u}_{\RW}$ be the law of $\P^{\u}_{\RW}$ under the exponential tilt such that the drift of the $i$\th component is $(v_i-u_i)/n$ for $i\in\{1,2\}$, i.e.,
\begin{align}\label{e.tilt definition}
\frac{\mathrm d\tilde \P^{\u}_{\RW}}{\mathrm d\P^{\u}_{\RW}}(\sfS(1), \ldots, \sfS(n)) \propto e^{\langle \bm\theta^*, \sfS(n)\rangle},
\end{align}
where $\bm \theta^* = \bm \theta^*(\u, \v, n)$ is the unique element of $\R^2$ such that, for $i\in\{1,2\}$, 
\begin{equation}\label{e.theta^* definition}
\frac{\E^{\bm 0}_{\RW}[S_i(1)e^{\theta_1^* S_1(1) + \theta_2^* S_2(1)}]}{\E^{\bm 0}_{\RW}[e^{\theta_1^* S_1(1) + \theta_2^* S_2(1)}]} = \frac{v_i-u_i}{n}.
\end{equation} 
Note that $\tilde\E^{\u}_{\RW}[\sfS(n)] = \v$. We emphasize that the measure $\tilde\P^\u_{\RW}$ still depends on $\v$ through the drift, though hidden from the notation. The measure is useful due to the following simple fact:

\begin{lemma}\label{l.equivalence of bridge laws}
It holds that $\P^{\u,\v}_{\RW, n} = \tilde\P^{\u,\v}_{\RW, n}$.
\end{lemma}

\begin{proof}
This follows immediately from the definitions. Indeed, for any event $\msf A$, 
\begin{align*}
\tilde\P^{\u,\v}_{\RW, n}(A) = \frac{\E^{\u}_{\RW}[\one_{\msf A} e^{\langle \bm \theta^*, \sfS(n)\rangle} \mid \sfS(n) = \v]}{\E^{\u}_{\RW}[e^{\langle \bm \theta^*, \sfS(n)\rangle} \mid \sfS(n) = \v]} = \P^{\u,\v}_{\RW, n}(\msf A)
\end{align*}
as the exponential term is a constant under the conditioning and thus cancels.
\end{proof}

We will need a local limit theorem at zero which is uniform over the tilts we have just introduced. As this is not immediate from standard local limit results from the literature, but as the proof is also fairly straightforward, we give it in Appendix~\ref{app.miscellaneous}.

\begin{lemma}[Uniform local limit estimate]\label{l.ratio of local probabilities}
Suppose $\msf X$ is a $\Z^d$-valued random variable such that $\mrm{span}\{\bm a-\bm b : \bm a, \bm b\in \mrm{Supp}(X)\} = \Z^d$ and the smallest eigenvalue $\sigma_{\min}$ of $\Sigma = \E[\msf X^T\msf X]$ is strictly positive. Let $M>0$ and $\bm\mu = \E[\msf X]$. Then there exist $c,\varepsilon>0$ such that for all $\u, \v, \w\in\Z^d$ and $n\in\N$ such that $\|\frac{\v-\u}{n}-\bm\mu\|_2 \leq \varepsilon$ and $\|\w\|_2 \leq Mn^{1/2}$, 
\begin{align*}
\tilde\P^{\u}_{\RW}\left( \sfS(n) = \v+\w \right) \in [cn^{-d/2},c^{-1}n^{-d/2}].
\end{align*}
Further, for any $\y,\z\in\Z^d$ (with $\tilde \P$ still defined as above with respect to $\u,\v$),
\begin{align*}
\tilde\P^{\y}_{\RW}\left( \sfS(n) = \z \right) \leq c^{-1}n^{-d/2}.
\end{align*}
\end{lemma}

Next we state a quantitative approximation of a random walk by Brownian motion. In particular, it makes explicit the dependence of the quality of the approximation on certain statistics of the law of the random walk; thus in our application to laws tilted as in \eqref{e.tilt definition}, we will be able to ensure a uniform approximation by controlling these quantities under the tilt.

\begin{lemma}[Multidimensional strong approximation by Brownian motion, {\cite[Lemma 17]{denisov2015random}}]\label{l.strong approximation}
If $\sX$ is a 2-dimensional random vector with $\E[\|\sX\|_2^{2+\delta}] < \infty$ for some $\delta \in (0, 1)$, then one can define a random walk with the same distribution as $\sfS(n)$ and a Brownian motion $\msf B(t)$ on the same probability space such that, for any $\gamma$ satisfying $0 < \gamma < \frac{\delta}{2(2+\delta)}$, and with $\sfS$ extended by linear interpolation to all of $[0,n]$,
\begin{align*}
\P^{\bm 0}_{\RW}\left(\sup_{u\leq n}|\sfS(u) - \msf B(u)| \geq n^{1/2-\gamma}\right) \leq C n^{2\gamma + \gamma \delta - \delta/2}.
\end{align*}
Here, $C$ is a constant that depends on $\gamma$ and the law of $\sX$, the latter only through $\E[\|\sX\|_2^\gamma]$ and $\sigma_{\max}/\sigma_{\min}$ (these being the largest and smallest eigenvalues of the covariance matrix of $\sX$).
\end{lemma}

\begin{proof}
The statement is precisely that of \cite[Lemma 17]{denisov2015random} except for making explicit the dependencies of $C$ (and extending $\sfS$ by linear interpolation rather than taking the floor of the argument $u$). The claimed explicit dependencies follow from the explicitly stated dependencies in \cite[Theorem 4]{gotze2010rates}, which is the same result used in the proof of \cite[Lemma 17]{denisov2015random}.
\end{proof}

We will also need a simple sub-Gaussian fluctuation bound on a 2D random walk bridge. Its proof is a simple consequence of standard tools, and so we defer its proof to Appendix~\ref{app.miscellaneous}.

\begin{lemma}\label{l.random walk bridge maximum fluctuation}
There exist $\varepsilon, c, C>0$ such that for $q=1$ and $2$; all $n\in\N$; $\u,\v\in\Z^2$ such that $\|\frac{\v-\u}{n}-\bm\mu\|\leq \varepsilon$; and $M>0$,
\begin{align*}
\P^{\u, \v}_{\RW, n}\left(\max_{k\in\intint{0,n}} | S_q(k) - u_q-k\left(\tfrac{v_q-u_q}{n}\right)| \geq Mn^{1/2}\right) \leq C\exp(-c\min(M^2,M\sqrt{n})).
\end{align*}
\end{lemma}

\subsubsection{Tools for 1D random walks}
We will also need a few tools for one-dimensional random walks, which will be applied to a single marginal of the two-dimensional random walks we consider in Theorem~\ref{t.ballot theorem with fixed number of steps}. The next lemma states a natural stochastic monotonicity of tilted random walks with respect to the tilt (equivalently, the induced drift).

\begin{lemma}[Stochastic monotonicity with respect to drift]\label{l.drift monotonicity}
Let $S$ be a 1-dimensional random walk with i.i.d.\ increments with a finite exponential moment. Let $\theta^{\shortuparrow} > \theta^{\shortdownarrow}$ and let $S^{\shortuparrow}$ and $S^{\shortdownarrow}$ be the random walks obtained from $S$ by performing an exponential tilt such that $S^*$ has drift $\theta^*$ for each $*\in\{\shortdownarrow,\shortuparrow\}$. Then it is possible to couple $S^{\shortuparrow}$ and $S^{\shortdownarrow}$ such that, for all $k\in\N$,
\begin{align*}
S^{\shortuparrow}(k)\geq S^{\shortdownarrow}(k).
\end{align*}
\end{lemma}

\begin{proof}
Let $\mu^{\shortuparrow}$ and $\mu^{\shortdownarrow}$ be the law of the increments of $S^{\shortuparrow}$ and $S^{\shortdownarrow}$, respectively. It is sufficient to show that $\mu^{\shortuparrow}$ stochastically dominates $\mu^{\shortdownarrow}$, as then one can couple the i.i.d. increments $X^{\shortuparrow}_i$ and $X^{\shortdownarrow}_i$ in the standard way, i.e., by setting $X^*_i = F_{\mu^*}^{-1}(U_i)$ for $*\in\{\shortdownarrow, \shortuparrow\}$, where $F_{\mu^*}^{-1}$ is the generalized inverse of the CDF $F_{\mu^*}$ of $\mu^*$ and $U_i$ are i.i.d. uniform random variables. 

Now, we know that
\begin{align*}
\frac{\diff \mu^{\shortuparrow}}{\diff \mu^{\shortdownarrow}}(x) \propto e^{(\theta^{\shortuparrow} - \theta^{\shortdownarrow})x}.
\end{align*}
To show the desired stochastic domination, we have to show that $F_{\mu^\shortuparrow}(x) \leq F_{\mu^\shortdownarrow}(x)$ for all $x\in\R$, i.e., $\P\left(X^{\shortuparrow} \leq x\right) \leq \P\left(X^{\shortdownarrow} \leq x\right)$. We can rewrite this as
\begin{align*}
\frac{\E\left[e^{(\theta^{\shortuparrow} - \theta^{\shortdownarrow})X^{\shortdownarrow}}\one_{X^{\shortdownarrow} \leq x}\right]}{\E\left[e^{(\theta^{\shortuparrow} - \theta^{\shortdownarrow})X^{\shortdownarrow}}\right]} \leq \P\left(X^{\shortdownarrow} \leq x\right).
\end{align*}
Observe that $e^{(\theta^{\shortuparrow} - \theta^{\shortdownarrow})X^{\shortdownarrow}}$ is an increasing function of $X^{\shortdownarrow}$ while $\one_{X^{\shortdownarrow} \leq x}$ is a decreasing function of the same. So the previous display is an immediate consequence of the Harris inequality.
\end{proof}

Finally, we will need a bound on the probability a mean zero one-dimensional random walk hits a line. As its proof is a fairly standard use of exponential martingales we also defer it to Appendix~\ref{app.miscellaneous}.

\begin{lemma}\label{l.probability random walk hits line}
Let $S$ be a 1-dimensional random walk with zero drift under $\P$. There exist $c, C, \rho_0>0$ such that the following holds. Let $\tilde \P$ denote the measure obtained by tilting $X_i$ by $\exp(\theta^*X_i)/\E[\exp(\theta^*X_i)]$ for each $i$ for some $\theta^*\in\R$, and let the resulting drift of $S$ be $\rho >0$. There exists $\tilde\theta$ such that, if $\rho < \rho_0$,  then, for $u\geq 0$, 
\begin{align*}
\tilde \P^u\left(S(j) \geq 0, j= 1, 2, \ldots\right) \in \Bigl[1-\exp\left(-\tilde\theta u\right), 1-\exp\left(-\tilde\theta(u+C)\right)\Bigr]
\end{align*}
Further, $\tilde\theta\in [c\rho, c^{-1}\rho]$. The same holds with $\tilde \P^u$ and $S$ replaced by $\tilde\P^{\u}_{\RW}$ and $S_2$ respectively, if $S$ has a non-singular covariance matrix.
\end{lemma}

\begin{corollary}\label{c.upper bound on hitting zero probability}
   Adopt notation as in Lemma~\ref{l.probability random walk hits line} and $\tau_0 = \min\{k\geq 1: S(k) \leq 0\}$, and let $\rho = (v-u)/n$. Then there exists $C$ and $\varepsilon>0$ such that, for $v>u$, $|v-u|\leq \varepsilon n$, $m = \min(n^2/(v-u)^2, \frac{1}{2}n)$, and $k=1, \ldots, m$,
   \begin{align*}
   \tilde\P^{u}\left(S(j) \geq 0, j=1, \ldots, k\right) \leq Cuk^{-1/2}.
   \end{align*}
   The same holds with $\tilde \P^u$ and $S$ replaced by $\tilde\P^{\u}_{\RW}$ and $S_2$ respectively, if $S$ has a non-singular covariance matrix.
\end{corollary}

The value $m$ above is a critical scale which essentially determines the occurrence of $\{\tau_0 = \infty\}$, i.e., if the random walk remains positive up till time $m$, it has a uniformly positive probability of remaining positive for the rest of the infinite horizon. The expression for $m$ can be seen by balancing the effects of drift and diffusivity. This critical scale will play a central in the proofs of both the upper and lower bounds of Theorem~\ref{t.ballot theorem with fixed number of steps}.

\begin{proof}[Proof of Corollary~\ref{c.upper bound on hitting zero probability}]
We may assume that $v \geq 2u$. Indeed, if not, we can raise $v$ to be $2u$ and this only increase the probability we are considering, by Lemma~\ref{l.drift monotonicity}. Now, by the FKG inequality, we may write
\begin{align*}
\tilde\P^u(\tau_0 = \infty)
&\geq \tilde\P^u(\tau_0 \geq k, S(k)\geq k^{1/2}, S(k+j) \geq 0, j=1,2, \ldots)\\
&\geq \tilde\P^u(\tau_0 \geq k) \cdot \tilde \P^u(S(k)\geq k^{1/2}, S(k+j) \geq 0, j=1,2, \ldots).
\end{align*}
The second factor may be lower bounded by
\begin{align*}
\sum_{\ell=k^{1/2}}^{2k^{1/2}}\tilde \P^u(S(k) = \ell)\cdot \tilde\P^{\ell}(\tau_0 = \infty) \geq \tilde \P^u(S(k) \in [k^{1/2}, 2k^{1/2}])\cdot \min_{j\in[k^{1/2}, 2k^{1/2}]} \tilde \P^j(\tau_0 =\infty).
\end{align*}
Note that $k(v-u)/n \leq k^{1/2}$ since $k\leq m = \min(n^2/(v-u)^2,\frac{1}{2}n)$. So by the local limit theorem estimate Lemma~\ref{l.ratio of local probabilities}, the first factor is lower bounded by an absolute constant.  Next let $\varepsilon>0$ be small enough that $\rho < \rho_0$, which is possible by Lemma~\ref{l.tilt bound}. Then by Lemma~\ref{l.probability random walk hits line}, $\tilde \P^j(\tau_0 =\infty) \geq 1-\exp(-cj(v-u)/n) \geq cj(v-u)/n$ for all $j\leq m^{1/2}$, as then $j(v-u)/n \leq m^{1/2}(v-u)/n \leq 1$. Thus we see that the second factor in the previous display is lower bounded by $ck^{1/2}(v-u)/n$. Overall we have shown that
\begin{align*}
c\frac{k^{1/2}(v-u)}{n}\cdot \tilde\P^u(\tau_0 \geq k) \leq \tilde\P^u(\tau_0 = \infty).
\end{align*}
Since the right-hand side is at most $Cuv/n$ by Lemma~\ref{l.probability random walk hits line} again and $v\geq 2u$, the proof is complete in the one-dimensional case. The two-dimensional case follows in the same way. 
\end{proof}

\subsection{Upper bound}

In this section we establish the upper bound half of Theorem~\ref{t.ballot theorem with fixed number of steps}. It is a quick consequence of decomposing at the midpoint and the uniform local limit theorem Lemma~\ref{l.ratio of local probabilities}, along with Lemma~\ref{l.probability random walk hits line} on the probability a random walk hits a line of given slope. 

The following lemma is the first step, allowing us to handle the event of landing at the given endpoint of $\v$. The argument presented below is essentially that of \cite{denisov2015random}.

\begin{lemma}[{\cite[Lemma 27]{denisov2015random}}]\label{l.simple ballot bound}
There exist $C$ and $\varepsilon>0$ such that for all $\u, \v \in \Z^2$ with $u_2,v_2 >0$ and $\|\frac{\v-\u}{n}-\bm\mu\| \leq \varepsilon$, 
\begin{align*}
\tilde\P^{\u}_{\RW}(\sfS(n) = \v, \tau_0 > n) \leq C n^{-1} \tilde\P^{\u}_{\RW}(\tau_0 > \tfrac{1}{2}n).
\end{align*}
\end{lemma}

\begin{proof}
By the uniform local limit theorem Lemma~\ref{l.ratio of local probabilities}, there exists $C>0$ such that for all $\v, \z\in \Z^2$ and $n\in\N$, 
\begin{align*}
\tilde\P^{\z}_{\RW}(\sfS(n) = \v) \leq Cn^{-1}.
\end{align*}
Now, by decomposing based on the value at $n/2$, we see that
\begin{align*}
\tilde\P^{\u}_{\RW}(\sfS(n) = \v, \tau_0 > n) &= \sum_{\z \in \Z^2: z_2 > 0} \tilde\P^{\u}_{\RW}(\sfS(n/2) = \z, \sfS(n) = \v, \tau_0 > n)\\
&= \sum_{\z \in \Z^2: z_2 > 0} \tilde\P^{\u}_{\RW}(\sfS(n/2) = \z, \tau_0 > \tfrac{1}{2}n)\cdot \tilde\P^{\z}_{\RW}(\sfS(n/2) = \v, \tau_0 > \tfrac{1}{2}n)\\
&\leq Cn^{-1}\sum_{\z \in \Z^2: z_2 > 0} \tilde\P^{\u}_{\RW}(\sfS(n/2) = \z, \tau_0 > \tfrac{1}{2}n) \leq Cn^{-1}\cdot \P^{\u}_{\RW}(\tau_0 > \tfrac{1}{2}n). \qedhere
\end{align*}
\end{proof}

\begin{lemma}\label{l.simple ballot upper bound via line}
There exist $C$ and $\varepsilon>0$ such that, for all $n\in\N$, and $u_2,v_2\in\N$ such that $\|\frac{\v-\u}{n}-\bm\mu\| \leq \varepsilon$ and $u_2,v_2 \geq C$,
\begin{align*}
\tilde \P^{\u}_{\RW}(\tau_0 > n) \leq Cn^{-1}u_2\max(v_2-u_2, \sqrt{n}).
\end{align*}
\end{lemma}

\begin{proof}
Observe that the probability is of an event that only involves the marginal process $S_2$, which is a one-dimensional random walk. Then we are done by Corollary~\ref{c.upper bound on hitting zero probability}.
\end{proof}

\begin{proof}[Proof of Theorem~\ref{t.ballot theorem with fixed number of steps}, upper bound, $\u,\v\in\mathbb H$]
We may assume without loss of generality that $u_2 \leq v_2$. By Lemma~\ref{l.equivalence of bridge laws},
\begin{align}\label{e.upper bound breakup}
\P^{\u,\v}_{\RW, n}\left(\tau_0 > n\right)
&= \tilde \P^{\u,\v}_{\RW, n}\left(\tau_0 > n\right)
= \frac{\tilde \P^{\u}_{\RW}\left(\msf S(n) = \v, \tau_0 > n\right)}{\tilde \P^{\u}_{\RW}\left(\msf S(n) = \v\right)}.
\end{align}
Using Lemmas~\ref{l.simple ballot bound} and \ref{l.simple ballot upper bound via line}, the numerator is upper bounded by $Cn^{-2}u_2\max(v_2, \sqrt{n})$. By Lemma~\ref{l.ratio of local probabilities}, the denominator is lower bounded by $cn^{-1}$. This completes the proof in the case that $v_2\geq n^{1/2}$.

Now we turn to the case that $u_2 \leq v_2 \leq n^{1/2}$. We start by noting that \eqref{e.upper bound breakup} and Lemma~\ref{l.equivalence of bridge laws} implies that, for general $\w,\z$,
\begin{align}\label{e.weak ballot upper bound}
 \tilde\P^{\w,\z}_{\RW, n}\left(\tau_0 > n\right) \leq Cn^{-1}\min(w_2,z_2)\cdot\max(w_2,z_2,n^{1/2}).
 \end{align} 

Next, we return to \eqref{e.upper bound breakup}. The denominator is still lower bounded by $cn^{-1}$. Now we bound the numerator. We write
\begin{align*}
\tilde\P^{\u}_{\RW}\left(\msf S(n) = \v, \tau_0 > n\right)
&= \sum_{\z\in\Z:0 < z_2 < n^{2/3}}\tilde\P^{\u}_{\RW}\left(\msf S(\tfrac{1}{2}n) = \z, \msf S(n) = \v, \tau_0 > n\right) + \tilde\P^{\u}_{\RW}\left(S_2(\tfrac{1}{2}n) \geq n^{2/3}\right).
\end{align*}
The second term is upper bounded by $\exp(-cn^{1/3})$ by a Chernoff bound and may be ignored. We turn to bounding the first term. Using \eqref{e.weak ballot upper bound} and a local limit theorem from \cite{richter58} (see Lemma~\ref{lem:2D-local-lim-theorem-Ric}) in the last line,
\begin{align*}
\MoveEqLeft
\sum_{\z\in\Z:0 < z_2 < n^{2/3}}\tilde\P^{\u}_{\RW}\left(\msf S(\tfrac{1}{2}n) = \z, \msf S(n) = \v, \tau_0 > n\right)\\
&= \sum_{\z\in\Z: 0 < z_2 < n^{2/3}}\tilde\P^{\u}_{\RW}\left(\msf S(\tfrac{1}{2}n) = \z, \tau_0 > \tfrac{1}{2}n\right)\cdot\tilde\P^{\z}_{\RW}\left(\msf S(\tfrac{1}{2}n) = \v, \tau_0 > \tfrac{1}{2}n\right)\\
&= \sum_{\z\in\Z: 0 < z_2 < n^{2/3}}\tilde\P^{\u,\z}_{\RW,\frac{1}{2}n}\left(\tau_0 > \tfrac{1}{2}n\right)\cdot \tilde\P^{\u}\left(\msf S(\tfrac{1}{2}n) = \z\right)\cdot\tilde\P^{\z}_{\RW}\left(\msf S(\tfrac{1}{2}n) = \v, \tau_0 > \tfrac{1}{2}n\right)\\
&\leq Cn^{-4}\sum_{\z\in\Z: 0 < z_2 < n^{2/3}}\min(u_2,z_2)\cdot\max(z_2,n^{1/2})\cdot \min(z_2,v_2)\cdot\max(z_2,n^{1/2}) e^{-c\|z\|^2/n}.
\end{align*}
where we dropped $u_2, v_2$ from the maximums since $u_2, v_2 \leq n^{1/2}$. Next using $\min(u_2, z_2)\leq u_2$ and $\min(z_2,v_2)\leq v_2$, we write the last display as
\begin{align*}
Cn^{-4}\cdot u_2v_2\sum_{\z\in\Z: 0 < z_2 < n^{2/3}} \max(z_2^2,n)\cdot e^{-c\|z\|^2/n}.
\end{align*}
The summand factorizes over $z_1$ and $z_2$, and the sum over $z_1$ is a constant. It is easy to see that the remaining sum over $z_2$ contributes $Cn^{2}$: the portion corresponding to $0<z_2<n^{1/2}$ gives $Cn^{3/2}$ and the remaining portion gives $Cn^2$. This completes the proof.
\end{proof}

\subsection{Lower bound}

Next we turn to the lower bound half of Theorem~\ref{t.ballot theorem with fixed number of steps}. This is much more delicate than the upper bound, and we elaborate on this slightly just ahead. Throughout this section we work in the case that $\u,\v\in\mathbb H$ without explicit mention.

\begin{proposition}\label{p.lower bound of ballot theorem with condition}
There exist $c, \varepsilon>0$ such that, if $\|\frac{\v-\u}{n}-\bm\mu\| \leq \varepsilon$ and $|v_2 - u_2|\geq 2n^{1/2}$,
\begin{align*}
\tilde\P^{\u}_{\RW}\bigl(\sfS(n) = \v, \tau_0 > n\bigr) \geq c \min(n^{-2} u_2v_2, n^{-1}).
\end{align*}
\end{proposition}

In fact, this result quickly implies the same estimate without the assumptions $|v_2 - u_2| \geq 2n^{1/2}$ and $v_2 > 2n^{1/2}$:

\begin{corollary}\label{c.lower bound of ballot theorem}
There exist $c, \varepsilon>0$ such that, if $\|\frac{\v-\u}{n}-\bm\mu\| \leq \varepsilon$,
\begin{align*}
\tilde\P^{\u}_{\RW}(\sfS(n) = \v, \tau_0 > n) \geq c \min(n^{-2} u_2v_2, n^{-1}).
\end{align*}
\end{corollary}

\begin{proof}
We may assume without loss of generality that $v_2 \geq u_2$, and further that $v_2 -u_2 < 2n^{1/2}$. Then we write
\begin{align*}
\tilde\P^{\u}_{\RW}(\sfS(n) = \v, \tau_0 > n) &= \sum_{\z \in \Z^2 : z_2 >0} \tilde{\P}^{\u}_{\RW}\left(\sfS(\tfrac{1}{2}n) = \z \,,\, \tau_0 > \tfrac{1}{2}n\right) \cdot \tilde{\P}^{\z}_{\RW}\left(\sfS(\tfrac{1}{2}n) = \v, \tau_0 > \tfrac{1}{2}n \right).
\end{align*}
Let $A = \u+\frac{1}{2}(\v-\u) +  [2n^{1/2}, 3n^{1/2}]^2$ and let $\sfS^{\mrm{rev}}(k) = \sfS(n-k)$ for $k=1, \ldots, n$. Then,
\begin{align*}
\tilde\P^{\u}_{\RW}(\sfS(n) = \v, \tau_0 > n)
&\geq \sum_{\z \in A} \tilde{\P}^{\u}_{\RW}\left(\sfS(\tfrac{1}{2}n) = \z \,,\, \tau_0 > \tfrac{1}{2}n\right) \cdot \tilde{\P}^{\z}_{\RW}\left(\sfS(\tfrac{1}{2}n) = \v, \tau_0 > \tfrac{1}{2}n \right)\\
&= \sum_{\z \in A} \tilde{\P}^{\u}_{\RW}\left(\sfS(\tfrac{1}{2}n) = \z \,,\, \tau_0 > \tfrac{1}{2}n\right) \cdot \tilde{\P}^{\v}_{\RW}\left(\sfS^{\mrm{rev}}(\tfrac{1}{2}n) = \z, \tau_0 > \tfrac{1}{2}n \right)\\
&= \sum_{\z \in A} \tilde{\P}^{\u,\z}_{\RW}\left(\tau_0 > \tfrac{1}{2}n\right) \tilde\P^{\u}_{\RW}\left(\sfS(\tfrac{1}{2}n) = \z\right)  \tilde{\P}^{\v,\z}_{\RW}\left(\tau_0 > \tfrac{1}{2}n \right)\tilde\P^{\v}_{\RW}\left(\sfS^{\mrm{rev}}(\tfrac{1}{2}n) = \z\right).
\end{align*}
By Proposition~\ref{p.lower bound of ballot theorem with condition} and since $|z_2-u_2|\geq 2n^{1/2}$, $|z_2-v_2| \geq 2n^{1/2}$, and $z_2 > 2n^{1/2}$, the first and third factors in the summand are lower bounded by $cn^{-1/2}u_2$ and $cn^{-1/2}v_2$, respectively.  The second and fourth are lower bounded by $cn^{-1}$ by Lemma~\ref{l.ratio of local probabilities}. Since there are $n$ terms in the sum, we obtain an overall lower bound of $cn^{-2}u_2v_2$, as required.
\end{proof}

\begin{proof}[Proof of Theorem~\ref{t.ballot theorem with fixed number of steps}, lower bound, $\u,\v\in\mathbb H$]
The lower bound is an immediate consequence of Corollary~\ref{c.lower bound of ballot theorem} and the upper bound in the local limit theorem estimate Lemma~\ref{l.ratio of local probabilities}.
\end{proof}

The idea of the proof of Proposition~\ref{p.lower bound of ballot theorem with condition} is to identify a critical scale, which we will denote $m$, which essentially determines the occurrence of the random walk staying positive as in the discussion immediately after Corollary~\ref{c.upper bound on hitting zero probability}. A number of ingredients of the proof already appeared in \cite{RWAT}, but here are made more difficult by the lack of stochastic monotonicity (as a function of the boundary data) of the random walk bridge laws.

\begin{proof}[Proof of Proposition~\ref{p.lower bound of ballot theorem with condition}]
We assume without loss of generality that $v_2 \geq u_2$. Let 
\begin{equation}\label{e.m definition}
m = \frac{n^2}{(v_2-u_2)^2},
\end{equation}
which is at most $\frac{1}{4}n$ by the assumption that $|v_2-u_2| \geq 2n^{1/2}$.
Let $\tilde \sfS(k) = \sfS(k) - k(\v-\u)/n$ (which is a mean zero random walk) so that
\begin{align*}
\tilde\P^{\u}_{\RW}(\sfS(n) = \v, \tau_0 > n) = \tilde\P^{\u}_{\RW}(\tilde \sfS(n) = \u, \tau_0 > n).
\end{align*}
We will adopt the convention that $\tilde\P^{\x}_{\RW}(\tilde \sfS\in \cdot)$ is the probability measure under which $\tilde \sfS$ starts at $\x$ (rather than $\sfS$); this will make it so that the Markov property of $\tilde \sfS$ can be written as, for example, $\tilde\P^{\x}_{\RW}(\tilde \sfS\in \cdot) = \tilde\E^{\x}_{\RW}[ \tilde \P^{\tilde \sfS(m)}_{\RW}(\tilde \sfS\in \cdot \mid \tilde \sfS(m)]$.

With the notational conventions established, we start the proof by writing 
\begin{align*}
\MoveEqLeft[1]
\tilde\P^{\u}_{\RW}(\tilde \sfS(n) = \u, \tau_0 > n)\\
&= \sum_{\z \in \Z^2 : z_2 + \frac{m}{n}(v_2-u_2) >0} \tilde{\P}^{\u}_{\RW}(\tilde \sfS(m) = \z \,,\, \tau_0 >m)\\
&\hspace{3.5cm} \times \tilde{\P}^{\z}_{\RW}\left(\tilde \sfS(n-m) = \u, \tilde S_2(k) \geq -\tfrac{(m+k)}{n}(v_2-u_2), k\in\intint{1,n-m}\right).
\end{align*}
For a $K>0$ to be fixed, let 
\begin{equation}\label{e.A definition}
A = \u + [Km^{1/2}, 2Km^{1/2}]^2; 
\end{equation}
this will be a set that $\tilde \sfS(m)$ lies in with good uniformly positive probability, and a subset of the sum over $\z$ in the previous display. Then clearly we have
\begin{align}
\MoveEqLeft[0]
\tilde\P^{\u}_{\RW}(\tilde \sfS(n) = \u, \tau_0 > n)\nonumber\\
&\geq \sum_{\z \in A} \tilde{\P}^{\u}_{\RW}(\tilde \sfS(m) = \z \,,\, \tau_0 >m) \cdot \tilde{\P}^{\z}_{\RW}\left(\tilde \sfS(n-m) = \u, \tilde S_2(k) \geq -\tfrac{(m+k)}{n}(v_2-u_2), k\in\intint{1,n-m}\right)\nonumber\\
&\geq \tilde{\P}^{\u}_{\RW}(\tilde \sfS(m) \in A \,,\, \tau_0 >m) \cdot\min_{\x\in A}\tilde{\P}^{\x}_{\RW}\left(\tilde \sfS(n-m) = \u, \tilde S_2(k) \geq -\tfrac{(m+k)}{n}(v_2-u_2), k\in\intint{1,n-m}\right). \label{e.lower bound breakup}
\end{align}
We will show that, for an appropriate choice of $K$, the first factor is lower bounded by $c\cdot ((u_2v_2/n)\wedge 1)$ and the second factor is lower bounded by $cn^{-1}$ for a constant $c>0$ depending on only $M$, which would complete the proof.

We will establish the estimate on the first factor of \eqref{e.lower bound breakup} in Lemma~\ref{l.two-dimensional reach diffusive set and stay above zero} ahead. Here we address the second factor by analysing the probability being minimized.
Let $J := \log_2(\frac{1}{8}n^{1/2}x_2^{-1}+1)$.  We claim that 
\begin{align}
\MoveEqLeft[1]
\left\{\tilde \sfS(n-m) = \u, \tilde S_2(k) \geq -\tfrac{(m+k)}{n}(v_2-u_2), k\in\intint{1,n-m}\right\}\nonumber\\
%
%
&\supseteq \bigcap_{j=0}^{J-1}\left\{\max_{k=2^{j}x_2^2, \ldots, 2^{j+1}x_2^2-1}\left\|\tilde \sfS(k) - \tilde \sfS(2^jx_2^2-1)\right\|_{\infty} \leq x_22^{3j/4}\right\}\label{e.event inclusion 1}\\
&\quad\cap\left\{\max_{k=2^{J}x_2^2, \ldots, n-m}\left\|\tilde \sfS(k) - \tilde \sfS(2^{J}x_2^2-1)\right\|_{\infty} \leq Kn^{1/2}\right\} \cap \left\{\tilde \sfS(n-m) = \u\right\}\label{e.event inclusion 2}
\end{align}
(note that $2^Jx_2^2 \leq n/4$ while $n-m \geq 3n/4$ by our definitions of $J$ and $m$). We assume $K\geq M$ (recall $\|\w\|_2 \leq M$) so that the intersection of the events in \eqref{e.event inclusion 2} is not empty.
 
Indeed, on the event on the right-hand side, for $j\in\intint{1,J-1}$ and $k\in\intint{(2^j-1)x_2^2, \ldots, 2^{j+1}x_2^2}$,
\begin{align*}
\tilde S_2(k) \geq x_2-\sum_{i=1}^{j} \max_{\ell=(2^{i}-1)x_2^2, \ldots, 2^{i+1}x_2^2}\left|\tilde S_2(\ell) - \tilde S_2(2^i-1)\right| \geq x_2- x_2\sum_{i=1}^j 2^{3i/4} \geq -(C_1 2^{3j/4}-1)x_2,
\end{align*}
while 
$$\frac{(m+k)}{n} (v_2-u_2) \geq \frac{(2^j-1)x_2^2}{n}(v_2-u_2) \geq (2^j-1)Kx_2$$
as, for $\x\in A$, 
$$x_2 \geq Km^{1/2} =  K\tfrac{n}{v_2-u_2}$$
since $m = n^2/(v_2-u_2)^2$ from \eqref{e.m definition}. By a similar calculation, for $q=1,2,$ on \eqref{e.event inclusion 1},
\begin{align}
\tilde S_q(2^Jx_2^2) -\x \in \left[-C_12^{3J/4}x_2, C_12^{3J/4}x_2\right] &\subseteq \left[-C_1n^{3/8}x_2^{1/4}, C_1n^{3/8}x_2^{1/4}\right] \subseteq \left[-C_1Kn^{1/2}, C_1Kn^{1/2}\right],\label{e.locations of RW at intermediate location in lower bound}
\end{align}
the inclusion due to the fact that $x_2\leq 2Km^{1/2} \leq Kn^{1/2}$. From this it is easy to see that $\{\tilde S_2(k) > -(m+k)(v_2-u_2)/n, k\in\intint{2^Jx_2^2, n-m}\}$ holds on the first event in \eqref{e.event inclusion 2}. So, setting $K$ large enough yields that, indeed, on the event in \eqref{e.event inclusion 1} and \eqref{e.event inclusion 2}, $\tilde S_2(k) > -(m+k)(v_2-u_2)/n, k\in\intint{1,n-m}$ holds.

It remains to lower bound the probability of the intersection of the events in \eqref{e.event inclusion 1} and \eqref{e.event inclusion 2}. Let us call the whole event $\msf E$, let $\msf E_j$ be the $j$th event in the intersection in \eqref{e.event inclusion 1}, and $\msf F_K$ be the first event in \eqref{e.event inclusion 2}, so that
\begin{align*}
\msf E = \bigcap_{j=1}^{J-1} \msf E_j \cap \msf F_K\cap \left\{\tilde \sfS(n-m) = \u\right\}.
\end{align*}

Recall that in the second factor in \eqref{e.lower bound breakup}, $\tilde \sfS$ is a mean-zero random walk started at $\x$. Recall also that under $\tilde \P^{\tilde \sfS(2^Jx_2^2)}_{\RW}(\tilde \sfS(\cdot) \in \cdot)$ and $\tilde \P^{\y}_{\RW}(\tilde \sfS(\cdot) \in \cdot)$, $\tilde \sfS$ starts at $\tilde \sfS(2^Jx_2^2)$ and $\y$, respectively (instead of $\sfS$ starting at those points).  Recalling \eqref{e.locations of RW at intermediate location in lower bound}, using the Markov property to condition on $\tilde \sfS(2^{J}x_2^2)$, and then applying a trivial bound and the tower property, yields
\begin{align}
\tilde\P^{\x}_{\RW}\left(\msf E\right)
&= \tilde\E^{\x}_{\RW}\Bigg[\tilde\P^{\x}_{\RW}\biggl(\bigcap_{j=1}^{J-1} \msf E_j \midd \tilde \sfS(2^{J}x_2^2)\biggr)\cdot \tilde\P^{\tilde \sfS(2^{J}x_2^2)}_{\RW}\left(\msf F_K, \tilde \sfS(n-m-2^Jx_2^2) =  \u\right)\Bigg] \nonumber\\
&\geq \tilde\P^{\x}_{\RW}\biggl(\bigcap_{j=1}^{J-1} \msf E_j\biggr)\cdot \min_{\y\in \x + [-C_1n^{1/2}, C_1n^{1/2}]^2} \tilde\P^{\y}_{\RW}\left(\msf F_K, \tilde \sfS(n-m-2^Jx_2^2) = \u\right). \label{e.a breakup in lower bound}
\end{align}
Observe that the $\msf E_j$ are independent and, by a standard Chernoff/Doob's maximal inequality applied to each coordinate, $\tilde\P^{\x}_{\RW}(\msf E_j) \geq 1-C\exp(-c2^{j/2})$. Thus the first probability in the previous display is lower bounded by an absolute constant. 

The probability in the second factor can be written as
\begin{align}\label{e.breakup in ballot lower bound}
\tilde \P^{\y}_{\RW}\left(\tilde \sfS(n-m-2^Jx_2^2) = \u\right)\cdot \tilde \P^{\y, \u}_{\RW, n-m-2^Jx_2^2}\left(\msf F_K\right).
\end{align}
In the first probability in the previous display, we have a mean zero random walk running for order $n$ steps, and we want it to reach a position within the ball of radius $Cn^{1/2}$ around its starting point; i.e., 
\begin{equation}\label{e.endpoint separation estimate}
\left\|\y-\u\right\|_2 \leq Cn^{1/2}.
\end{equation}
To see this, recall that (i) $\x \in A$, and, from \eqref{e.A definition}, $\|\x-\u\|_2 \leq  2Km^{1/2} \leq 2Kn^{1/2}$, (ii) from \eqref{e.a breakup in lower bound}, $\|\y-\x\|_{\infty} \leq C_1n^{1/2}$, and (iii) $n-m-2^Jx_2^2\geq \frac{1}{2}n$ as $m\leq \frac{1}{4}n$ and $2^Jx_2^2\leq \frac{1}{4}n$. So \eqref{e.endpoint separation estimate} holds by the triangle inequality. Thus by a local limit theorem estimate from Lemma~\ref{l.ratio of local probabilities}, the first probability of \eqref{e.breakup in ballot lower bound} is bounded below by $cn^{-1}$ for a constant $c>0$ depending on only $M$ and $K$ ($K$'s value may be increased ahead).

For the second probability of \eqref{e.breakup in ballot lower bound}, we first note that we can replace $\tilde \P$ by $\P$ using Lemma~\ref{l.equivalence of bridge laws}. Then by a union bound we can break up the probability of $\msf B_K^c$ into the sum of probabilities of a deviation of either component by at least $\frac{1}{2}Kn^{1/2}$ from the line of slope $(v_2-u_2)/n$ (or $(v_1-u_1)/n$). Finally by \eqref{e.endpoint separation estimate} and Lemma~\ref{l.random walk bridge maximum fluctuation}, we obtain that for a large enough $K$, each term in the union bound is at most $\frac{1}{4}$, so the second probability in \eqref{e.breakup in ballot lower bound} is lower bounded by $\frac{1}{2}$.
\end{proof}

It remains to lower bound the first probability in \eqref{e.lower bound breakup}, which we turn to next.

\begin{lemma}\label{l.two-dimensional reach diffusive set and stay above zero}
There exist $c,\varepsilon>0$ such that, if $\|\frac{\v-\u}{n}-\bm\mu\| \leq \varepsilon$ and $|v_2-u_2|\geq 2n^{1/2}$, then, with $m = n^2/(v_2-u_2)^2$ and $A$ as in \eqref{e.A definition},
\begin{align*}
\tilde{\P}^{\u}_{\RW}(\tilde \sfS(m) \in A \,,\, \tau_0 >m) \geq cu_2m^{-1/2}.
\end{align*}
\end{lemma}

\begin{proof}
We first show that with at least probability $cu_2m^{-1/2}$, $\tilde S_2$ will rise to at least $2\rho m^{1/2}$ above its expectation by a random time before $m/4$ and, at that random time, $\tilde S_1$ is within order $m^{1/2}$ of its expectation. Define the stopping times 
$$\xi_\rho = \min\left\{k\geq 0: \tilde S_2(k) \geq u_2+2\rho m^{1/2}\right\}, \quad \tilde\tau_0 = \min\left\{k\geq 0: \tilde S_2(k) \leq 0\right\}\quad\text{and}\quad T = \min(\tilde\tau_0, \xi_\rho).$$
Note that it suffices to lower bound $\tilde{\P}^{\u}_{\RW}(\tilde \sfS(m) \in A \,,\, \tilde\tau_0 >m)$. By standard estimates on the Gambler's ruin for a general one-dimensional random walk (e.g., \cite[Theorem 5.1.7]{Lawler_Limic_2010}), with the constant $c$ uniform in the tilt parameter (as long as it is smaller than a given constant, as implied by the assumption that $\|\frac{\v-\u}{n}-\bm\mu\| \leq \varepsilon$),
\begin{align*}
\tilde\P^{\u}_{\RW}\left(\tilde\tau_0 > \xi_{\rho}\right) = \tilde \P^{\u}_{\RW}\left(\tilde S_2(T) \geq u_2+ 2\rho m^{1/2}\right) \geq \frac{cu_2}{\rho m^{1/2}}.
\end{align*}
Similarly, by standard estimates on the hitting time in the Gambler's ruin (e.g., \cite[page 112, above (5.10)]{Lawler_Limic_2010}), again with $C$ uniform in the tilt parameter,
\begin{align}\label{e.E[T] upper bound}
\tilde\E^{\u}_{\RW}[T] \leq Cu_2\cdot \rho m^{1/2}.
\end{align}
So it follows by Markov's inequality that $\tilde \P^{\u}_{\RW}(T> m/4) \leq 4\cdot\tilde\E^{\u}_{\RW}[T]/m \leq C \rho u_2 m^{-1/2}$. This implies that, for appropriately small $\rho>0$,
\begin{align}
\tilde\P^{\u}_{\RW}\left(\tilde\tau_0 > \xi_{\rho}, \xi_\rho\leq \tfrac{1}{4}m\right)
= \tilde\P^{\u}_{\RW}\left(\tilde\tau_0 > \xi_{\rho}, T\leq \tfrac{1}{4}m\right)
&\geq \tilde\P^{\u}_{\RW}\left(\tilde\tau_0 > \xi_{\rho}\right) - \tilde\P^{\u}_{\RW}\left(T > \tfrac{1}{4}m\right)\nonumber\\
&\geq cu_2 \rho^{-1}m^{-1/2} - Cu_2\rho m^{-1/2}\nonumber\\
&\geq cu_2 m^{-1/2}; \label{e.c defintion for diffusive scale lower bound}
\end{align}
we fix such a value of $\rho$ from now on.

Next we turn to controlling $\tilde S_1(T)$. Let $\tilde\sigma_i^2 = \tilde \E^{\u}_{\RW}[(\tilde S_i(1))^2]$ for $i=1,2$ be the variance of the increment of the $i$\textsuperscript{th} component. Note that, since the increments are i.i.d., $k\mapsto \tilde S_i(k)^2 - \tilde\sigma_i^2 k$ for $i=1,2$ are both martingales with respect to the filtration generated by $k\mapsto \tilde S(k)$, with respect to which $T$ is a stopping time. Thus by the optional stopping theorem and \eqref{e.E[T] upper bound},
\begin{align*}
\tilde\E^{\u}_{\RW}[(\tilde S_i(T\wedge \tfrac{1}{4}m)-u_i)^2] = \tilde\sigma_i^2\cdot \tilde \E^{\u}_{\RW}[T\wedge \tfrac{1}{4}m] \leq Cu_2\rho m^{1/2}
\end{align*}
for a constant $C$ uniform in the tilt parameter; this uses that $\tilde\sigma_i^2$ can be bounded uniformly over the tilt parameter.

So, by Markov's inequality,
\begin{align*}
\tilde\P^{\u}_{\RW}\left(T\leq \tfrac{1}{4}m, |\tilde S_1(T)-u_1| > \tfrac{1}{4}Km^{1/2}\right) &\leq C \rho K^{-2}\cdot u_2m^{-1/2}\quad\text{and}\\
\tilde\P^{\u}_{\RW}\left(T\leq \tfrac{1}{4}m, \tilde S_2(T) > u_2+\tfrac{1}{4}Km^{1/2}\right) &\leq C \rho K^{-2}\cdot u_2m^{-1/2}.
\end{align*}
So by reducing $\rho$ if necessary, we can make both the above probabilities smaller than $\tfrac{1}{2}cu_2m^{-1/2}$, where $c$ is as in \eqref{e.c defintion for diffusive scale lower bound}. Combining the previous display with \eqref{e.c defintion for diffusive scale lower bound} yields that, for some $c>0$ (smaller than that in \eqref{e.c defintion for diffusive scale lower bound}), $\tilde\P^{\u}(\msf G_{\rho,R}) \geq cu_2m^{-1/2}$, where
\begin{align*}
\msf G_{\rho,K} := \left\{\tilde\tau_0 > \xi_{\rho}, \xi_\rho\leq \tfrac{1}{4}m, |\tilde S_1(\xi_\rho)-u_1| \leq \tfrac{1}{4}Km^{1/2}, \tilde S_2(\xi_\rho) \leq u_2+\tfrac{1}{4}Km^{1/2}\right\}.
\end{align*}

To establish a lower bound on $\tilde \P^{\u}_{\RW}(\tilde \sfS(m)\in A, \tau_0 > m)$, we first include $\msf G_{\rho,K}$. Then, by the strong Markov property of $\tilde \sfS$,
\begin{align*}
\tilde \P^{\u}_{\RW}(\tilde \sfS(m)\in A, \tilde\tau_0 > m, \msf G_{\rho,K}) 
&= \tilde\E^{\u}_{\RW}\left[\tilde \P^{\tilde \sfS(\xi_\rho)}_{\RW}\left(\tilde \sfS(m-\xi_\rho)\in A, \tilde\tau_0 > m-\xi_\rho\right)\one_{\msf G_{\rho,K}}\right]\\
&\geq \tilde\P^{\u}_{\RW}\left(\msf G_{\rho,K}\right)\cdot \min_{\substack{\w: |w_1-u_1| \leq \frac{1}{4}Km^{1/2},\\ \rho m^{1/2}\leq w_2 -u_2 \leq \frac{1}{4}Km^{1/2}}} \min_{\frac{3}{4}m\leq k\leq m} \tilde \P^{\w}_{\RW}(\tilde \sfS(k) \in A, \tau_0 > k).
\end{align*}
Given the lower bound of $cu_2m^{-1/2}$ derived above on the first factor, it suffices to show that the second factor is lower bounded by a constant.
 Note that $\w$ and $A$ lie in balls of radius order $m^{1/2}$ around $\u$. For $\{\tilde \sfS(k)\in A, \tau_0 > k\}$ to hold under $\tilde \P^{w}_{\RW}$, it suffices for $\tilde \sfS - \w$ (i.e., the sum of increments of $\sfS$) to stay in a tube of length $k$ and of radius $\frac{1}{2}\rho m^{1/2}$ (in $\R^2$) connecting $(0, (0,0))$ and $(k, (\frac{3}{2}Km^{1/2}, \frac{3}{2}Km^{1/2}))$; this uses the fact that $\|\w\|_{\infty} \leq \frac{1}{4}Km^{1/2}$. Call this event $\msf{Tube}_{k}$. Note that, since it is a function of only the increments of $\sfS$, $\msf{Tube}_{k}$ does not depend on the starting point $\w$.  Thus the second factor in the previous display is lower bounded by
 \begin{align*}
 \min_{\frac{3}{4}m\leq k\leq m} \tilde \P^{(0,0)}_{\RW}(\msf{Tube}_k).
 \end{align*}
On a high level, since $\msf{Tube}_k$ involved a tube of radius of order $m^{1/2}$ and $\frac{3}{4}m\leq k\leq m$, weak convergence to Brownian motion suggests that this probability is lower bounded by a constant. Since we need this estimate to be uniform over the exponential tilt inherent in $\tilde \P_{\RW}$ (which depends implicitly on $n$), we need to be slightly more quantitative, and we record the estimate ahead in Lemma~\ref{l.tube estimate}. This implies that indeed the previous display is lower bounded by a constant, completing the proof.
\end{proof}

\begin{lemma}\label{l.tube estimate}
There exist $\varepsilon>0$ and an absolute constant $c>0$ such that, if $\|\frac{\v-\u}{n}-\bm\mu\| \leq \varepsilon$ and $\frac{3}{4}m \leq k \leq m$, then 
\begin{align*}
\tilde \P^{(0,0)}_{\RW}(\msf{Tube}_k) \geq c,
\end{align*}
where $\msf{Tube}_k$ is as above.
\end{lemma}

\begin{proof}
By Lemma~\ref{l.tilt bound} and the assumption $\|\frac{\v-\u}{n}-\bm\mu\| \leq \varepsilon$, for any $\varepsilon>0$ there exists $C'$ such that $\|\bm\theta^*\|_2 \leq C'\varepsilon$, where $\bm\theta^*$ is as in \eqref{e.theta^* definition}. Now, let $\msf{Tube}'_k$ be the same event as $\msf{Tube}_k$ but with radius $\frac{1}{4}\rho m^{1/2}$ instead of $\frac{1}{2}\rho m^{1/2}$. Let $\msf B$ be a Brownian motion on $[0,1]$ as in Lemma~\ref{l.strong approximation}. Observe that, for a $\gamma >0$, if $\rho > n^{-\gamma}$,
$$\{\msf B\in\msf{Tube}'_k\}\cap \left\{\sup_{u\leq k}|\sfS(u) - \msf B(u)| < k^{1/2-\gamma}\right\} \subseteq \{\sfS\in\msf{Tube}_k\}.$$
Since the first event on the left-hand side has probability lower bounded by an absolute constant $c>0$, it suffices to show that the second event has probability at least $1-\frac{1}{2}c$ uniformly over the laws of $\sfS$ under $\tilde \P$. By Lemma~\ref{l.strong approximation}, it suffices to verify that under all these laws, the values of $\tilde\E[\|\sX\|^{3}]$, $\sigma_{\max}$, and $\sigma_{\min}$ are all uniformly bounded away from $0$ and $\infty$ for the range of $\bm\theta^*$ we are considering. It follows from the continuity of these quantities in the tilt parameter and the earlier mentioned bound on $\bm\theta^*$ that one can pick $\varepsilon>0$ small enough such that these uniform bounds hold. This completes the proof.
\end{proof}

\newcommand{\dbtilde}[1]{\tilde{\raisebox{0pt}[0.9\height]{$\tilde{#1}$}}}

\subsection{Endpoints below the $x$-axis}\label{s.ballot with negative endpoints}

Here we extend the upper bound on the ballot probability to the case where one or both endpoints are below the $x$-axis, which is the second half of Theorem~\ref{t.ballot theorem with fixed number of steps}; it is a fairly straightforward consequence of the first half of Theorem~\ref{t.ballot theorem with fixed number of steps}. As one might expect, the random walk then pays an exponential (in the distance below the $x$-axis) probability cost in order to come up to the $x$-axis in a single step, and then pays the usual ballot probability cost established in Theorem~\ref{t.ballot theorem with fixed number of steps}. We start with proving the exponential probability cost.

\begin{lemma}\label{l.overshoot tail}
There exist $\varepsilon, c, C>0$ such that for all $n\in\N$, $\u, \v\in\mathbb H_-$ with $\|\frac{\v-\u}{n}-\bm\mu\| \leq \varepsilon$, and $\w,\z\in\Z^2$,
%
\begin{align*}
\P^{\u,\v}_{\RW, n}\bigl(\sfS(1) = \w, \sfS(n-1) = \z\bigr) \leq C\exp\Bigl(-c(\|\w-\u\|_2 + \|\z-\v\|_2)\Bigr).
\end{align*}

\end{lemma}

\begin{proof}
First, by Lemma~\ref{l.equivalence of bridge laws}, we may replace $\P$ by $\tilde\P$ in the probability we are estimating. We then write
\begin{align*}
\tilde\P^{\u,\v}_{\RW, n}(\sfS(1) = \w, \sfS(n-1) = \z) = \frac{\tilde\P^{\u}_{\RW}(\sfS(1) = \w, \sfS(n-1) = \z, \sfS(n) = \v)}{\tilde\P^{\u}_{\RW}(\sfS(n) = \v)}.
\end{align*}
By the local limit theorem estimate Lemma~\ref{l.ratio of local probabilities}, there exists $\sigma^2,c>0$ such that the denominator is lower bounded by $cn^{-1}$ since $\|\frac{\v-\u}{n}-\bm\mu\| \leq \varepsilon$. We turn to bounding the numerator from above. By the Markov property we can write it as
\begin{align*}
\tilde\P^{\u}_{\RW}(\sfS(1) = \w)\cdot \tilde\P^{\w}_{\RW}(\sfS(n-2) = \z)\cdot \tilde\P^{\z}_{\RW}(\sfS(1) = \v).
\end{align*}
Since the increment distribution has exponential moments, there exists $C, c$ such that we can bound the first and third factors by $C\exp(-c\|\w-\u\|_2)$ and $C\exp(-c\|\z-\v\|_2)$. For the second factor, by the second part of Lemma~\ref{l.ratio of local probabilities} again, we can upper bound it by $Cn^{-1}$. Thus for all $\w,\z\in\Z^2$, we see that
\begin{align*}
\tilde\P^{\u,\v}_{\RW, n}(\sfS(1) = \w, \sfS(n-1) = \z) \leq C\exp\Bigl(-c(\|\w-\u\|_2 + \|\z-\v\|_2)\Bigr).
\end{align*}
This completes the proof.
\end{proof}

\begin{proof}[Proof of Theorem~\ref{t.ballot theorem with fixed number of steps}, $\u,\v\in\mathbb H_-$]
By decomposing based on the values of $\sfS$ at $1$ and $n-1$ and using the Gibbs property, 
\begin{align*}
\P^{\u, \v}_{\RW, n}\Bigl(\tau_0 > n-1\Bigr)
&= \sum_{\w,\z\in \mathbb H} \P^{\u,\v}_{\RW, n}\Bigl(\sfS(1) = \w , S_2(2) > 0, \ldots, S_2(n-2)>0,  \sfS(n-1) = \z\Bigr)\\
&=  \sum_{\w,\z\in \mathbb H} \P^{\u,\v}_{\RW, n}\Bigl(\sfS(1) = \w, \sfS(n-1) = \z\Bigr) \P^{\w,\z}_{\RW, n-2}(S_2(1) > 0, \ldots,  S_2(n-3) > 0\Bigr).
\end{align*}
The first factor in the summand is bounded by $\exp(-c(\|\w-\u\|_2 + \|\z-\v\|_2))$ by Lemma~\ref{l.overshoot tail} and the second is bounded by $\min(Cw_2z_2/n, 1)$ by Theorem~\ref{t.ballot theorem with fixed number of steps}. Since $\|\w-\u\|_2 \geq w_2 + |u_2| + (w_1-u_1)^2$ and similarly $\|\z-\v\|_2 \geq z_2+|v_2| + (z_1-u_1)^2$, the sum is upper bounded by $Cn^{-1}\exp(-c(|u_2| + |v_2|))$. 
\end{proof}

\section{Proof of level line to polymer reduction: \cref{prop:coupling-to-freepolymer}}\label{sec:prove-level-line-polymer-coupling}
Here we fill in the missing proof of \cref{prop:coupling-to-freepolymer}. We will begin with \eqref{eq:coupling-level-line-ineq} and work backwards, showing each time that it suffices to instead prove the lower bound in a modified setting, until we reach \eqref{eq:coupling-polymer-ineq} as a sufficient input. It is helpful to recall the proof strategy discussed after the statement of \cref{prop:coupling-to-freepolymer}. As mentioned, the results here essentially follow from \cite{CKL24}, so we will focus on highlighting the necessary modifications. 

 \begin{remark}
     Throughout this section, it is crucial that all errors are bounded uniformly in $j$. In particular, many similar prior works only studied $h = \fh + 1 - j$ for finite $j$, while we are interested in controlling a diverging number of level lines. We state here once and for all that the results stated in this section hold uniformly for $j \leq \frac1{100}\fh$. 
 \end{remark}

\subsection{Preliminary monotonicity adjustments}\label{subsec:monotonicity-adjustments}
From here onwards we will consider $\wR$ and $\mathsf{Dob}$ as fixed, but all proofs will hold uniformly over $(\wR,\mathsf{Dob}) \in \mathsf{Wiggle}(\cR_{j, k}, \w_{j,k}, \z_{j,k})$ as in the statement of \cref{prop:coupling-to-freepolymer}. The event which we wish to upper bound is a decreasing event (lowering heights will shrink level-lines, pushing them away from $\partial \Lambda$, hence increasing $\cL_j(x)$). By monotonicity, it suffices to prove that the same upper bound holds after we lower boundary conditions, drop the conditioning on $\varphi \geq 0$ on a subset of $\wR$, and condition on a decreasing event. 

First however, we make a minor adjustment in the level line to conform with the conventions used in \cite{CKL24}. Given the domain $\wR$ with Dobrushin boundary conditions $\mathsf{Dob}$, there is a unique polymer $\gamma$ (in particular satisfying the northeast splitting rule defined in \cref{def:admissible-polymers}) connecting the points $\x,\y$ where the boundary conditions change, such that immediately above $\gamma$ the sites have $\varphi \geq \fh+1-j$ and immediately below, $\varphi \leq \fh-j$. This should be viewed as an alternative definition to $\cL_j$ in $\wR$, indeed the only difference lies in whether certain microscopic components should be included in $\gamma$ or not due to a splitting rule or lack-thereof. An easy Peierls type argument (see e.g. \cite[Lemmas 4.12,15]{CL_DG_LL}\footnote{Here it was shown that a larger object encompassing both $\cL_j$ and $\gamma$, called a disagreement polymer, does not have a height discrepancy of more than $K \geq \log L$ except with probability $e^{-c\beta K}$.}) shows that the two definitions of level lines will not differ in height by more than $\log L$ except with probability $e^{-c\beta \log L}$, so in the context of \cref{prop:coupling-to-freepolymer} we may exchange $\cL_j$ with $\gamma$ at a cost of $\log L$ in the ceiling.

The following lemma shows that we can lower boundary conditions in a way that ensures that $\partial\wR$ is sufficiently regular around the points where the boundary changes from $\fh-j$ to $\fh+1-j$.

\begin{lemma}[Regularity of $\partial \wR$ at boundary change]\label{lem:regularity-of-wR}
    Begin with the domain and boundary conditions $\wR,\mathsf{Dob}$, denoting the boundary change points by $\x, \y$. By lowering some $\fh+1-j$ boundary conditions to $\fh-j$, we can adjust the locations of the boundary changes from $\x, \y$ to $\x', \y'$ such that 
    \begin{enumerate}
        \item $|\x-\x'|_1, |\y-\y'|_1 \leq 4\fW$
        \item\label{it:regularity-near-partial-wR} The forward cone $\x' + \cY^\blacktriangleleft$ does not intersect the left side of $\partial \wR$, and the backward cone $\y' + \cY^\blacktriangleright$ does not intersect the right side of $\partial \wR$. 
    \end{enumerate}
\end{lemma}
\begin{proof}
Let $\tilde\x$ be a point on $\partial \wR$ such that $\tilde x_2 = x_2 + 2\fW$ (arbitrarily chosen if there are multiple). Let $\x'$ be the rightmost point on the left side of $\partial \wR$ contained in $\tilde\x+\cY^\blacktriangleleft$. (It is possible that the only point is $\tilde\x$ itself, in which case $\x' = \tilde\x$.) Since $\partial \wR$ deviates by at most $\fW$ from $\partial \cR_{j, k}$ and $\wR\subset \cR_{j,k}$, the first coordinates $x_1, \tilde x_1$ and $x'_1$ all differ by at most $\fW$. Thus, $|\tilde x_2 - x'_2| \leq \fW$ since  $\cY^\blacktriangleleft$ is a cone with slope 1. This firstly implies that in total, $|\x - \x'|_1 \leq 4\fW$ as required.

Moreover, this also implies that $x'_2 \geq x_2 + \fW$. Again since $\partial \wR$ only differs from $\partial \cR_{j, k}$ by excursions of length at most $\fW$, this ensures that $x'_2$ remains part of the $\fh+1-j$ boundary condition arc under $\mathsf{Dob}$, so that a new boundary condition which changes from $\fh-j$ to $\fh+1-j$ at $\x'$ is obtained from $\mathsf{Dob}$ by lowering heights.

Finally, this procedure ensures that $\x' + \cY^\blacktriangleleft$ does not intersect the left side of $\partial\wR$ since $\x' + \cY^\blacktriangleleft \subset \tilde\x + \cY^\blacktriangleleft$, so any such intersection would violate the condition that $\x'$ was the rightmost point in $\partial\wR \cap (\tilde\x + \cY^\blacktriangleleft)$.
\end{proof}

Let $\mathsf{Dob}'$ be the result of the boundary change as described in \cref{lem:regularity-of-wR}, so we now work on the measure $\pi^{\mathsf{Dob}'}_{\wR}$. Recall that this measure imposes a floor $\varphi_\u \geq 0$ for all $\u \in \wR$. By monotonicity we may drop this floor condition on a subset of $\wR$. The resulting measure will still satisfy FKG as it is still a standard SOS measure, just with a different floor conditioning. That is, define $\hat\pi$ as the SOS measure where each $\varphi_u \in \Z$ instead of $\Z_{\ge0}$, and let $\pi^{\mathsf{Dob}'}_{\wR; F} = \hat\pi^{\mathsf{Dob}'}_{\wR}(\cdot \mid \varphi_\u \geq 0,\, \forall \u \in F)$. We will impose this floor condition on the subset 
\begin{equation}\label{eq:def-F}
    F := \wR \cap \{\z:\mathsf{Cl}_{j+1}(x_{k-1}) + \fW + \Upsilon \leq \z_2 \leq \mathsf{Cl}_{j+1}(x_{k-1}) + \fW + \Upsilon + L^{1/3+4\eta}\}\,,
\end{equation}
where the factor of $L^{1/3+4\eta}$ in the upper bound on $\z_2$ covers the height a typical random walk would reach even without an area tilt lowering the walk (as defined in \eqref{eq:Ij-definition}, the interval has width at most $L^{2/3+6\eta}$), and the factor of $\mathsf{Cl}_{j+1}(x_{k-1}) + \fW + \Upsilon$ is motivated by the next display.

Finally, define the half plane $\tilde\H = \{\z: z_2 \geq \mathsf{Cl}_{j+1}(x_{k-1}) + \fW + \Upsilon\}$. We will condition on the decreasing event (for the height function) that $\gamma \subset \tilde \H$. This is motivated by the fact that the bottom side of the starting rectangle $\cR_{j, k}$ is at $\mathsf{Cl}_{j+1}(x_{k-1})$ (recall \eqref{eq:rectangle-jk}), then we add $\fW$ to account for wiggles introduced in $\wR$, and add an extra buffer of $\Upsilon$. Hence, to prove \eqref{eq:coupling-level-line-ineq}, it suffices to prove the same inequality under $\pi^{\mathsf{Dob}'}_{\wR; F}(\cdot \mid \gamma\subset\tilde\H)$.

\subsection{Cluster expansion law}
We will use cluster expansion to study the law of $\gamma$ under $\pi^{\mathsf{Dob}'}_{\wR; F}(\cdot \mid \gamma\subset\tilde\H)$. Recall the polymer weights defined in \eqref{eq:def-q}. Recall also that the width of the rectangle $\cR_{j,k}$ is $|I(k-1)|\leq L^{2/3+6\eta}$.

\begin{proposition}[Cluster Expansion Law]\label{prop:CE} For $\beta \geq \beta_0$, there exists a decoration function $\Phi$ such that the following holds. 
\begin{enumerate}
    \item In the no-floor setting (i.e. no conditioning that heights are $\geq 0$):
    \begin{equation}\label{eq:CE-no-floor}\hat\pi^{\mathsf{Dob}'}_{\wR}(\gamma) \propto q_{\wR}(\gamma)\,.
    \end{equation}

    \item In the floor setting applied to a domain $F \subset \wR$: define $\cG := \{|\gamma| \leq 1.1|I(k-1)|\}$. Then,
    \begin{equation}\label{eq:CE-with-floor}\pi^{\mathsf{Dob}'}_{\wR; F}(\gamma \mid \cG) = (1+o(1))\frac{1}{Z}q^{\lambda_j}_{\wR; F}(\gamma)\,,
    \end{equation}
    for a normalizing factor $Z$, and $o(1) \leq L^{-1/6}$.
\end{enumerate}
\end{proposition}
\begin{proof}
    The proof of \eqref{eq:CE-no-floor} follows from \cite[Prop. 2.1]{CKL24}. The proof of \eqref{eq:CE-with-floor} follows from the one given in \cite[Section A.3]{CKL24} with two exceptions, the first is that we have $j$ potentially diverging with $L$ while \cite{CKL24} assumes constant $j$, and the second is that we have an SOS measure with a floor conditioning only on a subset $F \subset \wR$. Let $D_0, D_1$ be the regions above and below $\gamma$ in $\wR$, respectively. The missing input that we will show here\footnote{This serves as a replacement for the second display in section A.3 of \cite{CKL24}.} is that for $i = 0, 1$, \begin{align}\label{eq:CLMST-area-estimate}\tilde\pi_{D_i}^{h_i}\big(\phi_x \geq 0,\, \forall x \in D_i\cap F\big) = \exp\Big(-\hat\pi_\infty(\phi_0 > h_i)|D_i \cap F| + o(1)\Big)\,,
    \end{align}
    where for $i = 0$, the measure $\tilde\pi^{h_i}_{D_i}$  refers to $\hat\pi^{h_0}_{D_0}$ conditional on the event $\phi_x \geq h_0$ for all $x$ in $\partial D_i$ which border $\gamma$ and are required to be $\geq h_0$ by definition of the level line, and analogously for $i = 1$ conditional on $\phi_x \leq h_1$.  
    \eqref{eq:CLMST-area-estimate} is in turn essentially \cite[Prop. A.1]{jems}, with the following comments.
    \begin{itemize}
        \item Recall that by definition, $h_0 = \fh+1-j$ and $h_1 = \fh-j$. Hence, (uniformly over all $j \leq \frac1{100}\fh$) we have $\hat\pi_\infty(\phi_0 > h_i) =: N^{-1} \leq L^{-1+\frac1{100}}$. Hence, \cite{jems} holds for domains $D_i$ satisfying $|D_i| \leq N^{4/3+2\varepsilon}$ and $|\partial D_i|\leq N^{2/3+2\varepsilon}$ for any fixed $\varepsilon \leq 1/20$. 
        
        \item In fact \cite{jems} directly generalizes to estimating the floor event only on a subset $U \subset D_i$ if the area and boundary constraints are imposed instead on $U$. (This is because the proof partitions $U$ into squares and controls the error terms arising from gaps in between the squares and squares near the boundary, so what really matters are $|U|$ and $|\partial U|$. Such a generalization was carried out in the Discrete Gaussian setting in \cite[Lemma 2.9]{CL_DG_LL}.) In the application here, we take $U = D_i \cap F$. By \eqref{eq:Ij-definition},\eqref{eq:def-F}, we always have $|D_i \cap F| \leq L^{1+10\eta}$, and on the event $\cG$ we have $|\partial (D_i \cap F)| \leq |\gamma| + |\partial F| \leq O(L^{2/3+6\eta})$. Hence the conditions of \cite{jems} are satisfied for any choice of $\varepsilon \geq 3\eta + \frac{1}{150}$.

        \item Finally, the error given by the proof of \cite{jems} for our choice of domain $D_i \cap F$ is $o(1) \leq L^{-\frac13+10\eta+2\varepsilon+\frac1{100}}\leq L^{-1/6}$, and this is the dominant error in the proof of \cite[Section A.3]{CKL24}.\qedhere
      
    \end{itemize}
\end{proof}

We next show that conditioning on $\cG$ is negligible by an easy Peierls argument.
\begin{lemma}\label{lem:move-to-CE}
    There exists $c > 0$ such that for all $\beta$ sufficiently large, 
    \begin{align}
        &\pi^{\mathsf{Dob}'}_{\wR; F}(\cG) \ge 1-e^{-c\beta |I(k-1)|}\,,\label{eq:CE-likely}\\
        &\pi^{\mathsf{Dob}'}_{\wR; F}(\cG \mid \gamma\subset\tilde\H) \ge 1-e^{-c\beta |I(k-1)|}\,.\label{eq:CE-likely-given-softfloor}
    \end{align}
\end{lemma}
\begin{proof}
    Let $\tilde\pi_{D_i}^{h_i}$ be defined as above in the proof of \cref{prop:CE}. The aforementioned proof in \cite[Section A.3]{CKL24} shows in fact that even without the event $\cG$, we still have
    \[\pi^{\mathsf{Dob}'}_{\wR; F}(\gamma) \propto q_{\wR}(\gamma)\prod_{i = 0, 1}\tilde\pi_{D_i}^{h_i}\big(\phi_x \geq 0,\, \forall x \in D_i\cap F\big)\,.\]
    We will apply Peierls map arguments using the weight representation above.
    Consider a trivial map sending all $|\gamma| > 1.1|I(k-1)|$ to $\gamma_0$, a fixed minimal length path connecting the boundary disagreements. Comparing $\pi^{\mathsf{Dob}'}_{\wR; F}(\gamma)$ vs. $\pi^{\mathsf{Dob}'}_{\wR; F}(\gamma_0)$, the gain in the energy from the length is $e^{\beta(|\gamma| - |\gamma_0|)} \geq e^{.1\beta |I(k-1)|}$, while the potential loss in the energy is controlled by  bounding the area terms in $\gamma$ by
    $\prod\tilde\pi^{h_i}_{D_i}(\phi_x \geq 0,\, \forall x \in D_i \cap F) \leq 1$,
    and lower bounding the area terms in $\gamma_0$ by FKG:
    \[\prod\tilde\pi^{h_i}_{D_i}(\phi_x \geq 0,\, \forall x \in D_i \cap F) \geq C\exp(-e^{-4\beta(\fh+2-j)}|F|)\,.\]
    Since we assume that $j \leq \frac1{100}\fh$, we have that $\exp(-e^{-4\beta(\fh+2-j)}|F|) \geq C'\exp(-|\wR|L^{-1+\frac1{100}})$. This potential loss in energy is negligible compared to the gain of at least $e^{.1\beta |I(k-1)|}$ given the starting dimensions of $\cR_{j,k}$. On the other hand, the number of possible starting $\gamma$ with a given length is $C^{|\gamma|}$ for some universal constant $C$. Hence, the standard Peierls computation enumerating over possible starting $\gamma$'s gives that $\pi^{\mathsf{Dob}'}_{\wR; F}(|\gamma| > 1.1|I(k-1)|) \leq e^{-c\beta |I(k-1)|}$. Finally, the above proof applies also in the measure $\pi^{\mathsf{Dob}'}_{\wR; F}(\cdot \mid \gamma\subset\tilde\H)$ since the employed map preserves the conditioned event.
\end{proof}
By \eqref{eq:CE-likely-given-softfloor}, we can restrict to $\gamma \in \cG$ and pick up an additive error term of $e^{-c\beta |I(k-1)|}$. Moreover, it also shows that for $\gamma \in \cG$ such that $\gamma \subset \tilde\H$, we can write \begin{align*}
    \pi^{\mathsf{Dob}'}_{\wR; F}(\gamma \mid \gamma\subset\tilde\H) = (1-o(1))\pi^{\mathsf{Dob}'}_{\wR; F}(\gamma \mid \gamma\subset\tilde\H, \cG) = (1-o(1))\frac{\pi^{\mathsf{Dob}'}_{\wR; F}(\gamma \mid \cG)}{\pi^{\mathsf{Dob}'}_{\wR; F}(\gamma\subset\tilde\H \mid \cG)}\,, 
\end{align*}
and then using \cref{prop:CE} we have that this is equal to
\[(1-o(1))\frac{q_{\wR;F}(\gamma)e^{-\lambda_j\cA_F(\gamma)/L}}{\sum_{\substack{\gamma \subset\tilde\H \\\gamma\in \cG}}q_{\wR;F}(\gamma)e^{-\lambda_j\cA_F(\gamma)/L}} = (1-o(1))\frac{q_{\wR;F}(\gamma)e^{-\lambda_j\cA_F(\gamma)/L}}{\sum_{\gamma\subset\tilde\H}q_{\wR;F}(\gamma)e^{-\lambda_j\cA_F(\gamma)/L}}\]
where the proof of the latter equality above is essentially the same as that of \eqref{eq:CE-likely-given-softfloor}.

Hence, to bound the probability of an event on $\gamma$ under $\pi^{\mathsf{Dob}'}_{\wR; F}(\cdot \mid \gamma\subset\tilde\H)$, it suffices to prove the same bound in a polymer model with weight given by $q_{\wR;F}(\gamma)e^{-\lambda_j\cA_F(\gamma)/L}$ summing over all $\gamma \subset\tilde\H$, up to a multiplicative error of $1+L^{-1/6}$ and an additive error of $e^{-c\beta |I(k-1)|}$. 

\subsection{Coupling to an area-tilted, animal-valued random walk}
Define the new region
\[Q := \wR \cap \tilde\H\,.\]
Under the polymer model notation, the previous subsection concludes that it suffices to prove the lower bound under the measure $\bP^{\lambda_j, \x', \y'}_{Q, \wR; F}$. A key point is that the conditioning on the soft floor event $\gamma\subset\tilde\H$ has only the effect of changing one of the domains in the polymer model, and in particular the conditioning does not change the polymer weight. It will also be useful to extend $\wR$, defining
\begin{align*}&W := \text{extend $\wR$ upwards and downwards to an infinite strip}\,.
\end{align*}
The precise manner of the extensions is irrelevant, one way is to let $\cS$ be the infinite vertical strip with sides coinciding with the sides of the rectangle $\cR_{j, k}$, and define the union of two semi-infinite strips $\cS' = (\cS \cap \{\z: \z_2 \geq 2|I(k-1)|-\fW\}) \cup (\cS \cap \{\z:\z_2 \leq \Cl_{j+1}(x_{k-1})+ \fW\})$. 
\begin{lemma}\label{lem:remove-domain-top}
    For all $\gamma \in \cG \cap \cP_Q(\x',\y')$, we have $q_{\wR;F}(\gamma) = (1\pm e^{-c\Upsilon})q_{W;F}(\gamma)$. 
\end{lemma}
\begin{proof}
    Since $\gamma \in Q$, it stays distance $\Upsilon$ from the bottom of $\wR$. The length requirement $\gamma \in \cG$ also implies the same distance bound from the top of $\wR$ (and in fact $\gamma$ must stay $O(|I(k-1)|)$ away). The lemma is then immediate from the exponential decay property of decoration functions $\Phi$.
\end{proof}
Thus, adding a multiplicative factor of $1+e^{-c\Upsilon}$ to the error accumulation, it suffices to prove the bound under $\bP^{\lambda_j, \x', \y'}_{Q, W;F}$. We now turn to analyze the cone point decomposition. First observe that the benefit of moving from $\wR$ to $W$ for the polymer interactions is that under $\bP^{\lambda_j, \x', \y'}_{Q, W;F}$ the polymer now has the law of an area-tilted random walk in between its first and last cone points. Indeed, for every $\Gamma$ with at least two cone points, call its first and last points $\u, \v$ respectively. Then the weight of $\tilde\Gamma$, the portion of $\Gamma$ from $\u$ to $\v$, is given by 
\[q^{\lambda_j}_{W;F}(\tilde\Gamma) = e^{-\lambda_j\cA_F(\Gamma)/L}\prod_i q_{W}(\Gamma^{(i)})\,.\]
But now by \cref{lem:regularity-of-wR} and the definition of $W$, every irreducible component $\Gamma^{(i)}$ is entirely contained within $W$, so that $q_{W}(\Gamma^{(i)}) = q_{\Z^2}(\Gamma^{(i)})$, finally giving the structure of an area-tilted random walk with i.i.d. increments! This is almost the law $\P^{\lambda;\u, \v}(\cdot \given \gamma \subset \H)$ as desired from the proposition, and it remains to show the following. Recall that $X(\Gamma)$ is the difference vector between the start and end of $\Gamma$.
\begin{itemize}
    \item Firstly, we need to show that w.h.p. we do have first and last cone points $\u, \v$ (\cref{lem:linear-len-cpts}).

    \item Secondly, we will show that conditioning on $|X(\Gamma^{(i)})| \leq \Upsilon$ is negligible. We also show that the first and last cone points $\u, \v$ are not too far from $\x', \y'$. This will be done in \cref{lem:bounded-cone points}.

    \item We will clean up the area tilt, showing that we can change the area tilt from $\cA_F(\Gamma)$ to $\cA_F(\sfS)$, the area under the linear interpolation of the cone points of $\Gamma$ (\cref{lem:change-area-tilt}), and then to $\cA(\sfS)$. 

    \item Lastly, we globally shift coordinates so that $\tilde\H$ is identified with the upper half plane $\H$.
\end{itemize}

\begin{lemma}[{\cite[Lemmas 2.11-12]{CKL24},\cite[Eq. 4.5]{IST}}]\label{lem:linear-len-cpts}
    There exists constants $c_1, c_2 > 0$ such that under $\bP^{\lambda_j, \x', \y'}_{Q, W;F}$, except with probability $e^{-c_1\beta |y'_1 - x'_1|}$, the number of cone points is at least $c_2|y'_1 - x'_1|$ and the length of $\gamma$ is at most $1.1|y'_1 - x'_1|$. 
\end{lemma}
\begin{proof}
    This was essentially proven for $\bP^{\x', \y'}_{Q, W}$ (with no area tilt) in the cited works. The difference is that we have a slightly different domain $Q$ as opposed to a half space. The proof still holds verbatim even in this new setting.

    The result with the area tilt of $e^{-\lambda_j \cA_F(\Gamma)/L}$ follows since $\lambda_j \cA_F(\Gamma)/L \leq O(e^{4\beta j}L^{1+10\eta}/L)$. Since $j \leq \frac1{100}\fh$, this area tilt can only change probabilities by up to a factor of $\exp(L^{10\eta + \frac1{100}})$, which is negligible compared to $e^{-c_1\beta |y'_1 - x'_1|}$.
\end{proof}

\begin{lemma}[{\cite[Lemma 5.5, Prop. 5.8]{CKL24}}]\label{lem:bounded-cone points}
    For $K \geq \log L$, there exists $c>0$ such that we have
    \begin{align*}
        &\bP^{\x', \y'}_{Q, W}(|X(\Gamma^{(L)})|\vee |X(\Gamma^{(R)})| \geq K) \leq e^{-c\beta K}\,,\\
        &\bP^{\x', \y'}_{Q, W}(\max_i |X(\Gamma^{(i)})| \geq K) \leq e^{-c\beta K}\,.
    \end{align*}
    Moreover, the above bounds hold under $\bP^{\lambda_j; \x', \y'}_{Q, W; F}$ when $K \gg L^{10\eta + \frac1{100}}$, and in particular when $K \geq \Upsilon$.
\end{lemma}
\begin{proof}
    The same comments as for \cref{lem:linear-len-cpts} apply here. It should be emphasized however that the proof in \cite{CKL24} compares replacing the segment of $\Gamma$ up to the first cone point with an up-right path. Such a path always stays in the domain when the domain is a half plane; when the domain is $Q$, this is ensured by \cref{lem:regularity-of-wR} (and is the reason for that lemma).
\end{proof}
\begin{lemma}\label{lem:change-area-tilt}
    On the event that $|X(\Gamma^{(L)})|, |X(\Gamma^{(R)})|, \max_i |X(\Gamma^{(i)})| \leq K$, we have $|\cA_F(\Gamma) - \cA_F(\sfS)|/L \leq KL^{-1/3+6\eta}$. In particular, for $K = \Upsilon$, this is $o(1)$.
\end{lemma}
\begin{proof}
    The total difference between the two areas is upper bounded by $\sum X(\Gamma^{(i)})_1^2 \leq K\sum X(\Gamma^{(i)})_1 \leq K|I(k-1)| \leq KL^{2/3+6\eta}$. 
\end{proof}
Finally, we can remove the restriction on the area tilt being only applied to $F$, i.e. change $\cA_F$ back to $\cA$. By applying the max bound in \cref{cor:polymer_max} (whose proof holds both with $\cA_F$ or $\cA$ in the measure) with $\tilde R = L^{4\eta}$, this comes with a multiplicative cost of $(1+e^{-cL^{6\eta}})$ and an additive cost of $e^{-cL^{6\eta}}$. The resulting measure on the polymer between the first and last cone points is now precisely the measure given by $\P^{\lambda_j; \u, \v}(\cdot \given \gamma \subset \H)$. The dominant errors picked up along the way is an additive error of $e^{-c\beta\log L}$ from exchanging $\cL_j$ with $\gamma$, and a multiplicative error of $(1+L^{-\frac16})$ from \cref{prop:CE}.

\section{Proof of \cref{mainthm:jth-level-line} and \cref{mainthm:jth-level-line-LB}} \label{sec:last-proofs}
At this point, we now have a complete the proof of \cref{mainthm:tracy-widom-L1}, the upper bound for the top level line. In \cref{subsec:UB-all-levels} we will use this to prove \cref{mainthm:jth-level-line}, obtaining an upper bound for all level lines. In \cref{subsec:LB-finitely-levels} we will prove \cref{mainthm:jth-level-line-LB}, providing a matching lower bound for any level line of finite index. Together, this proves the 1:2:3 scaling relation stated in \cref{mainthm:scaling-relation}.
\subsection{Bounding all level lines from above}\label{subsec:UB-all-levels}
A simple monotonicity argument similar to the proof of Corollary~4 in \cite{comptes} will allow us to prove \cref{mainthm:jth-level-line} from \cref{mainthm:tracy-widom-L1}.

\begin{proof}[Proof of \cref{mainthm:jth-level-line}]
Fix $j\geq 2$. Recall $\cL_j$ is an $\fh-(j-1)$ level line.
For any $\ell \in \N$, define the box $\Lambda_{\ell} := \llbracket -\ell, \ell\rrbracket \times \llbracket 0, 2\ell \rrbracket$, and recall $\pi_{\ell}^0$ denotes the SOS model with floor inside of $\Lambda_{\ell}$.
Recall $\lambda_j$ and $H_j$ from \eqref{def:lambda-j} and  \eqref{def:Hj}.
Define 
$\ell_j := H_j^3 = \lambda_j^{-1}L$. Define $H(x):= \frac{1}{4\beta} \log 2x$.
Note  $H(\ell_j) =\fh - (j-1) - \frac{1}{4\beta}\log c_\beta$, where $c_\beta\to1$ as $\beta \to \infty$.

Fix $\ep\in (0,1)$, $j\geq 2$, $R \in [1, (\beta\log \ell_j)^{2/3}]$, and an interval $\cI \subset (1-\ep)L\, \cI_{flat}$ such that $|\cI| \leq cR^{1/2} H_j^2$. For convenience, assume $\cI$ is centered at $0$.
Choose $\beta$ and $L$ large so that $\ell_j  < 0.1(1-\ep)L$ and $\llbracket -\ell_j, \ell_j\rrbracket \supset 2\cI$. 
By \cite[Theorem~2]{jems} and \cite[Theorem~1.4]{CL_DG_LL}, there exists a constant $c'_\beta \to 0$ as $\beta\to\infty$ and $\ell_j^*$ satisfying
$|\ell_j^*-\ell_j| \leq c'_\beta \ell_j$ such that, 
with $\pi_{\ell_j^*}^0$-probability exceeding $1- \exp(-c(\log \ell_j^*)^2)$,  there exists a macroscopic $\fh - (j-1)$ level line $\cL_{(j)}$. 
Since $\Lambda_{\ell_j^*} \subset \Lambda_L$, and thus $\pi_{\ell_j^*}^0$ can be obtained from $\pi_L^0$ by lowering heights outside of $\Lambda_{\ell_j^*}$ to zero.
It follows from monotonicity that $\cL_{(j)}$ stochastically dominates $\cL_j$. By \cref{mainthm:tracy-widom-L1} applied with $L = \ell_j^*$, we find
\[
    \pi_L^0\Big( \max_{x\in \cI} \cL_j(x) > R (\ell_j^*)^{1/3} \Big) \leq Ce^{-cR^{3/2}}+ e^{-c (\log \ell_j^*)^2}\,.
\]
Since $R \leq (\beta \log \ell_j)^{2/3}$ and $\ell_j^* = \ell_j(1+o_\beta(1))$, the second  term on the right  can be absorbed into the first. Similarly, since $\ell_j^{1/3} = H_j$, the above implies \cref{mainthm:jth-level-line}.
\end{proof}

\subsection{Bounding the topmost level lines from below}\label{subsec:LB-finitely-levels}
We conclude with the proof of \cref{mainthm:jth-level-line-LB}, which proves that the finitely many top level lines all live on scale $O(L^{1/3})$.
\begin{proof}[Proof of \cref{mainthm:jth-level-line-LB}]
    We will prove the theorem by induction, where the statement holds for $j = 1$ by \cite[Theorem 1.1]{CKL24}, and each induction step follows by a similar proof. Proposition 3.1 of \cite{CKL24} contains helpful figures for the following. We wish to upper bound the probability of an increasing event. It thus suffices to show that the upper bound holds even after raising boundary conditions and conditioning on an increasing event. For concreteness, we will consider the specific interval $\cJ = [-H_j^2, H_j^2]$, although the proof holds for any choice of $\cJ \subset (1-\varepsilon)L\cI_{\mathsf{flat}}$. 
    
    Consider the rectangle $\cR = [-10H_j^2, 10H_j^2]\times[0, \delta_{\frac{\ep'}{3}, j-1} L^{1/3}]$. Just as in the proof of \cref{lem:wiggled-domains}, we first expose all the heights outside of $\cR$, which w.h.p. identifies $\fh$, and then along $\partial \cR$ we expose all connected components of sites with height $>\fh+1-j$. On the event $\min_{x\in[-10H_j^2, 10H_j^2]}\cL_{j-1}(x)\geq \delta_{\frac{\varepsilon'}{3}, j-1}L^{1/3}$, these components have size $\leq \log L$ except with probability $e^{-c\beta \log L}$. By the induction hypothesis, this event occurs with probability $1-\frac{\varepsilon'}{3}$. Hence, looking at the external boundaries of these components, we can find a chain of sites $\cC$ with height $\leq \fh+1-j$ such that $\cC$ differs from the left, top, and right sides of $\partial \cR$ by excursions of size $\leq \log L$. By monotonicity we can raise the heights of all these sites to $\fh+1-j$. We then raise the boundary conditions along the bottom of $\partial \cR$: along the interval $[-2H_j^2, 2H_j^2] \times \{0\}$, raise the heights to $\fh-j$, and along the rest of the bottom of $\partial \cR$ raise heights to $\fh+1-j$. Define $\u = (-2H_j^2, 0), \v = (2H_j^2, 0)$. We end up with a wiggled rectangular domain with boundary conditions $\fh+1-j$ and $\fh-j$, such that the height change occurs at points $\u, \v$ far away from the left and right boundary sides. Call this domain and boundary condition pair $(\wR, \mathsf{Dob})$. Finally, recall the splitting rule definition of the level line $\gamma$ introduced in the start of \cref{subsec:monotonicity-adjustments}, and define the increasing event
    \[\cG_\sqcap = \{\max_{x} \gamma(x) \leq\delta_{\frac{\varepsilon'}{3}, j-1}L^{1/3} - \log L\}\,.\]
    It suffices to prove that for some $\delta$,
    \[\pi^{\mathsf{Dob}}_{\wR}\Bigg(\min_{x\in [-H_j^2, H_j^2]} \gamma(x) <\delta L^{1/3} \given \cG_\sqcap\Bigg) \leq \frac{\ep'}3\,.\]
    
    Define $Q$ as the intersection of $\wR$ with the half plane $\{\z: z_2 \leq \delta_{\frac{\varepsilon'}{3}, j-1}L^{1/3} - \log L\}$.
    By \cref{prop:CE,lem:move-to-CE}, which holds mutatis mutandis for our rectangle here, we can move to the polymer model $\bP^{\lambda_j,\u,\v}_{Q,\wR; \wR}$ which recall has weights $q^{\lambda_j}_{\wR;\wR}(\gamma)$ as defined in \eqref{eq:def-q}, but restricts $\gamma \subset Q$. By a Peierls argument, we can show that the polymer $\gamma$ w.h.p. does not get close (say, e.g. within distance $\log L$) to the left and right sides of $\wR$. The buffer distance between $Q$ and the top of $\wR$ then ensures that $\gamma$ stays $\log L$ away from the left, top, and right sides of $\wR$, whence we have $q^{\lambda_j}_{\wR;\wR}(\gamma) = (1+e^{-c\beta\log L})q^{\lambda_j}_{\H;\wR}(\gamma)$ for $\H$ denoting the upper half plane. It thus suffices to prove that
    \[\bP^{\lambda_j, \u, \v}_{\H,\H;\wR}\Big(\min_{x \in [-H_j^2, H_j^2]}\gamma(x) < \delta L^{1/3}\given \gamma \subset Q\Big) \leq \frac{\ep'}{3}\,.\]
    The left side is bounded above by $\bP^{\lambda_j, \u, \v}_{\H,\H;\wR}(\min_{x \in [-H_j^2, H_j^2]}\gamma(x) < \delta L^{1/3})/\bP^{\lambda_j, \u, \v}_{\H,\H;\wR}(\gamma\subset Q)$. But the proof of \cite[Theorem 7.1]{CKL24} shows that w.h.p., $\gamma \sim \bP^{\lambda_j, \u, \v}_{\H,\H;\wR}$ can be  coupled to an area tilted random walk in the bulk, i.e., in the interval $[-2H_j^2 + L^\delta, 2H_j^2 - L^\delta]$ for some $\delta > 0$, and the length of $\gamma$ outside of this interval is $O(L^{\delta})$. Hence, $\bP^{\lambda_j, \u, \v}_{\H,\H;\wR}(\gamma\subset Q)$ is a constant depending on $\delta_{\frac{\ep'}{3}, j-1}$, while $\bP^{\lambda_j, \u, \v}_{\H,\H;\wR}(\min_{x \in [-H_j^2, H_j^2]}\gamma(x) < \delta L^{1/3})$ goes to 0 as $\delta \to 0$, so there exists some constant $\delta$ where the ratio is bounded above by $\ep'/3$.
\end{proof}

\appendix
\addtocontents{toc}{\protect\setcounter{tocdepth}{1}}

\section{Proofs of miscellaneous random walk estimates}\label{app.miscellaneous}

In this appendix we provide the proofs of various lemmas from Section~\ref{s.ballot theorem} whose proofs are fairly standard or straightforward, as well as lemmas needed in their proofs. In Section~\ref{s.tilt bounds} we state and prove Lemma~\ref{l.tilt bound}, which controls the tilt parameter in terms of the drift its exponential tilt induces; in Section~\ref{s.characteristc function bounds} we collect some estimates on characteristic functions and prove the uniform local limit theorem estimate Lemma~\ref{l.ratio of local probabilities}; in Section \ref{s.RWGreen} we prove the uniform Green's function estimates Lemma \ref{lem.2DRWLLT}; in Section~\ref{s.2d rw fluctuations} we prove Lemma~\ref{l.random walk bridge maximum fluctuation}; and in Section~\ref{s.rw hitting line} we prove Lemma~\ref{l.probability random walk hits line}.

\subsection{Tilt bounds}\label{s.tilt bounds}

\begin{lemma}\label{l.tilt bound}
Let $\bm \mu = \E[\msf X]$. There exist $\varepsilon>0$ and a constant $C$ (depending on only the law of $\msf X$) such that, if $n\in\N$ and $\v,\u\in B_{\varepsilon n}(\bm \mu)$, then there exists a unique $\bm \theta^* \in \R^2$  such that $\E[\msf X\exp(\langle \bm\theta^*, \msf X\rangle)]/\E[\exp(\langle \bm\theta^*, \msf X\rangle)] = (\v-\u)/n$ and  $\|\bm\theta^*\|_{2} \leq C\|\tfrac{1}{n}(\v-\u) - \bm\mu\|_{2}$.
\end{lemma}

\begin{proof}
Let $\varphi(\bm\theta) = \E[\exp(\langle \bm\theta, \msf X\rangle)]$ and note that the assumed condition is to find $\bm\theta^*$ such that  $\nabla\log\varphi(\bm\theta^*) = (\v-\u)/n$. Now, $\bm\theta\mapsto \nabla \log \varphi(\bm\theta)$ is an analytic function with $\nabla \log\varphi(\bm 0) = \E[\bm X] = \bm \mu$ and Jacobian $\nabla^2 \log\varphi(\bm 0) = \mrm{Cov}(\msf X)$ strictly positive definite (and in particular, invertible). Thus by the inverse function theorem, it is an open map whose range contains $\bm \mu$, so there exists some $\varepsilon>0$ such that $B_{2\varepsilon}(\bm \mu)$ is a subset of the range of $\nabla\log \varphi$. Let $\rho>0$ be such that $(\nabla\log\varphi)^{-1}(B_{2\varepsilon}(\bm \mu)) \subseteq B_{\rho}(\bm 0)$.
Thus for $\u, \v \in B_{\varepsilon n}(\bm \mu)$, there exists a $\bm\theta^* \in B_{\rho}(\bm 0)$ (and which is unique by the strict convexity of $\log\varphi$) such that $\nabla\log\varphi(\bm\theta^*) = (\v-\u)/n$.

Now, since $\nabla\log\varphi(\bm 0) = \E[\bm X] = \bm \mu$, it follows by the fundamental theorem of calculus and chain rule that
\begin{align*}
\tfrac{1}{n}(\v-\u) - \bm\mu = \nabla\log\varphi(\bm\theta^*) - \nabla\log\varphi(\bm 0) = \int_0^1 \nabla^2\log\varphi(t\bm\theta^*)\bm\theta^*\,\mathrm dt.
\end{align*}
Take the inner product on both sides with $\bm\theta^*$ to obtain
\begin{align*}
\left\langle \bm\theta^*, \tfrac{1}{n}(\v-\u) - \bm\mu\right\rangle 
= \int_0^1 \left\langle \bm\theta^*, \nabla^2\log\varphi(t\bm\theta^*)\bm\theta^*\right\rangle \,\mathrm dt
&\geq \int_0^1 \lambda_{\min}(\nabla^2\log\varphi(t\bm\theta^*)) \,\mathrm dt \cdot \|\bm\theta^*\|_2^2\\
&\geq \min_{\bm\theta\in B_{\rho}(\bm 0)}\lambda_{\min}(\nabla^2\log\varphi(\bm\theta)) \cdot \|\bm\theta^*\|_2^2.
\end{align*}
We recall that for every $\bm\theta$ for which $\varphi(\bm\theta)$ is defined, $\nabla^2\log\varphi(\bm\theta)$ is positive definite, i.e., it holds that $\lambda_{\min}(\nabla^2\log\varphi(\bm\theta)) > 0$. Since $\lambda_{\min}(\nabla^2\log\varphi(\bm\theta))$ is a continuous function of $\bm\theta$, it follows that the minimum in the previous display is a positive constant $c$. Applying the Cauchy-Schwarz inequality to the left-hand side of the previous display and simplifying then yields
\begin{align*}
\|\bm\theta^*\|_2 \leq c^{-1}\left\|\tfrac{1}{n}(\v-\u) - \bm\mu\right\| ,
\end{align*}
which completes the proof.
\end{proof}

\subsection{Characteristic function bounds}\label{s.characteristc function bounds}

\begin{lemma}\label{l.sharper triangle inequality}
Let $z_1, \ldots, z_n\in \C$ and let $\theta_i=\mrm{arg}(z_i)$ for $i=1, \ldots, n$. Then there exists $\theta\in[0,2\pi)$ such that
\begin{align*}
\left|\sum_{i=1}^n z_i \right| = \sum_{i=1}^n |z_i|\cos(\theta-\theta_i).
\end{align*}
\end{lemma}

\begin{proof}
Let $T = \sum_{i=1}^n z_i$ and $\theta = \mrm{arg}(T)$. Then
is real, so taking real parts and using that $\cos(x) = \cos(-x)$ completes the proof.
\end{proof}

\begin{lemma}\label{l.chara func bound away from 0}
Let $\sX$ be a $\Z^d$-valued random variable with moment generating function $M$ that has radius of convergence strictly greater than some $\lambda_0>0$. Suppose the span of the support of $\sX$ is $\Z^d$. Let $\psi_{\bm \lambda}$ be the characteristic function of $\sX$ under $\tilde\P_{\bm \lambda}$, where $\tilde \P_{\bm \lambda}$ is the probability measure under which the law of $\sX$ is an exponential tilt of the law of $\sX$ under $\P$, i.e., $\tilde\P_{\bm \lambda}(\sX\in \cdot) = \E[e^{\langle \bm \lambda, \sX\rangle}\one_{\sX\in\cdot}]/M(\bm \lambda)$.  Then for all $\delta>0$, there exists $\rho>0$ such that
\begin{align*}
\sup_{|\bm \lambda| \leq \lambda_0} \sup_{\|\bm t\|_2 \in [\delta, \pi]} |\psi_{\bm \lambda}(\bm t)| \leq 1-\rho.
\end{align*}
\end{lemma}

\begin{proof}[Proof of Lemma~\ref{l.ratio of local probabilities}]
Let $\tilde \sfS(k) = \sfS(k) - (\v- \u)\frac{k}{n}$, which is a drift $\bm 0$ random walk under $\tilde \P$. We start with the simple observation that
\begin{align*}
\tilde\P^{\u}\left( \sfS(n) = \v + \w \right) = \tilde\P^{\bm 0}\left( \sfS(n) - (\v - \u) = \w \right) = \tilde\P^{\bm 0}\left( \tilde \sfS(n) = \w \right).
\end{align*}
Let $\psi_n(\bm t) = \tilde\E^{\bm 0}[e^{i\langle \bm t, \tilde S(1)\rangle}]$ be the characteristic function of the increment of $\tilde \sfS(k)$ under $\tilde \P$ (note that this increment law depends on $n$). Then $\psi_n(\bm t)^n$ is the characteristic function of $\tilde \sfS(n)$ under $\tilde \P^{\bm 0}$. By the Fourier inversion formula,
\begin{align*}
\tilde\P^{\bm 0}\left( \tilde \sfS(n) = \w \right) = \frac{1}{(2\pi)^d}\int_{[-\pi,\pi]^d} \psi_n(\bm t)^ne^{-i\langle \bm t,\w\rangle} \,\diff\bm t.
\end{align*}
Since the support of $\sfS(1)$ spans $\Z^d$, Lemma~\ref{l.chara func bound away from 0} yields that for all $\delta>0$, there exists $\rho>0$ (independent of $n$) such that $|\tilde \E^{\bm 0}[e^{i\langle \bm t, \sfS(1)\rangle}]| \leq 1-\rho$ for all $\|\bm t\|_2 \in[\delta, \pi]$, as long as $\|\bm\theta^*\|_2\leq \lambda_0$ (as in Lemma~\ref{l.chara func bound away from 0}); since $\psi_n(t) = \tilde \E^{\bm 0}[e^{i\langle \bm t, \sfS(1)\rangle}e^{-i\langle \bm t, (\v-\u)/n\rangle}]$, the same estimate holds for $\psi_n(\bm t)$. The condition on $\bm \theta^*$ is guaranteed by Lemma~\ref{l.tilt bound} and the assumption $\|\frac{\v-\u}{n}-\bm\mu\|_2 \leq \varepsilon$. Thus it follows that
\begin{align*}
\left|\frac{1}{(2\pi)^d}\int_{\|\bm t\|_2 \in [\delta,\pi]} \psi_n(\bm t)^ne^{-i\langle \bm t, \w\rangle} \,\diff\bm t\right| \leq (1-\rho)^n.
\end{align*}

So it suffices to show that $\frac{1}{(2\pi)^d}\int_{\|\bm t\|_2\leq \delta} \psi_n(\bm t)^ne^{-i\langle \bm t, \w\rangle} \,\diff\bm t \in[cn^{-1}, c^{-1}n^{-1}]$. We first do a change of variable and write
\begin{align}\label{e.restricted fourier inversion}
\frac{1}{(2\pi)^d}\int_{\|\bm t\|_2\leq \delta} \psi_n(\bm t)^ne^{-i\langle \bm t, \w\rangle} \,\diff\bm t = \frac{1}{(2\pi)^dn^{d/2}}\int_{\|\bm t\|_2\leq \delta n^{1/2}} \psi_n\left(\frac{\bm t}{n^{1/2}}\right)^ne^{-i\langle \bm t, \w n^{-1/2}\rangle} \,\diff\bm t.
\end{align}

To analyze this, let $\tilde \Sigma_n = \tilde\E^{\bm 0}[\tilde \sfS(1)\tilde \sfS(1)^T]$ be the covariance matrix of the increment. Now, for $\|\bm t\|_2\leq \delta n^{1/2}$, a Taylor expansion of $\psi_n$ around $\bm 0$ yields that
\begin{align}\label{e.characteristic function expansion}
\psi_n\left(\frac{\bm t}{n^{1/2}}\right) = 1 + in^{-1/2}\langle \bm t,\tilde\E[\tilde \sfS(1)]\rangle - \tfrac{1}{2}n^{-1}\bm t^T\tilde \Sigma_n \bm t - \tfrac{i}{6}n^{-3/2}\tilde\E[\langle \bm t, \tilde \sfS(1)\rangle^3 e^{iun^{-1/2}\langle \bm t, \tilde \sfS(1)\rangle}]
\end{align}
for some $u \in [0,1]$. Recall $\tilde\E[\tilde \sfS(1)] = 0$. Next, by the definition of $\tilde\E$, Cauchy-Schwarz, and using that $\|\bm\theta^*\|_2$ is bounded (by Lemma~\ref{l.tilt bound}), it follows that there exists $C<\infty$ such that whenever $\|\frac{\v -\u}{n}-\bm\mu\|_2 \leq \varepsilon$,
\begin{align*}
\left|\tilde\E[\langle \bm t, \tilde \sfS(1)\rangle^3 e^{iun^{-1/2}\langle \bm t, \tilde \sfS(1)\rangle}]\right| \leq C\|\bm t\|_2^3.
\end{align*}
Now, if $\tilde\lambda_{\min, n}$ is the smallest eigenvalue of $\tilde\Sigma_n$, we know that $\bm t^T\tilde \Sigma_n \bm t \geq \tilde\lambda_{\min, n}\|\bm t\|_2^2$. Further, $\tilde\lambda_{\min, n}$ (as well as $\tilde\lambda_{\max, n}$) is a continuous function of the tilt parameter. Recall that $\lambda_{\min} > 0$ is the smallest eigenvalue of $\Sigma = \E[\sfS(1)\sfS(1)^T]$ (i.e., the covariance matrix of the untilted random walk increment). Then by Lemma~\ref{l.tilt bound} and continuity, there exists $\varepsilon>0$ and $\eta>0$ such that, if $\|\frac{\v-\u}{n}-\bm\mu\|_2\leq \varepsilon$, then $\tilde\lambda_{\min, n}>\eta$ and $\tilde\lambda_{\max, n}<\eta^{-1}$. Thus, we may write
\begin{align*}
\psi_n\left(\frac{\bm t}{n^{1/2}}\right) = 1 - \tfrac{1}{2}n^{-1}\bm t^T\tilde \Sigma_n \bm t \left(1+n^{-1/2}h_n(\bm t)\right)
\end{align*}
for some $h_n(\bm t)$ satisfying $|h_n(\bm t)| \leq C\|\bm t\|_2$.
For a $\delta>0$ small enough and all $\|\bm t\|_2 \leq \delta n^{1/2}$, this implies that there exists a $g_n$ which satisfies $\sup_{\|\bm t\|_2\leq \delta n^{1/2}}|g_n(\bm t)| \to 0$ as $n\to\infty$ such that
\begin{align*}
\psi_n\left(\frac{\bm t}{n^{1/2}}\right)^n = \exp\left(-\tfrac{1}{2}\bm t^T\tilde \Sigma_n \bm t \right)(1+g_n(\bm t)).
\end{align*}
Note that
\begin{align*}
\frac{1}{(2\pi)^d\sqrt{\det\tilde\Sigma_n^{-1}}}\int_{\R^d} \exp\left(-\frac{1}{2}\bm t^T\tilde\Sigma_n\bm t - i\langle \bm t, \w n^{-12}\rangle\right)\,\diff \bm t = \exp\left(-\frac{1}{2n}\w^T\tilde\Sigma_n^{-1}\w\right)
\end{align*}
as the left-hand side is the characteristic function of a multivariate normal distribution with mean zero and covariance matrix $\tilde\Sigma_n^{-1}$. Since $\tilde\lambda_{\min, n}$ and $\tilde\lambda_{\max, n}$ are bounded uniformly away from zero and $\infty$, and $\|\w\|_2 \leq Mn^{1/2}$, it follows that the integral on the left-hand side of the previous display is bounded uniformly (though depending on $M$) away from zero and $\infty$ as well.

We substitute the last two displays into \eqref{e.restricted fourier inversion} and take $n$ large enough that $\sup_{\|\bm t\|_2\leq \delta n^{1/2}}|g_n(\bm t)| \leq \frac{1}{2}$. Using that $\int_{\|\bm t\|_2> \delta n^{1/2}} \exp(-\frac{1}{2}\bm t^T\tilde\Sigma_n\bm t)\,\diff\bm t \to 0$ yields that, for some $c>0$,
\begin{align*}
\left|\frac{1}{(2\pi)^dn^{d/2}}\int_{\|\bm t\|_2\leq \delta n^{1/2}} \psi_n\left(\frac{\bm t}{n^{1/2}}\right)^ne^{-i\langle \bm t,\w n^{-1/2}\rangle} \,\diff\bm t\right| \in[cn^{-d/2}, c^{-1}n^{-d/2}],
\end{align*}
which establishes that $\tilde\P^{\u}\left( \sfS(n) = \v+\w \right) \in [cn^{-d/2}, c^{-1}n^{-d/2}]$ as required.

Now, since for any $\y$ and $\z$ in $\Z^d$ it holds that
\begin{align*}
\tilde\P^{\y}(\sfS(n) = \z) = \frac{1}{(2\pi)^d}\int_{\|\bm t\|_2 \in [\delta, \pi]}\psi_n(\bm t)^ne^{-i\langle \bm t, \z-\y\rangle}\,\mathrm d\bm t
\end{align*}
(where $\tilde \P$ is implicitly defined using $\u,\v$ still), the above estimates also establish that
\begin{align*}
\tilde\P^{\y}(\sfS(n) = \z) \leq c^{-1}n^{-d/2}
\end{align*}
with a $c>0$ uniform over $\u,\v$ such that $\|\frac{\v-\u}{n}-\bm\mu\|_2 \leq \varepsilon$ and all $\y,\z\in\Z^d$; this is simply because the upper bound part of the previous argument relied only on the triangle inequality and bounds on the absolute value of $|\psi_n(\bm t)|$, which of course is the same as that of $|\psi_n(\bm t)e^{-i\langle \bm t, \z-\y\rangle}|$. This completes the proof.
\end{proof}

\begin{proof}[Proof of Lemma~\ref{l.chara func bound away from 0}]
By definition,
By Lemma~\ref{l.sharper triangle inequality},
\begin{align}\label{e.absolute value of charac func bound}
|\psi_{\bm\lambda}(\bm t)| \leq \sup_{\theta\in[0,2\pi)}\sum_{\bm a\in\Z^d}\tilde\P_{\bm \lambda}(\sX = \bm a) \cos(\theta- \langle \bm t, \bm a\rangle).
\end{align}
We first claim that for every fixed $\bm \lambda, \theta,$ and $\bm t \in [\delta,\pi]^d$, the sum inside the supremum above is strictly smaller than 1. Indeed, the sum is clearly bounded above by $1$ and equality holds if and only if $\langle \bm t, \bm a\rangle\in \theta + 2\pi\Z$ for all $\bm a\in\Z^d$ for which $\tilde\P_{\bm \lambda}(\sX=a) > 0$. The condition $\langle \bm t, \bm a\rangle \in \theta + 2\pi\Z$ for all $\bm a$ implies $\langle \bm t, \bm a-\bm b\rangle \in 2\pi\Z$ for all $\bm a,\bm b \in \mrm{Supp}(\sX)$ (which is the same under both $\P$ and $\tilde\P_{\bm \lambda}$ for all $\bm \lambda$). Since $\{\bm a-\bm b: \bm a, \bm b\in\mrm{Supp}(\sX)\} = \Z^d$ by assumption this implies $\langle \bm t, \bm v\rangle \in 2\pi\Z$ for all $v\in\Z^d$. Taking $\bm v = \bm e_i$ for $i=1, \ldots, d$ implies $t_i\in 2\pi\Z$ for each $i=1, \ldots, d$. This is not possible since $\|\bm t\|_2\in[\delta,\pi]$.

With this claim established, the proof will be complete if we can show that the sum in \eqref{e.absolute value of charac func bound} is a continuous function of $\bm\lambda, \bm t,$ and $\theta$, since all take values in compact sets. For this it suffices to show that
\begin{align}\label{e.to show for charac func bound}
\lim_{M\to\infty}\sup_{\bm\lambda,\bm t, \theta}\left|\sum_{|\bm a|\geq M, \bm a\in\Z^d}\tilde\P_{\bm \lambda}(\sX=\bm a) \cos(\theta- \langle \bm t, \bm a\rangle)\right| = 0.
\end{align}
For this, by the triangle inequality,
\begin{align*}
\left|\sum_{|\bm a|\geq M, \bm a\in\Z^d}\tilde\P_{\bm \lambda}(\sX=\bm a) \cos(\theta- \langle \bm t, \bm a\rangle)\right| \leq \sum_{|\bm a|\geq M, \bm a\in\Z^d}\tilde\P_{\bm \lambda}(\sX = \bm a) = \tilde\P_{\bm \lambda}\left(\|\sX\|_2 \geq M\right).
\end{align*}
By the Markov inequality,
\begin{align*}
\tilde\P_{\bm \lambda}\left(\|\sX\|_2 \geq M\right) &\leq \frac{\tilde\E_{\bm \lambda}[\|\sX\|_2]}{M} = \frac{\E[\|\sX\|_2e^{\langle \bm\lambda, \sX\rangle}]}{M\E[e^{\langle \bm\lambda, \sX\rangle}]}.
\end{align*}
Now, by the continuity in $\bm\lambda$ of the right-hand side, there exists a $C<\infty$ such that the right-hand side is at most $C/M$ for all $|\bm\lambda|\leq \lambda_0$. This clearly converges to $0$ as $M\to\infty$, which establishes~\eqref{e.to show for charac func bound} and completes the proof.
\end{proof}

\subsection{2D random walk maximum and hitting estimates}\label{s.RWGreen}

In this section we prove Lemma \ref{lem.2DRWtail}. The proof will employ tilting to reduce to the case of mean zero 1D random walk bridges, which were dealt with in \cite{RWAT}. 

We will need estimates on the Green's functions $\P^\u(\mathsf{H}_\v < \infty)$. Such estimates were established in \cite[Proposition 3.2]{ioffe2014} for displacements $\v-\u$ on a subdiffusive scale. Here we deal with more general displacements by making use of tilted random walk measures, which we define as follows. Denote the increments of $\mathsf{S}$ by $(T,Z)$. For $\xi\in\mathbb{R}$ sufficiently small, there is a unique $\lambda(\xi)$ such that
\begin{equation}
    \mathbb{E}e^{\xi Z - \lambda(\xi)T} = 1.
\end{equation}
We then let $\mathbb{P}_\xi$ denote the law of the random walk (started from 0) with increments $\mathsf{X}^\xi = (T^\xi,Z^\xi)$ given by $\mathbb{P}(T^\xi = t, Z^\xi = z) = e^{\xi z - \lambda(\xi)t} \mathbb{P}(T=t,Z=z)$. The corresponding bridge law, starting at $\u$ and conditioned to hit $\v$, will be denoted $\mathbb{P}_\xi^{\u,\v}$; by Lemma \ref{l.equivalence of bridge laws} this is precisely the same as the untilted bridge law $\mathbb{P}^{\u,\v}$.

For $s$ in a neighborhood of 0, we may choose $\xi_s$ so that $\lambda'(\xi_s) = s$ (see Lemma~\ref{l.tilt bound}). Then $\E{Z}^{\xi_s}/\E{T}^{\xi_s} = s$, so that the 1D random walk $R_j := S_2(j) - sS_1(j)$ has mean 0.

\begin{lemma}\label{lem.2DRWLLT}
    There exists a bounded interval $K$ so that 
    \[
    \inf_{\mathsf{v} :\, v_2/v_1 \in K} \P_{\xi_{v_2/v_1}}(\mathsf{H}_\mathsf{v}<\infty) \ge cv_1^{-1/2}, \quad \sup_{s\in K}\sup_{y\in\Z} \P_{\xi_s}(\mathsf{H}_{(r,y)} < \infty) \le Cr^{-1/2} \mbox{ for all } r>0.
    \]
\end{lemma}

This lemma is largely a consequence of Lemma \ref{l.ratio of local probabilities}, which establishes similar bounds for local limit probabilities; we give the proof at the end of this subsection.

\begin{proof}[Proof of Lemma \ref{lem.2DRWtail}]
    The proof is a quick consequence of Lemma \ref{lem.2DRWLLT} and an analogous statement for 1D random walks from \cite{RWAT}. Shifting the walk vertically by $u_2$, it suffices to establish the estimate for $\u=\mathsf{0}$ and $\v$ replaced by $\mathsf{w} = (w_1,w_2) := (v_1,v_2-u_2)$. Let $s = w_2/w_1$, choose $\xi_s$ so that $\lambda'(\xi_s) = s$, and consider the 1D random walk $R_j := S_2(j) - s S_1(j)$ as above. Then the left hand side of \eqref{eq.2DRWmax} is bounded above by
    \begin{equation}\label{eq.maxR}
        \P_{\xi_s}^{\mathsf{0},\mathsf{w}}\left(\max_k R_k \ge M\right).
    \end{equation}
    We now split into cases depending on whether the value $M$ is attained in the left or right half of the walk. Let $\tau = \tau_M := \inf\{k : R_k \ge M\}$, and define the events $A_\mathrm{L} = \{\tau_M<\infty, \, S_1(\tau_M) \le w_1/2\}$ and $A_{\mathrm{R}} = \{\tau_M < \infty, \, S_1(\tau_M) > w_1/2\}$. We also introduce the notation $G_s(x,y) := \P_{\xi_s}(\mathsf{H}_{(x,y)}<\infty)$. For $A_{\mathrm{L}}$, by the strong Markov property we have
    \begin{align*}
        \P_{\xi_s}^{\mathsf{0},\mathsf{w}} (A_{\mathrm{L}}) &= \E_{\xi_s}\left[ \one_{\tau<\infty, \, S_1(\tau) \le w_1/2} \frac{G_s(\mathsf{w} - \mathsf{S}(\tau))}{G_s(\mathsf{w})} \right].
    \end{align*}
    Now on the event inside the expectation, we have $w_1-S_1(\tau) \ge w_1/2$, so it follows from the bounds in Lemma \ref{lem.2DRWLLT} that the ratio $G_s(\mathsf{w} - \mathsf{S}(\tau)) / G_s(\mathsf{w})$ is bounded above by a constant $C$. Thus
    \begin{equation}
        \P_{\xi_s}^{\mathsf{0},\mathsf{w}} (A_{\mathrm{L}}) \le C\cdot \P_{\xi_s}(\tau<\infty,\, S_1(\tau)\le w_1/2) \le C\cdot \P_{\xi_s}\left(\max_{k\le w_1/2} R_k \ge M\right).
    \end{equation}
    Since $R_k$ is a mean zero 1D random walk with finite exponential moments, uniformly over tilts $s\in K$, it follows from \cite[Lemma 3.4]{RWAT} that the last expression is bounded above by $C\exp(-c(\frac{M^2}{w_1} \wedge M))$.

    Now to handle the event $A_{\mathrm{R}}$, we reverse the random walk. Namely, define $\hat{\mathsf{S}}(k) := \mathsf{w} - {\mathsf{S}}(\mathsf{H}_{\mathsf{w}}-k)$. Then $\hat{\mathsf{S}}$ has increments $\hat{\mathsf{S}}(k+1)-\hat{\mathsf{S}}(k) = \mathsf{S}(\mathsf{H}_\mathsf{w} - k-1) - \mathsf{S}(\mathsf{H}_\mathsf{w}-k) = (-\mathsf{T},-\mathsf{Z})$. In particular, the 1D walk $\hat{R}_k = \hat{S}_2(k) - s\hat{S}_1(k)$ has the same law as $-R_k$. The event $A_\mathrm{R}$ can be rewritten as $\{\tau_M<\infty, \, \hat{S}_1(\tau_M) < w_1/2\}$, and so the same argument as above applied to $\hat{R}_k$ implies that $\P_{\xi_s}^{\mathsf{0},\mathsf{w}}(A_\mathrm{R}) \le C\exp(-c(\frac{M^2}{w_1}\wedge M))$. Applying a union bound in \eqref{eq.maxR} completes the proof.
\end{proof}

\begin{proof}[Proof of Lemma \ref{lem.2DRWLLT}]
Write $s=v_2/v_1$, and let $\mathsf{m}_{s} := \E\mathsf{X}^{\xi_s}  =: (\mu_s, s\mu_s)$. Note that because $\E^{c|\mathsf{X}|}<\infty$ for some $c>0$ by assumption, for $s$ lying in a sufficiently small compact interval $K$ around 0, $\xi_s$ and $\lambda(\xi_s)$ are small enough so that $\E e^{|\mathsf{X}^{\xi_s}|} < \infty$. The covariance matrix of $\mathsf{X}^{\xi_s}$ is nondegenerate as long as that of $\mathsf{X}$ is.

For the lower bound, we decompose
\begin{equation}\label{eq:green_upper}
    \P_{\xi_s}(\mathsf{H}_\v < \infty) = \sum_{n=1}^{v_1} \P_{\xi_s}(\mathsf{S}(n)=\v) \ge \sum_{|n-v_1/\mu_s|\le \sqrt{v_1}} \P_{\xi_s}(\mathsf{S}(n)=\v).
\end{equation}
We now further tilt the law $\P_{\xi_s}$ to have increment mean $\mathsf{v}/n$. Namely, define $\tilde{\P}_{\xi_s}$ by $d\tilde{\P}_{\xi_s}/d\P_{\xi_s}(\mathsf{X}) \propto e^{\langle \bm{\theta}^*,\mathsf{X}\rangle}$, where $\bm{\theta}^*$ is unique so that $\tilde\E_{\xi_s}\mathsf{X} = \v/n$. More precisely, $\bm{\theta}^*$ is unique such that $\nabla\varphi_s(\bm{\theta}^*) = \v/n$, where $\varphi_s(\bm{\theta}) = \log \E_{\xi_s} e^{\langle \bm{\theta},\mathsf{X}\rangle}$. For $n$ in the range of summation in \eqref{eq:green_upper}, we have 
\begin{equation}\label{eq:vms}
\lVert \v - n\mathsf{m}_{s}\rVert_2 = |v_1-n\mu_s|\cdot\lVert(1,s)\rVert_2 \le C\sqrt{n}
\end{equation}
for some $C>0$ depending on $s$.

Now we recall from elementary convex analysis that the Legendre dual $\varphi_s^*$ of $\varphi_s$ satisfies $\varphi_s^*(\v/n) = \langle\bm{\theta}^*,\v/n\rangle - \varphi_s(\bm\theta^*)$. It follows that 
\begin{equation}\label{eq:llt_tilt}
    \P_{\xi_s}(\mathsf{S}(n)=\v) = e^{-\langle \bm\theta^*,\v/n\rangle + n\varphi_s(\bm\theta^*)} \tilde\P_{\xi_s}(\mathsf{S}(n)=\v) = e^{-n\varphi_s^*(\v/n)} \tilde\P_{\xi_s}(\mathsf{S}(n)=\v).
\end{equation} 
The nondegenerate covariance assumption implies that $\nabla^2\varphi_s$ is nondegenerate, and since $\varphi_s^*(\mathsf{m}_s) = 0$ and $\nabla\varphi_s^*(\mathsf{m}_s)=0$, it follows from Taylor's theorem that $c\lVert \bm\theta-\mathsf{m}_s\rVert_2^2 \le \varphi_s^*(\bm\theta) \le c^{-1}\lVert\bm\theta-\mathsf{m}_s\rVert_2^2$ uniformly over $s\in K$ and $\bm\theta$ near $\mathsf{m}_s$. Taking $\bm\theta = \v/n$ and using \eqref{eq:vms} yields $\varphi_s^*(\v/n) \le c^{-1}(Cn^{-1/2})^2 \le Cn^{-1}$. Returning to \eqref{eq:llt_tilt}, we have $\P_{\xi_s}(\mathsf{S}(n)=\v) \ge c\tilde\P_{\xi_s}(\mathsf{S}(n)=\v)$ uniformly over $s\in K$ and $n$ in the summation range in \eqref{eq:green_upper}. Applying Lemma \ref{l.ratio of local probabilities}, we obtain
\[
\P_{\xi_s}(\mathsf{H}_\v<\infty) \ge c'\sum_{|n-v_1/\mu_s| \le \sqrt{v_1}} cn^{-1} \ge c' \sqrt{v_1}\cdot \frac{c}{\sqrt{v_1}+v_1/\mu_s} \ge cv_1^{-1/2}.
\]
The constants above depend only on $s$ and the increment law, so the infimum over $\v$ with $s = v_2/v_1$ lying in a small enough interval $K$ is also bounded below by $cv_1^{-1/2}$.

For the upper bound, we tilt only by the horizontal coordinate. Namely, for $n$ fixed define $\tilde\P_{\xi_s}$ by $d\tilde\P_{\xi_s}/d\P_{\xi_s}(T,Z) \propto e^{\theta^*T}$, where $\theta^*$ is uniquely chosen so that $\tilde\E_{\xi_s} T = v_1/n$. In particular $\theta^*$ satisfies $\kappa_s'(\theta^*) = v_1/n$, where $\kappa_s(\theta) = \log\E_{\xi_s} e^{\theta T}$. The uniform upper bound in Lemma \ref{l.ratio of local probabilities} implies that for all $n$,
\[
\P_{\xi_s}(\mathsf{S}(n)=\v) = e^{-\theta^*v_1 + n\kappa_s(\theta^*)}\tilde\P_{\xi_s}(\mathsf{S}(n)=\v) \le c^{-1} n^{-1}e^{-\theta^*v_1 +n\kappa_s(\theta^*)} = c^{-1} n^{-1}e^{-n\kappa_s^*(v_1/n)},
\]
where $\kappa_s^*$ is the Legendre dual of $\kappa_s$. The same argument  as above shows that $\kappa_s^*(v_1/n) \ge c'(v_1/n-\mu_s)^2$, hence
\begin{equation}
    \P_{\xi_s}(\mathsf{S}(n)=\v) \le c^{-1}n^{-1} e^{-c'(v_1-n\mu_s)^2/n}.
\end{equation}
It follows that
\begin{align*}
    \sum_{|n-v_1/\mu_s|\le v_1/2\mu_s} \P_{\xi_s}(\mathsf{S}(n)=\v) &\le \frac{c^{-1}}{v_1/2\mu_s} \sum_{n} e^{-c'\mu_s(n-v_1/\mu_s)^2/(\frac32 v_1)}\\
    &\le \frac{C}{v_1}\int_{-\infty}^\infty e^{-c''(x-v_1/\mu_s)^2/v_1}\,dx \le Cv_1^{-1/2}.
\end{align*}
On the other hand, the Chernoff bound gives, for any $\theta>0$,
\begin{align*}
    \sum_{|n-v_1/\mu_s|>v_1/2\mu_s} \!\!\!\!\P_{\xi_s}(\mathsf{S}(n)=\v) &\le \sum_{n = 1}^{v_1/2\mu_s} \P_{\xi_s}(S_1(n) - n\mu_s  \ge v_1/2) +\!\sum_{n=3v_1/2\mu_s}^{v_1} \P_{\xi_s}(-S_1(n) + n\mu_s  \ge v_1/2)\\
    &\le \sum_{n=1}^{v_1/2\mu_s} e^{-\theta (v_1/2+n\mu_s)+n \kappa_s(\theta)} + \sum_{n=3v_1/2\mu_s}^{v_1} e^{-\theta(v_1/2-n\mu_s)+n\kappa_s(-\theta)}.
\end{align*}
Now $\kappa_s(\theta) = \mu_s\theta + O(\theta^2)$, so the summands in the last line are bounded above by $\exp(-\theta v_1/2 + C\theta^2n) \le \exp(-\theta v_1/4)$ for $\theta\le (4C)^{-1}$. Thus the two sums in the last display are both bounded above by $v_1 e^{-\theta v_1/4} \le C'v_1^{-1/2}$, where $C'$ depends only on $C$. Combining with the previous display proves the desired upper bound.
\end{proof}

Next we turn to the hitting time estimate Lemma~\ref{lem:hitting-time-est}. Its proof needs a sharp local limit estimate from \cite{richter58}; it differs from Lemma~\ref{l.ratio of local probabilities} in that it has a precise exponent but does not concern tilted laws (and therefore also does not yield uniformity over the tilt).

\begin{lemma}[{\cite[Theorem 2]{richter58}}]\label{lem:2D-local-lim-theorem-Ric} Let $(\mu, 0)$ and $\Sigma$ denote the mean and covariance matrix for the increment law of the random walk $\sfS$. Define the centered walk $\sfS'(n) := \sfS(n) - n(\mu, 0)$. For $n \in \Z_+$, and $\w \in \Z^2$ such that $|\w| = o(n)$ as $n \to \infty$,
        \[\P^{\mathsf{0}}_{\RW}(\sfS'(n) = \w) = \frac{1}{2\pi n\sqrt{\det\Sigma}}e^{-\w^t\Sigma^{-1} \w/2n + n\Psi(\w/n)}\left(1+O\left(\tfrac{\norm{\w}}{n}\right)\right)\,,\]
        where $\Psi = \sum_{k = 3}^\infty Q_k$ with each $Q_k$ a multi-linear form of degree $k$ with coefficients depending only on $\P$, such that $\Psi$ converges for all sufficiently small vectors.
\end{lemma}

\begin{proof}[Proof of Lemma~\ref{lem:hitting-time-est}]
    We may assume that $v_1$ is sufficiently large, since the lemma is trivially true if we only consider finitely many $v_1$ by setting $C$ large enough. Since the random walk can only move right, we have that for any time $t$, 
    \[\P^{\mathsf{0}}_{\RW}(\sH_\v =t) = \P^{\mathsf{0}}_{\RW}(\sfS(t) = \v)\,.\]
    In particular, for any fixed $\varepsilon > 0$ we have
    \[\P^{\mathsf{0}}_{\RW}\left(\sH_\v \leq \tfrac{v_1}{\mu} - \varepsilon v_1\right) \leq \P^{\mathsf{0}}_{\RW}\left(\sum_{i =1}^{v_1/\mu - \varepsilon v_1}X_1(i) \geq v_1\right) \leq \exp(-c\varepsilon^2 v_1)\,,\]
    where the second inequality follows by a Chernoff bound. We can similarly bound the probability that $\sH_\v \geq \frac{v_1}{\mu} + \varepsilon v_1$.

    For the remaining possible values of $\sH_\v$, we will use the local limit theorem stated above in \cref{lem:2D-local-lim-theorem-Ric}. We first write
    \[\P^{\mathsf{0}}_{\RW}(\sfS(\tfrac{v_1}{\mu} + k) = \v) = \P^{\mathsf{0}}_{\RW}(\sfS'(\tfrac{v_1}{\mu}+k) = \v - (v_1, 0) - (\mu k, 0)) = \P^{\mathsf{0}}_{\RW}(\sfS'(\tfrac{v_1}{\mu}+k) = (-\mu k, v_2))\,.\]
    We only need to consider $|k| \leq \varepsilon v_1$, and recall $v_2\leq \varepsilon v_1$. Then, by Lemma~\ref{lem:2D-local-lim-theorem-Ric} with $n=\tfrac{v_1}{\mu}+k$ and for all sufficiently small $\varepsilon$,
    \[\left|(\tfrac{v_1}{\mu}+k)\Psi\left(\frac{(-\mu k, v_2)}{\tfrac{v_1}{\mu}+k}\right)\right| \leq C\frac{|k|^3 + |k|^2v_2 + |k|v_2^2 + v_2^3}{v_1^2} \leq C\frac{\max(|k|^3, v_2^3)}{v_1^2}\]
    for a constant $C$ depending only on the increment law $\P$.
    Similarly, the term $1+O(\|w\|/n)$ in Lemma~\ref{lem:2D-local-lim-theorem-Ric} is
    \[1+O\left(\tfrac{\sqrt{\mu^2k^2+v_2^2}}{v_1}\right) = 1+O(\varepsilon^2).\]
    Lastly, for the Gaussian term of $e^{-\w^t\Sigma^{-1} \w/2n}$ with $\w = (-\mu k,v_2)$, we have \[\exp(-c_1(k^2 + kv_2 +v_2^2)/v_1) \leq e^{-\w^t\Sigma^{-1} \w/2n} \leq \exp(-c_2(k^2 + kv_2 + v_2^2)/v_1)\,,\]
    for constants $c_1, c_2$ depending only on the random walk increment law. Since $\frac{1}{2}\max(|k|,v_2)^2 \leq k^2+kv_2+v_2^2 \leq 3\max(|k|,v_2)^2$, and $\max(|k|^3, v_2^3)/v_1^2 \leq \varepsilon \max(|k|,v_2)^2/v_1$, we obtain from Lemma~\ref{lem:2D-local-lim-theorem-Ric} that, for small enough $\varepsilon$,
    \begin{align*}
    \frac{C^{-1}}{v_1}\exp\left(-c_1\frac{\max(k,v_2)^2}{v_1}\right) \leq \P^{\mathsf{0}}_{\RW}(\sfS(\tfrac{v_1}{\mu} + k) = \v) \leq \frac{C}{v_1}\exp\left(-c_2\frac{\max(k,v_2)^2}{v_1}\right)
    \end{align*}
    for all $|v_2| \leq \varepsilon v_1$. We now use this to analyze the probability of interest in two cases. In both cases we first lower bound the probability of the event being conditioned on and then upper bound the unconditional probability of $\sH_\v$ lying outside the claimed interval.
    
    \textbf{Case 1: $v_2 \geq \sqrt{v_1}$.} We have, for any $\delta>0$ and some constant $c_3$ depending only on the law of the random walk increment,
    \begin{align*}
        \P^{\mathsf{0}}_{\RW}\left(\sH_\v < \infty\right) 
         \geq \sum_{|k| \leq \delta v_2}\P^{\mathsf{0}}_{\RW}(\sfS(\tfrac{v_1}{\mu} + k) = \v) \geq \tfrac{2c_3\delta v_2}{v_1}\exp(-3c_1\delta^2\tfrac{v_2^2}{v_1})\,,
    \end{align*}
    and 
    \begin{align*}
        \sum_{Kv_2 \leq |k| \leq \varepsilon v_1}\P^{\mathsf{0}}_{\RW}(\sfS(\tfrac{v_1} {\mu} + k) = \v) &\leq \sum_{Kv_2 \leq |k| \leq \varepsilon v_1}\tfrac{c_3}{v_1}\exp(-c_2\tfrac{k^2}{v_1}) \\
        &\leq \tfrac{2c_3}{v_1}\exp(-c_2\tfrac{K^2v_2^2}{v_1})\sum_{0 \leq j \leq \varepsilon v_1-Kv_2}\exp(-c_2\tfrac{2Kv_2}{v_1}j)\\
        &\leq \tfrac{2c_3}{c_2Kv_2}\exp(-c_2\tfrac{K^2v_2^2}{v_1})\,,
    \end{align*}
    where the last inequality above follows by the geometric sum and the inequality $1 - e^{-x} \geq \frac{x}{2}$ for $0 \leq x \leq 1$. So we obtain
    \begin{align*}
    \P^{\mathsf{0}}_{\RW}\left(\sH_\v \not\in [\tfrac{v_1}{\mu} - Kv_2, \tfrac{v_1}{\mu} + Kv_2] \given \sH_\v < \infty\right) &\leq C\frac{v_1\delta^{-1}}{Kv_2^2}\exp\left(-c_2\frac{K^2v_2^2}{v_1} + 3c_1\delta^2\frac{v_2^2}{v_1}\right)\\
    &\quad + C\frac{v_1\delta^{-1}}{v_2}\exp\left(-c\varepsilon^2v_1 + 3c_1\delta^2\frac{v_2^2}{v_1}\right).
    \end{align*}
    Since $v_2 \leq \varepsilon v_1$, it follows that $v_2^2 \leq \varepsilon v_1^2$. So we set $\delta=\min(\frac{1}{3}c_1^{-1/2}c^{1/2}, 1)$, so that the second term in the exponent of the second term can be absorbed by the first term in that exponent. Next, since $v_2 \geq \sqrt{v_1}$, the prefactor of the first term is at most $C$, and the prefactor of the second term can be omitted by modifying $c$ in that term.  Thus for all $K$ larger than a constant depending on the law of the random walk increment,
    \begin{align*}
    \P^{\mathsf{0}}_{\RW}\left(\sH_\v \not\in [\tfrac{v_1}{\mu} - Kv_2, \tfrac{v_1}{\mu} + Kv_2] \given \sH_\v < \infty\right) \leq C\exp\left(-c_2\min\left(\frac{K^2v_2^2}{v_1}, v_1\right)\right)
    \end{align*}

    \textbf{Case 2: $v_2 \leq \sqrt{v_1}$.} Similar to above, we have
    \begin{align*}
        \P^{\mathsf{0}}_{\RW}\left(\sH_\v < \infty\right)
         \geq \sum_{|k| \leq \sqrt{v_1}}\P^{\mathsf{0}}_{\RW}(\sfS(\tfrac{v_1}{\mu} + k) = \v) \geq \tfrac{2c_3}{\sqrt{v_1}}\exp(-3c_1)\,,
    \end{align*}
    and 
    \begin{align*}
        \sum_{K\sqrt{v_1} < |k| \leq \varepsilon v_1}\P^{\mathsf{0}}_{\RW}(\sfS(\tfrac{v_1} {\mu} + k) = \v) \leq \sum_{K\sqrt{v_1} < |k| \leq \varepsilon v_1}\tfrac{c_3}{v_1}\exp(-c_2\tfrac{k^2}{v_1}) \leq \tfrac{2c_3}{c_2K\sqrt{v_1}}\exp(-c_2K^2)\,,
    \end{align*}
    by a similar computation as in Case 1. Thus, for all $K$ larger than a constant depending on $C$,
    \begin{equation*}
    \P^{\mathsf{0}}_{\RW}\left(\sH_\v \not\in [\tfrac{v_1}{\mu} - K\sqrt{v_1}, \tfrac{v_1}{\mu} + K\sqrt{v_1}] \given \sH_\v < \infty\right) \leq C\exp\left(-c\min(K^2, v_1)\right). \qedhere
    \end{equation*}
\end{proof}

\subsection{2D random walk fluctuation bound}\label{s.2d rw fluctuations}

\begin{proof}[Proof of Lemma~\ref{l.random walk bridge maximum fluctuation}]
     Without loss of generality we may assume $q=1$. By horizontal translation invariance, we may assume $u_1 = 0$.  We use again that $\P^{\u, \v}_{\RW, n} = \tilde \P^{\u, \v}_{\RW, n}$ from Lemma~\ref{l.equivalence of bridge laws}. Let $\tilde X_1(i) = X_1(i) - v_1/n$, so that, under $\tilde \P^{\u}_{\RW}$, $\tilde S_1(k) = S_1(k) - kv_1/n$ is a one-dimensional mean zero random walk started from $0$ and, under $\tilde \P^{\u, \v}_{\RW, n}$, has endpoint $0$. So we need to bound
    $$\tilde\P^{\u, \v}_{\RW, n}\left( \max_{k\in\intint{1,n}} |\tilde S_1(k)| \geq Mn^{1/2}\right).$$
    By symmetry, the probability that the maximum occurs in $k\in\intint{1,n/2}$ is the same as that it occurs in $k\in\intint{n/2, n}$. Thus, by a union bound, 
    $$\tilde\P^{\u, \v}_{\RW, n}\left( \max_{k\in\intint{1,n}} |\tilde S_1(k)| \geq Mn^{1/2} \right) \leq 2\cdot\tilde\P^{\u, \v}_{\RW, n}\left( \max_{k\in\intint{1,n/2}} |\tilde S_1(k)| \geq Mn^{1/2} \right).$$

    Define the stopping time $\lambda$ by 
    $$\lambda := \min\left\{k \geq 1 : |\tilde S_1(k)| \geq Mn^{1/2}\right\}.$$
    We want to bound $\tilde\P^{\u, \v}_n(\lambda\leq n/2)$. By definition,
    $$\tilde\P^{\u, \v}_{\RW, n}(\lambda\leq n/2) = \frac{\tilde\P^{\u}(\lambda\leq n/2, \tilde \sfS(n) = 0)}{\tilde\P^{\u}_{\RW}(\tilde \sfS(n) = 0)}.$$
    By the uniform local limit theorem Lemma~\ref{l.ratio of local probabilities}, the denominator is lower bounded by $cn^{-1}$ for an absolute constant $c>0$. We analyze the numerator by decomposing on the value of $\lambda$ and applying the Markov property to obtain
    $$\tilde\P^{\u}_{\RW}(\lambda\leq n/2, \tilde \sfS(n) = 0) = \sum_{k=1}^{\lfloor n/2 \rfloor} \tilde\P^{\u}_{\RW}(\lambda = k, \tilde \sfS(n) = 0)
     = \sum_{k=1}^{\lfloor n/2 \rfloor}\tilde\E^{\u}_{\RW}\left[\one_{{\lambda = k}}\tilde\P^{\tilde \sfS(k)}(\tilde \sfS(n-k) = 0) \right].$$
    By the uniform local limit theorem Lemma~\ref{l.ratio of local probabilities}, there exists deterministic $C > 0$ such that, almost surely, for $k\in\intint{1,n/2}$,
    $$\tilde\P^{\tilde \sfS(k)}_{\RW}(\tilde \sfS(n-k) = 0) \leq C(n-k)^{-1} \leq Cn^{-1}.$$
    Thus,
    $
    \tilde\P^{\u}(\lambda\leq n/2, \tilde \sfS(n) = 0) \leq Cn^{-1}\cdot \tilde\P^{\u}(\lambda\leq n/2).
    $

    This yields that 
    \begin{align*}
    \tilde\P^{\u, \v}_{\RW, n}\left( \max_{k\in\intint{1,n/2}} |\tilde S_1(k)| \geq Mn^{1/2} \right) \leq C\cdot \tilde\P^{\u}_{\RW}\left( \max_{k\in\intint{1,n/2}} |\tilde S_1(k)| \geq Mn^{1/2} \right),
    \end{align*}
    which is bounded by $C\exp(-c\min(M^2,M\sqrt{n}))$ by a standard Chernoff bound and Doob's maximal inequality.
\end{proof}

\subsection{Random walk hitting a line}\label{s.rw hitting line}

\begin{proof}[Proof of Lemma~\ref{l.probability random walk hits line}]
Let $\phi(\theta) = \E[e^{\theta X}]$ be the moment generating function of $X$. Then $\phi(0) = 1$, $\phi'(0) = \E[X] = 0$, and $\phi$ is convex. Further, $\phi'(\theta^*) = \rho \phi(\theta^*) > 0$. Since $\E[X] = 0$, it follows that $\P(X < 0) > 0$, and so $\phi(\theta)$ increases to $\infty$ as $\theta$ decreases to the left boundary of the interval where $\phi$ is finite (which is negative and may be $-\infty)$. These facts together imply that there exists $\tilde\theta > 0$ such that $\phi(\theta^*-\tilde\theta) = \phi(\theta^*)$; further, $\theta^*-\tilde\theta < 0$.

We now consider the measure $\dbtilde\P$ obtained by tilting $X_i$ under $\tilde\P$ by $e^{-\tilde\theta X_i}$ for each $i$. Notice that no further normalization is required since $\phi(\theta^*-\tilde\theta) = \phi(\theta^*)$; indeed,
\begin{align*}
\tilde\E[e^{-\tilde\theta X_i}] = \E\left[e^{(\theta^*-\tilde\theta) X_i - \log \phi(\theta^*)}\right] = 1.
\end{align*}
 Then, under $\dbtilde\P$, the increments of $S$ remain i.i.d., but have mean given by $\phi'(\theta^*-\tilde\theta)/\phi(\theta^*-\tilde\theta) < 0$, by the convexity of $\phi$ along with $\phi'(0) = \E[X_i] = 0$ and $\theta^*-\tilde\theta < 0$.

Let $\tau = \min\{k: S(k) < -x\}$. We rewrite the probability we are bounding as $\tilde\P^0(S(k) \geq -x, k=1, 2, \ldots) = \tilde\P^0(\tau = \infty)$. Observe that, under $\dbtilde \P^0$, $\tau < \infty$ almost surely since $S$ has negative drift under $\dbtilde\P^0$. Now using this observation we analyse $\tilde\P^0(\tau<\infty)$ by writing
\begin{align*}
\tilde\P^0(\tau<\infty) = \sum_{n=1}^\infty \tilde\P^0(\tau = n) = \sum_{n=1}^\infty \dbtilde\E^0[\one_{\tau = n}e^{\tilde\theta S(n)}] = \sum_{n=1}^\infty \dbtilde\E^0[\one_{\tau = n}e^{\tilde\theta S(\tau)}] = \dbtilde\E^0[e^{\tilde\theta S(\tau)}].
\end{align*}
Write the overshoot $O_x = -(S(\tau)+x) >0 $. So
\begin{align*}
\tilde\P^0(\tau<\infty) = e^{-\tilde\theta x}\cdot\dbtilde\E^0[e^{-\tilde\theta O_x}].
\end{align*}

Since $O_x,\tilde\theta\geq 0$, the expectation is at most $1$, so $\tilde\P^0(\tau=\infty) \geq 1-e^{-\tilde\theta x}$. This completes the proof of the desired lower bound. Now we turn to the upper bound, which means we have to lower bound $\dbtilde\E^0[e^{-\tilde\theta O_x}]$. By Jensen's inequality,
\begin{align*}
\dbtilde\E^0[e^{-\tilde\theta O_x}] \geq e^{-\tilde\theta \dbtilde\E^0[O_x]}.
\end{align*}
So it suffices to upper bound $\dbtilde \E^0[O_x]$. By \cite[Theorem 2 (I)]{mogul1974absolute},
\begin{align}\label{e.ladder height moment bound}
\dbtilde \E^0[O_x] \leq 3\cdot \frac{\dbtilde\E[|X|^3]}{\dbtilde\E[X^2]}.
\end{align}
Recall that $\dbtilde\E^0[|X|^\alpha] = \E^0[|X|^\alpha e^{(\theta^*-\tilde\theta)X-\log\phi(\theta^*)}]$ for each $\alpha\in\R$. Let $\theta_0>0$ be such that $\phi(\theta_0) < \infty$. By the continuity of $\theta \mapsto \E[|X|^\alpha\exp(\theta X - \log\phi(\theta))]$ for each $\alpha>0$, and the fact that $\E^0[|X|^3]/\E^0[X^2]$ is finite,   \eqref{e.ladder height moment bound} is bounded by a constant $C$ depending on only the law of $X$ under $\P^0$ as long as $|\theta|\leq \theta_0$. That $\theta^*, \tilde\theta\leq\theta_0$ is guaranteed by taking $\rho_0$ small enough by Lemma~\ref{l.theta control}.
Overall, we obtain that, for some $C>0$ depending on only the law of $X_1$ under $\P^0$, 
\begin{align*}
\P^0(\tau<\infty) \geq \exp\left(-\tilde\theta\left[x+C\right]\right).
\end{align*}

Lemma~\ref{l.theta control} guarantees that $\tilde\theta\in[c\rho, c^{-1}\rho]$ for some constant $c>0$ depending on only the law of $X$ under $\P$, completing the proof.

The fact that the same holds for the marginal of a two-dimensional random walk follows from the continuity of all the quantities that appear in the above proof as a function of the exponential tilt parameter for the two-dimensional random walk.
\end{proof}

\begin{lemma}\label{l.theta control}
Let $\phi$, $\rho$, $\theta^*,\tilde\theta$, and $\theta_0$ be as in the proof of Lemma~\ref{l.probability random walk hits line} above; in particular $0<\theta^*\leq \theta_0$. Then there exists $c>0$ depending on only the law of $X$ under $\P$ such that $c\rho< \theta^*,\tilde\theta \leq c^{-1}\rho$.
\end{lemma}

\begin{proof}
We first note that $\phi(\theta)$ is strongly convex: indeed, 
$$\phi''(\theta) = \E[X^2e^{\theta X}] \geq \E[X^2e^{\theta X}\one_{X\geq 0}] \geq \E[X^2\one_{X\geq 0}] =: m > 0,$$
the final inequality since $\E[X] = 0$ implies $\P(X\geq 0)>0$. Thus it follows that, for some $m>0$, and all $\theta\in\R$, $\phi(\theta) \geq m\theta^2$; this also uses that $\phi'(0) = \E[X]= 0$.
For  any  $\theta$ we write
\begin{align}\label{e.phi in terms of phi''}
\phi(\theta) - 1 = \phi(\theta) - \phi(0) = \int_0^\theta \int_0^x \phi''(y)\,\diff y\,\diff x
\end{align}
to conclude that $|\theta| \leq m^{-1}\sqrt{\phi(\theta)}$. In particular,
$$|\theta^*-\tilde\theta| \leq m^{-1}\sqrt{\phi(\theta^*-\tilde\theta)} = m^{-1}\sqrt{\phi(\theta^*)} \leq m^{-1}\sqrt{\phi(\theta_0)}$$
since $\phi$ is increasing on $[0,\infty)$ and $\theta^*\leq \theta_0$. Similarly $\theta^* \leq m^{-1}\sqrt{\phi(\theta_0)}$ (which may be weaker than the earlier assumed $\theta\leq \theta_0$). 

Next, let $M = \sup_{|\theta| \leq m^{-1}\sqrt{\phi(\theta_0)}}\phi''(\theta)$, and note that $m$ serves as a lower bound on the infimum of the same. Using \eqref{e.phi in terms of phi''}, we obtain that
\begin{align*}
\phi(\theta^*) &\in [1+m(\theta^*)^2, 1+M(\theta^*)^2] \quad\text{and}\\
\phi(\theta^*-\tilde\theta) &\in [1+m(\theta^*-\tilde\theta)^2, 1+M(\theta^*-\tilde\theta)^2]
\end{align*}
Since the quantities on the left are equal, we conclude that for some $c>0$ depending on only $m$ and $M$,
\begin{align*}
c\theta^* \leq |\theta^*-\tilde\theta| \leq c^{-1}\theta^*.
\end{align*}

Finally, let $L = \sup_{|\theta| \leq c^{-1}\sqrt{\phi(\theta_0)}}(\log\phi)''(\theta)$ and $\ell = \inf_{|\theta| \leq c^{-1}\sqrt{\phi(\theta_0)}}(\log\phi)''(\theta)$; note that $\ell>0$. Then,
\begin{align*}
\rho = \frac{\phi'(\theta^*)}{\phi(\theta^*)} = \frac{\phi'(\theta^*)}{\phi(\theta^*)} - \frac{\phi'(0)}{\phi(0)} = \int_0^{\theta^*} (\log\phi)''(t)\,\diff t \in [\ell\theta^*,L\theta^*]
\end{align*}
This establishes that there exists a $c>0$ depending on only the law of $X$ under $\P$ such that, if $\theta^* \leq \theta_0$, then $c\rho \leq \theta^*, |\theta^*-\tilde\theta| \leq c^{-1}\rho$. That $\theta\leq \theta_0$ is guaranteed by the assumption $\rho\leq \rho_0$ and setting $\rho_0$ small enough, by Lemma~\ref{l.tilt bound}. This completes the proof.
\end{proof}

\bibliographystyle{abbrv}
\bibliography{sosUB}

\end{document}